\documentclass[11pt,letterpaper]{article}
\usepackage[T1]{fontenc}
\usepackage[margin=1.05in,headheight=14pt]{geometry}
\usepackage{amsmath,amssymb,amsthm,mathtools,microtype,fancyhdr,xcolor}
\usepackage{tikz}
\definecolor{isoPrimal}{RGB}{22,65,113}
\definecolor{isoDual}{RGB}{179,66,12}
\definecolor{isoRadius}{RGB}{0,103,88}
\definecolor{isoGuide}{RGB}{151,158,164}
\definecolor{isoShade}{RGB}{232,243,242}
\definecolor{isoCommon}{RGB}{255,213,106}
\definecolor{isoFirst}{RGB}{82,47,158}
\definecolor{isoSecond}{RGB}{0,126,105}
\definecolor{paperlink}{RGB}{0,0,114}
\usepackage[colorlinks=true,linktoc=all,allcolors=paperlink,pdftitle={Double-dimer loops on isoradial graphs},pdfauthor={Zhongyang Li}]{hyperref}
\newtheorem{theorem}{Theorem}[section]
\newtheorem{lemma}[theorem]{Lemma}
\newtheorem{proposition}[theorem]{Proposition}
\newtheorem{corollary}[theorem]{Corollary}
\theoremstyle{remark}
\newtheorem*{remark}{Remark}
\numberwithin{equation}{section}
\newcommand{\clauseref}[1]{\textup{(\ref{#1})}}
\newcommand{\CLE}{\mathrm{CLE}_4}
\newcommand{\ii}{\mathrm i}
\newcommand{\E}{\mathbb E}
\DeclareMathOperator{\dist}{dist}
\newcommand{\D}{\mathbb D}
\newcommand{\PP}{\mathbb P}
\DeclareMathOperator{\diam}{diam}
\newcommand{\dd}{\mathrm d}
\DeclareMathOperator{\Tr}{Tr}
\newcommand{\Om}{\Omega}
\newcommand{\eps}{\varepsilon}

\newcommand{\cL}{\mathcal L}
\newcommand{\ddt}{\delta\downarrow0}
\newcommand{\ind}{\mathbf1}
\newcommand{\tr}{\operatorname{tr}}
\newcommand{\supp}{\operatorname{supp}}

\newcommand{\ZZ}{\mathbb Z}
\newcommand{\RR}{\mathbb R}

\newcommand{\curl}{\operatorname{curl}}
\newcommand{\Cov}{\operatorname{Cov}}

\newcommand{\fillset}{\operatorname{fill}}

\title{Double-dimer loops on isoradial double graphs\\in simply and multiply connected domains}
\author{Zhongyang Li\\ \small Department of Mathematics, University of Connecticut}
\date{}
\begin{document}
\maketitle
\begin{abstract}
We study the loops formed by two independent critical dimer coverings of an isoradial double graph with a uniform angle bound. We prove global convergence of whole curves up to reparametrization and reversal, retaining multiplicities. In a bounded simply connected Jordan domain with kernel convergence and Hausdorff convergence of the boundaries, the limit is the nested conformal loop ensemble of parameter four~($\CLE$). In a bounded domain with finitely many disjoint Jordan boundary components and at least one hole we delete one outer primal vertex and one edge midpoint on each inner boundary, assuming uniform convergence of each boundary curve up to reparametrization. When the deletion sites converge, we prove global convergence without conditioning. In units of one contour jump the limiting relative heights are the difference of two independent lattice Gaussians. At each height difference the limiting loops come from iterated two-valued sets of a Gaussian free field with a harmonic shift. We obtain this same law by prescribing the difference or both individual matching sectors in the stated ranges, even when the marks move. For arbitrarily moving sites, the free curve laws converge if and only if the joint law of the parities of the loop counts around the holes converges. Moving just the outer deletion can prevent convergence. In an annulus we also treat the full graph without deletions. In both models, at fixed or random heights, the contractible ensembles in the remaining domains are independent given all separating loops. Their outermost layers come from critical Brownian loop soups conditioned to have no separating cluster, with independent nested~$\CLE$ inside the loops.
\end{abstract}

\begingroup
\small
\let\stdaddvspace\addvspace
\renewcommand{\addvspace}[1]{\stdaddvspace{6pt}}
\makeatletter
\renewcommand*\l@section{\@dottedtocline{1}{1.25em}{2.3em}}
\makeatother
\tableofcontents
\endgroup
\clearpage
\section{The model and the three main theorems}\label{sec:intro}

A \emph{dimer covering}, or perfect matching, of a graph is a subset of edges that covers each vertex exactly once. On a finite graph with positive edge weights, we sample a covering with probability proportional to the product of its edge weights. In the symmetric difference of two independent coverings, each vertex has degree zero or two. The edges thus form disjoint cycles alternating between the two coverings. We call these cycles \emph{double-dimer loops}.

Do the loops converge as whole curves, even near a rough boundary? Theorem~\ref{th:global} treats simply connected Jordan domains. With holes, the answer can depend on a single boundary vertex.

In the marked model of Section~\ref{sec:holes-model}, independent sampling leaves the relative heights random. We prove that the full unoriented loop ensemble converges in law if and only if the parities of the loop counts around the holes converge jointly in law (Theorem~\ref{main}\clauseref{case:parity}). For any positive number of holes, moving just the outer deletion can prevent convergence (Proposition~\ref{prop:free-example}).

\subsection{Isoradial graphs and the curve topology}\label{sec:model}
Our \emph{primal graph} is an \emph{isoradial graph} embedded in the whole plane by straight edges. Each face is inscribed in a circle of the same radius~$\delta$, with its center strictly inside the face. The \emph{dual graph} has one vertex at the circumcenter of each primal face. For each primal edge~$e$, the dual edge~$e^*$ is the straight segment joining the circumcenters of the two faces sharing~$e$.

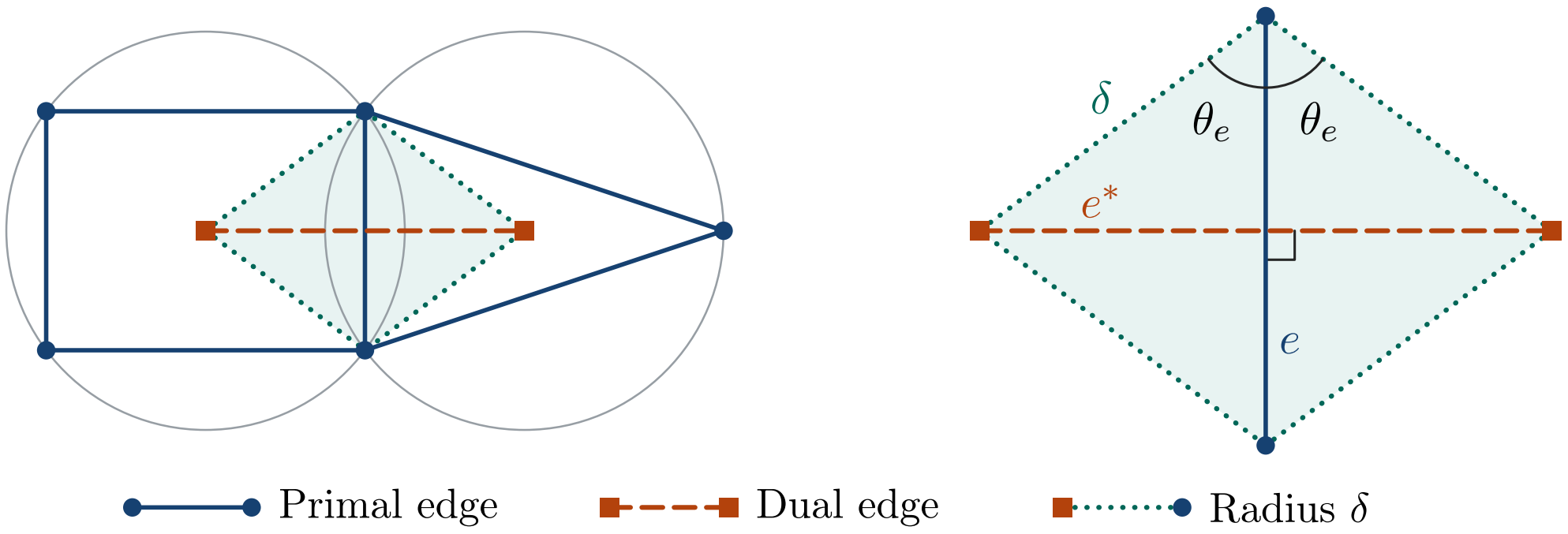
\begin{figure}[!ht]
\centering
\begin{tikzpicture}[
  line join=round, line cap=round, font=\normalsize,
  primal/.style={draw=isoPrimal,line width=1.05pt},
  dual/.style={draw=isoDual,line width=1.15pt,dash pattern=on 5pt off 2.7pt},
  radial/.style={draw=isoRadius,line width=1.2pt,dash pattern=on 0pt off 2.75pt},
  guide/.style={draw=isoGuide,line width=.48pt},
  anglemark/.style={draw=black!85,line width=.58pt},
  vertex/.style={circle,fill=isoPrimal,inner sep=0pt,minimum size=4.4pt},
  centerpoint/.style={rectangle,fill=isoDual,inner sep=0pt,minimum size=4.7pt},
  keylabel/.style={anchor=west,inner sep=0pt,font=\small}]
  \begin{scope}[x=1.67cm,y=1.67cm]
    \fill[isoShade] (0,.6)--(.8,0)--(0,-.6)--(-.8,0)--cycle;
    \foreach \x in {-.8,.8} \draw[guide] (\x,0) circle[radius=1];
    \draw[primal] (0,.6)--(-1.6,.6)--(-1.6,-.6)--(0,-.6)--(1.8,0)--cycle;
    \draw[radial] (0,.6)--(.8,0)--(0,-.6)--(-.8,0)--cycle;
    \draw[primal] (0,.6)--(0,-.6);
    \draw[dual] (-.8,0)--(.8,0);
    \foreach \p in {(-1.6,.6),(-1.6,-.6),(0,.6),(0,-.6),(1.8,0)}
      \node[vertex] at \p {};
    \foreach \x in {-.8,.8} \node[centerpoint] at (\x,0) {};
  \end{scope}
  \begin{scope}[shift={(7.55cm,0)},x=3cm,y=3cm]
    \filldraw[fill=isoShade,radial] (0,.6)--(.8,0)--(0,-.6)--(-.8,0)--cycle;
    \draw[anglemark] (.081,0)--(.081,-.081)--(0,-.081);
    \draw[primal] (0,.6)--(0,-.6);
    \draw[dual] (-.8,0)--(.8,0);
    \draw[anglemark] (-.16,.48) arc[start angle={-90-atan(4/3)},
      end angle={-90+atan(4/3)},radius=.2];
    \foreach \x in {-.15,.15} \node at (\x,.305) {$\theta_e$};
    \node[isoRadius,above left,inner sep=2.2pt] at (-.4,.3) {$\delta$};
    \node[isoPrimal,right,inner sep=3pt] at (0,-.315) {$e$};
    \node[isoDual,above,inner sep=3pt] at (-.46,0) {$e^*$};
    \foreach \y in {-.6,.6} \node[vertex] at (0,\y) {};
    \foreach \x in {-.8,.8} \node[centerpoint] at (\x,0) {};
  \end{scope}
  \begin{scope}[shift={(-1.95cm,-2.32cm)}]
    \draw[primal] (0,0) node[vertex] {} -- (1,0) node[vertex] {};
    \node[keylabel] at (1.22,0) {Primal edge};
    \draw[dual] (4,0) node[centerpoint] {} -- (5,0) node[centerpoint] {};
    \node[keylabel] at (5.22,0) {Dual edge};
    \draw[radial] (7.8,0) node[centerpoint] {} -- (8.8,0) node[vertex] {};
    \node[keylabel] at (9.02,0) {Radius~$\delta$};
  \end{scope}
\end{tikzpicture}
\caption{The squares mark the circumcenters of two adjacent faces (left). In the enlarged diamond (right), $e$ bisects the angle~$2\theta_e$, giving~$|e|=2\delta\cos\theta_e$ and~$|e^*|=2\delta\sin\theta_e$.}
\label{fig:diamond}
\end{figure}

The four radii from these two centers to the endpoints of~$e$ form a rhombus of side~$\delta$, the \emph{diamond} of~$e$, with diagonals~$e$ and~$e^*$ (Figure~\ref{fig:diamond}). We require the diamonds to tile the plane. Write~$2\theta_e$ for the angle at either primal vertex of the diamond. We assume~$\theta_0\le\theta_e\le\pi/2-\theta_0$ for some~$\theta_0>0$ independent of~$e$ and~$\delta$. The graph may vary as~$\delta\downarrow0$ and need not be periodic.

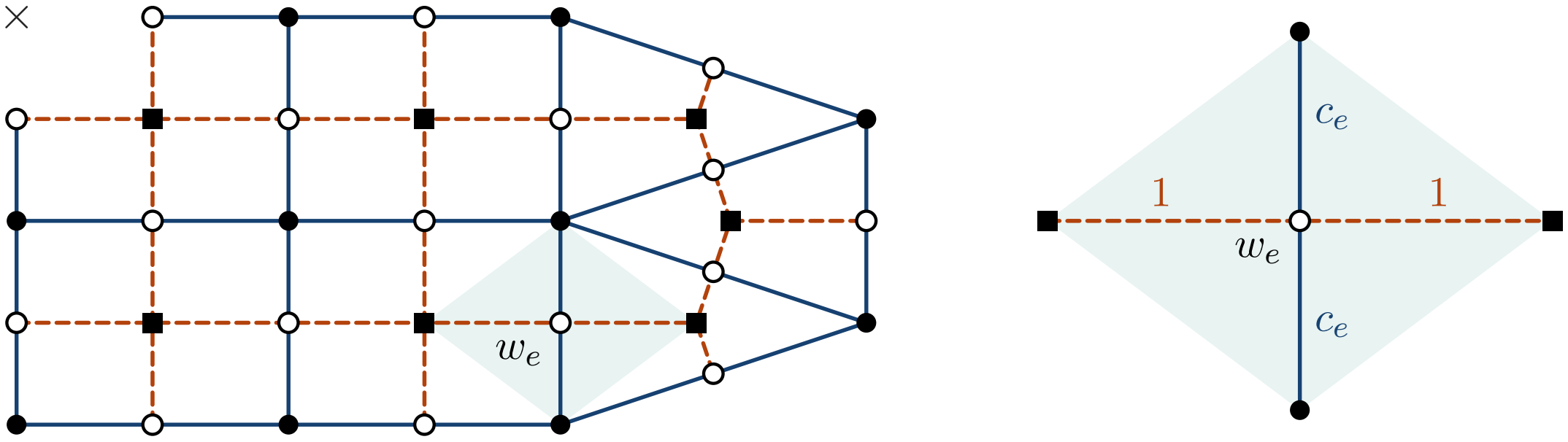
\begin{figure}[!ht]
\centering
\begin{tikzpicture}[
  line join=round, line cap=round, font=\normalsize,
  phalf/.style={draw=isoPrimal,line width=1.02pt},
  dhalf/.style={draw=isoDual,line width=1.04pt,dash pattern=on 3.15pt off 2pt},
  psite/.style={circle,fill=black,inner sep=0pt,minimum size=5.1pt},
  dsite/.style={rectangle,fill=black,inner sep=0pt,minimum size=5.1pt},
  wsite/.style={circle,draw=black,fill=white,line width=.82pt,inner sep=0pt,minimum size=5pt}]
  \begin{scope}[x=1.54cm,y=1.54cm]
    \fill[isoShade] (0,.6)--(.8,0)--(0,-.6)--(-.8,0)--cycle;
    \draw[phalf] (-3.2,1.2)--(-3.2,-.6)--(0,-.6);
    \draw[phalf] (-3.2,.6)--(0,.6) (-2.4,1.8)--(0,1.8);
    \draw[phalf] (-1.6,-.6)--(-1.6,1.8) (0,-.6)--(0,1.8);
    \draw[phalf] (0,-.6)--(1.8,0)--(0,.6)--(1.8,1.2)--(0,1.8)
                 (1.8,0)--(1.8,1.2);
    \foreach \x in {-2.4,-.8} \draw[dhalf] (\x,-.6)--(\x,1.8);
    \foreach \y in {0,1.2} \draw[dhalf] (-3.2,\y)--(.8,\y);
    \draw[dhalf] (.9,-.3)--(.8,0)--(1,.6)--(.8,1.2)--(.9,1.5)
                 (1,.6)--(1.8,.6);
    \foreach \x in {-1.6,0} \foreach \y in {-.6,.6,1.8}
      \node[psite] at (\x,\y) {};
    \foreach \p in {(-3.2,-.6),(-3.2,.6),(1.8,0),(1.8,1.2)}
      \node[psite] at \p {};
    \foreach \x in {-2.4,-.8,.8} \foreach \y in {0,1.2}
      \node[dsite] at (\x,\y) {};
    \node[dsite] at (1,.6) {};
    \foreach \x in {-3.2,-1.6,0} \foreach \y in {0,1.2}
      \node[wsite] at (\x,\y) {};
    \foreach \x in {-2.4,-.8} \foreach \y in {-.6,.6,1.8}
      \node[wsite] at (\x,\y) {};
    \foreach \y in {-.3,.3,.9,1.5} \node[wsite] at (.9,\y) {};
    \node[wsite] at (1.8,.6) {};
    \node[black!85,font=\large,inner sep=0pt] at (-3.2,1.8) {$\times$};
    \node[below left,inner sep=4.4pt] at (0,0) {$w_e$};
  \end{scope}
  \begin{scope}[shift={(6.7cm,.924cm)},x=2.86cm,y=2.86cm]
    \fill[isoShade] (0,.6)--(.8,0)--(0,-.6)--(-.8,0)--cycle;
    \draw[phalf] (0,-.6)--(0,.6);
    \draw[dhalf] (-.8,0)--(.8,0);
    \foreach \y in {-.6,.6} \node[psite] at (0,\y) {};
    \foreach \x in {-.8,.8} \node[dsite] at (\x,0) {};
    \node[wsite] at (0,0) {};
    \node[below left,inner sep=4.4pt] at (0,0) {$w_e$};
    \foreach \y in {-.33,.33} \node[isoPrimal,right] at (0,\y) {$c_e$};
    \foreach \x in {-.44,.44} \node[isoDual,above] at (\x,0) {$1$};
  \end{scope}
\end{tikzpicture}
\caption{The cross marks the deleted corner of the double graph. Black disks are primal vertices and black squares are dual vertices. The right panel shows the weights at the white midpoint~$w_e$.}
\label{fig:double-graph}
\end{figure}

\paragraph{The double graph.}
Retain a finite region of faces bounded by disjoint simple primal cycles, together with their edges and vertices. Overlay the primal graph with the interior dual. Color the primal vertices and the dual vertices of the retained faces black. At each edge midpoint~$w_e$ put a white vertex joined to both endpoints of~$e$ and to each adjacent retained face center. With the boundary deletions specified below, this overlay is the \emph{double graph} (Figure~\ref{fig:double-graph}). Its half-edges have weights
\begin{equation}\label{eq:weights}
 c_e=|e^*|/|e|=\tan\theta_e\quad\text{on primal halves},
 \qquad 1\quad\text{on dual halves}\,.
\end{equation}
Multiplying the weights at each~$w_e$ by~$c_e^{-1/2}$ gives the critical weights of~\cite[p.~282]{LiH} in the square-root gauge. This leaves the law unchanged since every covering uses exactly one edge at~$w_e$.

\newpage

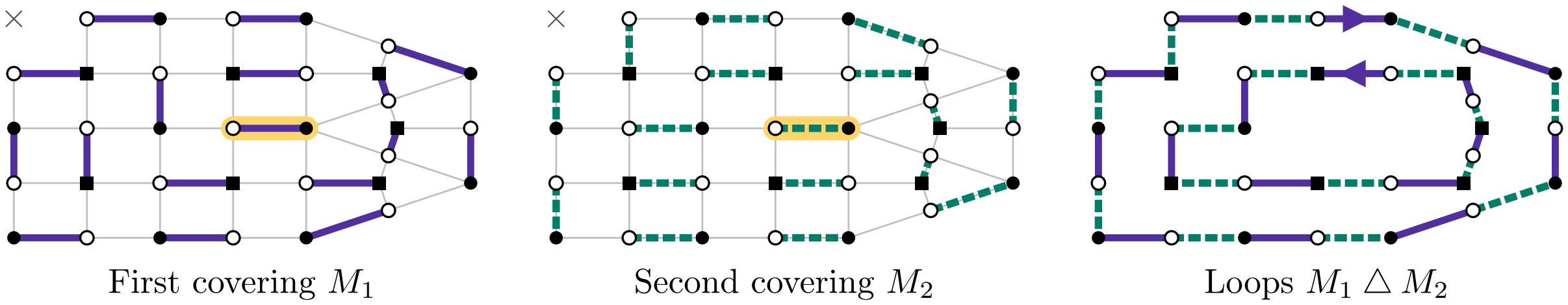
\begin{figure}[!ht]
\centering
\begin{tikzpicture}[
  x=.093cm,y=.093cm,line join=round,line cap=round,
  scaffold/.style={draw=black!25,line width=.52pt},
  firstdimer/.style={draw=isoFirst,line width=2.05pt},
  seconddimer/.style={draw=isoSecond,line width=2.15pt,line cap=butt,
    dash pattern=on 3.6pt off 1.25pt},
  primaldot/.style={circle,fill=black,inner sep=0pt,minimum size=3.85pt},
  dualdot/.style={rectangle,fill=black,inner sep=0pt,minimum size=3.95pt},
  whitedot/.style={circle,draw=black,fill=white,line width=.63pt,
    inner sep=0pt,minimum size=3.85pt}]
  \foreach \panel/\offset in {1/0,2/5.52,3/11.04} {
  \begin{scope}[xshift=\offset cm]
    \ifnum\panel<3
      \draw[scaffold] (-32,12)--(-32,-6)--(0,-6)
        (-32,6)--(0,6) (-24,18)--(0,18)
        (-16,-6)--(-16,18) (0,-6)--(0,18)
        (0,-6)--(18,0)--(0,6)--(18,12)--(0,18) (18,0)--(18,12)
        (-24,-6)--(-24,18) (-8,-6)--(-8,18)
        (-32,0)--(8,0) (-32,12)--(8,12)
        (9,-3)--(8,0)--(10,6)--(8,12)--(9,15) (10,6)--(18,6);
      \node[black!70,inner sep=0pt,font=\small] at (-32,18) {$\times$};
    \fi
    \ifnum\panel=2\else
      \draw[firstdimer]
        (-32,0)--(-32,6) (-32,12)--(-24,12) (-24,-6)--(-32,-6) (-24,6)--(-24,0)
        (-24,18)--(-16,18) (-16,0)--(-8,0) (-16,12)--(-16,6) (-8,-6)--(-16,-6)
        (-8,18)--(0,18) (0,0)--(8,0) (0,12)--(-8,12) (9,-3)--(0,-6)
        (9,3)--(10,6) (9,9)--(8,12) (9,15)--(18,12) (18,6)--(18,0);
    \fi
    \ifnum\panel=1\else
      \draw[seconddimer]
        (-32,0)--(-32,-6) (-32,12)--(-32,6) (-24,-6)--(-16,-6) (-24,6)--(-16,6)
        (-24,18)--(-24,12) (-16,0)--(-24,0) (-16,12)--(-8,12) (-8,-6)--(0,-6)
        (-8,18)--(-16,18) (0,0)--(-8,0) (0,12)--(8,12) (9,-3)--(18,0)
        (9,3)--(8,0) (9,9)--(10,6) (9,15)--(0,18) (18,6)--(18,12);
    \fi
    \ifnum\panel<3
      \draw[isoCommon,line width=7pt] (-8,6)--(0,6);
      \ifnum\panel=1
        \draw[firstdimer] (-8,6)--(0,6);
      \else
        \draw[seconddimer] (-8,6)--(0,6);
      \fi
      \node[whitedot] at (-8,6) {};
      \node[primaldot] at (0,6) {};
    \fi
    \foreach \p in {(-16,18),(0,18),(18,12),(-32,6),(-16,6),(18,0),(-32,-6),(-16,-6),(0,-6)}
      \node[primaldot] at \p {};
    \foreach \p in {(-24,12),(-8,12),(8,12),(10,6),(-24,0),(-8,0),(8,0)}
      \node[dualdot] at \p {};
    \foreach \p in {(-24,18),(-8,18),(9,15),(-32,12),(-16,12),(0,12),(9,9),(-24,6),(18,6),(9,3),(-32,0),(-16,0),(0,0),(9,-3),(-24,-6),(-8,-6)}
      \node[whitedot] at \p {};
    \ifnum\panel=1
      \node[font=\small] at (-7,-11.1) {First covering~$M_1$};
    \else\ifnum\panel=2
      \node[font=\small] at (-7,-11.1) {Second covering~$M_2$};
    \else
      \fill[isoFirst] (-2.25,18)--(-5.25,19.5)--(-5.25,16.5)--cycle;
      \fill[isoFirst] (-5.75,12)--(-2.75,13.5)--(-2.75,10.5)--cycle;
      \node[font=\small] at (-7,-11.1) {Loops~$M_1\mathbin{\triangle} M_2$};
    \fi\fi
  \end{scope}
  }
\end{tikzpicture}
\caption{Two dimer coverings of the graph in Figure~\ref{fig:double-graph}. The highlighted common edge cancels in the symmetric difference~$M_1\mathbin{\triangle} M_2$, leaving two nested loops of 18 and 14 edges.}
\label{fig:coverings}
\end{figure}

Given coverings~$M_1$ and~$M_2$, orient each double-dimer loop from white to black along edges of~$M_1$ and from black to white along edges of~$M_2$. Its sign~$\sigma_\gamma$ is~$+1$ for a counterclockwise loop and~$-1$ for a clockwise loop. In Figure~\ref{fig:coverings} the outer loop has sign~$-1$ and the inner loop has sign~$+1$. The curve ensembles themselves are unoriented.

\paragraph{Topology.}
For parametrized loops~$\gamma,\widetilde\gamma$ use the distance~$\inf_\psi\|\gamma-\widetilde\gamma\circ\psi\|_\infty$ over circle homeomorphisms of either orientation. We take simple loops modulo these homeomorphisms. The cost of a partial one-to-one matching is the supremum of the paired curve distances and the half-diameters of all unmatched curves. We take the infimum over matchings. This keeps multiplicities. Section~\ref{sec:metric} describes the ambient complete space. Global convergence in law in a bounded box refers to this matching metric on collections having only finitely many loops above each positive diameter threshold.

The \emph{fill}~$\fillset(K)$ of a compact connected set~$K$ in the plane is the union of~$K$ and all bounded components of its complement. In a bounded box, to prove global convergence it suffices to couple along a further subsequence of every subsequence so that almost surely, for every~$a>0$, all loops on either side of diameter at least~$a$ eventually have partners, with the largest distance of paired curves tending to zero. Indeed, the remaining unmatched loops cost at most~$a/2$. The local version used in the proof is stated in Section~\ref{sec:access}.

\newpage
\subsection{Simply connected domains}\label{sec:simply}
Let~$D\subsetneq\mathbb C$ be simply connected and~$o\in D$. Take all faces bounded by one simple primal cycle, let~$D_\delta$ be its interior and delete any one boundary primal vertex~$a_\delta$. Assume~$o\in D_\delta$ and~$(D_\delta,o)\to(D,o)$ in the Carath\'eodory kernel sense. Write~$\mathcal L_\delta$ for the resulting loops and~$\mathcal L$ for the nested conformal loop ensemble of parameter four in~$D$, denoted by~$\CLE(D)$. Nesting means that we repeat the construction independently inside each loop of the first layer, and continue recursively.

\begin{theorem}[Global curve limit]\label{th:global}
Suppose that~$D$ is a bounded Jordan domain and that, in addition to kernel convergence,~$\partial D_\delta\to\partial D$ in Hausdorff distance. Then~$\mathcal L_\delta$ converges globally in law to~$\mathcal L$ as a collection of curves with multiplicities. For each~$a>0$,
\begin{equation}\label{e:strong}
 \lim_{\eta\downarrow0}\limsup_{\delta\downarrow0}
 \PP\big(\exists\gamma\in\mathcal L_\delta:\
 \diam\gamma\ge a,\ \dist(\gamma,\partial D)\le\eta\big)=0\,.
\end{equation}
\end{theorem}

Uniform convergence of boundary parametrizations suffices for the domain assumptions by winding numbers and compact inclusion. The \hyperref[prop:rooms]{two-square example} at the end of Section~\ref{s:end} shows why kernel convergence alone does not suffice.

Estimate~\eqref{e:strong} concerns all macroscopic loops, including those that make only a short visit to the boundary layer. We first match whole loops selected by a fixed interior window, even for an unbounded proper simply connected kernel (Theorem~\ref{th:local}). To pass to the global metric we also have to control loops whose entire traces lie close to the boundary. Sections~\ref{s:tree}--\ref{s:end} prove this additional estimate and combine the two arguments.

\subsection{Boundary conditions with holes}\label{sec:holes-model}
A loop surrounding several holes contributes to all their heights at once. We label the boundary components so that we can prescribe all relative heights. In the simply connected arguments~$D$ denotes the domain and~$o$ a basepoint. In the results with holes we use~$\Om$ for the domain,~$D$ for the vector of height differences and~$o$ for the outer deletion when there is one.

Let~$\Om$ be a bounded domain with outer Jordan boundary~$B_0$ and~$g\ge1$ disjoint Jordan curves~$B_i$ bounding distinct holes, disjoint also from~$B_0$. Fix a point in each open hole, and take infinity for the exterior. Retain all faces between disjoint simple primal cycles with the same nesting. Denote the resulting open domain by~$\Om_\delta$. Write~$V,E,F$ for the primal vertices, edges and retained faces.

Use the overlay and weights of~\eqref{eq:weights} with the following boundary conditions.
\begin{description}
\item[Unmarked annulus.] Take~$g=1$ and keep the full overlay. We also use~$A,A_\delta$ for~$\Om,\Om_\delta$. The two cycles converge in Hausdorff distance to their corresponding boundaries and the inner cycle eventually surrounds the chosen hole point.
\item[Marked domain.] Take~$g\ge1$. Delete one boundary primal black vertex~$o$ on component zero and one white midpoint of a boundary edge~$r_i$ on each component~$i>0$. For the square-grid convention with at least two holes see~\cite[Section~5.3]{Ba}. The choices are arbitrary and may move with the mesh. The boundary parametrizations converge uniformly up to homeomorphism on each component.
\end{description}
Euler's formula gives~$|E|-|V|-|F|=g-1$. Thus both conventions balance the two colors, whereas the full overlay with more than one hole has no perfect matching. Existence for the two conventions follows from Lemmas~\ref{lem:factor} and~\ref{forest}. Both approximation hypotheses give eventual inclusion of compact subsets in the corresponding open regions, by winding stability in the marked case and by connecting points away from the limiting curves to points of known side in the unmarked case. For the latter argument the outer cycle surrounds the chosen hole point by nesting, and the inner cycle is eventually disjoint from any fixed path to infinity in the exterior of the limiting inner curve.

We call a loop \emph{separating} or \emph{essential} if it surrounds one or more chosen hole points. We use this convention even for discrete loops touching a polygonal boundary. In the continuum the remaining loops are contractible.

For a single matching write~$S_i$ for its signed white-to-black intersection count with a generic oriented cut from hole~$i$ to infinity. Take the cut tangent first in the oriented intersection, so a positive circuit about that hole contributes one. For one hole write~$\iota(wb)$ for the signed count on the half-edge~$w\to b$ and put~$F_\delta=S_1$. Use superscripts to distinguish the two independent matchings, which we call replicas. Off the loop traces put~$H_\delta(z)=\sum_{\gamma}\sigma_\gamma\ind_{\{z\text{ inside }\gamma\}}$, summing over all loops. At the chosen point in hole~$i$ its value is
\begin{equation*}
 D_i=S_i^{(1)}-S_i^{(2)}
 =\sum_{\gamma:\ i\text{ inside }\gamma}\sigma_\gamma .
\end{equation*}
Thus~$D=(D_i)_{i=1}^g$ records the relative boundary heights in units of one contour jump. Since each difference is independent of the cut, a change of cuts shifts~$S=(S_i)_{i=1}^g$ by a deterministic vector. Let~$X_\delta=F_\delta-\E F_\delta$ in the unmarked annulus. In the marked model use~$X=S-m_\delta$ with~$m_\delta$ any vector of integer coordinate medians. This convention chooses a cut-independent lattice origin up to a possible choice of median. A single matching sector specifies the value of~$X_\delta$ or~$X$, respectively.

\subsection{Global convergence in domains with holes}\label{sec:free-intro}

In the \emph{free law} we sample the two matchings independently with their original weights, with the same deletions in the marked case. No heights or loop counts are prescribed. In this subsection and the next, write~$D_\delta$ for the discrete difference vector,~$\Gamma_\delta$ for the unoriented curves and~$D,\Gamma$ for their respective limits when they exist. The same family of continuum laws describes both fixed and random heights. We first define the law at a prescribed height vector and then give the weights with which these laws occur under free sampling.

\paragraph{The field at a prescribed height difference.}
Let~$\omega_i$ be harmonic measure of~$B_i$ in~$\Om$, with boundary value one on~$B_i$ and zero on the other components. Set~$a=2\lambda=\sqrt{\pi/2}$. For~$n=(n_1,\ldots,n_g)\in\ZZ^g$, the field from which we construct the limiting loops is
\begin{equation}\label{eq:shifted-field}
 \Psi_n=\Phi_\Om+a\sum_{i=1}^g n_i\omega_i\,,
 \qquad \operatorname{Cov}(\Phi_\Om)=(-\Delta_\Om)^{-1}\,,
\end{equation}
where~$\Phi_\Om$ is the zero-Dirichlet Gaussian free field. The outer boundary value is zero and the value at hole~$i$ is~$an_i$.

Start with~$\Om$ and the field~\eqref{eq:shifted-field}. In each parent domain subtract the current outer value and take the two-valued set of~\cite[Section~3.4]{FPS} at levels~$-a,a$. Its conditional harmonic function has values~$\pm a$ on the new boundaries and keeps the subtracted data on surviving old boundaries. Retain the new boundary loops of the complementary domains and iterate with the inherited data. Denote this law by~$\cL(\Om,n)$. Section~\ref{sec:identify} uses uniqueness and measurability from~\cite{FPS} and verifies that these boundaries consist of inherited components and new Jordan loops. In simply connected cells this gives ordinary nested~$\CLE$ by~\cite[Theorem~2.20]{ALS}.

\paragraph{The heights under free sampling.}
For a separating loop~$\gamma$ let~$v(\gamma)\in\{0,1\}^g$ indicate the holes it surrounds. Write~$\mathcal A_\delta$ for the separating loops of~$\Gamma_\delta$ and set
\begin{equation}\label{eq:free-parity}
 \mathcal R=(\ZZ/2\ZZ)^g,\qquad
 R_\delta=D_\delta\bmod 2
      =\sum_{\gamma\in\mathcal A_\delta} v(\gamma)\bmod 2\,.
\end{equation}
Indeed the two possible signs of a loop agree modulo two. Thus the unoriented curves determine~$R_\delta$ even though they need not determine~$D_\delta$. For example, suppose one separating loop surrounds both holes of a two-hole domain and there are no other separating loops. The possible differences are~$(1,1)$ and~$(-1,-1)$. If the separating loops consist instead of two loops surrounding one hole each, with different holes inside them, all four sign pairs are possible under free sampling. Both configurations have parity~$(1,1)$.

The weights of the heights use the matrix of Dirichlet energies
\begin{equation}\label{eq:energy-matrix}
 (U_\Om)_{ij}=\int_\Om\nabla\omega_i\cdot\nabla\omega_j\,\dd^2 z,\qquad
 \|x\|_\Om^2=x^{\mathsf T}U_\Om x\,.
\end{equation}
Each harmonic measure has finite energy. Indeed the boundary components are positively separated, so a smooth function constant on a neighborhood of each component realizes the same boundary data with finite energy. The Dirichlet principle gives the bound for the harmonic extension. Equivalently, one can transfer to a circular domain by conformal invariance of energy, where the harmonic measures extend smoothly across the circles. A combination of zero energy is constant and vanishes on~$B_0$. Its values at the other components are the coefficients of the combination, proving positive definiteness.

For~$e\in\RR^g$ define the probability mass function on~$\ZZ^g$ by
\begin{equation}\label{eq:single-shift}
 \mu_e(k)=Z_e^{-1}\exp\!\left(-\frac{\pi}{2}\|k-e\|_\Om^2\right),\quad
 Z_e=\sum_{k\in\ZZ^g}\exp\!\left(-\frac{\pi}{2}\|k-e\|_\Om^2\right)\,.
\end{equation}
Write~$\eta_e$ for the mass function of the difference of two independent samples from~$\mu_e$. Replacing~$e$ by~$e+j$ for~$j\in\ZZ^g$ translates both samples by~$j$ and leaves~$\eta_e$ unchanged. For~$r\in\mathcal R$ write~$n\equiv r$ for coordinatewise agreement modulo two and put
\begin{equation}\label{eq:parity-mixture}
 \beta_n=\exp\!\left(-\frac{\pi}{4}\|n\|_\Om^2\right),\qquad
 C_r=\sum_{n\equiv r}\beta_n,\qquad
 \mathsf M_r=\sum_{n\equiv r}\frac{\beta_n}{C_r}\,\cL(\Om,n)\,.
\end{equation}
All these sums converge by positive definiteness. The two coefficients in the exponents play different roles. The coefficient~$\pi/2$ occurs in the law of a single matching. For a pair with difference~$n$, completing the square in the sum of their energies gives the coefficient~$\pi/4$ in~$\beta_n$. The remaining sum over the common translation of the pair depends on~$n$ only through its parity vector. This is why the conditional weights in~\eqref{eq:parity-mixture} contain no shift. Section~\ref{sec:free-heights} gives the calculation.

It is useful to distinguish two ways of prescribing heights. Fixing the difference~$n$ allows all pairs of sectors~$(h+n,h)$ for which both matchings exist. Fixing the pair selects a single term of this mixture. In the unmarked annulus we first prove convergence for individual pairs and then sum over them. In the marked model the identification argument applies directly to either conditioning.

\newpage

\begin{theorem}[Global curve limits in domains with holes]\label{main}\label{thm:main}\label{thm:free}
Use either model of Section~\ref{sec:holes-model}. All curve limits below are in law in the global matching metric. Except where convergence of the marks is specified, the deletion sites may move arbitrarily.
\begin{enumerate}
\renewcommand{\theenumi}{\roman{enumi}}
\renewcommand{\labelenumi}{\textup{(\theenumi)}}
\item\label{case:free}\textup{Free matchings.}
In the unmarked annulus take~$e=1/2$. In the marked model suppose the deletion sites converge to~$p^*=(p_0^*,\ldots,p_g^*)$ with~$p_i^*\in B_i$. Take the class~$e=e(\Om,p^*)$ determined by the centered current law in Corollary~\ref{cor:fixed-shift}. Then~$D_\delta$ converges in total variation to~$\eta_e$ and the free unoriented curves converge to
\begin{equation}\label{eq:free-convergent}
 \sum_{n\in\ZZ^g}\eta_e(n)\,\cL(\Om,n)\,.
\end{equation}

\item\label{case:diff}\textup{Fixed relative heights.}
For each fixed~$n\in\ZZ^g$, given~$D_\delta=n$ alone the unoriented curves converge to~$\cL(\Om,n)$.

\item\label{case:pair}\textup{Fixed individual sectors.}
Prescribe the two single matching sectors separately, with fixed difference~$n$. The unoriented curves again converge to~$\cL(\Om,n)$ in the following ranges.
\begin{itemize}
\item In the unmarked annulus fix~$X_1=h_1$ and~$X_2=h_2$ for the two copies of~$X_\delta$, with~$h_1,h_2\in\ZZ+1/2$ and~$h_1-h_2=n$.
\item In the marked model fix~$X^{(1)}=h_1$ and~$X^{(2)}=h_2$ for any~$h_1,h_2\in\ZZ^g$ with~$h_1-h_2=n$. More generally the two prescribed integer flux vectors may vary at bounded distance from their means with fixed difference~$n$.
\end{itemize}

\item\label{case:parity}\textup{Parity criterion.}
For every~$r\in\mathcal R$, given~$R_\delta=r$ the difference~$D_\delta$ converges in total variation to the weights~$\beta_n/C_r$ on~$n\equiv r$, and~$\Gamma_\delta$ converges to~$\mathsf M_r$.

The free unoriented curve laws converge if and only if the joint laws of the parity vectors~$R_\delta$ converge. In that case write~$\Pi_r=\lim_{\ddt}\PP(R_\delta=r)$. The global curve limit and the total variation limit of the integer difference satisfy
\begin{equation}\label{eq:free-limit}
 \operatorname{Law}(\Gamma)=\sum_{r\in\mathcal R}\Pi_r\mathsf M_r,\qquad
 \PP(D=n)=\Pi_r\frac{\beta_n}{C_r}\quad(n\equiv r)\,.
\end{equation}
\end{enumerate}
Each conditioning event in~\clauseref{case:diff}--\clauseref{case:parity} has probability bounded away from zero for sufficiently fine mesh. In every case the convergence is joint with the full separating subcollection, the integer difference and the pairings of~$aH_\delta$ against any finite list of smooth compactly supported tests. In~\clauseref{case:diff} and~\clauseref{case:pair} the limiting field and curves are coupled by the recursive construction from~$\Psi_n$. In~\clauseref{case:free} and~\clauseref{case:parity} this same coupling gives the conditional law of the field and curves at each~$D=n$ of positive limiting mass.
\end{theorem}

Thus one may first sample~$D$ independently of a zero-Dirichlet field~$\Phi_\Om$ and then use~\eqref{eq:shifted-field} with that random boundary vector. The two annular boundary conditions give the same limiting curves at a common difference, even for separately prescribed sectors in the indicated ranges. At fixed difference the limit is independent of the deletion sites, even when they have no limits. Neither arbitrary balanced deletions nor sequences of prescribed individual sectors diverging from their means are included.

Section~\ref{sec:identify} first proves Theorem~\ref{main}\clauseref{case:pair} and the marked case of~\clauseref{case:diff}. In the unmarked annulus Corollary~\ref{cor:difference} averages the fixed pairs at a common difference to complete~\clauseref{case:diff}. Section~\ref{sec:free-heights} uses~\clauseref{case:diff} to prove~\clauseref{case:free} and~\clauseref{case:parity}. That section also treats \hyperref[cor:random-marks]{random common marks}.

\paragraph{What changes when the marks move.}
Under free sampling the deletion sites affect the limiting curve law only through the~$2^g$ weights in~\eqref{eq:free-limit}. Conversely, the curve law determines every weight~$\Pi_r$ as the probability of the parity vector~$r$. Indeed, fix a disk inside each hole. A loop surrounding its center has diameter at least that of the disk, and small uniform perturbations preserve its absolute winding about the center. Thus the parity vector survives passage to the limit and equals~$r$ almost surely under~$\mathsf M_r$.

In Proposition~\ref{prop:free-example} we construct a rhombus with~$g$ hexagonal holes. On each triangular mesh we compare two outer deletions while keeping all inner deletions fixed. If we delete the top vertex, then~$\PP(R_{\delta,i}=1)=1/2$ for every hole~$i$ at every mesh. If we delete the bottom vertex, then~$\lim_{\ddt}\PP(R_{\delta,i}=1)<1/2$ for every~$i$. Each choice gives a global limit. Alternating the two choices gives two distinct subsequential limits.

Two oppositely oriented essential loops in an annulus cancel in the height difference. Even at equal heights we can therefore ask what remains after revealing the separating loops.

\subsection{The law between separating loops}
For a bounded finitely connected Jordan domain~$V$, take a critical Brownian loop soup, a Poisson process of loops with intensity half the Brownian loop measure of Section~\ref{sec:chambers}. A cluster consists of the traces connected to a given trace by finite chains of intersecting traces. Condition on no cluster closure separating a hole from the exterior. Write~$\nu_V$ for the law of the outer boundaries of the outermost clusters, those whose closures have maximal fills under inclusion. Filling their interiors independently with ordinary nested~$\CLE$ gives the contractible law~$\nu_V^{\rm nest}$. This is ordinary nested~$\CLE$ when~$V$ is simply connected. In an annulus the first layer is the ensemble of~\cite[Section~3.1]{SWW}. Section~\ref{sec:chambers} proves the properties needed for higher connectivity.

Write~$\mathcal A$ for all the separating loops of the limiting collection~$\Gamma$ and~$\mathcal V(\mathcal A)$ for the \emph{chambers}, the components left after removing their traces from~$\Om$. Let~$\Gamma_V$ be the collection of all contractible loops in~$V$. Use the signed realization of Section~\ref{sec:identify} at each height difference, with separating signs~$\sigma=(\sigma_\gamma)_{\gamma\in\mathcal A}$.

\begin{theorem}[Conditional law in the chambers]\label{thm:chambers}
The following assertions hold almost surely.
\begin{enumerate}
\renewcommand{\theenumi}{\alph{enumi}}
\renewcommand{\labelenumi}{\textup{(\theenumi)}}
\item\label{ch:fixed}\textup{Fixed heights.}
For each~$n\in\ZZ^g$ let~$\Gamma$ have law~$\cL(\Om,n)$, as in Theorem~\ref{main}\clauseref{case:diff}--\clauseref{case:pair}. Then
\begin{equation}\label{eq:chambers}
 \operatorname{Law}\big((\Gamma_V)_{V\in\mathcal V(\mathcal A)}
                 \mid\mathcal A\big)
       =\bigotimes_{V\in\mathcal V(\mathcal A)}\nu_V^{\rm nest}\,.
\end{equation}
The same identity holds conditional on both~$\mathcal A$ and~$\sigma$. Given all the unoriented curves, the signs~$\sigma$ are uniform over assignments satisfying~$\sum_{\gamma\in\mathcal A}\sigma_\gamma v(\gamma)=n$.

\item\label{ch:mix}\textup{Random heights.}
In the free and parity-conditioned limits in Theorem~\ref{main}\clauseref{case:free} and~\clauseref{case:parity}, the chamber law is again~\eqref{eq:chambers}. Given~$\mathcal A$, the family~$(\Gamma_V)_{V\in\mathcal V(\mathcal A)}$ is conditionally independent of~$(\sigma,D)$. Given all the unoriented curves, the separating signs are independent fair signs and
\begin{equation*}
 D=\sum_{\gamma\in\mathcal A}\sigma_\gamma v(\gamma)\,.
\end{equation*}
\end{enumerate}
\end{theorem}

Thus at fixed heights the dependence of the unoriented ensemble on~$n$ is carried by the separating curves. Under free sampling or conditioning on parity, once those curves are known one can sample the difference by tossing one fair coin per separating loop. A loop surrounding several holes uses the same coin for all of them.

In an annulus this decomposition follows from the conditional field laws of Aru, Lupu and Sep\'ulveda~\cite[Proposition~4.18 and Corollaries~4.20 and~4.22]{ALS}. Section~\ref{sec:ann-proof} compares their boundary explorations with ours. The extension here is the joint product law for arbitrary finite connectivity. In particular a single chamber may have several holes, and its soup conditioning excludes clusters surrounding any nonempty group of them.

\subsection{One hole}\label{sec:one-hole}

Let~$A$ be a Jordan annulus conformally equivalent to~$\{r<|z|<1\}$. Put~$L=\log(1/r)/(2\pi)$ and~$q=e^{-\pi/L}$. With~$\omega$ the harmonic measure of the inner boundary, the field in~\eqref{eq:shifted-field} is~$\Phi_A+an\omega$. Under~$\nu_A^{\rm nest}$ every loop is contractible in~$A$.

The Brownian bridge description comes from~\cite[proof of Lemma~4.2]{ALS}. We prove convergence of the entire discrete ensemble for both boundary conventions, including at a prescribed count. We first impose one of the flux conditions in Theorem~\ref{main}\clauseref{case:diff}--\clauseref{case:pair} and then fix the count. We write~$\PP_{\rm f}$ and~$\operatorname{Law}_{\rm f}$ when we start instead from two independent matchings without a flux constraint.

\begin{corollary}[Annular limits at a fixed count]\label{cor:annulus}\label{cor:both}
Use either annular model with any conditioning in Theorem~\ref{main}\clauseref{case:diff}--\clauseref{case:pair} at a fixed difference~$n\in\ZZ$. Let~$\Gamma_\delta$ be the resulting unoriented discrete ensemble and let~$\Gamma$ have law~$\cL(A,n)$. Write~$K_\delta,K$ for their respective numbers of essential loops. Then~$(\Gamma_\delta,K_\delta)$ converges in law to~$(\Gamma,K)$. To sample~$K$, run a Brownian bridge of duration~$L$ from~$0$ to~$an$. Starting at time zero, record the first time the bridge moves a distance~$a$ from its starting value. Repeat this rule from each recorded position until no further displacement of size~$a$ is completed. The number of recorded times has the law of~$K$. Record also the sign of each successive displacement. In the signed discrete model the joint law of~$K_\delta$ and the signs of the essential loops in order from outside to inside converges in total variation to the length and sign word of this bridge record.

The counts of positive limiting probability are exactly the integers~$k\ge |n|$ with~$k-n$ even. For each such~$k$ we have, in the global matching metric,
\begin{equation}\label{eq:ann-fixed-count}
 \operatorname{Law}(\Gamma_\delta\mid K_\delta=k)
 \ \Longrightarrow\ \operatorname{Law}(\Gamma\mid K=k)\,.
\end{equation}

On~$\{K=k\}$ order the essential loops~$\gamma_1,\ldots,\gamma_k$ from outside to inside. Set~$\gamma_0=B_0$, $\gamma_{k+1}=B_1$, and let~$A_j$ be the open annulus between~$\gamma_j$ and~$\gamma_{j+1}$. Given the ordered loops, the collections of contractible loops in~$A_0,\ldots,A_k$ have joint law~$\bigotimes_{j=0}^k\nu_{A_j}^{\rm nest}$.

In particular, under either flux conditioning of Theorem~\ref{main}\clauseref{case:diff}--\clauseref{case:pair} with~$n=0$,
\begin{align}
 \lim_{\delta\downarrow0}\PP(K_\delta=0)
 &=\PP(K=0)=\prod_{m\ge1}(1-q^{2m})(1-q^{2m-1})^2\in(0,1)\,,\notag\\
 \operatorname{Law}(\Gamma_\delta\mid K_\delta=0)
 &\ \Longrightarrow\ \nu_A^{\rm nest}\,.\label{eq:ann-no-essential}
\end{align}

For the free pair and every fixed~$k\ge0$, the probability of~$K_\delta=k$ is bounded away from zero for fine mesh, even if the marks move arbitrarily. The law~$\operatorname{Law}_{\rm f}(\Gamma_\delta\mid K_\delta=k)$ converges globally to the right side of~\eqref{eq:ann-fixed-count} for any~$n$ with~$|n|\le k$ and~$k-n$ even. In particular this limiting law does not depend on which such~$n$ is used.
\end{corollary}

We prove Corollary~\ref{cor:annulus} in Section~\ref{sec:ann-proof}. Theorem~\ref{thm:count} first gives the count and sign word for a fixed pair in the unmarked annulus. Whole-curve convergence then transfers the count to the marked model. At each fixed count a discrete recoloring identity allows us to remove the height condition even for moving marks.

At equal heights there is still a positive probability of essential loops. Conditioning only on~$K_\delta=0$ gives~$\nu_A^{\rm nest}$ in the limit. For~$k>0$, prescribing the count leaves the separating curves random. The product law conditions on their full limiting shapes. It does not assert convergence under conditioning on a prescribed sequence of discrete separating polygons. We compute the \hyperref[sec:free-count]{free count probabilities} in Section~\ref{sec:free-heights}.

\subsection{Proof strategy and prior work}

\paragraph{Curve limits on the square lattice.}
Basok and Izyurov~\cite[Theorem~2]{BI} proved convergence of the centered nesting field in the upper half-plane. For the complete ensemble on the Temperleyan square lattice in the upper half-plane, the OpenAI preprint~\cite[Theorem~1.1]{OAI} gives convergence as curves after mapping to the disk. Li~\cite[Theorem~1.2]{Li} obtained a global curve limit for the biased Aztec diamond, where a diffeomorphism carries nested~$\CLE$ to the liquid ellipse.

On the square grid, Goel~\cite[Theorem~3(2)]{Goel} assumes kernel convergence to a bounded simply connected domain. For each interior window satisfying the relevant continuity condition, the preprint states convergence of the whole loops whose traces or fills meet the window. The global results in~\cite[Theorem~3(1), (3)]{Goel} cover odd corner-rooted Temperleyan rectangles and approximations of marked rectilinear Jordan polygons satisfying his marked convergence and local alignment hypotheses. A macroscopic loop confined to a shrinking boundary layer can miss every fixed interior window. Theorem~\ref{t:boundary} rules out such loops uniformly under the angle bound, giving the passage from Theorem~\ref{th:local} to Theorem~\ref{th:global}.

Goel~\cite[Open Questions~6.1--6.2]{Goel} asks about multiply connected domains and about isoradial and~$s$-embedded graphs. Theorems~\ref{th:global} and~\ref{main} treat the isoradial models of Sections~\ref{sec:model}--\ref{sec:holes-model}. In domains with holes we obtain joint convergence with the field tested against any finite list of smooth compactly supported functions.

\paragraph{Recovering whole curves.}
Kenyon~\cite[Theorem~4 and Corollary~5]{K} used twisted Kasteleyn determinants to study the homotopy classes of nontrivial loops. We identify the finite-puncture law using the half-plane theorem of Dub\'edat~\cite{Dub}, the coefficient estimate of Basok and Chelkak~\cite{BC} and the continuum tail estimate of Bai and Wan~\cite{BW}. To recover curves we use the distinction between traversal counts and signed crossings of short segments developed in~\cite[Sections~2--5]{OAI}. Our projectors adapt the arches and switches of~\cite[Sections~3--6]{Li}. On a general isoradial graph the rows of the lattice need not repeat. We obtain the traversal bound from local harmonic estimates and alternation of a determinant.

To prove Theorem~\ref{th:tail} we estimate a coefficient of the annular polynomial of Section~\ref{s:cap}. Lemma~\ref{l:charge} bounds a weighted, truncated factorial moment by the absolute value of this coefficient. The proof uses two properties of the same tensor. It is alternating in the black sites, and on short paths its contractions are bounded by local traversal counts. We split the middle circle into short arcs and use the Fourier modes of a harmonic primitive on each patch. The low modes have small rank, so alternation makes their joint contribution small in every large order. The high modes come with small path weights, so the induction at larger thresholds controls them. This gives a single estimate for all orders used in the induction, including those comparable to the number of available edges.

Sections~\ref{s:cap}--\ref{s:tail} establish the traversal estimate without assuming a scaling limit for the loops. The weighted two-chord estimate of Section~\ref{s:disk} has a factor depending on the number of distinct loops reaching across a fixed annulus. We keep that factor until Section~\ref{sec:criterion}. All the short segments in one disk have the same weight, so a single truncation suffices for the entire disk.

Sections~\ref{sec:access}--\ref{sec:mono} identify the records at finitely many punctures. In Section~\ref{sec:wilson} we estimate the signed minors as functions of the deleted vertex. The maximum principle moves the ground to a compact interior layer for the estimate, giving both crossing bounds directly in the approximating domains. Section~\ref{sec:criterion} then recovers whole curves from the records and proves Theorem~\ref{th:local}. The boundary argument in Sections~\ref{s:tree}--\ref{s:end} uses a current estimate for wired spanning trees and independent loop signs to control the loops that miss the interior windows, completing the proof of Theorem~\ref{th:global}.

\paragraph{From simply connected polygons to domains with holes.}
Theorem~\ref{th:local} controls loops visiting a fixed interior window. Theorem~\ref{t:boundary} controls entire loops in a moving boundary layer even if the polygons have no prescribed kernel. Section~\ref{sec:poly} combines them for the cut polygons used in both models with holes. A test polygon can have a second large region connected through a narrowing passage, so the distinction between these estimates matters.

Li~\cite{LiH} studied height fluctuations on isoradial double graphs with the weights in~\eqref{eq:weights}. For Temperleyan discretizations of Riemann surfaces, Berestycki, Laslier and Ray~\cite[Theorem~1.3]{BLR2} proved a conformally invariant scaling limit for the centered height under their random walk hypotheses. Chelkak and Deiman~\cite[Theorems~1.6--1.7]{CD} identified the Gaussian free field and discrete Gaussian contributions to the limiting height correlations on square-grid cylinders with boundary components of different colors. Basok~\cite[Sections~5.1--5.3]{Ba} treats height correlations in cylindrical and multiply connected examples in a general theory of the compactified field.

On rectilinear reference domains we use Nicoletti's joint height moments at distinct points and his discrete Gaussian limit for the centered hole heights~\cite[Theorems~1.1--1.2]{Ni}. Section~\ref{curr} supplies the estimate at coincident points needed for integrated currents. These inputs give a subsequential current law with a lattice shift. When the marks converge, we recover the shift modulo integer translations from cumulants of currents supported in disjoint disks. This determines the free difference law. The unmarked annulus requires no input from~\cite{Ni}.

The height law alone leaves the individual contours undetermined. Oppositely oriented loops surrounding the same holes can cancel in every boundary height difference. We identify the contours using the uniqueness of two-valued sets for general boundary data~\cite[Theorem~3.21]{FPS}.

The full annular incidence matrix has a sign change around the hole. Its twisted determinant gives the half-integer law. For the marked model, a forest with specified exits replaces this twist. We normalize the missing rows by their escape probabilities. The inverse then has a conformally covariant limit away from its pole. Comparison with the square-lattice moments of~\cite{Ni} identifies the harmonic lattice term. Section~\ref{sec:recolour} derives the annular Brownian bridge law for the ordered signs from the discrete sector probabilities. Appendix~\ref{app:enclosure} uses the conditional field mean and the signs in Theorem~\ref{thm:chambers}\clauseref{ch:mix} to compute the enclosure probability for a uniformly chosen separating loop.

Both matrices have the same local equations on disks as the matrix of a simply connected square on the same graph. Section~\ref{sec:ann-ward} compares each model with this square to prove a single conditional field identity. We prove separate deletion estimates in Section~\ref{sec:tight} because normalizing a determinant with missing rows costs small escape probabilities. Sections~\ref{sec:poly}--\ref{boundary} treat the geometry. In both models an interior determinant comparison controls the law of prescribed arrows. With high probability, at every center of a compact set the paths of one color determine the local matching. This lets us transfer passage counts and simplicity from round disks. Section~\ref{loc} gives a scale-uniform version for windows approaching a marked boundary. A white deletion forces a long branch. Two tests, one near the deletion and one at fixed distance, would detect any macroscopic contour approaching it. Their limiting covariance rules this out.

Sections~\ref{sec:field}--\ref{sec:small} recover boundary heights and control small loops. Section~\ref{sec:identify} treats separating loops as the edges of a finite tree. Exploring from the relevant boundary components simultaneously leaves a field whose harmonic values can be determined from the remaining signs. This identifies the entire law, including loops enclosing several holes.

\paragraph{Conditional independence.}
The exploration in Section~\ref{sec:identify} reveals more than the separating curves. In particular it also reveals contractible loops. Independence inside the exposed disks alone therefore does not imply~\eqref{eq:chambers}. Section~\ref{sec:chambers} first stops the exploration at the disk children. A new exterior test at a cut then gives a resampling rule conditional on the separating curves. We prove uniqueness for the simultaneous updates in all the remaining domains. The product law satisfies those updates, which proves Theorem~\ref{thm:chambers}\clauseref{ch:fixed}.

\paragraph{Random boundary heights.}
Section~\ref{sector} recovers the integer fluxes from currents tested in thin boundary strips. For two independent matchings, completing the square in their limiting masses separates the energy of the difference from a periodic Gaussian sum. This sum depends on the difference only through its parity vector. Section~\ref{sec:free-heights} mixes the fixed-height laws and proves the converse criterion by reading the parities from whole curves. The fixed-height product law then passes to the mixture. Combining the conditional difference law with the uniform sign assignments at fixed difference gives the fair signs of Theorem~\ref{thm:chambers}\clauseref{ch:mix}.

In Section~\ref{sec:free-example} we reflect a cut and count the sites between the two cuts to distinguish the two outer deletions in Proposition~\ref{prop:free-example}. The same example fixes the additive constant in Theorem~\ref{thm:shift}, which expresses the lattice shift in terms of boundary tangent angles and harmonic measures. We prove both the parity criterion and the example without using this explicit formula.

\subsection{Approximating the boundary curves}\label{sec:approximation}
Both models of Section~\ref{sec:holes-model} are available on any of the ambient graph sequences considered here. We record the construction because Section~\ref{sec:identify} needs approximations to each limiting domain.

Parametrize a boundary curve by a homeomorphism~$\gamma$ of~$\RR/\ZZ$ onto that curve. Take a piecewise linear approximation in general position with uniform error at most~$\delta$. Follow the boundaries of the successive faces it visits, joining successive crossing edges by paths in each face. The resulting closed primal walk stays within~$O(\delta)$ of~$\gamma$ in this parametrization, up to pauses. Give its vertices the original cyclic times, breaking ties by arbitrarily small perturbations. The forward increments between successive times tend uniformly to zero, since each face has diameter at most~$2\delta$ and~$\gamma^{-1}$ is uniformly continuous. For the same reason, the circular time distance between any two occurrences of equal or adjacent sites tends uniformly to zero. Let~$\eta_\delta\to0$ bound both quantities.

When a vertex repeats, remove the walk on the shorter parameter interval between the two occurrences, keeping its initial vertex and time. All vertices removed lie within~$o(1)$ of the repeated vertex by uniform continuity of~$\gamma$. Thus each removal preserves winding about a fixed interior point for all sufficiently fine meshes. The only new forward increment is at most~$2\eta_\delta$ if the previous increments were at most~$\eta_\delta$. Since the endpoints of the new step are adjacent, their circular time distance is at most~$\eta_\delta$. For~$2\eta_\delta<1/2$ this distance is the new forward increment. Induction preserves the bound through all removals.

The nonzero winding prevents collapse to a point or a doubled edge. We obtain a simple primal cycle. Interpolate along its edges using the surviving times. The largest remaining time increment tends to zero, so uniform continuity of~$\gamma$ gives uniform convergence of the parametrizations. The finitely many boundary curves have pairwise positive distances. Their approximating cycles are eventually disjoint, and winding preserves the prescribed nesting.

\clearpage
\part{Traversals of interior annuli}\label{part:traversals}

\section{An annular polynomial}\label{s:cap}

A single loop can cross an annulus many times. We count these passages separately so that the estimate will also control chords cut out of a loop by a disk. The present section states the bound and expresses the relevant weighted count as a polynomial coefficient. Sections~\ref{s:holes}--\ref{s:tail} estimate that coefficient and prove the bound.

\subsection{Traversals in a reference square}\label{sec:reference-square}
Write~$B(z,r)$ for the open disk of center~$z$ and radius~$r$, and~$\D=B(0,1)$. We use the simply connected model of Section~\ref{sec:simply}. Write~$Q_L=(-L,L)^2$. At each mesh, take all closed faces meeting~$\overline Q_L$ and fill the region bounded by their outer cycle. This gives our reference polygon.

The graph of these faces is two-vertex-connected. The faces meeting the open square are edge-connected by generic polygonal paths inside it. A face cycle added along an edge preserves two-vertex-connectivity. At a contact in the interior of an edge the incident faces share that edge. At a contact vertex include all incident faces in cyclic order, starting with one meeting the open square. Hence the outer boundary is a simple cycle and the polygon lies within distance~$2\delta$ of the square. Follow the ray from the center through the lower left corner of the square up to its first hit of the polygon boundary. Delete the hit vertex or, for an interior hit on a boundary edge, either endpoint of that edge. Throughout Part~\ref{part:traversals} the double-dimer loops are those of this polygon with this deleted vertex.

Put~$N=1/\delta$. Normalize lengths by a fixed dilation so that the limiting square has diameter at most one. Fix a compact set~$K_{\rm obs}\subset Q_L$. The test family consists of annuli
\begin{equation*}
 A=\{r<|z-z_0|<r+w\},\qquad
 0<w\le r,\qquad \overline B(z_0,r+w)\subset K_{\rm obs}\,.
\end{equation*}
Use generic circles, missing vertices and transverse to edges. Let~$m(A)$ count components of loops in the open annulus with ends on different boundary circles, counting repeated traversals of one loop separately.

\begin{theorem}[Traversals in the square]\label{th:tail}
There are~$K_0<\infty$ and~$\delta_0>0$, depending only on the angle bound and the fixed geometry, such that for all~$0<\delta<\delta_0$ and all annuli in the test family,
\begin{equation*}
 \PP(m(A)\ge t)\le e^{-t}
 \qquad\text{for every integer }t\ge K_0w^{-3}\,.
\end{equation*}
\end{theorem}

The following consequence is a tightness statement. For each fixed pair of concentric disks strictly inside the square the number of distinct loops meeting the inner disk and leaving the outer one is tight as~$\delta\to0$.

\begin{corollary}\label{c:T}
For fixed concentric disks~$B_r\Subset B_R\Subset Q_L$, let~$b_*$ count the different loops meeting~$B_r$ and leaving~$\overline B_R$. There are constants~$c,C>0$ independent of sufficiently small mesh such that
\begin{equation*}
 \PP(b_*\ge j)\le C e^{-cj}\,.
\end{equation*}
\end{corollary}

\begin{proof}
Take a strictly intermediate concentric annulus of width at most its inner radius and width bounded below by a fixed positive constant. Its closed outer disk lies in a fixed compact subset of the square. Choose generic circles within these constraints at every mesh. Each counted loop gives at least two traversals of this annulus. Apply Theorem~\ref{th:tail}.
\end{proof}

\subsection{The middle circle and the two caps}

Orient each primal edge~$e$ arbitrarily, write~$t_e$ for its unit tangent and~$n_e=\ii t_e$ for its left normal, and write~$y_e$ for the position of its white midpoint~$w_e$. Use the primal and dual differences
\begin{equation*}
 dP(e)=P(e^+)-P(e^-),\qquad d_*Q(e)=Q(L_e)-Q(R_e)\,,
\end{equation*}
where~$e^\pm$ are the head and tail of~$e$,~$L_e$ and~$R_e$ are the faces on its left and right,~$P(a_\delta)=0$ and~$Q$ is zero on exterior faces. Write~$C=\operatorname{diag}(c_e)$. Take the white rows of the Kasteleyn matrix to be the edge midpoints and the black columns to be the remaining primal vertices and interior faces. The matrix is
\begin{equation}\label{eq:K}
 K=[Cd,\ d_*]\,.
\end{equation}
Before the root is deleted, each corner~$(v,h)$ of a retained face~$h$ gives a quadrilateral with vertices~$v$, the center of~$h$ and the two white midpoints adjacent to~$v$ on~$\partial h$. We call it a \emph{corner face}. Each corner face has sign product~$-1$, and removing the boundary root only opens faces to the exterior. The matrix is square by Euler's formula. The identity~$d_*^{\mathsf T}d=0$ and injectivity of both incidence matrices also give invertibility.
Write~$Z=|\det K|$ for the matching partition function.

Fix a test annulus~$A$ of inner radius~$r$ and width~$w$. We work for~$w\ge C_*\delta$ with a sufficiently large constant~$C_*$. The two cuts are circles concentric with~$A$, of generic radii within~$w/1000$ of~$r+w/4$ and~$r+3w/4$. Choose all additional circles generic, perturbing radii by less than~$w/1000$ as needed.

If an edge crosses one of the cuts twice, insert two vertices between the crossings. Give the three successive edges weights~$|K_{wb}|,1,1$ and signs~$\operatorname{sgn}(K_{wb}),-1,1$. A used edge extends by using the first and last edges and an unused one by using the middle edge. Both surrounding face lengths increase by two and their sign products change sign, so the Kasteleyn rule persists. This operation preserves~$Z$, the monomer ratios (partition functions after deleting sites away from the cuts, divided by~$Z$), and all loop traces. In the block determinant below we keep the notation~$K$ for the matrix of the subdivided graph. Either color may now occur on the inside end of a cut edge.

The two caps are the closed disk up to the first cut and the closed exterior beyond the second. Superpose the replicas and forget their labels. An edge is single if exactly one replica uses it, so the loops consist of the single edges. The single edges meeting a cut are the terminals. The portions in a cap between consecutive visits to its cut along a loop are the cap arches. An inner arch is deep if it reaches radius~$r$, and an outer arch is deep if it reaches radius~$r+w$. Mark both terminals of each deep arch. Let~$b$ count the loops with marks. The pieces of these loops between consecutive deep arches are the connecting paths. A connecting path with ends in opposite caps is a through path.

There are exactly~$m=m(A)$ through paths. Indeed each change of cap in the cyclic list of deep arches gives a traversal between the last hit of the first boundary circle and the first subsequent hit of the other. Any such traversal meets both cuts, and the last and first deep arches on its two sides give this change. In particular~$m$ is even. For the two subannuli~$A_1,A_2$ between a boundary circle and its neighboring cut,
\begin{equation}\label{e:outside}
 b\le \#\{\text{deep arches}\}\le (m(A_1)+m(A_2))/2\,.
\end{equation}
Each deep arch gives at least two such subannulus traversals.

\subsection{Exterior coefficients}

Set
\begin{equation*}
 J=\begin{pmatrix}0&1\\0&0\end{pmatrix},
 \qquad P_s=\frac12\begin{pmatrix}1&s\\s&1\end{pmatrix},\qquad s=\pm1\,.
\end{equation*}
Use a variable~$z_e$ on every edge meeting either cap and put~$z_e=1$ on other edges. Sum over exterior multiplicity patterns~$\nu$ on the indicated edges with multiplicities zero, one or two, degree two in the caps and partial degree at most two elsewhere. In the block notation below~$e$ denotes the double-graph edge~$wb$, and~$[z^\nu]$ extracts the coefficient of~$\prod_e z_e^{\nu_e}$. The pattern~$\nu$ determines the terminals, arches and marks in both caps. Number all terminals, marked or unmarked, starting at one and proceeding counterclockwise from a basepoint off the graph on each cut. At a marked terminal of rank~$i$ put
\begin{equation*}
 U_e=P_{\alpha(-1)^i\chi_e}\,,
\end{equation*}
where~$\chi_e=1$ when the white-to-black tangent followed by the counterclockwise cut tangent gives the positive orientation, and~$\chi_e=-1$ otherwise. For each~$\zeta\in\{-1,1\}$ use~$\alpha=1$ on the inner cut and~$\alpha=\zeta$ on the outer cut. All other~$U_e$ are identity matrices. These data depend on~$\nu,\zeta$ alone.

Let the \emph{free band}~$\mathcal F$ consist of the sites of the double graph lying strictly between the cuts, none of whose incident edges meets a cap. Every edge~$e$ at a site of~$\mathcal F$ is an unsubdivided edge with~$z_e=1$ and~$U_e=I_2$. Indeed the first and last of the three edges replacing a subdivided edge cross a cut, so none of their four ends belongs to~$\mathcal F$, and variables and projectors occur only on edges meeting a cap. Call a site of~$\mathcal F$ \emph{interior} if all its neighbors belong to~$\mathcal F$. Allow source entries~$M_{wb}$ between arbitrary white and black sites of~$\mathcal F$. Define
\begin{align}
 \Phi(M)&=\frac1{Z^2}\sum_{\zeta=\pm1}\sum_\nu [z^\nu]\,
 \det\big((z_e K_{wb}U_e+M_{wb}J)_{w,b}\big),\label{e:phi}\\
 B_p(M_1,\ldots,M_p)
 &=\frac1{p!}\,[t_1\cdots t_p]\,
 \Phi\left(\sum_{j=1}^p t_j M_j\right)\,.\label{e:B}
\end{align}

The term~$z_e K_{wb}U_e$ is zero on a nonedge. We call the two coordinates of each block colors one and two. Write~$\mathcal C_p$ for the entries of~$B_p$ on matrix units, in the order~$(b_1,w_1,\ldots,b_p,w_p)$. This tensor is alternating separately in its black and white sites, since the perturbation selects row color one and column color two. It satisfies~$K\mathcal C_p=0$ in each black variable and~$K^{\mathsf T}\mathcal C_p=0$ in each white variable, including at coincidences. Precisely, for every interior white site~$w$ and all values in~$\mathcal F$ of the remaining arguments,
\begin{equation*}
 \sum_{b\sim w}K_{wb}\,\mathcal C_p(b,w_1,b_2,w_2,\ldots,b_p,w_p)=0\,,
\end{equation*}
with the same equation in every other black variable. The sum over the white neighbors of an interior black site vanishes in the same way in each white variable. For the first equation add~$tK_{wb}$ to~$M_{w_1 b}$ for all~$b$ incident to~$w$. These are allowed source entries because~$w$ is interior. The source term enters only rows of color one, and the edges at~$w$ have~$z_e=1$ and~$U_e=I_2$. Hence, for every~$\nu$,~$\zeta$ and~$M$, row~$(w,2)$ has the entry~$K_{wb}$ in column~$(b,2)$ for each neighbor~$b$ of~$w$ and is zero elsewhere. The change therefore adds~$t$ times row~$(w,2)$ to row~$(w_1,1)$. The determinant remains constant for every value of the other source variables, also when~$w_1=w$, since the two rows are different. Differentiate in~$t$ and in all remaining sources. For the transpose equation use column~$(b,1)$ added to column~$(b_1,2)$ in the same way. Thus the equations hold for every mixed derivative. We have~$B_p(M,\ldots,M)=[t^p]\Phi(tM)$.

\paragraph{Color contraction.}
Expand the determinant in~\eqref{e:phi} over permutations, and split each selected entry into its physical part, from~$z_eK_{wb}U_e$, and its source part, from~$M_{wb}J$. In a term of this expansion the pair~$wb$ of a selected entry is a \emph{physical edge} in the first case and a \emph{formal edge} in the second. The selected pairs, with multiplicity, form a multigraph of degree two, the \emph{picture} of the term. For each term in a coefficient of~\eqref{e:phi} fix its picture. Strip off edge scalars and orient each nondoubled cycle arbitrarily. Its color factor is the trace of the ordered matrix product, using the block matrix on a white-to-black step and its adjugate on a black-to-white step. A doubled physical edge contributes the determinant of its block matrix, and a pair selected once as a physical edge and once as a formal edge is a nondoubled cycle of two steps. Here and below the scalar signs on the physical edges are included separately.

To verify this rule, at each visited site list the incident occurrences in cycle order. Reordering the two colors changes the determinant sign by their alternating sign. Thus up to a fixed sign independent of the color choices the site contraction is the tensor~$\epsilon_{12}=1$,~$\epsilon_{21}=-1$,~$\epsilon_{11}=\epsilon_{22}=0$. Pair the two site contractions at the ends of every reverse step of block~$A$. They give~$\epsilon A^{\mathsf T}\epsilon=-\operatorname{adj}(A)$, with a fixed minus sign absorbed in the color-independent sign. A doubled edge instead uses the two-by-two determinant directly. To fix all signs, put every matrix equal to the identity, temporarily including the formal edges. The two alternating matchings on each cycle then have a common permutation product sign, since reversing the choice changes both permutation signs by the same factor. Thus a picture has just one overall sign after taking the traces. For a picture using only physical edges the product with the scalar Kasteleyn signs is positive, since all matching terms in~$\det K$ have the same sign and the two copies are squared. With formal edges the overall sign may depend on their locations, but it is fixed while changing the matrix on an existing physical edge.

A \emph{test path in the middle band} is an oriented path lying strictly between the cuts, avoiding vertices and meeting edges transversely. Its endpoints lie off the graph, and both endpoints of every edge it crosses are interior sites of~$\mathcal F$. For such a path~$I$ put~$L_I(w,b)=K_{wb}\iota_I(w\to b)$ with~$\iota_I$ signed intersection, positive when the ordered pair of edge and path tangents is positively oriented. This uses the reverse tangent order from the flux convention in Section~\ref{sec:holes-model}. For an oriented path~$\xi$ in the double graph, its \emph{index} on~$I$ is the sum~$\iota_I(\xi)$ of the signed intersections of its oriented edges with~$I$. Denote the counterclockwise middle circle of radius~$r+w/2$ (perturbed if necessary) by~$S$. For~$C_*$ sufficiently large, every site within distance~$w/5$ of~$S$ is an interior site of~$\mathcal F$, since this neighborhood stays at distance at least~$w/30\ge3\delta$ from both cuts and every edge of the double graph is shorter than~$\delta$. In particular~$S$ is a test path in the middle band. Put~$a_p=B_p(L_S,\ldots,L_S)$.

\begin{lemma}\label{l:charge}
For positive even~$p$,
\begin{equation}\label{e:charge}
 (-1)^{p/2}a_p\ \ge\
 2^{-p}\E\!\left[2^{-b}\binom{m/2}{p/2}\mathbf1_{\{m>p\}}\right]\,.
\end{equation}
For any positive integer~$p$ and test paths~$I_j$ in the middle band let~$H(I_j)$ be the sum of absolute indices on~$I_j$ of the connecting paths. Then
\begin{equation}\label{e:mass}
 |B_p(L_{I_1},\ldots,L_{I_p})|\le
 \frac{2}{p!}\E\prod_{j=1}^p H(I_j)\,.
\end{equation}
\end{lemma}

\begin{proof}

The sources~$L_{I_j}$ are supported on edges of the double graph at sites of~$\mathcal F$, so in this proof we do not split the entries. Every selected pair~$wb$ is a physical edge with block~$z_eK_{wb}U_e+M_{wb}J$, where~$M_{wb}=K_{wb}\sum_jt_j\iota_{I_j}(w\to b)$. Each picture then has positive scalar weight, each cycle contributes the trace of the matrix product in traversal order, and a reverse step uses the adjugate. The two replica assignments of a cycle already give the factor two in the probability measure. Thus divide each trace by two. Doubled edges contribute one after stripping scalars, since a doubled edge is not a terminal and~$\det(I_2+tJ)=1$. With path sources the product along a connecting path~$\xi$ is
\begin{equation*}
 I_2+J\sum_j t_j\iota_{I_j}(\xi)
\end{equation*}
because~$J^2=0$. The reverse matrices are~$I_2-tJ$ for~$I_2+tJ$ and~$P_{-s}$ for~$P_s$. An unmarked loop has trace two identically.

Orient all loops counterclockwise. On either circle the effective sign of a marked projector on a loop~$\gamma$ is a common circle sign times~$(-1)^{d_\gamma}$, where~$d_\gamma$ counts the other loops enclosing it. Indeed, let~$d_0$ count interiors at the basepoint of that cut. Just before terminal~$i$ the count has parity~$d_0+i-1$. It is~$d_\gamma$ at an entry into~$\gamma$ and~$d_\gamma+1$ at an exit. The oriented intersection sign is positive at entry and negative at exit. The adjugate accounts for reversal of an edge, giving~$\alpha(-1)^{d_0+1+d_\gamma}$ in either case. The ends of any marked arch thus have identical effective projectors. Of the two choices of~$\zeta$, one makes the circle signs agree and the other makes them disagree. If one of the cuts carries no marked terminal, then~$m=0$ and there is no through path, so either choice may be called agreeing.

For~$I=S$, the index of a connecting path with both ends in the same cap is zero, while the indices of the through paths alternate between~$+1,-1$ on each loop. For agreeing signs,~$P_sJP_s=(s/2)P_s$ gives the normalized factor~$2^{-b}(1-t^2/4)^{m/2}$. For disagreeing signs each through path goes from~$P_s$ to~$P_{-s}$. Its constant term vanishes. With~$v_s=(1,s)^{\mathsf T}/\sqrt2$, the identity~$v_s^{\mathsf T}Jv_{s'}=s'/2$ shows that the linear factors pair to~$t^2/4$ since both arrival sign and index reverse. The sum over the two choices is therefore
\begin{equation*}
 2^{-b}\big((1-t^2/4)^{m/2}+(t^2/4)^{m/2}\big)\,.
\end{equation*}
For~$m=0$ both terms equal~$2^{-b}$. At~$m=p$ the signed coefficient is~$2^{-b-p}(1+(-1)^{p/2})\ge0$, and for~$m<p$ it is zero. This proves~\eqref{e:charge}.

For general~$I_j$ each connecting path can supply at most one variable. Each transition between the unit vectors has modulus at most one at degree zero or at most the absolute index at degree one. Dropping the restriction that the chosen paths be different and summing over the two signs proves~\eqref{e:mass}.
\end{proof}

If~$I$ is contained in a disk of center~$z_c$ and radius~$s$ and the closed concentric disk of radius~$2s$ lies strictly between the cuts, with both circles generic, then
\begin{equation}\label{e:local}
 H(I)\le m(\{s<|z-z_c|<2s\})\,.
\end{equation}
Indeed every connecting path has both ends outside the larger disk. Its portions inside are disjoint proper chords, each of absolute index at most one, because a proper chord separates the larger disk and~$I$ stays inside it. Every contributing chord meets the smaller disk and supplies a traversal of the indicated annulus. This localization also works for paths which wind many times in the original annulus.

\section{Free arguments and unsigned minors}\label{s:holes}

We estimate unsigned minors of the original, unsubdivided matrix~$K$ of~\eqref{eq:K}. All sources lie in a fixed compact subset of the reference square. We return to the determinant of~\eqref{e:phi} in Section~\ref{sec:free}.

\subsection{Winding and scalar determinants}\label{sec:wind}

A sign change across cuts joining interior monomers gives two contributions to each scalar determinant. Small loops winding about an interior point have the whole-plane weights. For these loops the coefficient of~$\log N$ comes from the Brownian winding distribution. Loops reaching the boundary region can return many times in the primal network, which has only one absorbing vertex. We count these returns by a matrix of hitting probabilities between two circles.

In this subsection write~$R$ for the half-side~$L$ of the reference square in Section~\ref{sec:reference-square}. With the incidence conventions of~\eqref{eq:K}, the two scalar Laplacians are
\begin{equation*}
 M_{\rm p}=d^{\mathsf T}Cd\,,\qquad M_{\rm d}=d_*^{\mathsf T}C^{-1}d_*\,.
\end{equation*}
The primal network is free with the deleted vertex grounded. The dual network is killed on exit, retaining the full diagonal. Write~$M$ for either matrix and~$a_{xy}$ for its conductances. Take~$2k$ points off the edges of both graphs, joining them in pairs by polygonal cuts transverse to the half-edges and avoiding all vertices of the double graph. A half-edge with~$m$ crossings has sign~$(-1)^m$. On each edge~$xy$ let~$\chi_{xy}$ be the parity sign of its intersections with the cuts. This is the product of the two half-edge signs. The matrix~$M^\chi$ has unchanged diagonal and off-diagonal entries~$-a_{xy}\chi_{xy}$.

\begin{lemma}\label{lem:wind}
Fix~$k$ and~$0<r_0<R$. Suppose the points lie in~$Q_{r_0}$. For each~$\varepsilon>0$ and either scalar Laplacian,
\begin{equation}\label{eq:wind-bound}
 1\le \frac{\det M^\chi}{\det M}\le C_\varepsilon N^{k/2+\varepsilon}\,,\qquad
 0<((M^\chi)^{-1})_{xx}\le (M^{-1})_{xx}\le C_0\log N
\end{equation}
for all sufficiently large~$N$ and all ungrounded vertices~$x$. The constants are uniform at fixed angle bound,~$R$,~$r_0$ and~$k$.
\end{lemma}

\begin{proof}
\emph{Resistance bounds.}
The diagonal of~$M^{-1}$ is the resistance to ground, by the voltage equation with unit current at~$x$. We construct flows of energy~$O(\log N)$. For the primal graph, choose a point~$Y$ uniformly in~$B(0,R/4)$ and a vertex of its containing face by a fixed rule. From each primal vertex~$u$ in~$\overline Q_R$, follow the segment~$[u,Y]$ to this target vertex by edges of the faces met along the segment. Successive faces share an edge almost surely. All these faces belong to the cover. Use simple paths, erasing any repetitions. For a starting vertex outside the square, first reach the square by a bounded number of edges. Indeed, let~$p$ be a point of contact of a covering face with the square. Starting anywhere on the boundary of the face, follow the boundaries of the faces met by a segment of length~$5\delta$ from~$p$ towards the center, stopping earlier if the center is reached. All faces incident to~$p$ belong to the cover, and the terminal face is wholly inside the square. A vertex lying only in a filled hole can first follow faces along a segment towards the square until it meets the cover. This takes distance~$O(\delta)$ since the filled polygon lies in the convex~$2\delta$-neighborhood of the square. Each such short segment meets a bounded number of faces by their diameter and area bounds.

The angular distribution of~$Y$ as seen from any starting vertex in the square has uniformly bounded density, by polar integration. Thus an edge at distance comparable to~$s\ge\delta$ from the starting vertex of the segment is used with probability at most~$C_1\delta/s$. There are~$O((s/\delta)^2)$ edges in this dyadic annulus. The expected signed flow therefore has bounded energy per annulus, with a bounded additional cost for the initial short path and the innermost disk. Subtract the expected flows from~$x$ and from the deleted vertex, whose target distributions agree. This gives the desired unit flow. For the dual walk use the same construction with a disk of fixed radius beyond the square and follow the whole-plane dual paths up to their first exit. This proves the last bound of~\eqref{eq:wind-bound}.

\emph{The loop expansion.}
Write~$M=D_0(I-P)$ where~$D_0$ is its diagonal and~$P$ the substochastic transition matrix. The spectral radius of~$P$ is less than one by accessibility of ground. The signed transition matrix~$(P^\chi)_{xy}=\chi_{xy}P_{xy}$ is dominated in absolute value by~$P$. The Neumann series gives the inverse comparison and the energy form gives positivity. Give each rooted closed walk of~$m\ge1$ steps mass~$1/m$ times the product of its transition probabilities. Denote this measure by~$\lambda$, retaining orientations. Expansion of the logarithm gives
\begin{equation}\label{eq:wind-log}
 \log\frac{\det M^\chi}{\det M}
 =\sum_{m\ge1}\frac{\operatorname{tr}(P^m)-\operatorname{tr}((P^\chi)^m)}{m}
 =2\lambda\{\chi(\gamma)=-1\}\,,
\end{equation}
where~$\chi(\gamma)$ is the product along the walk. Modulo two the intersection count with a cut is the difference of the winding numbers about its ends. Thus a negative loop has odd winding about at least one point. The sign of a loop is independent of the cuts, so we may choose them inside~$Q_{r_0}$. Every negative loop meets one of these cuts.

\emph{Whole-plane loops on one scale.}
Let~$\lambda^\infty$ use the whole-plane transition probabilities, for either graph. We claim that uniformly in the graph and in~$z$ off its edges,
\begin{equation}\label{eq:wind-shell}
 \lambda^\infty\{r\le\operatorname{diam}\gamma<2r,\ 
       \operatorname{wind}_z\gamma\text{ odd}\}
 =\frac{\log 2}{8}+o(1)\qquad(\delta/r\to0)\,.
\end{equation}
Translate~$z$ to zero and divide lengths by~$r$, writing~$h=\delta/r$. For the resulting whole-plane walk use vertex masses and generator
\begin{equation*}
 \mu_x=\frac14\sum_{y\sim x}a_{xy}|x-y|^2\,,\qquad
 \mathcal A f(x)=\frac{1}{2\mu_x}\sum_{y\sim x}a_{xy}(f(y)-f(x))\,.
\end{equation*}
These masses divide each rhombus equally between the two vertices of the graph under consideration. Thus~$\mu_x\asymp h^2$ and the discrete measures converge locally to area. The star identities in~\cite[Lemma~2.2]{CS} give zero drift and covariance rate~$I$. The walk~$X$ converges to standard planar Brownian motion along every convergent sequence of starting vertices. Indeed the jumps are bounded by~$2h$, the second moment of increments over a time interval of length~$s$ after any stopping time is~$2s$, and the martingale and quadratic martingale identities characterize every subsequential limit. Uniform integrability on bounded intervals follows from the fourth moment bound below.

Write~$p_t(x,y)$ for the transition density relative to~$\mu$ and~$\PP^t_{xx}$ for the law conditioned to return at time~$t$. For a cyclically invariant event~$F$ of the polygonal walk excluding constant paths,
\begin{equation}\label{eq:wind-ct}
 \lambda^\infty(F)=\int_0^\infty\sum_x\mu_x p_t(x,x)\PP^t_{xx}(F)\,\frac{dt}{t}\,.
\end{equation}
To check the normalization, expand by the number~$m$ of jumps. Combine the initial and final holding intervals at the root into one of length~$s_0$. Integration over its split and division by~$t$ give the factor~$s_0/(s_0+\cdots+s_{m-1})$ multiplying the transition product and the exponential holding-time densities. Averaging over the~$m$ cyclic shifts replaces this factor by~$1/m$, also for walks that are repetitions.

\emph{Convergence of the return densities.}
For~$\mathcal E(f)=-\langle f,\mathcal A f\rangle_\mu$ one has the uniform Nash inequality
\begin{equation*}
 \|f\|_{2,\mu}^2\le C_1\|f\|_{1,\mu}\mathcal E(f)^{1/2}\,.
\end{equation*}
Indeed extend finitely supported~$f$ affinely on triangles from each face center to the edges, assigning the average of the corner values to the center. On each triangle the integral of the squared extension is comparable to~$h^2$ times the sum of squares of its three values. Its integral in absolute value is at most a constant times~$h^2$ times the sum of their absolute values. The Dirichlet integral on a face is bounded by a constant times the sum of squared differences on its edges, by the uniform triangle angles and bounded face degrees. Apply the planar Nash inequality to the extension, obtained by splitting the Fourier integral at radius~$s$ and optimizing the sum of~$s^2$ times the squared~$L^1$ norm and~$s^{-2}$ times the Dirichlet integral.

Set~$T_t=\exp(t\mathcal A)$. Integration of~$\frac{d}{dt}\|T_tf\|_{2,\mu}^2=-2\mathcal E(T_tf)$ using~$L^1$ contraction gives~$\|T_t\|_{1\to2}\le C_1t^{-1/2}$. By symmetry, semigroup composition and~$\|\mathcal A T_t\|_{2\to2}\le 1/(et)$,
\begin{equation}\label{eq:wind-heat}
 0\le p_t(x,y)\le C_1/t\,,\qquad |\partial_t p_t(x,y)|\le C_1/t^2\,.
\end{equation}
On compact positive time intervals these densities are equicontinuous in space as~$h\to0$. Replace~$p_t(x,\cdot)$ inside a disk of radius~$\rho$ by its harmonic extension from the exit vertices. By~$\mathcal A p_t=\partial_t p_t$ and the squared-distance martingale, the error is at most~$C_2(\rho+h)^2$. By~\cite[Corollary~2.9]{CS} the extension varies between two points~$y,y'$ in the concentric half disk by at most~$C_2(|y-y'|+h)/\rho$. First take~$\rho$ small and then~$h$ and~$|y-y'|$ small. Symmetry treats the first variable. The walk convergence and the area approximation identify every locally uniform limit as the Gaussian kernel~$(2\pi t)^{-1}\exp(-|x-y|^2/(2t))$.

For converging roots and durations with positive limiting duration, the return bridges converge to Brownian bridges, rescaling time to~$[0,1]$. Indeed the Markov property weights the law up to time~$ut$,~$0<u<1$, by~$p_{(1-u)t}(X_{ut},x)/p_t(x,x)$. This factor is bounded and converges locally uniformly as a function of~$X_{ut}$. Reversibility controls the last half by the same argument. Linear interpolation changes the step paths by at most~$2h$. On compact time intervals away from zero and on any fixed disk of roots, the integrated measures in~\eqref{eq:wind-ct} therefore converge weakly to the Brownian bridge integral with weight~$dA(x)\,dt/(2\pi t^2)$. 

The argument from~\eqref{eq:wind-ct} through the bridge convergence applies to either whole-plane graph. It uses only the angle bound and will also be used for the annulus in Section~\ref{sec:mass}. For the event in~\eqref{eq:wind-shell} the roots lie within distance two of zero, since nonzero winding puts zero in the convex hull. Brownian bridges from almost every root avoid zero almost surely. Their winding is then stable under uniform perturbations. The endpoint diameters one and two have zero integrated mass by scaling a unit-time bridge by~$\sqrt t$ and integrating over~$t$.

\emph{Time tails.}
The part with~$t>T$ costs~$O(1/T)$ by~\eqref{eq:wind-heat}. For small times, applying~$\mathcal A$ to~$|y-x|^4$ at~$y$ gives an upper bound~$C_1(|y-x|^2+h^2)$ by zero drift and the jump bound. Integration and Doob's inequality yield
\begin{equation*}
 \E_x\sup_{s\le t}|X_s-x|^4\le C_1(t^2+h^2t)\,.
\end{equation*}
One may first stop on exiting large disks and pass to the limit. Diameter at least one requires displacement at least~$1/2$ on the first half or on the reversed second half. For~$h^2\le t\le u$, the Markov property halfway and~\eqref{eq:wind-heat} bound the return density with this event by~$C_1(t^2+h^2t)/t\le 2C_1t$. The contribution is~$O(u)$. For~$t<h^2$ at least~$m=\lfloor1/(2h)\rfloor$ jumps are needed. The jump count is dominated by a Poisson variable of mean~$C_1t/h^2$. Using its~$m$th factorial moment and summing over~$O(h^{-2})$ possible roots bounds this contribution by~$O(h^{-2}C_1^m/(m\,m!))=o(1)$.

The resulting Brownian loop mass at a fixed nonzero winding number~$j$ is~$(\log 2)/(2\pi^2j^2)$ by~\cite[Lemma~A.2]{CGK}. Using~$\sum_{j\in2\mathbb Z+1}j^{-2}=\pi^2/4$ proves~\eqref{eq:wind-shell}. The proof applies along every sequence with~$h\to0$, giving the stated uniformity.

\emph{Summing the scales.}
Fix~$\ell=(R-r_0)/4$. Negative loops of diameter less than~$\ell$ meet~$Q_{r_0}$ and stay inside~$Q_{r_0+\ell}$. They have the whole-plane weights for all sufficiently small meshes. Given~$\alpha>0$, choose~$M_0$ so large that every shell in~\eqref{eq:wind-shell} with~$r\ge M_0\delta$ costs at most~$(1/8+\alpha)\log 2$. Smaller loops winding about a point stay in its~$M_0\delta$-disk. Their mass is~$O_{M_0}(1)$ since this disk contains~$O_{M_0}(1)$ vertices and from each there is an exit path of bounded length with transition probabilities bounded below. Consequently the walk killed on leaving this disk has a uniform geometric survival bound for fixed~$M_0$. Summing the dyadic shells from~$M_0\delta$ up to diameter~$\ell$ gives
\begin{equation}\label{eq:wind-disk}
 \lambda\{\chi(\gamma)=-1,\ \operatorname{diam}\gamma<\ell\}
 \le 2k(1/8+\alpha)\log N+O_\alpha(1)\,.
\end{equation}

\emph{Returns from the outer region.}
Choose fixed radii~$0<a<b<\ell/4$. Cover~$\overline Q_{r_0}$ by finitely many disks of radius~$a/2$ centered in this square. Near each center choose a vertex within~$2\delta$ and use it as the common center of two discrete disks of radii~$a,b$. Let~$A,B$ be their exterior vertex boundaries, the possible first exit vertices. Each has size~$O(\delta^{-1})$ by area comparison. Each negative loop of diameter at least~$\ell$ meets a cut and hence visits the smaller disk of at least one pair. Its diameter forces it to leave the larger disk of that pair. It therefore meets both~$A$ and~$B$ for that pair. We bound the mass for one pair at a time. Write~$H_{AB}$ for the matrix of first hits of~$B$ from~$A$ before killing and~$H_{BA}$ for the reverse passage. The loop mass meeting both sets equals
\begin{equation}\label{eq:wind-trace}
 \sum_{m\ge1}\frac{1}{m}\operatorname{tr}\big((H_{BA}H_{AB})^m\big)\,.
\end{equation}
Indeed mark each first visit to~$B$ following a visit to~$A$ in cyclic order, ignoring further visits to~$B$ until the next visit to~$A$. Starting at a mark decomposes the loop uniquely into alternating first passages. A loop repeated~$q$ times with~$m$ marks in total has~$m/q$ distinct marked rotations. Its weight after dividing by~$m$ is the transition product divided by~$q$, as in the original loop measure.

The entries of~$H_{AB}$ are bounded by~$C_1\delta$. The walk up to first exit from the larger disk has the whole-plane law. The exit probability at a given vertex from the center is~$O(\delta)$ by~\cite[Proposition~A.1]{CS} and the degree bound, and Harnack's inequality~\cite[Proposition~2.7(ii)]{CS} gives the same bound from~$A$ since~$a<b$. In the dual network all row sums of~$H_{BA}$ are bounded by~$1-c$ for some~$c>0$. The whole-plane walk has a uniformly positive probability of following an outward radial segment to beyond the square within a fixed tube avoiding~$A$. This follows by walk convergence and compactness of the possible starting directions. On that event the dual walk is killed before hitting~$A$.

For the primal network write~$o_\partial$ for the grounded vertex and~$T_E$ for the first hitting time of a set~$E$, using~$T_x$ for a singleton. The function~$v(y)=\PP_y(T_{o_\partial}<T_A)$ is the voltage with value one at~$o_\partial$ and zero on~$A$. The current into~$A$ is at least~$c/\log N$ by the resistance bound already proved, grounding~$A$ together for the resistance from~$o_\partial$. Indeed it suffices to send a unit flow to any one vertex of~$A$. On the portion inside the larger disk, comparison with the voltage zero on~$A$ and one on~$B$ bounds this current from above by
\begin{equation*}
 \frac{\max_B v}{R_{\rm eff}(A,B)}\,.
\end{equation*}
Here~$B$ separates~$A$ from~$o_\partial$, so comparison at the neighbors of~$A$ bounds each incoming current. The resistance~$R_{\rm eff}(A,B)$ is bounded below by a positive constant. A radial Lipschitz test potential taking the specified values has energy~$O(1)$ since there are~$O(\delta^{-2})$ edges and each difference is~$O(\delta)$. A bounded Harnack chain in a fixed open annulus about radius~$b$ gives~$\min_B v\ge c\max_B v\ge c'/\log N$.

Thus in both networks the row sums of~$H_{BA}$ are at most~$q_N=1-c'/\log N$ for a suitable~$c'>0$. Keeping the last factor~$H_{AB}$ separate gives
\begin{equation*}
 \operatorname{tr}\big((H_{BA}H_{AB})^m\big)
 \le |B|C_1\delta q_N^m\le C_2 q_N^m\,.
\end{equation*}
Consequently~\eqref{eq:wind-trace} is~$O(1+\log\log N)$. Summing over the finitely many pairs and combining with~\eqref{eq:wind-log} and~\eqref{eq:wind-disk} bounds the logarithm of the determinant ratio by~$(k/2+4k\alpha)\log N+O_\alpha(1+\log\log N)$. Choosing~$4k\alpha<\varepsilon$ proves~\eqref{eq:wind-bound}.
\end{proof}

\subsection{Projection near a branch point}\label{sec:branch}

Removing a row of a matrix can be represented by adjoining its coordinate vector and expanding the determinant along that column. We will also set aside a neighboring dual column. Their projections onto the orthogonal complement of the retained columns are small for the same local reason. We give the argument in a disk so it applies both to the square and to the two boundary conditions of Section~\ref{sec:holes-model}.

Use normalized incidence columns with signs,
\begin{equation*}
 [A,F]=[C^{1/2}d^\sigma,C^{-1/2}d_*^\sigma]\,.
\end{equation*}
Use the incidence conventions of~\eqref{eq:K}. The sign~$\sigma_{eu}$ multiplies the entry joining the midpoint~$w_e$ to its black neighbor~$u$. Thus a real vector of row values~$(f_e)_e$, written as a column, satisfies the corresponding local incidence equations when it is orthogonal to these columns.

\begin{lemma}[Projection in a disk]\label{lem:branch}
Let~$p$ be in the interior of a corner quadrilateral incident to a white site~$w$ and a dual site~$j$. Suppose the disk~$B(p,4s)$ lies in the interior of the graph region. In the disk the signs are the crossing parities of a finite family of cuts having in total exactly one endpoint in the disk, namely~$p$, up to multiplication of rows and columns by signs.

Let~$X$ be a real matrix with a row for every white site in~$B(p,4s)$, retaining every normalized signed incidence column supported in the disk except the dual column~$Y$ at~$j$. Extend these local columns by zero on the remaining rows. Other columns may impose additional equations. Let~$P$ be orthogonal projection onto~$\ker X^{\mathsf T}$ and~$E_w$ the row coordinate vector. For~$0<\alpha<1/2$ and sufficiently small~$\delta/s$,
\begin{equation}\label{eq:hodge-project}
 \|PY\|_2+\|PE_w\|_2\le C_\alpha(\delta/s)^{1/2-\alpha}\,.
\end{equation}
The constant and the threshold on~$\delta/s$ depend only on~$\alpha$ and the angle bound.
\end{lemma}

\begin{proof}
Row sign changes act by an orthogonal transformation on the columns and on the projection space. Column sign changes leave the norms unchanged. We can thus use the cut signs directly. If the kernel is zero the assertion is immediate. Otherwise fix a real unit vector~$f\in\ker X^{\mathsf T}$.

\emph{The lifted potential.} Take the two-sheeted cover of this disk branched at~$p$. Away from the mark, crossing any of the sign paths switches the sheet label. Equivalently the transport along a half-edge is multiplication by~$\sigma_{eu}$. Work in a primal polygon enclosing the disk of radius~$3s$ and contained in the disk of radius~$4s$. Its lift, filled across the branch point, is a topological disk. Choose the polygon within~$B(p,3s+2\delta)$ as described below. All the columns used for the interior equations are supported in~$B(p,4s)$ for sufficiently small~$\delta/s$.

On a lift of the oriented primal edge~$e$, let~$\tau=\pm1$ be the sheet label at~$w_e$ and define the real one-form
\begin{equation*}
 \omega(\widetilde e)=\tau c_e^{-1/2} f_e\,,
\end{equation*}
with the opposite value on reversal. On a lifted face~$h\ne j$ with sheet label~$\xi$ at its center, the corresponding labels at the midpoints are~$\tau=\xi\sigma_{eh}$. The counterclockwise integral is therefore~$\xi(F^{\mathsf T}f)_h=0$. The lifted face over~$j$ has a boundary going twice around the base face. The two turns have opposite values on corresponding edges and cancel. Thus all face integrals vanish. Integrating on the disk gives~$\omega=du$ for a real function~$u$. The deck involution~$\iota$ negates~$\omega$, so~$u+u\circ\iota$ is constant. Choose the additive constant to make~$u\circ\iota=-u$.

At a lifted interior vertex~$v$ with label~$\xi$, the incident edge labels satisfy~$\tau=\xi\sigma_{ev}$. The signed sum of~$c_e\omega(\widetilde e)$ with head-minus-tail incidence is~$\xi(A^{\mathsf T}f)_v=0$. Hence~$u$ is harmonic at every interior vertex, including the vertices bordering the branched face. Its energy, counted once per lifted unoriented edge, satisfies
\begin{equation*}
 \sum_{\widetilde e} c_e|du(\widetilde e)|^2\le 2\sum_e |f_e|^2=2\,.
\end{equation*}
\emph{A bound on the outer scale.} Write~$M(r)$ for the maximum of~$|u|$ on both lifts of the vertices at distance at most~$r$ from~$p$. We first bound~$M(s)$ by a constant. For each radius~$t\in[s,2s]$ take the outer boundary of the union of primal faces meeting the open disk of radius~$t$. These faces are edge-connected by generic paths in the disk. Adding their cycles successively along shared edges preserves two-vertex-connectivity, so the outer boundary is a simple cycle. It encloses the open disk and lies between radii~$t$ and~$t+2\delta$. The same construction at radius~$3s$ provides the polygon used above. Each boundary has~$O(s/\delta)$ edges by the area bound for faces meeting the circle and bounded degrees. Spacing the radii by~$4\delta$ gives at least a constant times~$s/\delta$ disjoint cycles. Since the total energy is at most two, for at least one of these cycles the energy on its lift is~$O(\delta/s)$. This lift runs through both sheets, so Cauchy--Schwarz and ellipticity bound the difference between~$u$ at either lift of each vertex and its opposite value by a constant. The maximum principle inside this cycle gives~$M(s)=O(1)$.

\emph{Decay on smaller scales.} For the decay towards~$p$, we claim that there exist~$\lambda\in(0,1/8)$ and~$D<\infty$, depending only on~$\theta_0,\alpha$, such that
\begin{equation}\label{eq:hodge-decay}
 M(\lambda r)\le \lambda^{1/2-\alpha}M(r)
 \qquad (D\delta\le r\le s)\,.
\end{equation}
If~$M(r)=0$ then~$M(\lambda r)=0$ as well. Otherwise translate~$p$ to zero, scale~$r$ to one, and divide by~$M(r)$. Along any sequence with~$\delta/r\to0$, the normalized functions have subsequential limits on compact subsets of the double cover of the punctured unit disk. Indeed on each lifted disk avoiding the origin they are bounded by one and harmonic for the isoradial conductances with mesh~$\delta/r$. Apply~\cite[Proposition~3.1]{CS} in these charts and take a diagonal subsequence. The limiting harmonic function is odd under interchange of sheets. In the coordinate~$\zeta$ with~$z=\zeta^2$ it extends harmonically across zero by boundedness and vanishes there by oddness. The interior gradient bound in the unit disk gives an absolute constant~$C_0$ such that its modulus on~$|z|\le2\lambda$ is at most~$C_0\sqrt{2\lambda}$.

Choose~$\lambda$ so that~$C_0\sqrt{2\lambda}<\lambda^{1/2-\alpha}$. If~\eqref{eq:hodge-decay} failed for arbitrarily large~$r/\delta$, the normalized functions on such a subsequence would exceed the claimed bound in modulus on the compact annulus~$\lambda\le |z|\le2\lambda$. Indeed the cycle constructed as above at radius~$\lambda r$ lies in this annulus after rescaling, and every vertex within distance~$\lambda r$ of~$p$ lies on it or inside it. Its lift bounds a finite lifted polygon in which~$u$ is harmonic at every interior vertex, so by the maximum principle~$M(\lambda r)$ is at most the maximum of~$|u|$ on the lifted cycle. Uniform convergence there contradicts the preceding bound. This proves~\eqref{eq:hodge-decay}.

Increase~$D$ so that~$\lambda D>5$. Iterate from~$s$ down to the first radius below~$D\delta$. This radius still contains all endpoints of edges bounding~$j$. Hence~$|u|=O((\delta/s)^{1/2-\alpha})$ there, which gives~$|f_e|=O((\delta/s)^{1/2-\alpha})$ on those edges by the formula for~$\omega$. The row at~$w$ is one of these edges. Thus~$|\langle f,E_w\rangle|$ satisfies the same estimate. The column~$Y$ is supported on the edges of~$j$, with bounded entries and bounded degree, so the estimate also holds for~$|\langle f,Y\rangle|$. Taking the supremum over unit vectors~$f\in\ker X^{\mathsf T}$ in each bound proves~\eqref{eq:hodge-project}.
\end{proof}

\subsection{Arbitrarily many deleted sites}\label{sec:hodge}
We now use the scalar estimate one pair at a time. A bound with constants depending arbitrarily on the number of marks would be insufficient for the annular polynomial.

\begin{lemma}\label{lem:holes}
Fix a compact subset of the open reference square and the angle bound. Let~$Z(B,W)$ denote the unsigned matching partition function after deleting a set~$B$ of~$k$ black sites and a set~$W$ of~$k$ white sites in this compact set, with~$Z$ the original partition function. Uniformly in~$k$ and the sites, for each~$\varepsilon>0$ and all sufficiently large~$N$,
\begin{equation*}
 Z(B,W)\le N^{(1/2+\varepsilon)k}Z\,.
\end{equation*}
The mesh threshold here is independent of~$k$. We shall also need a stronger estimate for one or two pairs. Fix~$d_0>0$. If~$1\le k\le 2$ and all~$2k$ sites are mutually at distance at least~$d_0$, then for sufficiently large~$N$ depending also on~$d_0$,
\begin{equation*}
 Z(B,W)\le N^{(-1/2+\varepsilon)k}Z\,.
\end{equation*}
\end{lemma}

\begin{proof}
Multiply~$K$ on the left by~$C^{-1/2}$ to obtain
\begin{equation*}
 \widehat K=[C^{1/2}d,C^{-1/2}d_*]\,.
\end{equation*}
As in~\eqref{eq:K}, the root and exterior columns are absent.

For each~$b\in B$ mark a point inside an incident corner quadrilateral as in Section~\ref{s:cap}. For each~$w\in W$ choose an incident quadrilateral and mark a point~$p_w$ in its interior. Denote its dual black vertex by~$j_w$. Choose all marks distinct, even in the same quadrilateral. The cuts can be drawn inside a fixed smaller square.

Pair the marks and join each pair by a polygonal path in the interior, transverse to the half-edges and missing the vertices. For a black neighbor~$u$ of~$w_e$ let~$\sigma_{eu}=(-1)^{m_{eu}}$, where~$m_{eu}$ counts the crossings of the half-edge~$w_eu$ by these paths. Multiply each entry of~$\widehat K$ by the corresponding sign to obtain
\begin{equation*}
 \widehat K^\sigma=[A,F]=[C^{1/2}d^\sigma,C^{-1/2}d_*^\sigma]\,.
\end{equation*}

The absolute determinant after deleting rows~$W$ and columns~$B$ counts the matchings with the normalized weights. Indeed consider a simple alternating cycle of length~$2m$ in the difference of two matchings of the punctured graph. If it encloses~$q$ original vertices strictly inside, Euler's formula gives~$m+q-1$ quadrilaterals inside it. The boundary root is exterior to the cycle. Each quadrilateral has original sign product~$-1$, so the original cycle product is~$(-1)^{m+q-1}$. Each mark and its deleted vertex lie on the same side of the cycle, since the open quadrilateral joins them without crossing the cycle. The undeleted interior vertices are matched among themselves. Thus the additional signs have product~$(-1)^q$, leaving~$(-1)^{m-1}$, exactly the sign of the permutation change. The same argument without marks gives the unpunctured formula.

Let~$L,L_*$ be the Gram matrices of the full primal and dual column blocks of the twisted normalized matrix, and~$L^0,L_*^0$ their untwisted versions. Each Gram matrix has the unchanged scalar diagonal, and an off-diagonal edge weight acquires the product of the two half-edge signs. Thus these are precisely the two twisted scalar matrices of Section~\ref{sec:wind}. For either scalar Laplacian~$M$ before twisting, let~$\chi_i$ denote the twist from the~$i$th cut and~$\chi=\prod_{i=1}^k\chi_i$. By the loop expansion in~\eqref{eq:wind-log}, the logarithm of the determinant ratio is twice the mass of closed walks with negative sign. Each such walk has negative sign for at least one cut. Therefore, for~$0<\alpha<1/2$, the one-pair bound of Lemma~\ref{lem:wind} gives
\begin{equation*}
 \frac{\det M^\chi}{\det M}
 \le \prod_{i=1}^k\frac{\det M^{\chi_i}}{\det M}
 \le (C_\alpha N^{1/2+\alpha})^k\,.
\end{equation*}
This uses no lower bound on the distance between marks. Each inverse diagonal is at most~$C_0\log N$ by domination by the untwisted walk.

Let~$X$ retain all rows and omit any~$q$ black columns including~$B$. The determinant of its Gram matrix is at most the product of the determinants of its two diagonal blocks, by the Schur complement inequality. Applying Jacobi's complementary minor identity to each block and Hadamard's inequality to the resulting inverse minors gives
\begin{equation*}
 \frac{\sqrt{\det(X^{\mathsf T}X)}}{|\det\widehat K|}
 \le
 \left(\frac{\det L\,\det L_*}{\det L^0\,\det L_*^0}\right)^{1/2}
 (C_0\log N)^{q/2}
 \le (C_\alpha N^{1/2+\alpha})^k(C_0\log N)^{q/2}\,.
\end{equation*}
Here the untwisted blocks are orthogonal. For~$q=k$ adjoin the coordinate columns~$E_w$ of the deleted rows~$w\in W$. Expansion along them recovers the twisted minor. Their norms are one, and undoing the row normalization in the ratio costs at most~$C_1^k$ by ellipticity. Taking~$\alpha<\min(\varepsilon,1/2)$ proves the first assertion after absorbing constants and logarithms.

For separated sites omit also the dual columns~$Y_w$ at the faces containing the marks of~$w\in W$. They are distinct and outside~$B$, so~$q=2k$. Fix~$s>0$ smaller than~$d_0/10$ and than one tenth the distance from the compact set to the boundary of the square. For large~$N$ among the marks and omitted black sites each disk of radius~$4s$ around a white mark contains just that mark and the corresponding dual site. All the white rows have been retained in~$X$. In each such disk the cut signs have exactly one endpoint, and the only missing local column is~$Y_w$. By Lemma~\ref{lem:branch}, with~$P$ the projection onto~$\ker X^{\mathsf T}$,
\begin{equation*}
 \|PY_w\|_2+\|PE_w\|_2\le C_\alpha(\delta/s)^{1/2-\alpha}\,.
\end{equation*}

All constants in this local argument are independent of the other holes. Write~$Y,E$ for the two families of added columns. Expanding along~$E$ and restoring the row factors gives
\begin{equation*}
 \frac{Z(B,W)}{Z}=
 \left(\prod_{w_e\in W}c_e^{-1/2}\right)
 \frac{|\det[X,Y,E]|}{|\det\widehat K|}\,.
\end{equation*}
If~$X$ has dependent columns this determinant is zero. Otherwise subtracting the projection onto the span of~$X$ from each added column preserves it. Apply Hadamard's inequality to the projected columns in~$\ker X^{\mathsf T}$ and use the preceding Gram estimate for~$X$. This yields
\begin{equation*}
 \frac{Z(B,W)}{Z}
 \le \bigl[C'_\alpha N^{1/2+\alpha}(\log N)
                  (\delta/s)^{1-2\alpha}\bigr]^k\,.
\end{equation*}
Taking~$3\alpha<\varepsilon$ leaves room to absorb the fixed powers of~$\log N$ and the constants uniformly in~$k$.
\end{proof}
\subsection{Bounds on the free tensor}\label{sec:free}

\begin{lemma}\label{l:free}
There is a constant~$C$ such that, for all sufficiently large~$N$, all annuli of the test family with~$w\ge C_*\delta$ and every~$p\ge1$, uniformly for sources in a fixed compact subset of the square,
\begin{equation*}
 \|\mathcal C_p\|_\infty\le \frac{C^p N^{11p/20}}{p!}\,.
\end{equation*}
The threshold on~$N$ is independent of~$p$ and the annulus.
\end{lemma}

\begin{proof}
By alternation we need only consider distinct sites of each color. Select the~$p$ formal edges with block~$J$. In the cycle contraction the trace on a cycle containing any such edge has absolute value at most one by rank and operator norm, regardless of its scalar sign. Every remaining nondoubled cycle contributes at most two. Removing the formal edges leaves~$p$ open paths and, say,~$h$ nondoubled closed cycles as well as doubled edges. The physical weights with multiplicities times~$2^h$ can be counted by two matchings with holes. Alternate replica labels on each path. The two ends of an unlike-color path have the same missing label, and those of a like-color path have opposite missing labels. The numbers of black-black and white-white paths agree, so both replicas have balanced holes. The closed cycles give~$2^h$ independent choices. Each pair of matchings recovers the physical edges of the picture, hence the exterior pattern, and the formal edges were fixed in advance. There are at most~$4^p$ assignments of the holes and two choices of~$\zeta$. Contracting the subdivisions at the cuts preserves the matching partition function with any of these source holes, since each original edge state has a unique extension of the same weight.

For a fixed tuple of matrix units, each selected formal edge already carries its own variable. Extracting their product introduces no permutation factor. In particular the~$1/p!$ of~\eqref{e:B} survives. Lemma~\ref{lem:holes} with~$\varepsilon=1/20$ on the two hole sets, of sizes~$k$ and~$p-k$, gives the upper bound~$2\cdot4^p N^{11p/20}/p!$. The two sizes add up to~$p$ and an empty hole set contributes a factor one. In Section~\ref{s:disk} we shall use this counting argument at order two, applying the separated estimate of Lemma~\ref{lem:holes} there.
\end{proof}

\section{A common cutoff for all tensor arguments}\label{s:common}
The equations of Section~\ref{s:cap} hold even when two arguments coincide. We can therefore move every argument out of the middle band using the same cutoff. Its derivative costs a factor of order~$1/w$, compensated by the area of its support. This leaves the factorial of Lemma~\ref{l:free} intact.

Throughout Sections~\ref{s:common}--\ref{s:repeat} assume~$C_*\delta\le w\le1$, increasing the absolute lower scale factor~$C_*$ if necessary. There is no upper restriction on~$p$. Write~$V$ for the band of half-width~$w/12$ about~$S$.

\subsection{A whole-plane inverse}\label{sec:plane-inverse}

In this subsection~$K=[Cd,d_*]$ denotes the incidence matrix on the whole plane with no deletion or subdivision. For a primal edge use the notation~$e=x_+-x_-$ also for its complex vector. Put~$e^*=f_+-f_-=\ii c_e e$, where~$f_+$ is the left dual vertex. The diagonals meet at~$y_e$. Let~$g,g_*$ be the whole-plane Green functions of the positive, unnormalized Laplacians on the two graphs. By~\cite[Theorem~2.5]{CS}, with an additive constant fixed by the normalization at infinity,
\begin{equation}\label{eq:free}
 g(z,b)=-\frac{1}{2\pi}\log|z-b|+O(\delta^2/|z-b|^2)
 \qquad(z\ne b)
\end{equation}
and~$g(b,b)=-(2\pi)^{-1}\log\delta+O(1)$, with the same statements on the dual. These kernels are symmetric. Indeed on a large disk the zero boundary Green function differs from the whole-plane kernel by the negative harmonic extension of its boundary values, which are constant up to~$o(1)$ for either fixed pole as the radius goes to infinity, with the same constant.

On the whole plane define
\begin{equation*}
 T(b,w_e)=
 \begin{cases}
 g(x_+,b)-g(x_-,b)& b\text{ primal},\\
 c_e^{-1}\bigl(g_*(f_+,b)-g_*(f_-,b)\bigr)& b\text{ dual}.
 \end{cases}
\end{equation*}
We have~$TK=I$ by the two Laplace equations and~$d^{\mathsf T}d_*=0$. For a column~$v$ of~$KT-I$ we have~$d^{\mathsf T}v=d_*^{\mathsf T}C^{-1}v=0$ by symmetry and the same equations. Hence~$C^{-1}v$ is a closed one-form, the gradient of an entire harmonic function on the primal graph. This gradient tends to zero at infinity by~\eqref{eq:free}. Paths of~$O(1+s/\delta)$ edges between points at distance~$s$ exist by following the faces along a line, using the area and diameter bounds. Use simple paths, so only a bounded number of their edges can lie in any fixed disk at fixed mesh. Outside a sufficiently large disk the increments are arbitrarily small. Thus the function has sublinear growth at fixed mesh, and the interior gradient estimate of~\cite[Corollary~2.9]{CS} makes it constant. This proves~$KT=I$.

\begin{lemma}\label{lem:kernel}
For~$b,w_e$ in bounded sets at distance bounded below from one another,
\begin{equation}\label{eq:second}
 T(b,w_e)=\frac1{2\pi}\Re\frac{\tau_b e}{b-y_e}+O(\delta^3),
 \qquad \tau_b=1\ \text{on primal sites},\quad \tau_b=\ii\ \text{on dual sites}\,.
\end{equation}
The implied constant depends only on these bounds and on the angle bound.
\end{lemma}
\begin{proof}
On the diamond graph formed by the sides of the rhombi, integrate the one-form taking the value~$t^3$ on a side of complex vector~$t$. Opposite sides cancel around every rhombus. The resulting function~$S_3$ is~$O(\delta^2)$ on bounded sets when anchored at zero value near the origin, by the same path bound on the diamond graph.

On either graph~$z,z^2$ and~$z^3+S_3/2$ are discrete harmonic. For the last assertion take successive diamond vectors~$p,q$ in counterclockwise order around a vertex. The neighbor increment is~$p+q$, the conductance times the increment is~$-\ii(q-p)$, and the increment of~$S_3$ is~$p^3+q^3$. The cubic terms telescope by
\begin{equation*}
 (q-p)\big[(p+q)^2+(p^2-pq+q^2)/2\big]=3(q^3-p^3)/2\,.
\end{equation*}
Take a disk of fixed radius about~$y_e$ avoiding~$b$ by a fixed distance, and a branch~$F(z)=-(2\pi)^{-1}\log(z-b)$ there. The real function
\begin{equation*}
 H_0(z)=\Re\big(F(z)+ S_3(z) F'''(z)/12\big)
\end{equation*}
has unnormalized Laplacian~$O(\delta^4)$ on a slightly smaller disk. Indeed the Taylor terms through degree three cancel by the harmonic polynomials above. The term involving~$S_3$ times the Laplacian of~$F'''$ is~$O(\delta^4)$ or smaller, and each product of increments is~$O(\delta^4)$.

By~\eqref{eq:free},~$g-H_0=O(\delta^2)$ there. Subtract the whole-plane Green potential of its Laplacian restricted to a further fixed subdisk. This potential is~$O(\delta^2)$, and its difference across the central edge is~$O(\delta^3)$. Indeed the sum of absolute Green values is~$O(\delta^{-2})$ on this bounded region and that of absolute differences is~$O(\delta^{-1})$ by summing~$O(\delta/(\delta+s))$ at pole distance~$s$, using~\eqref{eq:free} and the diagonal estimate. For the harmonic remainder the interior gradient estimate gives the same~$O(\delta^3)$ difference. The corrector in~$H_0$ itself changes by~$O(\delta^3)$. Taking the symmetric difference of~$\Re F$ about~$y_e$ proves~\eqref{eq:second}, including the factor~$e^*/c_e=\ii e$ on the dual. Every constant in this proof depends only on the angle bound, on a bound for~$|b|+|y_e|$ and on the lower bound for~$|b-y_e|$.
\end{proof}

\subsection{A tensor expansion}

Return to the free arguments of the annular polynomial, keeping the notation~$\tau_b,y_e$ of the preceding subsection. On~$V$, the tensor~$\mathcal C_p$ has an exact expansion
\begin{equation}\label{e:tensor}
 \mathcal C_p=\sum_\lambda c_\lambda
       \prod_{i=1}^p U_{\lambda,i}(b_i)W_{\lambda,i}(w_i),
 \qquad
 \sum_\lambda |c_\lambda|\le\frac{C^p N^{11p/20}}{p!}\,.
\end{equation}
Every factor is real and has the form
\begin{equation}\label{e:factor}
 U(b)=\Re(\tau_b u(b))+O(\delta^2 w^{-3}),\qquad
 W(w_e)=\delta^{-1}\Re(e\,v(y_e))+O(\delta^2 w^{-3})
\end{equation}
where~$u,v$ are holomorphic on a slightly larger band.

Indeed use the whole-plane inverse~$T$ constructed above. Away from the pole it has the expansion
\begin{equation*}
 T(b,w_e)=\frac{1}{2\pi}\Re\frac{\tau_b e}{b-y_e}
                      +O(\delta^3 w^{-3})
\end{equation*}
at separation at least~$cw$. This follows from Lemma~\ref{lem:kernel} after translating~$y_e$ to the origin and rescaling by the separation, which leaves the inverse differences unchanged and replaces the mesh by~$\delta/|b-y_e|$. The translated and rescaled graph is again a whole-plane isoradial graph with the same angle bound, and the two sites are at unit distance, so the lemma applies with a fixed constant.

Choose one radial cutoff~$\chi$ equal to one within~$w/9$ of~$S$, zero at distance at least~$w/6$ and with Lipschitz constant~$C/w$. Its support and a~$2\delta$-neighborhood are in the interior of the free band, where the matrix agrees with the whole-plane incidence matrix. Hold all arguments but one fixed, write~$G$ for the tensor as a function of this argument, and extend~$\chi G$ by zero. For a black argument we have
\begin{equation*}
 G(b)=\sum_{w',b'}T(b,w')K_{w'b'}(\chi(b')-\chi(w'))G(b')
\end{equation*}
on~$V$, by~$TK=I$ applied to~$\chi G$ and the homogeneous equation. For a white argument~$w_0$, apply~$(KT)^{\mathsf T}=I$ and~$K^{\mathsf T}G=0$ on the cutoff support to obtain
\begin{equation*}
 G(w_0)=\sum_{w',b'} T(b',w_0)K_{w'b'}(\chi(w')-\chi(b'))G(w')\,.
\end{equation*}
Iterate over all~$2p$ arguments. Every new argument is at distance at least~$cw$ from~$V$ and still in the free region. Coincident arguments require no exception in either equation. The transition region with its incident edges has area~$O(w)$ after thickening by~$2\delta$, so it contains at most~$Cw/\delta^2$ edges by the rhombus area bound. Take~$T/\delta$ as the new factor. The sum of the absolute multipliers left in this one substitution is at most
\begin{equation*}
 \frac{Cw}{\delta^2}\,\delta\,\frac{C\delta}{w}\le C'.
\end{equation*}
The bound on the coefficient sum in~\eqref{e:tensor} follows from Lemma~\ref{l:free}. The expansion of~$T$ gives~\eqref{e:factor}.
In the black factor the holomorphic function is a constant times~$(e'/\delta)/(z-y_{e'})$ for a remote edge~$e'$. In the white factor it is a constant times~$\tau_{b'}/(b'-z)$ for a remote site~$b'$. Thus for~$0\le j\le3$,
\begin{equation*}
 |u^{(j)}|+|v^{(j)}|\le C_jw^{-1-j}\,.
\end{equation*}
Both errors in~\eqref{e:factor} are at most~$C\delta^2 w^{-3}$ by scaling~\eqref{eq:second}. All these estimates also hold when a black factor from one slot is paired with a white factor from another.

\section{Fourier modes of the path integral}\label{s:approx}
We approximate the period along the middle circle by low Fourier modes on small disks. Two features are needed. The low modes must have a rank bound valid for any number of tensor arguments. The error left by discarding the high modes must have a representation by actual paths, so it can be estimated using~\eqref{e:mass}.

\subsection{A local primitive}

Partition~$S$ into at most~$C/w$ short arcs~$I$ of length at most~$w/1600$. Take~$s$ between~$w/200$ and~$w/150$, so each length is at most~$s/8$. In each patch use a disk centered at the arc midpoint~$z_c$, adjusting~$s$ within the stated range for transversality of the circles of radii~$s$ and~$2s$. Fix~$C_*$ large enough that~$24\delta<s/4$ even at~$s=w/200$. This leaves room for the averaging triangles below. Take the endpoints of the arcs off the graph. In what follows a local path is a test path of Section~\ref{s:cap} contained in~$B(z_c,s)$ and crosses at most~$Cw/\delta$ edges counted with multiplicity. We may join faces in the disk of radius~$3s/4$ by perturbed segments by area comparison. Indeed all crossed edges have diamonds in a strip of area~$O(w\delta)$, and a segment or one of the original arcs crosses each edge at most twice. The disks of radius~$2s$ lie in~$V$.

For a single pair of factors let
\begin{equation*}
 \mathcal J(M;U,W)=\delta\sum_{w',b'} M_{w'b'} U(b')W(w')\,.
\end{equation*}
For a corner face~$(x,f)$ of the double graph, with~$x$ primal and~$f$ dual, put~$z=(x+f)/2$,~$\tau=f-x$. At each endpoint of a path use the pair~$(z,\tau)$ of the face containing that endpoint. We claim that, with~$q=-\ii\bar u v/2$,
\begin{equation}\label{e:prim}
 \mathcal J(L_I;U,W)=
 [h(z)+\Re(\tau q(z))]_{\rm start}^{\rm end}
                    +O(\delta^2 w^{-3}),\qquad
 h=\Re(-\ii A),\qquad A'=uv\,.
\end{equation}
Here~$A$ is a primitive on the patch, normalized to vanish at its center. The estimate holds for every local path.

At a white center let~$a=e/2$ and~$b=e^*/2=\ii c_e a$ and take the center as local origin. A step from~$f_-$ to~$f_+$ with~$x$ fixed contributes~$\delta c_e U(x)W(w_e)$, and one from~$x_-$ to~$x_+$ with~$f$ fixed contributes~$-\delta U(f)W(w_e)$. Replace the factors by their principal terms in~\eqref{e:factor}, with error~$O(\delta^3 w^{-4})$ per step. Expanding the two real parts gives four terms of weight~$1/4$.

For the term with black values~$u(x),\ii u(f)$ and white value~$\delta W=e v(0)$ a primitive up to~$O(\delta^3 w^{-4})$ per step is
\begin{equation*}
 -\ii\left(2A(z)+\frac{\tau^2}{4}(uv'-u'v)(z)\right),\qquad A'=uv\,.
\end{equation*}
Indeed for a step changing~$f$, the increment inside parentheses is
$2buv+xb(u'v+uv')-xb(uv'-u'v)=2b(u+xu')v$
up to~$O(\delta^3 w^{-4})$, with functions on the right evaluated at zero. For a step changing~$x$ interchange~$(x,b)$ with~$(f,a)$ to obtain~$2a(u+fu')v$ with the same error. For the term with black values~$\overline{u(x)},-\ii\overline{u(f)}$ and the same white value a primitive is
\begin{equation*}
 -\ii \tau\overline{u(z)}v(z)\,.
\end{equation*}
For a step changing~$f$, the increment before multiplication by~$-\ii$ is~$2b\bar u v+(b\bar x-x\bar b)\overline{u'}v$ up to~$O(\delta^3 w^{-4})$, and~$b\bar x-x\bar b=2b\bar x$ by orthogonality. For a step changing~$x$ it is~$-2a\bar u v-2a\bar f\,\overline{u'}v$ to the same accuracy. The remaining terms are conjugates. The per-step bound follows from~\eqref{e:factor} and the derivative bounds there. Each product in the Taylor remainder has at most two derivatives in total. Summing over at most~$Cw/\delta$ steps and absorbing the quadratic endpoint corrections into~$O(\delta^2 w^{-3})$ gives~\eqref{e:prim}, since the pure and mixed expressions each have weight one quarter and the other two are their conjugates.

Fix one starting face near~$z_c$. For each~$\xi$ on the circle of radius~$s/2$ about~$z_c$, form a matrix~$F(\xi)$ by averaging~$L_{I'}$ of paths from the starting face to the following random terminal face. Fix one transverse local path to each possible terminal face once and for all, independently of the factors and of the tensor slot. First select a white center within~$C\delta$ of~$\xi$ with barycenter~$\xi$, then take a uniformly random one of its four corners. Such a distribution exists by taking three white centers within~$2\delta$ of the ends of equally spaced rays of length~$20\delta$ from~$\xi$. Make the choices measurably, for example by enumerating triangles and using barycentric weights. At a given center the corner coordinates~$z$ average to the center and~$\tau$ averages to zero. Thus
\begin{equation}\label{e:boundary}
 \mathcal J(F(\xi);U,W)=h(\xi)+c(U,W)+O(\delta^2 w^{-3})\,,
\end{equation}
where the constant is independent of~$\xi$. The linear Taylor terms of~$h$ cancel, and~$\|\nabla^2 h\|_\infty+\|\nabla q\|_\infty\le Cw^{-3}$ on the averaging neighborhood.

\subsection{Keeping the low modes}

For a boundary function~$F$ on the circle of radius~$s/2$, write~$P_{\le \ell}F$ and~$P_{>\ell}F$ for the parts of its Poisson extension with frequencies~$|n|\le \ell$ and~$|n|>\ell$, respectively. Thus the coefficient of its~$n$th Fourier mode at~$z_c+\rho(s/2)e^{\ii\theta}$ is multiplied by~$\rho^{|n|}e^{\ii n\theta}$. We apply the operators entrywise to the path matrices just constructed, using the appropriate circle for each arc. Write~$[f]_I=f(y)-f(x)$ if~$I$ goes from~$x$ to~$y$ in the orientation of~$S$.

Fix~$0<\eta<1/2$ and put~$\ell=\lceil \log(2/\eta)/\log4\rceil$. Write~$D=2\ell\,\#\{I\}$, where the count runs over the arcs of the partition. Define
\begin{equation}\label{e:split}
 R=\sum_I[P_{>\ell}F]_I,\qquad M=L_S-R .
\end{equation}
At both endpoints~$\rho\le1/4$. The high-frequency part of the Poisson kernel, relative to uniform angular measure, is bounded in modulus by~$2\sum_{n>\ell}4^{-n}\le C\eta$. Since~$F$ itself averages local paths,~$R$ is an integral of local path matrices against a measure of total variation at most~$C\eta/w$. The original~$L_S$ is the sum of the local arc matrices. Consequently~$M$ has a path representation with total variation at most~$C/w$. These representations do not depend on the factors used in a contraction.

We claim that for any list of factors~$U_i,W_j$ in one summand of~\eqref{e:tensor}, the matrix of pairings has the form
\begin{equation}\label{e:lowrank}
\begin{aligned}
 \big(\mathcal J(M;U_i,W_j)\big)_{ij}&=A+E,
 &\operatorname{rank}A&\le D\le Cw^{-1}\log(2/\eta),\\
 |A_{ij}|&\le Cw^{-2},
 &|E_{ij}|&\le C\delta^2w^{-4}.
\end{aligned}
\end{equation}
All constants are independent of the size of the matrix. Also~$|\mathcal J(R;U_i,W_j)|\le C\eta w^{-2}$, since each local path has scaled integral~$O(w^{-1})$ by~\eqref{e:prim}.

\emph{The endpoint terms.}
For one pair~$U_i,W_j$ let~$h_{ij}$ be the local harmonic primitive of~\eqref{e:prim}. At an arc endpoint~$x$ let~$z_x,\tau_x$ be the data of its corner face. Replacing the face value in~\eqref{e:prim} by~$h_{ij}(x)$ leaves the correction
\begin{equation*}
 h_{ij}(z_x)-h_{ij}(x)+\Re(\tau_x q_{ij}(z_x)).
\end{equation*}
The arcs on both sides of~$x$ use the same face. The two primitives have the same derivative data on the overlap, since~$u_i,v_j$ come from a single expansion on~$V$. They differ there by a constant, and~$q_{ij}$ is identical on both sides. Thus the corrections cancel exactly when the arc increments are summed. We need no single-valued primitive around the annulus.

On each patch, applying the high-frequency kernel to~\eqref{e:boundary} annihilates the constant and costs at most~$C\eta$ in the error. Since the full Poisson extension of~$h_{ij}$ equals~$h_{ij}$ inside the circle, subtraction in~\eqref{e:split} gives
\begin{equation*}
 \mathcal J(M;U_i,W_j)
    =\sum_I[P_{\le \ell}h_{ij}]_I+O(\delta^2 w^{-4}) .
\end{equation*}
Here the error is~$O(\delta^2w^{-3})$ on each of at most~$C/w$ arcs. Take the sum as~$A_{ij}$. It is~$O(w^{-2})$ because the primitive normalized at the center is~$O(w^{-1})$ and the truncated Poisson kernels at the endpoints have uniformly bounded mass in absolute value.

\emph{Rank on a patch.}
Expand~$u_i=\sum_{a\ge0}u_{ia}(z-z_c)^a$ and~$v_j=\sum_{b\ge0}v_{jb}(z-z_c)^b$. Integrating the product and keeping frequencies up to~$\ell$ gives, up to a constant,
\begin{equation*}
 P_{\le \ell}h_{ij}(z)
   =\Re\left(-\ii\sum_{a=0}^{\ell-1}u_{ia}
       \sum_{b=0}^{\ell-1-a}v_{jb}
                \frac{(z-z_c)^{a+b+1}}{a+b+1}\right).
\end{equation*}
For each~$a$ the increment of the corresponding summand in parentheses is an outer product in~$i,j$. Taking real parts costs at most a factor two in rank. Summing over the arcs proves~\eqref{e:lowrank}.

\section{One determinant bound for all orders}\label{s:repeat}

The low modes can occupy at most~$D$ columns of a nonzero determinant. Every further column must use the second-order error in~\eqref{e:lowrank}. Alternation in just the black arguments suffices to produce this determinant. We use the patches of Section~\ref{s:approx} with their chosen radii~$s$, the cutoff~$0<\eta<1/2$ and the rank bound~$D$ above. The order~$p$ is a positive integer.

\begin{proposition}\label{p:main}
Suppose~$C_*\delta\le w\le1$, $p\ge w^{-3}$ and~$D\le p/10$. Put
\begin{equation*}
 M_p=\max_{\rm patches}
       \big(\E\,m(\{s<|z-z_c|<2s\})^p\big)^{1/p}.
\end{equation*}
For all sufficiently large~$N$, where~$C$ and the threshold on~$N$ depend only on the angle bound and the fixed geometry and not on~$\eta$,~$p$ or the annulus,
\begin{equation}\label{e:main}
 |a_p|\le (C N^{-1/20})^p+
 2\left(\frac{C}{w}\frac{M_p}{p}\,\eta^{1/10}\right)^p .
\end{equation}
\end{proposition}

\begin{proof}
Expand~$B_p((M+R),\ldots,(M+R))$. In terms with~$r\ge p/10$ copies of~$R$, use the local path representations in every slot. By~\eqref{e:mass}, \eqref{e:local} and H\"older's inequality each path tuple costs at most~$2M_p^p/p!$. The mass of its coefficients is bounded after integration by~$(C/w)^p\eta^r$. Summing over the choices of slots and using~$p!\ge(p/\mathrm e)^p$ gives the second term of~\eqref{e:main}.

For~$r<p/10$ let~$k=p-r$, and put the~$M$ slots first by symmetry. Antisymmetrize the first~$k$ black variables of~$\mathcal C_p$, averaging over permutations with their signs. This leaves the tensor unchanged. Insert its expansion~\eqref{e:tensor} and perform this operation on each summand before contraction. For that summand the first~$k$ scaled pairings give exactly
\begin{equation*}
 \frac1{k!}\det\big(\mathcal J(M;U_i,W_j)\big)_{i,j=1}^k .
\end{equation*}
Indeed permuting just the black arguments permutes the~$U$ factors relative to the~$W$ factors. The common matrix~$M$ is essential here.

Expand by columns using~\eqref{e:lowrank}. Any term with more than~$D$ columns from~$A$ vanishes. Hadamard's inequality and~$k!\ge(k/\mathrm e)^k$ therefore give
\begin{equation*}
 \frac{|\det(A+E)|}{k!}
 \le (Cw^{-2})^k k^{-k/2}
             (\delta/w)^{2(k-D)} .
\end{equation*}
In fact each column has norm at most~$C\sqrt k\,w^{-2}$, with an extra factor~$(\delta/w)^2$ for an error column, and there are at most~$2^k$ choices. The other~$r$ pairings each cost at most~$Cw^{-2}$.

Return to unscaled units by multiplying by~$\delta^{-p}$. The sum of the absolute coefficients in~\eqref{e:tensor} is bounded by~$C^pN^{11p/20}/p!$. As~$k\ge9p/10$, we have~$k^{-k/2}\le C^p p^{-9p/20}$ and~$2(k-D)\ge8p/5$. Including all choices of slots, the total for this range is bounded by
\begin{align*}
 \left(CN^{31/20}w^{-2}p^{-29/20}(\delta/w)^{8/5}\right)^p
 &=\left(CN^{-1/20}w^{-18/5}p^{-29/20}\right)^p\\
 &\le\left(CN^{-1/20}w^{3/4}\right)^p .
\end{align*}
The last inequality uses~$p\ge w^{-3}$. This proves~\eqref{e:main}.
\end{proof}
\section{Descending induction on the threshold}\label{s:tail}

\begin{proof}[Proof of Theorem~\ref{th:tail}]
By the normalization of Section~\ref{sec:reference-square}, all test widths are at most one. Every auxiliary annulus~$A_1,A_2$ in~\eqref{e:outside} and every patch annulus in Proposition~\ref{p:main} belongs to the same test family, and its width is at least~$\kappa w$, where we may take~$\kappa=1/300$. This uses the requirement on the full outer disk and the inequality~$r\ge w$.

Fix an integer~$B\ge 2\kappa^{-3}$ and a constant~$H$ so large that
\begin{equation}\label{e:H}
 2e^{-Bt}+2^{(B+1)t} e^{-Ht}\le e^{-t}\qquad(t\ge1)\,.
\end{equation}
We will choose~$K_0\ge8$ large at the end of the proof, in terms of constants that do not depend on the mesh, and prove simultaneously over the family
\begin{equation}\label{e:assert}
 \PP(m(A)\ge t)\le e^{-t}
 \qquad\text{for integers }t\ge K_0 w^{-3}\,.
\end{equation}
Fix a sufficiently fine mesh, depending on~$K_0$, and induct downwards on the positive integer~$t$. The family has the uniform deterministic bound~$m(A)\le C N$ by the number of intersections at one boundary circle. Thus the induction starts, and widths~$w<C_*\delta$ are automatically covered. Indeed every admissible~$t$ for such a width exceeds~$K_0(C_*\delta)^{-3}$, which is larger than~$CN$ for a fine mesh. Assume the assertion for all larger integers and take an admissible~$t$ for~$A$, where~$w\ge C_*\delta$. Then~$t\ge K_0\ge8$ because~$w\le1$. In particular~$t$ is large enough to choose an even~$p$ with~$t/3\le p\le t/2$.

For any auxiliary annulus of width~$w'$ and any integer~$u\ge Bt$,
\begin{equation*}
 u>t,\qquad u\ge Bt\ge K_0(\kappa w)^{-3}\ge K_0(w')^{-3}\,.
\end{equation*}
Thus the induction hypothesis applies at the same mesh in every auxiliary annulus, including those with different centers. By~\eqref{e:outside} the probability of~$b>Bt$ is at most~$2e^{-Bt}$. On~$\{m\ge t,b\le Bt\}$ we have~$m>p$ and the binomial coefficient in~\eqref{e:charge} is at least one. Hence
\begin{equation}\label{e:induct}
 \PP(m(A)\ge t)\le 2e^{-Bt}+2^{Bt+p}|a_p|\,.
\end{equation}
We show that~$|a_p|\le e^{-Ht}$.

For the patches of Section~\ref{s:approx}, the induction hypothesis gives
\begin{equation}\label{e:moment}
 M_p\le Bt+C p\le C_B p\,.
\end{equation}
Indeed, for a patch count~$Y$ the induction at the integer~$\lfloor Bt+x\rfloor+1$ gives~$\PP(Y>Bt+x)\le e^{-x}$ for~$x\ge0$. Consequently~$\E (Y-Bt)_+^p\le p!$ by tail integration. Apply the triangle inequality in~$L^p$ to each count before taking the maximum. No joint independence of these counts is used.

Choose~$\eta=\eta_0 w^{20}$, with~$0<\eta_0<1/2$ so small that the second term in~\eqref{e:main} under~\eqref{e:moment} is at most~$\tfrac12 e^{-3Hp}$. Indeed its base is at most~$C C_B\eta_0^{1/10}w$. The rank bound satisfies
\begin{equation*}
 D\le C w^{-1}\big(\log(2/\eta_0)+20\log(1/w)\big)\,.
\end{equation*}
Since~$\sup_{0<w\le1}w^2\log(1/w)=1/(2\mathrm e)$, choose~$K_0$ sufficiently large, depending on these fixed constants, so this is at most~$K_0 w^{-3}/30\le p/10$ for every~$0<w\le1$. This choice precedes the choice of a sufficiently fine mesh. Since~$p\ge K_0 w^{-3}/3\ge w^{-3}$, Proposition~\ref{p:main} applies, with the first term also at most~$\tfrac12 e^{-3Hp}$ for large~$N$. This proves the desired coefficient bound. Equations~\eqref{e:induct} and~\eqref{e:H} finish the induction.
\end{proof}

The constant~$C_*$ is fixed first. We then choose~$\kappa,B,H$, next~$\eta_0,K_0$, and finally~$\delta_0$. The smallness requirements on the mesh are uniform in the width, center and threshold. In particular~$C N^{-1/20}\le \tfrac12 e^{-3H}$ suffices for the determinant term in~\eqref{e:main}.

\section{Two separating chords in a disk}\label{s:disk}
We keep the reference square. The polynomial weights an event by a factor depending on the number of loops visiting two circles. We retain that factor. It is the same for all test segments in a fixed disk, so Section~\ref{sec:criterion} can remove it for an entire partition at once.

\begin{proposition}\label{p:disk}
Fix concentric disks~$B_s\Subset B_r\Subset B_R\Subset Q_L$ with generic radii along the sequence of meshes. Let~$b_*$ count the distinct loops meeting~$B_r$ and leaving~$\overline B_R$. For a segment~$I=[x,y]\subset B_s$ with endpoints off the graph, let~$D_I$ count the components of loops in~$B_R$ that are proper chords separating~$x$ and~$y$. Uniformly in~$I$, for all sufficiently small meshes,
\begin{equation}\label{e:weighted}
 \E\big[2^{-b_*}\mathbf 1_{\{D_I\ge2\}}\big]
 \le C\big(|I|^2+\sqrt\delta\big)\,.
\end{equation}
The constant and the threshold on the mesh depend only on the disks, the square and the angle bound. Two disjoint subarcs of an oriented loop with ends outside~$\overline B_R$ and opposite nonzero indices on a transverse~$I$ imply~$D_I\ge2$.
\end{proposition}

The event~$\{D_I\ge2\}$ can be read from the superposition in a neighborhood of~$\overline B_R$. Each chord is followed only up to its two hits of the circle. The number~$b_*$ may depend on connections outside this neighborhood.

\begin{proof}
\emph{One exterior region.} Consider the superposition with replica labels forgotten. Subdivide edges crossing~$\partial B_r$ twice as in Section~\ref{s:cap} and cut the loops at this circle. A terminal is a singly occupied crossing. Mark both ends of every exterior arch reaching~$\partial B_R$. Call such arches deep and their loops active, so that their number of distinct loops is~$b_*$ from Corollary~\ref{c:T}.

On active loops the pieces between successive deep arches are called connecting paths. Each can be extended at both ends by following the adjacent deep arch up to the first hit of the outer circle from that end. These extended paths are disjoint proper chords of~$B_R$. Indeed, between consecutive deep arches every exterior visit stays short of the outer circle, and the two end portions of the same deep arch are disjoint by transversality. Let~$D(x,y)$ count these chords separating~$x$ from~$y$, for points in~$B_r$ off the graph. Put
\begin{equation}\label{eq:combX}
 X(x,y)=2^{-b_*-3}\big(D(x,y)-\mathbf 1_{\{D(x,y)\ {\rm odd}\}}\big)\,.
\end{equation}
In particular~$X(x,y)\ge 2^{-b_*-2}$ when at least two chords separate the points.

Every proper chord that meets the test disk occurs in this construction. Starting with that chord, its first and last crossings of~$\partial B_r$ abut exterior arches reaching~$\partial B_R$. Conversely every extension just described is a component inside~$B_R$. Thus~$D(x,y)=D_I$ for~$I=[x,y]\subset B_s$. A subarc with ends outside the closed disk has index equal to the sum over its complete chord components. This proves the geometric assertion.

Use~\eqref{e:phi} and~\eqref{e:B} with the single exterior cap outside~$B_r$, omitting the sum over~$\zeta$ and using~$\alpha=1$. Here the free region~$\mathcal F$ consists of the sites inside~$\partial B_r$ none of whose incident edges meets the cap, with interior sites and test paths defined as in Section~\ref{s:cap}, the paths now lying inside~$\partial B_r$. The homogeneous equations and the proof of Lemma~\ref{l:free} are unchanged. Fix radii~$s<s'<s''<r$. The following source identities are used only for points and paths in~$B_{s''}$. At fine mesh all their crossed half-edges have both sites interior to the free region, even with the two extra steps for the incidence equations. This fixed margin is important because the block on an edge at the cap could be a projector. For this calculation let~$I$ be any transverse test path in~$B_{s''}$ from~$x$ to~$y$, perturbing the segment if needed. Orient every loop counterclockwise for the contraction. As in Lemma~\ref{l:charge}, the effective projector on~$\gamma$ is~$P_{\rho_\gamma}$ with~$\rho_\gamma=c(-1)^{d_\gamma}$ for a sign~$c$ common to all loops of the configuration. The uncolored configuration fixes~$\rho_\gamma$, whereas the orientation sign~$\sigma_\gamma$ of Section~\ref{sec:model} depends on the replica assignment.

On the connecting path belonging to a chord~$\xi$, the product between its two marked matrices is~$I_2+t\iota_I(\xi)J$. The portions extending it to~$\partial B_R$ miss~$I$. Since~$P_sJP_s=(s/2)P_s$ and~$\operatorname{Tr}P_s=1$, the color contraction divided by the original number of replica assignments gives the exact identity
\begin{equation}\label{eq:combprod}
 \Phi(tL_I)=
 \E\left[2^{-b_*}\prod_\xi
   \left(1+\tfrac t2\rho_{\gamma(\xi)}\iota_I(\xi)\right)\right]\,,
\end{equation}
where~$\gamma(\xi)$ is the loop containing~$\xi$.

Each chord has index zero or~$\pm1$, with nonzero index precisely when it separates the endpoints. Thus the sum of the squared indices is~$D(x,y)$. Their signed sum is
\begin{equation*}
 S=\sum_\xi \rho_{\gamma(\xi)}\iota_I(\xi)
   =\sum_{\gamma\ {\rm active}}\rho_\gamma\iota_I(\gamma)\,.
\end{equation*}
The loops separating~$x,y$ form two possibly empty nesting chains, according to which endpoint they contain. On each chain the signs in this last sum alternate from outside inward. When both chains occur the two outermost separators have the same projector sign, since they have the same ancestors. Their indices have opposite signs because they enclose opposite endpoints. Thus their signed indices are opposite. Activity retains an initial segment of each chain. Indeed an enclosing separator meets~$I$ and must extend beyond the outer circle if it encloses a loop that does so. Thus~$|S|\le1$. Reduction modulo two gives~$S^2=\mathbf 1_{\{D(x,y)\ {\rm odd}\}}$. The second coefficient of the product in~\eqref{eq:combprod} is~$(S^2-D(x,y))/8$.

Consequently, with the normalization of~\eqref{e:B},
\begin{equation}\label{eq:Fdisk}
 F(x,y):=8\E X(x,y)=-8B_2(L_I,L_I)\ge0\,.
\end{equation}

\emph{Averaging and the quadratic estimate.}
Use~$B_{s''}$ as the working disk. Apply the argument of~\eqref{e:tensor} to the disk tensor with~$p=2$. For the four variables choose four fixed radial transition annuli with pairwise disjoint closures between~$\partial B_{s''}$ and~$\partial B_r$. The substitutions in Section~\ref{s:common} have bounded total coefficient cost per variable, since the transition widths are fixed. For a sufficiently fine mesh the four remote sites are separated from one another and from~$B_{s''}$ by a common constant~$d_0>0$.

Use the counting argument of Lemma~\ref{l:free}. If one replica has~$k$ pairs of deleted sites, the other has~$2-k$. Apply the second bound of Lemma~\ref{lem:holes} with~$\varepsilon=1/4$ to each nonempty deletion set. The product of the two ratios is at most
\begin{equation*}
 N^{-k/4}N^{-(2-k)/4}=N^{-1/2}=\sqrt\delta\,.
\end{equation*}
Thus the sum of the absolute coefficients is at most~$C\sqrt\delta$. The leading functions in~\eqref{e:factor} have bounded derivatives through order three and the errors are~$O(\delta^2)$, with constants depending on the fixed disks. The leading functions are holomorphic throughout the working disk, so the primitives in~\eqref{e:prim} are single-valued there. We may perturb a segment into a pair of generic segments with at most~$C/\delta$ crossings by the diamond area bound. The stepwise proof of~\eqref{e:prim} therefore gives an error~$O(\delta^2)$ on the whole path.

Use the corner coordinates~$z,\tau$ of~\eqref{e:prim}, taking~$z$ as the representative of the face. For points of~$B_{s'}$ the sampled representatives below are in~$B_{s''}$ for all sufficiently small meshes. Moving the point within its face leaves every separation indicator unchanged. For~$x\in B_{s'}$ choose a distribution on white centers within~$C\delta$ of~$x$ with barycenter~$x$. Then choose one of the four corners of that diamond uniformly. Denote the resulting face law by~$\mu_x$. At a fixed center, the four~$z$'s have mean the center and the four~$\tau$'s have mean zero. We can also require~$\mu_x$ to give probability at least a fixed~$c>0$ to the particular face containing~$x$ when~$x$ is off the graph. Indeed assign a fixed small mass to one of its incident centers and express the residual barycenter as a convex combination of three nearby centers. To see existence, take three points on equally spaced rays of length~$20\delta$ from the desired residual barycenter and approximate each by a white center within~$2\delta$.

Use a bar for independent choices at~$x,y$, using the same chosen faces for the two integrals in each product. Let~$J_i$ denote the scaled integral~$\mathcal J$ for the~$i$th pair of factors and~$h_i$ its harmonic primitive in~\eqref{e:prim}. Each endpoint value in~\eqref{e:prim} differs from its central harmonic value by~$O(\delta)$, and its mean differs by~$O(\delta^2)$ by Taylor expansion. Thus
\begin{equation*}
 \overline{J_1J_2}=(h_1(y)-h_1(x))(h_2(y)-h_2(x))+O(\delta^2)\,.
\end{equation*}
In detail, writing~$J_i=h_i(y)-h_i(x)+e_i$, the two linear error terms in the averaged product are~$O(\delta^2)$ because~$\overline{e_i}=O(\delta^2)$ and the harmonic increments are bounded. The quadratic term is bounded by~$\sup |e_1|\sup |e_2|=O(\delta^2)$ even though the two errors use the same sampled endpoints. The factors~$\delta$ in the two scaled integrals give a multiplier~$\delta^{-2}$ on returning to~$B_2$. Hence the total error in~$\bar F$ is at most
\begin{equation*}
 C\delta^{-2}\sum_\lambda |c_\lambda|\delta^2\le C'\sqrt\delta\,.
\end{equation*}
Multiplying the leading terms by~$-8c_\lambda/\delta^2$ and summing gives
\begin{align}
 \bar F(x,y)&=Q(x,y)+O(\sqrt\delta)\,,\label{eq:diskQ}\\
 Q(x,y)&=H(x,x)+H(y,y)-2H(x,y)\,,\notag\\
 H(x,y)&=-\frac{4}{\delta^2}\sum_\lambda c_\lambda
 \big(h_{\lambda,1}(x)h_{\lambda,2}(y)+h_{\lambda,2}(x)h_{\lambda,1}(y)\big)\,.\notag
\end{align}
We need a bound for~$Q$ independent of the coefficients defining~$H$. Choose an annulus concentric with our disks between~$\partial B_{s''}$ and~$\partial B_r$, with width bounded below and at most its inner radius. We may vary the radii slightly to keep them generic. Each proper chord separating the two sampled points meets their joining segment in~$B_{s''}$ and has an end on~$\partial B_R$. Hence it supplies at least one traversal of this annulus. Distinct chords supply distinct traversals, including when they belong to the same loop. By~\eqref{eq:combX} and~\eqref{eq:Fdisk},~$\bar F$ is bounded by the expected number of traversals. Theorem~\ref{th:tail} bounds this expectation uniformly, by summing its tail above a fixed threshold and using one below it. Consequently~$|Q|\le C$ on~$B_{s'}\times B_{s'}$ by~\eqref{eq:diskQ}. The function~$H$ is symmetric and separately harmonic.

\emph{The quadratic bound from separate harmonicity.}
The bound on~$\sum_\lambda|c_\lambda|$ alone gives only~$O(\delta^{-3/2})$ for~$H$ after rescaling. We use only a rectangular difference, which can be controlled by~$Q$. Let~$M(u)$ be the supremum of~$|Q|$ on pairs in the concentric disk of radius~$u$. For~$x,y$ in the disk of radius~$u$ and~$v>0$ with~$u+v<s'$,
\begin{equation}\label{eq:mixgrad}
 |Q(x,y)|\le C |x-y|^2v^{-2}M(u+v)\,.
\end{equation}
Fix~$p_0,q_0$ in the smaller disk and write
\begin{equation*}
 T(p,q)=H(p,q)-H(p,q_0)-H(p_0,q)+H(p_0,q_0)\,.
\end{equation*}
The single-variable terms in~$Q$ cancel under this operation. Thus~$T$ is minus half the corresponding difference of~$Q$ and~$|T|\le 2M(u+v)$ on the product of the larger disks. For fixed~$q$ there, the interior gradient estimate in~$p$ bounds~$|\nabla_p T|$ by~$Cv^{-1}M(u+v)$ on the smaller disk. Each component of this gradient is harmonic in~$q$. Applying the same estimate in~$q$ gives
\begin{equation*}
 \|\nabla_p\nabla_q H(p,q)\|
 =\|\nabla_p\nabla_q T(p,q)\|\le Cv^{-2}M(u+v)
\end{equation*}
on the product of the smaller disks. Set~$d=y-x$ and~$z_t=x+td$. Symmetry of~$H$ gives
\begin{equation*}
 Q(x,y)=\int_0^1\!\int_0^1
 d^{\mathsf T}(\nabla_p\nabla_q H)(z_t,z_l)d\,\dd l\,\dd t\,.
\end{equation*}
Both segments stay in the smaller disk, proving~\eqref{eq:mixgrad}.

Take~$u=s$ and fix~$v>0$ with~$s+v<s'$. The event that both sampled faces are the original faces has probability at least~$c^2$. On this event the separation indicators have their original values. Since~$F\ge0$, it follows that~$c^2 F(x,y)\le\bar F(x,y)$. The lower bound on~$X$ following~\eqref{eq:combX} and the upper bounds~\eqref{eq:diskQ} and~\eqref{eq:mixgrad} give
\begin{equation*}
 2c^2\E\big[2^{-b_*}\mathbf 1_{\{D_I\ge2\}}\big]
 \le c^2 F(x,y)\le\bar F(x,y)
 \le C\big(|x-y|^2+\sqrt\delta\big)\,.
\end{equation*}
This is~\eqref{e:weighted} for~$I=[x,y]$.
\end{proof}

\clearpage
\part{Recovery of curves and control at the boundary}\label{part:curves}

\section{Local convergence and finite punctures}\label{sec:access}

We return to the simply connected polygons of Section~\ref{sec:simply}. Throughout the local argument we assume only kernel convergence to a proper simply connected domain. 

For the simply connected model we use the following subsequence formulation of \emph{local curve convergence with fills}. Every subsequence has a further subsequence with a coupling to a single nested~$\CLE(D)$ such that almost surely, for each compact~$K\Subset D$ and~$a>0$, one-to-one partial matchings eventually cover every loop on either side with diameter at least~$a$ whose fill meets~$K$. The supremum of the distances for these pairs tends to zero. The partner may miss the window or fall below the threshold. Whole curves are compared, without clipping at the window.

\begin{theorem}[Interior windows]\label{th:local}\label{cor:windows}
For every proper simply connected kernel~$D$, the ensembles~$\mathcal L_\delta$ converge locally as curves with fills to~$\mathcal L$. The same whole-curve matching holds when the selection rule on each side requires the trace to meet the compact window. Almost surely the limiting loops are disjoint Jordan curves in~$D$, each traced once and of planar area zero. For every~$a>0$ only finitely many of diameter at least~$a$ meet a given compact window.

These conclusions also hold after translation and rescaling whenever the resulting mesh tends to zero and the transformed domains have a proper simply connected kernel.
\end{theorem}

We use the rescaled statement in Section~\ref{s:end} at points whose distance to the discrete boundary tends to zero.

We prove this theorem in Section~\ref{sec:criterion}. We first identify what finitely many interior points reveal about the loops, and then control the excursions that these observations can miss.

\subsection{Enclosure records}

A reduced lamination at a finite set of punctures is a finite collection of disjoint simple closed curves up to isotopy in the punctured domain, each surrounding at least two punctures. Parallel copies are retained. Discrete loops can use boundary edges. We read their classes in the plane minus the listed points, or equivalently push the boundary of the closed Jordan polygon slightly into its interior, fixing the punctures. Inclusion of any simply connected domain containing the points induces an isomorphism on these punctured fundamental groups, as is seen using generators in a smaller topological disk containing the punctures. In this section and the next two we prove the following result.

\begin{theorem}\label{th:finite}
Take any finite list of distinct points~$z_i\in D$ and any deterministic~$z_{i,\delta}\to z_i$ off the embedded graphs. Keep the free homotopy classes of all loops enclosing at least two listed points, with multiplicities and nesting. The resulting reduced lamination of~$\mathcal L_\delta$ converges in total variation to that of~$\mathcal L$. Use isotopies supported in disjoint small interior disks to identify the moving punctures.
\end{theorem}

The reduction retains more than we shall use in Section~\ref{sec:criterion}, where we keep only the multisets of enclosed points. Local unipotence lets us remove the blocks indexed by two crossings of the same cut, as in~\cite[Proposition~7.1]{Li} and~\cite[proof of Lemma~3.3]{Goel}. All inverse estimates needed here are derived below from scalar Green functions.

\paragraph{Finiteness on the continuum side.}
For a fixed~$x\in D$, almost surely there is a first-generation loop enclosing~$x$ by~\cite[Section~2.2, property~1]{SW}. Iterate in its interior. At every stage the containing domain, mapped to~$\D$ with~$x$ at zero, has a fresh first generation. Let~$R_i$ be the maximum modulus on its loop around zero in these coordinates. The~$R_i$ are independent with the same law and are strictly below one almost surely, since every such trace is compact in~$\D$. If a second point~$y\ne x$ is still enclosed at depth~$k$, Schwarz's lemma on the successive changes of disk coordinate gives
\begin{equation*}
 |g_x(y)|\le R_1\cdots R_k,
\end{equation*}
where~$g_x$ is the initial disk map. Indeed the map from the next disk back to the preceding disk fixes zero and has range in the disk of radius~$R_i$. The product tends to zero almost surely, since some fixed bound below one holds infinitely often. Thus only finitely many loops contain a given pair, which proves finiteness for each finite list without assuming the curve convergence to be proved. Also~$x$ misses all traces almost surely by disjointness and iteration. Fubini on bounded windows gives zero area for the union of the traces.

Let~$g_\delta:D_\delta\to\mathbb D$ and~$g:D\to\mathbb D$ send~$o$ to zero with positive derivative. The maps and their inverses converge locally uniformly by the kernel theorem. Each~$g_\delta$ extends homeomorphically to the boundary. Pass to a subsequence on which~$g_\delta(a_\delta)\to\xi$. Write~$\phi=m\circ g$ for a uniformization to~$\mathbb H$, where~$m$ takes~$\xi$ to infinity.

We need several independent exits through the boundary. The important feature of the final straight segment is that remaining length measures boundary distance even in the approximating polygon.

\begin{lemma}\label{lem:exit}
One can choose arbitrarily many distinct finite points~$p$ of~$\partial D$ with segments~$[b,p)$ in~$D$ such that~$p$ is the unique nearest boundary point to~$b$. For any nearest point~$p_\delta$ to~$b$ on~$\partial D_\delta$ we have
\begin{equation}\label{eq:rad}
 p_\delta\longrightarrow p,\qquad
 \dist(z,\partial D_\delta)=|z-p_\delta|\quad(z\in[b,p_\delta])\,.
\end{equation}
The limits of~$g$ along the segments exist and are distinct. Also~$g_\delta(p_\delta)$ tends to the corresponding limit. We can keep all these limits away from~$\xi$.
\end{lemma}

\begin{proof}
The boundary has infinitely many finite points since~$D$ is simply connected and proper. Choose interior points arbitrarily close to different such points and take nearest boundary points. Moving each center partway toward its contact makes the minimizer unique by strictness in the triangle inequality. The distances for a fixed center converge by kernel convergence. Indeed join the center to~$o$ by a fixed compact path in~$D$. A larger disk contained along a subsequence would then enlarge its kernel, and a smaller limiting distance contradicts compact inclusion. Every limit point of the minimizers is outside~$D$, proving~\eqref{eq:rad} by uniqueness and the triangle inequality.

Here is a useful modulus of continuity. For a disk~$B(z,s)$ with center a fixed positive distance from~$o$, each component of~$D_\delta\cap B(z,s)$ has~$g_\delta$-image of diameter at most~$C/\sqrt{\log(1/s)}$ for small~$s$. In fact, writing~$L(t)$ for the total image length of~$D_\delta\cap\partial B(z,t)$, we have
\begin{equation*}
 \int_s^{\sqrt s} L(t)^2\,\frac{\dd t}t
 \le 2\pi\int_{D_\delta}|g_\delta'|^2\,\dd A=2\pi^2\,.
\end{equation*}
Choose a transverse circle with the resulting length bound. Its arcs form finitely many disjoint crosscuts. The component under consideration is separated from~$o$ by one crosscut, since successively cutting a disk along disjoint crosscuts gives a tree of components. A short crosscut of the unit disk cuts off, on the side away from zero, a set of diameter at most a constant times its length. If the entire circle lies inside~$D_\delta$, use the bounded side of its image instead. This proves the modulus, also on the closure of each component.

Apply the modulus to the terminal part of each segment, then use interior convergence at any fixed positive remaining distance. This gives a unique limit on the unit circle for the access and for the discrete endpoints. Two accesses to distinct physical points cannot end at the same~$\zeta\in\partial\mathbb D$. Indeed the spherical area of the image under~$g^{-1}$ is bounded by~$4\pi$, so the same length argument gives radii decreasing to zero on which the spherical length of~$g^{-1}(\mathbb D\cap\partial B(\zeta,t))$ tends to zero. Both accesses would meet this single arc close to their distinct endpoints. Discard at most one contact to avoid~$\xi$.
\end{proof}

\paragraph{Choice of the cuts.}
Reserve a contact~$p_0$ for normalization and choose one further distinct contact for each puncture, avoiding~$\xi$ as in Lemma~\ref{lem:exit}. Join the punctures to these further contacts by disjoint simple polygonal arcs~$\ell_i$, retaining short straight terminal segments of the accesses. Here are details of existence. Truncate the terminal accesses at their last visits to disjoint small semicircles in half-plane coordinates around the corresponding real contacts. The retained tails lie in the half-disks. The region above the semicircles is a topological disk containing the punctures. Join the punctures to the assigned points on its boundary successively, avoiding the remaining punctures. A slit from the boundary to an interior point leaves the region connected. Pull these joins back to~$D$. Away from the short terminal accesses they are compact and can be replaced by polygonal paths in disjoint neighborhoods. One can reserve slightly shorter terminal segments and approach their interior ends along the same straight lines, then erase any unnecessary detours. The normalizing access need only be disjoint from the cuts near its end.

Use the same compact pieces with vanishing adjustments and the actual nearest segments of~\eqref{eq:rad} in~$D_\delta$. Make the cuts transverse to the graph, missing all its vertices, with a bounded number of segments. We can perturb both ends of the terminal segment, adjusting the adjacent join, within~$o(\delta)$ so as to exit through the relative interior of an edge. At a nearest vertex the inward radius lies strictly in the polygonal sector because the open tangent disk lies inside. At least one incident side makes an angle less than~$\pi$ with this radius inside the sector. Moving the contact sufficiently little along that side keeps the join inside near the vertex, and the remaining compact portion stays inside by a sufficiently small perturbation. For each mesh the perturbations can be arbitrarily small, so generic choices avoid all the graph vertices. Extend each cut slightly outside the cycle so the last crossed boundary half-edge is included whenever present. Bounded angles imply that a length~$s$ segment meets at most~$C(1+s/\delta)$ rhombi, by area in a tube of width~$O(\delta)$. This bounds the number of crossings, including an~$O(1)$ correction at the tip. The cuts stay mutually separated by a fixed positive distance. The disk modulus above keeps the images of the terminal pieces in arbitrarily small disjoint endpoint neighborhoods. Compact convergence fixes the rest of the cut classes. In particular the distance to the boundary plus~$\delta$ along a perturbed segment is comparable to the remaining length plus~$\delta$, by~\eqref{eq:rad} and the Lipschitz property of distance.
Orient the cuts from the punctures to the boundary. The cut word of a transverse based loop lists the crossings in traversal order, recording the generator of cut~$j$ for a crossing from right to left and its inverse for the opposite crossing. We may test these words on finitely many compact based generator loops, transverse to the compact portions of the cuts. Their words persist under the small adjustments. They generate in both domains by the same inclusion into the punctured plane.

\section{Two components of the inverse}\label{sec:green}

Use the real matrix~\eqref{eq:K} and the edge notation~$y_e,t_e,n_e$ of Section~\ref{s:cap}.

Put~$G_\delta=(d_*^{\mathsf T}C^{-1}d_*)^{-1}$, the positive Green matrix for the dual walk killed on leaving the face set. Write~$(P_e,Q_e)$ for column~$e$ of~$K^{-1}$. Multiplication by~$d_*^{\mathsf T}C^{-1}$ gives
\begin{equation}\label{eq:Q}
 Q_e(f)=\frac{G_\delta(f,L_e)-G_\delta(f,R_e)}{c_e},
 \qquad CdP_e=\mathbf e_e-d_*Q_e\,,
\end{equation}
where~$\mathbf e_e$ is the unit coordinate vector. Exterior Green entries are zero.

\begin{lemma}\label{lem:root}
For a boundary vertex~$x_0$ let~$A_\delta$ be the counterclockwise boundary arc from~$a_\delta$ to~$x_0$. Let~$h_\delta$ be the probability that the dual walk exits through~$A_\delta$, with value~$\mathbf 1_{A_\delta}(e)$ on each individual exit through~$e$. Then
\begin{equation}\label{eq:H}
 P_e(x_0)=-c_e^{-1}\big(h_\delta(L_e)-h_\delta(R_e)\big)\,.
\end{equation}
\end{lemma}

\begin{proof}
Orient boundary edges counterclockwise for the calculation. The exit probability from~$f$ is~$\sum_{j\in A_\delta}c_j^{-1}G_\delta(f,L_j)$ by the Dirichlet equation. Summing~$dP_e$ in~\eqref{eq:Q} along the arc gives the negative difference of these sums divided by~$c_e$, by symmetry of~$G_\delta$. The remaining source term~$\mathbf 1_{A_\delta}(e)/c_e$ is precisely the exterior value in~\eqref{eq:H}. Reversing~$e$ changes both sides by the same sign.
\end{proof}

\subsection{Estimates for the killed walk}

We use the potential kernel, interior Lipschitz estimate, weak Beurling estimate and compactness of discrete harmonic gradients from Chelkak and Smirnov~\cite[Theorem~2.5, Corollary~2.9, Propositions~2.11 and~3.1]{CS}. Their conductance on the dual is~$c_e^{-1}$. We take the positive inverse of the unnormalized Laplacian, hence the logarithmic singularity is~$-(2\pi)^{-1}\log|x-y|$. The interior dual vertices are precisely the faces inside the primal cycle. Each outgoing edge is stopped separately. Exterior centers are connected by following generic paths in the exterior of the cycle. This gives the simply connected discrete domain of~\cite[Section~2.1]{CS}, with boundary distance differing by at most~$O(\delta)$ from the physical distance to the cycle.

Write~$s_\delta(x)=\delta+\dist(x,\partial D_\delta)$ and fix a Beurling exponent~$0<\beta<1$, decreased when necessary. The probability of traveling distance~$R$ before exit is at most~$C(s_\delta(x)/R)^\beta$ when~$R\ge s_\delta(x)$. Apply the weak Beurling estimate in the component cut out by a disk of radius~$R$ about~$x$, with the circle as target. The complement after this cut is connected on the dual graph. In fact each center outside the disk admits an edge path with increasing radius to infinity by the angle bound, and discarded inside components attach to the complement. For points in a fixed bounded set separated by~$d_0>0$,
\begin{equation}\label{eq:green}
 0\le G_\delta(f,h)\le C_{d_0}
        \min(1,s_\delta(f)^\beta)\min(1,s_\delta(h)^\beta)\,.
\end{equation}
First the Green matrix is bounded there. Even if the approximating diameters diverge, start on the annulus of width~$4\delta$ about the circle of radius~$d_0/4$ centered at~$h$. Stop at killing or at a large fixed concentric circle. The expected occupation at~$h$, divided by its total conductance, before this stop is bounded by the disk Green estimate from the free potential kernel and the maximum principle. The probability of reaching the large circle alive is at most~$1/2$ for a sufficiently large radius, since some boundary point stays in a fixed bounded set. After reaching that circle the walk must return to the small annulus to visit~$h$. Taking a supremum on the annulus bounds the full occupation by twice the stopped bound. Starting farther away only requires first hitting the annulus. Now stop a walk from~$f$ at distance~$d_0/4$ from~$f$ or on killing. Use symmetry to do the same at~$h$. The two Beurling factors give~\eqref{eq:green}.

On separated interior compact sets the Green entries converge to the Dirichlet Green function~$G_D$ with the above normalization. For poles tending to an interior point, add the whole-plane kernel in the normalization of~\cite[Definition~2.3]{CS}. This is the negative of~$g_*$ in Section~\ref{sec:plane-inverse}. Its point source cancels the one of~$G_\delta$ exactly, before any limit. Its values on a fixed small circle converge by~\cite[Theorem~2.5]{CS}. The regular part on that disk is bounded by the maximum principle, and harmonic compactness gives the required singularity for any subsequential limit. Away from the pole the limit is harmonic and bounded outside a small disk by the annulus argument. At every finite boundary point it tends to zero by the stopping estimate, using convergence of distances to the boundary at each fixed interior point.

To check uniqueness for unbounded~$D$, the analytic function~$z/(g^{-1}(z)-o)$ on the unit disk, extended through zero, is bounded since~$g^{-1}$ maps a neighborhood of zero onto a neighborhood of~$o$. It has nonzero radial limits almost everywhere by Fatou's theorem and Jensen's formula. Thus~$g^{-1}$ has finite radial limits almost everywhere, necessarily in~$\partial D$. Apply bounded harmonic uniqueness in the disk to the difference from~$G_D$, which vanishes at every finite boundary point since~$|g|\to1$ there. Interior difference quotients along converging directions converge to the directional derivatives by~\cite[Proposition~3.1]{CS}, first in one variable, then in the other by harmonicity and the interior bounds.

Let~$p_{0,\delta}$ be a nearest boundary point in~\eqref{eq:rad} for the access to~$p_0$. Choose~$x_0$ to be an endpoint of a boundary edge containing the normalizing contact~$p_{0,\delta}$. Its image has the same limit by the length-area modulus in the proof of Lemma~\ref{lem:exit}, applied to the incident face. Let~$\alpha=\phi(p_0)$ denote the real access value. We have
\begin{equation}\label{eq:Hlim}
 h_\delta(y)\longrightarrow h(y)=\pi^{-1}\arg(\phi(y)-\alpha)
\end{equation}
with interior gradient convergence. On the left the value is taken at any sequence of interior dual centers tending to~$y\in D$. Indeed, in disk coordinates the counterclockwise boundary arc converges at both ends by Lemma~\ref{lem:exit}. Its limit maps under~$m$ to the interval~$(-\infty,\alpha)$, whose harmonic measure is the indicated argument divided by~$\pi$. Fix an angle away from these endpoints. Choose~$R$ so the disk modulus is smaller than a quarter of the chordal separation from both endpoints. For~$y=g^{-1}(r\zeta)$ on that radius with~$r$ close enough to one and then for small enough mesh, all exits reachable within~$B(y,R)$ have the prescribed label. A dual trajectory up to its exit midpoint lies in the closed primal polygon. The error in the prescribed value is at most~$C(s_\delta(y)/R)^\beta$. For almost every angle the finite radial limit just proved makes~$\dist(y,\partial D)\to0$. Bounded harmonic uniqueness identifies the limit, and compactness gives the gradient assertion. The disk modulus also shows that near any retained cut end the label is constant on exits accessible within a fixed small disk from the terminal segment, uniformly in the mesh.

\subsection{Separated columns}

For~$x\ne y$ in~$D$ and a real tangent vector~$v$ at~$y$, set~$q=\phi(x)$,~$r=\phi(y)$ and~$a=\phi'(y)v$. Define the real-linear pair~$H_p,H_f$ by
\begin{equation}\label{eq:complex}
 H_f(x,y;v)+\ii H_p(x,y;v)
 =\frac{1}{2\pi}\left(\frac{a}{q-r}-\frac{\bar a}{q-\bar r}\right)\,.
\end{equation}
In particular~$H_f=\partial_v^y G_D$, since~$G_D=(2\pi)^{-1}\log|(q-\bar r)/(q-r)|$.

\begin{proposition}\label{prop:sep}
For a black vertex~$b$ of type~$\nu=p$ (primal) or~$\nu=f$ (face) on one cut and a source~$e$ on a different cut, using the actual incident ends of the crossed half-edges, we have
\begin{equation}\label{eq:sep}
 |K^{-1}(b,e)|\le C\delta s_\delta(y_e)^{\beta-1}\,.
\end{equation}
After truncating the cuts at any fixed positive remaining terminal length,
\begin{equation}\label{eq:lim}
 K^{-1}(b,e)=|e|\,H_\nu(b,y_e;n_e)+o(\delta)
\end{equation}
uniformly. The interior formula holds on arbitrary separated compact sets.
\end{proposition}

\begin{proof}
Write~$s_x=s_\delta(x)$ and~$s_y=s_\delta(y_e)$. For separated points in the bounded region under consideration,~\eqref{eq:green} and the interior Lipschitz estimate applied in the source give
\begin{equation*}
 |Q_e(f)|\le C\delta s_f^\beta s_y^{\beta-1},
 \qquad
 |dP_e(j)|\le C\delta^2s_{y_j}^{\beta-1}s_y^{\beta-1}\,.
\end{equation*}
For the second bound apply the same estimate in the other variable and use~\eqref{eq:Q}. The disks used have radii a small constant times the smaller of boundary distance and separation. At distance~$O(\delta)$ replace a gradient estimate by the sum of the absolute values, with the exterior value zero. Formula~\eqref{eq:H} gives~$|P_e(x_0)|\le C\delta s_y^{\beta-1}$ by the same argument for~$h_\delta$ after subtracting the constant exit label near the end of the source cut. This includes an exterior neighbor in~\eqref{eq:H}. To spell out this last estimate, the two face centers at an interior crossed edge can be joined to the crossing through their incident faces and the common edge in length~$O(\delta)$ in the closed polygon. At a boundary edge use the exit midpoint instead of the missing center. Thus sufficiently near the end these points see the same exit label within a fixed small radius. Write~$c_0$ for that label. The escape estimate gives~$|h_\delta-c_0|\le C s_y^\beta$ throughout a disk of radius~$c s_y$ about an incident center when~$s_y\gg\delta$. Apply the interior gradient bound there. For~$s_y=O(\delta)$ use the escape bound separately at each center, with zero error at the exit. On compact pieces one uses the interior gradient bound directly.

For a prescribed compact set of sources away from the normalizing endpoint, shorten the normalizing access into a neighborhood disjoint from this set. Sum~$dP_e$ from~$x_0$ along the normalizing access, then through the interior to the target access or target point and down the access where necessary. Near an end this path stays on the side of the actual cut. The primal endpoint of a crossed half-edge belongs to a face met by that cut and can be joined along its boundary. Mere Euclidean proximity across a slit would not ensure this property. For uniform separation, cover the compact source and target pieces by finitely many small disks. For each pair, paths in~$D$ can avoid the source center, and hence a sufficiently small neighborhood of it. For a limiting boundary source every fixed compact path stays away from it. This construction, shortened at the ends if necessary, gives a finite cover of the separated pairs by compactness. Follow each segment on primal edges of the faces it meets. There are~$O(1)$ steps per interval of length~$\delta$, and~\eqref{eq:rad} gives~$s_{y_j}\asymp t+\delta$ at remaining length~$t$. The sum over length~$h$ at either end therefore costs at most
\begin{equation}\label{eq:tail}
 C\delta s_y^{\beta-1}
 \sum_{k=0}^{\lceil h/\delta\rceil}\delta((k+1)\delta)^{\beta-1}
 \le C'\delta s_y^{\beta-1}(h+\delta)^\beta\,.
\end{equation}
This proves~\eqref{eq:sep}.

In the interior,~$|e^*|/c_e=|e|$ gives~\eqref{eq:lim} for~$Q_e$ by the convergence of Green differences. Its interior first differences also converge after division by the edge length and~$|e|$. Thus summation for~$P_e/|e|$ on compact paths tends to integration of the form~$u\mapsto-\partial_{\ii u}^x H_f(x,y;n_e)$. Bounded path lengths and uniform closeness to the target segments suffice, since the form has the primitive~$H_p$ in~\eqref{eq:complex}. The value at~$x_0$ divided by~$|e|$ tends along~$y_e\to y$,~$n_e\to v$ to~$-\partial_v h(y)$ by~\eqref{eq:Hlim}. This is exactly the value of~$H_p$ at~$q=\alpha$. Letting the omitted normalizing length tend to zero in~\eqref{eq:tail} fixes the additive constant. The argument along all convergent sequences of directions gives uniformity.
\end{proof}

\section{The monodromy observable}\label{sec:mono}

Following the cut word convention of Section~\ref{sec:access}, assign transport~$I+N_j$ to an oriented edge crossing cut~$j$ from right to left, where~$N_j$ is a complex~$2$ by~$2$ matrix with~$N_j^2=0$. The opposite crossing gives~$I-N_j$. Multiply transports from left to right in traversal order. Write~$\rho$ for the resulting representation of the punctured fundamental group in~$\mathrm{SL}_2(\mathbb C)$ and~$\mathcal M_\delta(\rho)$ for the expected product over all loops of~$\Tr\rho(\gamma)/2$. This quantity ignores loops surrounding fewer than two punctures.

Index each crossing~$s$ of a half-edge~$w_{e_s}b_s$ by its primal edge~$e_s$, black endpoint~$b_s$, cut~$j_s$ and sign~$\sigma_s$ for white-to-black traversal, positive for right to left relative to the cut. This is the negative of the intersection convention used with~$L_I$. Use the primal edge as the row index of~$K$ and hence as the column index of~$K^{-1}$. The bipartite determinant identity~\cite[Theorem~2 and Section~3.3]{K} and Sylvester's identity give
\begin{equation*}
 \mathcal M_\delta=\det(I+B),\qquad
 B_{st}=K^{-1}(b_s,e_t)\sigma_t K(e_t,b_t)N_{j_t}\,.
\end{equation*}
Multiple crossings of one edge, necessarily on the same cut, can be added because the perturbation squares to zero. If~$B_0$ consists of the same-cut blocks then~$BB_0=B_0^2=0$. Multiplying by~$I-B_0$ leaves the determinant unchanged and replaces~$B$ by~$O=B-B_0$. This cancellation is the reason that only separated columns enter the proof.

For each column site~$t$ use the weight~$w_t=\delta s_\delta(y_{e_t})^{\beta-1}$. Proposition~\ref{prop:sep} bounds each block of~$O$ in column~$t$ by~$Cw_t$ on compact parameter sets. Moreover,
\begin{equation}\label{eq:mass}
 \sum_t w_t\le C,\qquad \sum_{t\text{ in terminal lengths }h}w_t\le C(h+\delta)^\beta
\end{equation}
by~\eqref{eq:rad} and the count of rhombi. Left multiplication by the diagonal with entries~$\sqrt{w_t}$ and right multiplication by its inverse bounds each block by~$C\sqrt{w_s w_t}$. Thus the Hilbert--Schmidt norm is bounded and removing terminal lengths~$h$ costs~$O((h+\delta)^{\beta/2})$ in this norm.

\subsection{The differential on a cut}

For fixed truncated cuts use~\eqref{eq:lim}. A point of a cut between successive crossings lies in a corner face indexed by a primal vertex~$x$ and an adjacent dual vertex~$f$. Along the cut both coordinates are within~$O(\delta)$ of the moving point. A primal half-edge crossing changes only~$f$ and a dual one changes only~$x$. With the jumps taken in the direction of the cut, we obtain the vector identities
\begin{equation}\label{eq:steps}
 \sigma_t K(e_t,b_t)|e_t|n_{e_t}
 =
 \begin{cases}
  -\Delta f,&b_t\text{ primal},\\
  \ii\Delta x,&b_t\text{ dual}.
 \end{cases}
\end{equation}
Indeed at a head the sign for moving from the right face to the left face is negative and~$c_e|e|=|e^*|$. At the left face the sign for moving from the tail to the head is positive. At the other two half-edges the entry of~$K$ and the orientation sign both reverse.

Both jump measures have bounded total variation and converge weakly to~$\dd y$ along the cut before multiplication by~$-1$ or~$\ii$. This follows by summation by parts from uniform approximation of the parametrized cut by each step function. It requires no limiting frequency for the directions of the edges. In a cyclic trace, each variable occurs once as a column, and its type chooses the row component for the next factor. Expanding at fixed types and taking products of the two weakly convergent measures therefore gives the block differential
\begin{equation}\label{eq:mat}
 \begin{pmatrix}
 H_p(x,y;-\dd y)&H_p(x,y;\ii\dd y)\\
 H_f(x,y;-\dd y)&H_f(x,y;\ii\dd y)
 \end{pmatrix}\otimes N_j
\end{equation}
for different cuts, with zero same-cut block. In detail the scalar coefficients are continuous on the product of the compact cut pieces, so finite sums of products of one-variable functions approximate them uniformly. Nonadjacent occurrences of one cut use independent integration variables. The error from~\eqref{eq:lim} tends to zero since there are~$O(\delta^{-1})$ sites and each factor is~$O(\delta)$ at fixed truncation.

\subsection{Comparison with the canonical determinant}

With~$q=\phi(x)$ and~$r=\phi(y)$, conjugate the first matrix in~\eqref{eq:mat} by~$U=\left(\begin{smallmatrix}1&-\ii\\1&\ii\end{smallmatrix}\right)$. Direct substitution in~\eqref{eq:complex} gives
\begin{equation}\label{eq:sheets}
 \frac{\ii}{2\pi}
 \begin{pmatrix}
 \dd r/(q-r)&-\dd\bar r/(q-\bar r)\\
 \dd r/(\bar q-r)&-\dd\bar r/(\bar q-\bar r)
 \end{pmatrix}\,.
\end{equation}
Thus if~$\gamma_j=\phi(\ell_j)$ and~$C_j=\gamma_j-\overline{\gamma_j}$, where the minus sign reverses the reflected orientation, the limiting operator has kernel
\begin{equation}\label{eq:canonical}
 \mathcal O_{ij}(q,\dd r)=\frac{-N_j\,\dd r}{2\pi\ii(q-r)}\quad(i\ne j),\qquad
 \mathcal O_{ii}=0
\end{equation}
on the direct sum of the arclength spaces of the doubled contours, with two-dimensional complex fibers.

On a terminal radius in~$D$, a fixed interior pole~$x$ off the radius gives~$G_D(x,y)\le C|y-p|^\beta$ by~\eqref{eq:green} and passage to the limit. Since~$\phi(y)$ tends to a finite real number, the half-plane Green formula gives~$\Im\phi(y)\le C|y-p|^\beta$. The gradient estimate for this positive harmonic function on the disk of radius~$|y-p|/2$ yields
\begin{equation*}
 |\phi'(y)|\le C|y-p|^{\beta-1}\,.
\end{equation*}
Consequently the doubled contours have finite length, and distinct ones have positive separation including their endpoints. Truncation at remaining length~$h$ omits~$O(h^\beta)$ image length.

For every integer~$k\ge2$ the preceding calculation and~\eqref{eq:mass} give~$\Tr O^k\to\Tr\mathcal O^k$. Indeed the error from deleting a factor's terminal variables is bounded by the product of Hilbert--Schmidt norms with one deleted part. For a Hilbert--Schmidt operator~$T$ write~$\det_2(I+T)=\det((I+T)e^{-T})$ for the regularized Fredholm determinant. Since~$\Tr O=0$,~$\det(I+\lambda O)=\det_2(I+\lambda O)$. In the weighted basis these determinants are bounded by~$\exp(C|\lambda|^2)$ by the inequality~$|(1+z)e^{-z}|\le e^{|z|^2/2}$ applied to the eigenvalues. Use the logarithmic trace series near zero, then normal families in~$\lambda$. The estimates apply along every converging sequence of monodromy parameters, so at~$\lambda=1$ we obtain
\begin{equation}\label{eq:detlimit}
 \mathcal M_\delta(\rho)\longrightarrow \det\nolimits_2(I+\mathcal O)
 \quad\text{locally uniformly in }\rho\,.
\end{equation}

\begin{proof}[Proof of Theorem~\ref{th:finite}]
The cases of zero and one puncture are immediate. We identify the right side of~\eqref{eq:detlimit} at the points~$q_j=\phi(z_j)$ by evaluating the \emph{same} limit on square grids in expanding rectangles. This comparison uses the two determinant and continuum statements in Dub\'edat's proof of~\cite[Theorem~1]{Dub}. A related half-plane comparison appears in~\cite[Lemma~9.11]{Li}.

\emph{Cut coordinates.}
Fix based generator loops in the upper half-plane, each crossing its own cut once transversely near the puncture and otherwise missing all cuts. For each~$j$ take a simply connected open neighborhood of the doubled arc~$C_j$ in~\eqref{eq:canonical}, disjoint from the others. These arcs are simple including at their real contacts, so such neighborhoods exist by the planar arc theorem. Within each neighborhood replace the upper arc by a simple polygonal arc with the same endpoints, vertical near the real axis, and use its reflected reverse for the lower part. To do this, stop at the first hit of a sufficiently small positive regular height, chosen below the heights on the preceding compact portion of the upper arc. The remaining part lies in a small half-disk about the endpoint. Replace it inside that half-disk, staying below the stopping height, and approximate the preceding compact arc by a simple polygonal arc in a thin neighborhood, strictly above the stopping height except at the join. This is possible by transversality at the join, since the terminal access is analytic away from its endpoint. Keep the upper replacement in the intersection of its neighborhood and the reflection of that neighborhood, so that the reflected arc also lies in the required set.

The replacement keeps the generators with their crossing signs. The polygonal approximations can be made transverse to the same test loops with exactly these crossings. The cyclic integrals defining~$\Tr\mathcal O^k$ are also unchanged. In each variable the two adjacent contours are different from its own, by the zero diagonal blocks. With all other variables fixed the integrand is a holomorphic differential throughout the chosen neighborhood. Apply Cauchy's theorem one variable at a time, including for repeated occurrences of one label. The integrals are absolutely convergent by separation and rectifiability. The trace series near zero and analytic continuation in the scalar multiplier prove equality of the regularized determinants.

\emph{The reference sequence.}
For a fine square-grid spacing~$h$ use the half-plane square lattice of~\cite[Theorem~1]{Dub}, placed as in~\cite[Section~3.2.2]{Dub} with mesh parameter~$2h$ there. Its sites are the points of~$h\mathbb Z^2$ with positive imaginary part, and its lowest row, at height~$d_h=h$, carries the primal vertices with abscissas in~$2h\mathbb Z$. The grids below have their bottom row on this row. Use the primal grid of spacing~$2h$ based at~$\ii d_h$ and the translated rectangle~$R_L+\ii d_h$, where
\begin{equation*}
 R_L=(-L,L)\times(0,2L),\qquad L/(2h)\in\mathbb N\,.
\end{equation*}
Delete its upper right corner. The double graph has all nearest-neighbor edges on the closed grid of spacing~$h$ with this corner removed. There are odd numbers of sites along both sides and all weights are one. Its isoradial primal circumradius is~$\sqrt2 h$. We keep one fixed system of polygonal cuts for~\cite[Lemma~11]{Dub}. Translate~$\phi$ and all the contours horizontally once so that no supporting line of a segment passes through zero and the punctures and interior corners have nonzero real parts. Only finitely many translations are excluded, since every horizontal segment has nonzero height. This translation preserves~\eqref{eq:canonical}. For each nonzero~$v\in\ZZ^2$ a supporting line meets the ray~$\{hv:h>0\}$ at most once. We can therefore choose~$h\downarrow0$ avoiding all vertex hits, as well as the countably many spacings placing punctures or interior corners on grid lines or giving an overlap with a grid edge. For small~$h$ and large~$L$ the cuts meet the rectangle boundary only on their final vertical segments. Truncate them just beyond the bottom row, including the crossed horizontal edges.

At fixed~$h$ compute the rectangle expectation by the finite twisted determinant in~\cite[Eq.~(2.1) and Section~5.4]{Dub}. Use that paper's Kasteleyn gauge and transport convention on the rectangle for this computation, with the same representation of loop words. Indeed the finite formula gives the trace of each actual loop, which is independent of its orientation. Thus we are comparing the same scalar observable even if the untwisted matrices use different gauges.

Write~$B$ for the untwisted doubled matrix and~$B_\rho$ for its twist. In
\begin{equation*}
 \det\big(I+(B_\rho-B)B^{-1}\big)
\end{equation*}
only the rows at white sites adjacent to the cuts differ from identity. This is a fixed finite set once~$h$ is fixed and~$L$ is large. Expansion along the other rows leaves just the principal block on this set, involving finitely many untwisted inverse entries. These converge by the odd-rectangle exhaustion with one corner deleted in~\cite[Section~5.4]{Dub}. The limit of the rectangle expectations is therefore exactly the half-plane finite-rank determinant~$D_h(\rho)$ of that section. This step uses no convergence of infinite-volume loop components. At fixed~$h$ the cut crossings on the half-plane graph are exactly the crossings used in all sufficiently large rectangles.

Fix real monodromies sufficiently close to the identity. At each~$h$ take~$L=L(h)$ tending to infinity so that the rectangle expectation and~$D_h(\rho)$ differ by at most~$h$. These rectangles have kernel~$\mathbb H$ from~$\ii$. Their deleted corners tend to the prime end at infinity in normalized disk coordinates. To see this, let~$f:R_1\to\mathbb H$ map the midpoint of the bottom side to zero and the upper right corner to infinity. Normalize by~$f'(0)=1$, possible by Schwarz reflection. The maps~$z\mapsto Lf((z-\ii d_h)/L)$ tend to the identity with their derivatives on compact subsets of~$\mathbb H$ and map the deleted corners to infinity. The M\"obius maps from~$\mathbb H$ to the disk normalizing the compositions at~$\ii$ therefore converge to the corresponding map for the identity. We can take~$\phi=\mathrm{id}$ in~\eqref{eq:detlimit} for this comparison. The vertical ends give nearest-point accesses in every large rectangle, with a spare bottom contact for~\eqref{eq:Hlim}.

By~\cite[Lemma~11]{Dub}, $D_h(\rho)$ tends to the half-plane tau function. By~\cite[Theorem~20]{Dub} the latter is the nested~$\CLE$ trace expectation for these real unipotent data. Equation~\eqref{eq:detlimit} applied to the chosen rectangles therefore identifies our determinant. Both applications of~\eqref{eq:detlimit} use the same sign convention in~\eqref{eq:steps}. The choice of~$L(h)$ can depend on the representation because this identification is pointwise. Conformal invariance transfers it to~$D$.

\emph{Continuation and coefficients.}
For a reduced lamination~$\Gamma$, let~$|\Gamma|$ be its complexity in a fixed triangulation as in~\cite[Definition~1.1 and Remark~1.2]{BC}. By the continuum assertion of Bai and Wan~\cite[Corollary~1.5]{BW}, for every~$R>1$,
\begin{equation*}
 \sup_\Gamma R^{|\Gamma|}\PP(\mathcal L\text{ reduces to }\Gamma)<\infty\,.
\end{equation*}
By~\cite[Remark~1.2(i) and Section~3.2]{BC} a lamination is determined by its intersection numbers with the edges of the triangulation. These nonnegative intersection coordinates have fixed dimension and sum~$|\Gamma|$, giving at most polynomially many laminations of each complexity. Reading curves through the triangles bounds total word length by a constant times complexity in a fixed generating set. Thus on compact sets of representations the trace products grow at most exponentially in~$|\Gamma|$. Indeed a loop~$\gamma$ of word length~$\ell$ has~$|\Tr\rho(\gamma)|\le2M^\ell$, where~$M$ bounds the operator norms of~$\rho$ on the generators and their inverses for~$\rho$ in the compact set, and~$\Gamma$ has at most~$|\Gamma|$ loops, since each of them crosses an edge of the triangulation. Their probability expansion converges locally uniformly and defines an invariant entire function.

The regularized determinant is entire since~$\mathcal O$ depends linearly on the matrices with values in the Hilbert--Schmidt operators. Equivalently use~\eqref{eq:detlimit} after the following substitution. For each free generator substitute
\begin{equation*}
 N_j=\begin{pmatrix}u_jv_j&-u_j^2\\ v_j^2&-u_jv_j\end{pmatrix}\,.
\end{equation*}
Every complex square-zero matrix of size two has this form. If its upper right entry is nonzero, take a square root of its negative and solve for~$v_j$ from the diagonal, using the determinant equation. Otherwise take~$u_j=0$ and choose~$v_j$ from the lower left entry. The two entire functions after substitution agree on a real open box around zero. The one-variable identity theorem in each coordinate gives equality everywhere.

In the basis~$\prod_{\gamma\in\Gamma}\Tr\rho(\gamma)$ the coefficient of~$\Gamma$ is~$2^{-\#\Gamma}$ times its probability. This holds for the finite polynomial and, by the decay above and uniqueness in~\cite[Theorem~1.4]{BC}, for the continuum expectation. Apply inequality~(1.7) of that theorem to the difference of the discrete and continuum functions, using~\eqref{eq:detlimit} on its compact set of representations. The constant and the compact set in that inequality do not depend on the function. By uniqueness the coefficients of the difference are the differences of the coefficients, so each of them tends to zero. Each probability converges. The countable limiting law has mass one, so the convergence is in total variation. Every subsequence admitted a further subsequence with convergent root image, and the identified law is independent of that image.
\end{proof}

\section{Interior estimates in the approximating domains}\label{sec:wilson}

We need to bound crossings in a fixed compact part of~$D$. The polygon outside this compact set can be very large, and a narrow passage can separate the deleted vertex from every observation disk. The resistance to that vertex need not satisfy the estimate used in the square. We move the ground in a signed minor before estimating the scalar determinants. This leaves the probability measure in the conclusion unchanged.

\begin{lemma}[Interior deletions]\label{lem:local-minors}
For the polygons of Section~\ref{sec:simply} and every fixed compact set~$K_0\Subset D$, both estimates of Lemma~\ref{lem:holes} hold for deletions in~$K_0$. The threshold along the approximating sequence is independent of the number of deleted pairs in the first estimate and of the choice of the boundary vertex in both estimates.
\end{lemma}

\begin{proof}
\emph{The signed minor as a function of the ground.}
Choose connected open sets~$U_0\Subset U_1\Subset U_2\Subset D$ containing~$K_0$ in~$U_0$. One can use finite unions of disks connected by chains of overlapping disks. Draw all the marks and cuts of Section~\ref{sec:hodge} in~$U_0$. Restore the missing primal column of the signed normalized matrix, then remove the columns~$B$ and rows~$W$ of the punctures. The matrix has one more column than rows. Write~$H$ for its vector of alternating maximal minors in a fixed column order. Laplace expansion with a repeated row gives the homogeneous equation for~$H$. If the vector vanishes there is nothing to prove.

At any primal vertex outside~$U_1$ all incident rows are present and untwisted, for sufficiently small mesh. Multiply them by their primal incidence signs and by~$\sqrt{c_e}$ and sum. The dual terms telescope, with zero on the exterior. Thus the primal values of~$H$ are harmonic for the free network, up to and including the boundary. Every component outside~$U_1$ is joined to the layer of vertices just inside~$U_1$ by connectivity. The maximum principle gives a vertex~$a$ in this layer with
\begin{equation*}
 |H(a_\delta)|\le |H(a)|\,.
\end{equation*}
The layer stays in a fixed compact subset of~$U_2$ separated from~$\overline U_0$. Only the left side needs the matching interpretation proved in Lemma~\ref{lem:holes}. On the right we estimate an absolute determinant. The unpunctured normalizing determinant has the same absolute value for every ground, since the sum of all untwisted primal columns is zero. Equivalently, its squared modulus is the product of the fixed dual determinant and a primal tree sum.

\emph{Resistances in the interior.}
For the primal network grounded at~$a$, every point of a fixed compact subset of~$D$ has resistance~$O(\log N)$ to~$a$. Join the compact set and the layer by a finite connected cover of disks whose doubled disks are compactly contained in~$D$. More precisely, the union is connected, and a finite chain between any two disks can use a vertex in each open overlap at fine mesh. Inside a disk the two flows to a common random target constructed in Lemma~\ref{lem:wind} give the estimate between any two sites of the disk. The doubled disks contain all edges used. Concatenating a bounded number of unit flows multiplies the energy bound by at most a fixed constant.

For the dual network there is a missing face center in a fixed bounded set at every sufficiently fine mesh. Otherwise a subsequence of polygons would contain every fixed disk about~$o$ eventually, contrary to convergence to a proper kernel. To see this, use disks of radius tending to infinity along that subsequence. Every face meeting a disk of radius one less has its center in the larger disk. All these faces would be retained, whereas every subsequence has the same kernel. Take the whole-plane dual flow from the given site to this one center, constructed in a fixed larger disk by the same random-target argument. Restrict the flow to edges incident to the retained sites and identify all exterior sites. Divergences at retained sites are unchanged and the energy cannot increase. This proves the dual estimate even if the diameters of the approximating polygons tend to infinity.

\emph{Loops contributing to the determinants.}
We detail the localization of Lemma~\ref{lem:wind}, since its bound on all inverse diagonals is unnecessary here. Fix a small length~$\ell$ so that the~$4\ell$-neighborhood of~$\overline U_0$ is compact in~$D$ and misses the possible grounds. For a single cut, every negative loop of diameter below~$\ell$ stays in this neighborhood. Its weight is the whole-plane weight, and odd parity requires odd winding about at least one endpoint. For any prescribed~$\alpha>0$,~\eqref{eq:wind-disk} applies with~$k=1$, using shell error~$0<\beta<\alpha/4$ to leave room for the return term.

Cover~$\overline U_0$ by the smaller disks of the return calculation in Section~\ref{sec:wind}, with the same buffers there and all larger disks inside this neighborhood. Each negative loop of diameter at least~$\ell$ meets a cut and makes both passages for some pair. In both networks the outer-to-inner return kernel has row sums at most~$1-c/\log N$. Indeed the unit flow bound just proved gives conductance at least~$c/\log N$ between the inner vertex boundary and ground. The comparison uses a flow to a single site on that inner boundary. Wiring all its sites together can only decrease the resistance. The Lipschitz test between the two vertex boundaries bounds their conductance from above by a constant. Comparing the voltage at the incoming edges of the inner boundary, then using Harnack on the outer ring as in Lemma~\ref{lem:wind}, gives the claimed lower bound on the probability to reach ground first. The outward kernel has entries~$O(\delta)$ by the same interior disk estimate. For a given pair let~$A,B$ now denote the exterior vertex boundaries of the smaller and larger disks, respectively. In the notation of~\eqref{eq:wind-trace}, each entry of~$H_{BA}H_{AB}$ is at most~$C\delta$, and its row sums are at most~$q_N=1-c/\log N$. For the~$m$th power we keep its last factor and bound its other row sums. Thus
\begin{equation*}
 \sum_{m\ge1}\frac{\tr((H_{BA}H_{AB})^m)}m
 \le C|B|\delta\sum_{m\ge1}\frac{q_N^{m-1}}m
 \le C'(1+\log\log N).
\end{equation*}
Together with~\eqref{eq:wind-log} this gives the scalar determinant ratio at most~$C_\alpha N^{1/2+\alpha}$ per cut, for any~$\alpha>0$. Absolute walk domination gives the inverse diagonal bound~$C\log N$ on the compact sets where columns are omitted.

\emph{Restoring the columns.}
For the product twist the negative-loop sets are covered by the single-cut negative-loop sets. Use the Gram estimate of Lemma~\ref{lem:holes} with ground~$a$ and~$q=k$. After adjoining the~$k$ coordinate columns and restoring the row weights this gives a ratio at most~$[C_\alpha N^{1/2+\alpha}(\log N)^{1/2}]^k$. For the separated estimate use~$q=2k$. The disks in the projection argument can be chosen disjoint, inside~$U_0$ and away from~$a$, with a common fixed radius~$s$ chosen using~$d_0$ and the compact inclusion. Each pair of projected columns costs at most~$C_\alpha(\delta/s)^{1-2\alpha}$, giving the bound~$[C_{\alpha,s} N^{-1/2+3\alpha}\log N]^k$. Choose~$3\alpha<\varepsilon$ and absorb the constants and logarithms inside the brackets. No mesh threshold depends on~$k$.
\end{proof}

\begin{proposition}[Two interior bounds]\label{prop:interior-counts}
For the polygons of Section~\ref{sec:simply}, fix generic concentric disks~$B_s\Subset B_r\Subset B_R\Subset D$. With~$b_*$ and~$D_I$ as in Proposition~\ref{p:disk}, there are constants~$c,C>0$ such that at every sufficiently fine mesh
\begin{equation*}
 \PP(b_*\ge j)\le C e^{-cj}\,,\qquad
 \E[2^{-b_*}\ind_{\{D_I\ge2\}}]\le C(|I|^2+\sqrt\delta)\,.
\end{equation*}
The first bound holds for all integers~$j\ge1$ and the second for every segment~$I\subset B_s$ with endpoints off the graph. The constants and threshold can be chosen in common for a fixed finite list of triples.
\end{proposition}

\begin{proof}
Choose a compact enlargement of the largest closed disk inside~$D$ and rescale once so that its diameter is at most one. At fine mesh all of its sites used in the construction, including incident stars, are interior. We check where the ambient polygon enters the estimates of Part~\ref{part:traversals}.

The cycle sign used in Section~\ref{s:cap} follows by counting quadrilaterals inside a cycle. Simple connectivity and deletion on the boundary are sufficient. The exterior patterns can extend to the entire polygon. The trace contraction uses only the cyclic order of the visits and the two replica labelings of each unmarked loop. When the formal edges are removed in Lemma~\ref{l:free}, all endpoints of the resulting open paths are in the free band. Applying Lemma~\ref{lem:local-minors} there to the two replicas with~$\varepsilon=1/20$ gives the same~$C^p N^{11p/20}/p!$ at every order~$p$.

All subsequent substitutions in Sections~\ref{s:common}--\ref{s:repeat} are made in the free band. They use the whole-plane kernel, the incidence equations on full stars and the area bound on the transition region. The threshold induction of Section~\ref{s:tail} is taken over annuli whose closed outer disks are in the fixed compact enlargement. The two auxiliary outer disks are contained in the original outer disk. For a patch, the center lies on the middle circle up to the permitted perturbation and the outer radius is at most~$2w/150$. Its closed outer disk is therefore also contained in the original one. The common width lower bound~$w/300$ is unchanged. In particular, repeated calls to the induction never require another enlargement of the compact set. Its deterministic starting bound~$CN$ counts edges at a circle of bounded radius and does not involve the number of edges in the polygon. Thus~\eqref{e:assert} holds on this family. Taking an intermediate annulus as in Corollary~\ref{c:T} gives the first assertion.

In the one-cap calculation of Section~\ref{s:disk}, the four disjoint transition annuli give a fixed separation~$d_0$ before the mesh is chosen. The deletions in the two replicas have sizes~$k$ and~$2-k$. The second estimate of Lemma~\ref{lem:local-minors} with~$\varepsilon=1/4$ supplies the factor~$N^{-1/2}$ for the product. The bound on~$Q$ in~\eqref{eq:diskQ} uses the expected number of traversals of an intermediate annulus. Summing the local version of~\eqref{e:assert} above its fixed threshold controls that expectation, including repeated passages of a single loop. The source identities and interior estimates use only the fixed buffers between the circles, so the proof of~\eqref{e:weighted} applies with the same powers of length and mesh. Undoing the dilation changes the constants only. Taking extrema over finitely many triples proves the last assertion.
\end{proof}
\section{A local criterion for convergence of whole loops}\label{sec:criterion}

A loop can follow an arc and then return along nearly the same route. Enclosure tests may miss both passages. The half-plane argument of~\cite[Sections~3--5]{OAI} detects such returns by signed crossings of short segments. We formulate a criterion using only a bound on opposite crossings and convergence of the finite enclosure records. The criterion applies before any choice of convergent parametrizations of the discrete loops.

Work along a mesh sequence. Choose countable dense sets of coordinate lines transverse to every discrete graph, avoiding its vertices. For each such line take all closed segments~$S\Subset D$ with endpoints in a fixed countable dense subset of the line. For each segment take a sequence of partitions~$\mathcal P_j(S)$ with mesh tending to zero. Choose all endpoints off the graphs. Add the endpoints to a countable dense probe set~$Q\subset D$ disjoint from every graph. Choose these probes so that the limiting Jordan loops miss~$Q$ almost surely. Indeed a deterministic interior point almost surely lies inside an outermost loop of~$\CLE$ by~\cite[Section~2.2, property~1]{SW}, and iteration in the containing loops gives the assertion.

Give a discrete loop either orientation. The index of an arc on a cell~$I$ is the signed number of transverse intersections, with the sign determined by the direction of passage across the line. In particular the index of the whole loop is, up to an overall convention, the difference of its two enclosure indicators at the endpoints of~$I$. For a rational~$r>0$, let~$B(I,r)$ be the following event. Two subarcs of the same loop, disjoint except possibly at their ends, each have one end on each side of the line at normal distance greater than~$r$. Their indices on~$I$ are nonzero and have opposite signs. Neither arc is required to stay in the neighborhood of the segment. Call a partition of~$S$ good at scale~$r$ if none of its cells~$I$ satisfies~$B(I,r)$. We will use
\begin{equation}\label{eq:opp}
 \liminf_{j\to\infty}\limsup_{\delta\to0}
 \PP\left(\bigcup_{I\in\mathcal P_j(S)}B(I,r)\right)=0
\end{equation}
for each~$S,r$ with the closed~$2r$-neighborhood of~$S$ in~$D$. It suffices to use arbitrarily small~$r$.

\begin{theorem}\label{th:recover}
Suppose finite enclosure records converge in law to those of nested~$\CLE$ in~$D$, where a record keeps the multisets of enclosed probe sets of size at least two. Then~\eqref{eq:opp} implies local curve convergence with fills. In particular one needs no separate traversal count or boundary confinement assumption.
\end{theorem}

\begin{proof}
The proof first confines all possible trace points, and then recovers the cyclic order. This order of the two steps lets us work without any preliminary compactness of parametrizations.

\emph{The coupling.}
Take an arbitrary subsequence. Fix an enumeration of~$Q$. The signature of a loop is the indicator sequence of the probes it encloses. Record the enclosures for the initial finite parts of~$Q$ and the binary indicators of the unions in~\eqref{eq:opp} for every~$S,r,j$. Each coordinate has tight laws on a countable discrete space. The joint laws are tight in the countable product, by taking a summable sequence of error probabilities. Take a further subsequence and use the Skorokhod representation on this product. Attach the discrete configurations by their conditional distributions. For the continuum sample use a regular conditional distribution given its records. This can be done with a sequence of compact traces and a cemetery symbol in a standard Borel space. For example the loops enclosing each pair of probes form a finite list, ordered from outside in. Read the lists in order of the pairs, dropping repeats. Enclosure of a point off a Jordan trace is measurable, since connection to the exterior in its complement can be tested by countably many polygonal paths. Every loop occurs because its interior contains a pair. Consistency of the restrictions identifies the joint law of the limiting records. Every fixed coordinate is eventually constant almost surely.

For each~$S,r$ there are almost surely arbitrarily fine fixed partitions whose bad indicator is eventually zero. For each fixed~$j$ the probability that the limiting indicator equals one is at most the corresponding mesh limsup. Choose deterministic~$j_k\uparrow\infty$ with these upper bounds below~$2^{-k}$. By Borel--Cantelli, all but finitely many limiting indicators along this list vanish. For each such fixed~$k$ eventual equality in that coordinate transfers this to the discrete samples. The first usable mesh may depend on the partition. Intersect these probability-one events over all tests. This order of quantifiers permits random subsequences of loops below.

\emph{Signatures.}
Every fixed pair of distinct probes lies inside at most finitely many target loops, by finiteness of the reduced lamination. Each target loop encloses a pair of probes by density. In particular the loops form a countable family.

For any sequence of discrete loops, pass to a subsequence where the individual enclosure indicators at all probes stabilize. If the limiting signature contains two probes, it belongs to a unique target loop~$C$. Indeed only finitely many target loops enclose that pair. They are ordered by inclusion, and distinct loops have different signatures by the Jordan theorem, disjointness and density. The finite records first separate this list and then fix every further probe. To be precise, fix a pair in the signature. The record at any sufficiently long prefix lists \emph{all} loops enclosing that pair, counted with multiplicity. A single prefix distinguishes the finitely many target loops on this list. At all subsequent fixed prefixes the row for the same target is determined by restriction to that distinguishing prefix. Thus an eventually stabilizing signature must be that target's entire signature. Two distinct loops at the same meshes cannot both realize it on an infinite subsequence, since the distinguishing row eventually has multiplicity one.

\emph{Excluding extra trace points.}
Suppose the discrete loops have diameter at least~$a>0$ and have trace points tending to~$x\in D$. If the signature is constant on the probes in a neighborhood of~$x$, choose a closed disk about~$x$ in that neighborhood of radius less than~$a/5$. From a visit tending to~$x$, follow the loop up to its first exit from a smaller concentric disk. After extraction, the exit points tend to a point different from~$x$. Take a coordinate line strictly separating the two limiting ends and a test segment~$S$ on that line containing the entire intersection with the smaller disk in its relative interior and contained in the first disk. Choose~$r$ smaller than both normal distances with the required neighborhood inclusion.

On an eventually good fixed partition, the arc has total index~$\pm1$ on~$S$ and hence nonzero index on some cell. The whole loop has zero index on every cell by stabilization at the finitely many endpoints. The complementary arc contradicts goodness. Thus every interior accumulation point of the traces must be on~$C$ if there is such a loop. For a signature with at most one probe, the only possible interior accumulation point is that probe itself. A second point obtained by following the loop to a small fixed distance from it excludes this case as well. In the singleton case take a radius smaller than both~$a/5$ and a quarter of the distance of the probe to~$\partial D$. A subsequential limit of the first exits from this disk lies in~$D$ and has a neighborhood on which all probe indicators in the limiting signature vanish. The argument at this second point uses a fresh test from the same countable family.

\emph{Confinement and traces.}
Each target loop~$C$ has an eventual unique partner specified by a finite prefix of its signature containing a pair and distinguishing all loops around that pair. By density we may enlarge the prefix so that it also records a probe outside~$C$. The partner then has diameter bounded below and separates two fixed probes, one inside and one outside~$C$. Hence it hits a fixed compact path in~$D$. All these visits tend to the trace of~$C$ in distance. An excursion outside any relatively compact neighborhood of~$C$ would have to meet a compact separating shell in~$D$ disjoint from~$C$, already excluded. Conversely every small ball centered on~$C$ contains interior and exterior probes joined inside the ball. The partner intersects that ball eventually. A finite cover now gives Hausdorff convergence.

We next control all discrete loops of diameter at least~$a$ whose fills meet a compact~$K\Subset D$. Enclose~$K$ in the interior of a connected compact set~$K'\Subset D$, for example a closed conformal disk. If a sequence of such loops hits~$K'$, extract a limiting signature and an interior trace point as above. If the traces miss~$K'$, their interiors contain~$K'$ and hence a fixed pair of probes there. In both cases a subsequence must be the eventual partner of one target loop. This also proves local finiteness of the target family at positive diameter. Indeed, enumerate the target loops. If infinitely many of diameter at least~$a$ have fills meeting~$K$, choose for every~$j$ such a loop outside the first~$j$. Choose successively finer meshes on which its partner is distinct from the first~$j$ partners, has diameter at least~$a/2$ and has fill meeting~$K'$. The last property follows from trace convergence if the target hits~$K$, and otherwise from an enclosed probe in~$K'$. The preceding extraction applied with~$K'$ in place of~$K$ forces a subsequence to be the partners of a single target loop, a contradiction.

Consequently all discrete loops of diameter at least~$a$ whose fills meet~$K$ are eventually among the partners of a fixed finite list. Use the targets of diameter at least~$a/2$ whose fills meet~$K'$. Otherwise extraction from a violating sequence gives a fixed target. In the trace-hit case the accumulation point belongs to that target by the exclusion argument. In the other case the whole connected enlargement is inside the discrete loops and the two fixed probes remain enclosed. Hausdorff convergence forces its diameter to be at least~$a$, and either a trace accumulation point in~$K'$ or the enclosed pair in~$K'$ forces membership in the list. The same list includes every target tested at~$(K,a)$. This argument does not require eventual stability of the event that a trace touches the boundary of a given window.

\emph{Order.}
Use a plane Schoenflies homeomorphism~$\psi$ taking~$C$ to the unit circle and a fixed enclosed probe to zero. The partners lie in shrinking annuli about the circle and wind once after a choice of orientation. Let~$F_n$ be a real lift of their angular coordinate in turns, with~$F_n(t+1)=F_n(t)+1$. We claim
\begin{equation}\label{eq:lift}
 \max_{0\le s\le1,\ s\le t\le s+1}
 (F_n(s)-F_n(t))\longrightarrow0\,.
\end{equation}
Suppose that on a subsequence~$F_n(s_n)-F_n(t_n)\ge b>0$ with~$s_n\le t_n\le s_n+1$. Choose integers~$k_n$ so that on a further subsequence~$F_n(s_n)-k_n\to u$. Choose a nondegenerate closed interval
\begin{equation*}
 [\alpha,\beta]\Subset(u-\min(b,1),u).
\end{equation*}
For large~$n$ the lift covers~$k_n+[\alpha,\beta]$ downwards on~$[s_n,t_n]$ and upwards on~$[t_n,s_n+1]$, since~$F_n(s_n+1)=F_n(s_n)+1$. In the first interval stop at the first hit of the lower level and start at the last preceding hit of the upper level. Reverse the roles in the second interval. This gives disjoint subarcs on the parameter circle staying within the chosen angular interval, with both endpoints strictly inside their respective time intervals. We may first shrink~$[\alpha,\beta]$ as much as needed.

Choose this interval so that its image arc
$\psi^{-1}(\{\exp(2\pi\ii v):\alpha\le v\le\beta\})$
lies in a small disk compact in~$D$. A line from our countable family strictly separates the two distinct ends of this arc. Take a test segment~$S$ covering the intersection of the line with a slightly larger disk and a rational~$r$ small enough for the neighborhood condition and the strict normal distances. Both passages lie in the larger disk eventually, by uniform continuity of~$\psi^{-1}$ on a fixed compact annulus. Fix one eventually good partition for~$S,r$.

Join matching ends of the passages by inverse images under~$\psi$ of radial segments. These connectors shrink to their respective endpoints and avoid the test line. The resulting oriented closed path lies eventually in a simply connected neighborhood missing every endpoint of this fixed partition. Indeed the endpoints miss~$C$, and we can take the inverse image of a slightly enlarged open annular sector of width less than one turn and sufficiently small radial thickness. Hence this closed path has zero winding about each partition endpoint, even if the connectors intersect a passage. On each cell its index is the difference of these two zero windings up to sign. The connectors contribute nothing, so the two passages have opposite indices cell by cell. The first passage has total index~$\pm1$ on~$S$ because all its crossings lie there and its ends are on opposite sides. One cell therefore witnesses~$B(I,r)$, a contradiction.

Finally~$M_n(t)=\sup_{s\le t} F_n(s)$ is continuous, nondecreasing and of degree one. The supremum is attained within the last period, so~\eqref{eq:lift} gives uniform approximation to~$F_n$. After normalizing~$F_n(0)$ modulo one, replace~$M_n$ by~$(1-1/n)M_n(t)+t/n$ to get a strictly increasing lift. The normalized lifts~$M_n$ are bounded on~$[0,1]$ by monotonicity, degree one and~\eqref{eq:lift}. The resulting circle homeomorphisms approximate the angular coordinates uniformly. Together with radial convergence and uniform continuity of~$\psi^{-1}$ this gives convergence in the curve metric including order.

\emph{One matching for all windows.}
Take an increasing exhaustion by closed conformal disks~$K_j$ with~$K_j\subset\operatorname{int}K_{j+1}$ and thresholds~$1/j$. For level~$j$ use the finite target list just proved with enlargement~$K_{j+1}$. At mesh index~$n$ take the largest~$j\le n$ for which the lists up to~$j$ have distinct partners for distinct targets, cover all the required discrete loops at the respective levels, and all matched distances are less than~$1/j$. Use the empty matching if none exists. Every fixed~$j$ qualifies eventually, so the chosen levels tend to infinity. The lists and checks can be read from countably enumerated loops and tests. For instance use the first distinguishing prefix in the probe enumeration to specify each candidate partner. One may keep parametrized target loops in the coupling and compute the matching distances with a countable dense family of piecewise linear circle homeomorphisms of both orientations, by uniform continuity. Every compact window and positive threshold are covered at a finite level. This proves the assertion in the stated topology.
\end{proof}

\subsection{The opposite crossing estimate}
\begin{proof}[Proof of Theorem~\ref{th:local}]
We prove~\eqref{eq:opp} under the original law in~$D_\delta$. The same finite collection of disks will serve for every sufficiently fine partition of the test segment.

\emph{A local event for the partition.}
Fix~$S,r$ as in~\eqref{eq:opp}. Cover~$S$ by finitely many open disks centered on~$S$, indexed by~$d=1,\ldots,m$. Give each disk two concentric enlargements, writing the triple as~$B_{s_d}\Subset B_{r_d}\Subset B_{R_d}$ with~$R_d<r/2$. Choose all circles generic for the mesh sequence. This is possible since for each center only countably many radii are excluded. For large~$j$, every cell~$I\in\mathcal P_j(S)$ lies in some smallest disk by the Lebesgue number property. Fix one such index~$d(I)$ and let~$D_I$ be the chord count of Proposition~\ref{p:disk} for this triple.

On~$B(I,r)$ the two subarcs have their endpoints outside~$\overline B_{R_{d(I)}}$ by the normal distance condition. If they share an endpoint we can shorten them near that endpoint, preserving the strict inequalities and all intersections with~$I$. The index of each subarc is the sum of the indices of its complete chord components in that disk. Indeed, the endpoints of the subarc are outside the closed disk and all its intersections with~$I$ are inside. Close each component by either arc of the boundary circle. This adds no intersection with~$I$ and gives a Jordan loop, so a nonzero summand separates the endpoints of~$I$. The two chosen components are distinct, since each is a whole component in the open disk and the shortened subarcs are disjoint. Thus
\begin{equation*}
 \bigcup_{I\in\mathcal P_j(S)} B(I,r)
 \ \subset\ E_j:=\bigcup_{I\in\mathcal P_j(S)}\{D_I\ge2\}\,.
\end{equation*}
\emph{A common truncation.}
In the original polygon let~$b_d$ count the distinct loops meeting~$B_{r_d}$ and leaving~$\overline B_{R_d}$, and put~$b_{\max}=\max_{1\le d\le m} b_d$. Proposition~\ref{prop:interior-counts} and the finite union bound give~$\PP(b_{\max}>M)\le C e^{-cM}$. The disks were chosen before the partition, so neither constant depends on~$j$. On~$\{b_{\max}\le M\}$ the weight~$2^{-b_{d(I)}}$ is at least~$2^{-M}$ for every cell simultaneously. With~$h_j=\max_I |I|$ and~$n_j=\#\mathcal P_j(S)$ we obtain
\begin{align}
 \PP_{D_\delta}(E_j)
 &\le \PP_{D_\delta}(b_{\max}>M)
   +2^M\sum_{I\in\mathcal P_j(S)}
      \E_{D_\delta}\big[2^{-b_{d(I)}}\ind_{\{D_I\ge2\}}\big]\notag\\
 &\le C e^{-cM}+C2^M\big(|S|h_j+n_j\sqrt\delta\big)\,.\label{eq:common-truncation}
\end{align}
Indeed~$\sum_I |I|^2\le h_j|S|$. The tail probability is paid once for the partition, even when many cells use one disk.

\emph{Order of limits.}
For fixed~$M,j$ the mesh limit in~\eqref{eq:common-truncation} removes~$n_j\sqrt\delta$. Next send~$j$ to infinity, so that~$h_j\to0$, and finally let~$M$ tend to infinity. These estimates hold on the whole approximating sequence.
This proves~\eqref{eq:opp}. The finite records required by Theorem~\ref{th:recover} follow from Theorem~\ref{th:finite} by retaining the enclosed probe sets with their multiplicities. Applying the criterion proves local convergence with fills.

A loop whose trace meets a window has its fill meeting that window. Thus the same partial matchings cover all the required trace hits on both sides, with the same bound on the error. No condition is imposed on whether the partner also hits the window. The local finiteness proved in the recovery argument for fills implies the asserted finiteness for traces. The nested simple ensemble consists of disjoint interior Jordan curves traced once, and the fixed-point argument in Section~\ref{sec:access} gives zero area for their traces.

A translation and a rescaling by a factor~$1/r_\delta$ change the circumradius to~$\delta/r_\delta$ and preserve the angle bound, the weights and the boundary deletion rule. The argument just given applies to the transformed sequence whenever it satisfies the stated mesh and kernel conditions. No common bounding box is required.
\end{proof}

\paragraph{Rescaling.}
We record the consequence of Theorem~\ref{th:local} used for the boundary argument.

\begin{description}
\item[(H)] Start with any sequence of simply connected test polygons of the specified graph type, without assuming a kernel on the original scale. Take any subsequence,~$x_\delta\in D_\delta$ and bounded positive scales~$r_\delta$ with~$\delta/r_\delta\to0$. Whenever~$(D_\delta-x_\delta)/r_\delta$ converges from zero to a proper simply connected kernel, the rescaled loops converge locally as whole curves with fills to nested~$\CLE$ of that kernel.
\end{description}

Indeed, the transformed sequence in \textup{(H)} satisfies the hypotheses of Theorem~\ref{th:local} with basepoint zero.

\section{Wired branches near the boundary}\label{s:tree}

Put~$d_\delta(x)=\dist(x,\partial D_\delta)$. To pass from local to global convergence we prove the following confinement estimate.
\begin{theorem}\label{t:boundary}
Consider any sequence of simply connected polygons in a fixed box, with the graph and arbitrary boundary deletion of Section~\ref{sec:simply}. No kernel convergence is assumed. For each~$a>0$,
\begin{equation}\label{e:strip}
 \lim_{\eta\downarrow0}\limsup_{\delta\downarrow0}
 \PP\big(\exists\gamma\in\mathcal L_\delta:\ 
 \diam\gamma\ge a,\ \max_{x\in\gamma} d_\delta(x)\le\eta\big)=0\,.
\end{equation}
\end{theorem}
In this estimate the entire loop is required to lie in the boundary layer. Theorem~\ref{t:boundary} is proved in Section~\ref{s:end}. We derive the single-visit estimate~\eqref{e:strong} from it in the proof of Theorem~\ref{th:global}.

Wire the exterior to a single root and sample a dual spanning tree with probability proportional to the product of its edge conductances~$c_e^{-1}$. Retain the actual exit edge at each hit of the root. A branch starts at a dual vertex and ends at the boundary crossing. Wilson's algorithm uses the walk on the full dual graph stopped at this crossing. In estimates for this section and the next we allow arbitrary sizes of domains, arbitrary translations and scales, always with the same angle bound.

\begin{proposition}\label{p:tree}
Let~$h\to0$ and~$\delta\to0$ at any relative rates. Uniformly over the above graphs and polygons, the probability that some dual vertex in~$B(0,1)$ with~$d_\delta\le h$ has a wired branch of diameter greater than a fixed~$b>0$ tends to zero.
\end{proposition}

For scaling limits of individual loop-erased walks and their use in dimer models see~\cite{YY,BLR}. Here we need a simultaneous estimate over a possibly growing set of starts. An estimate for one start would leave a factor depending on the mesh. We count boundary edges whose interior faces drain to a distant exit. Their expected weighted count is bounded. A long branch starting near the boundary forces a large conditional expectation of this same count on one side of a cut. Selecting disjoint sides will allow us to sum the lower bounds.

\subsection{Localizing a wired forest}\label{sec:stopped}

Let~$W$ be a finite set of faces such that every omitted face can be joined to infinity by a chain of omitted faces sharing successive edges. We call this the exterior condition. It holds for the faces of a simple primal polygon. It is preserved by intersection and by removing a collection of paths of faces leading to the exterior. We use the weighted directed forest on~$W$ with one arrow out of each face and no directed cycle. An arrow crossing~$e$ has weight~$a_e=c_e^{-1}$. All outside faces are roots, with the last edge and the actual outside face recorded. Write~$\PP_W$ for the law proportional to the product of the arrow weights. Locate each face at its center and include the outside endpoint of the last step. For the polygon this is the dual marginal of the matching by the weighted Temperley bijection~\cite[Theorem~1]{KPW}. We use Wilson's algorithm~\cite[Chapter~4]{LP} with these exit labels retained.

\begin{lemma}[A local escape bound]\label{lem:local-escape}
Write~$\varphi(x)$ for the number of steps in a shortest dual path from~$x$ to a face outside~$W$. There is a constant~$C$ depending only on the angle bound such that for~$q\in\mathbb C$,~$m\ge1$ an integer and~$r\ge216m\delta$,
\begin{equation}\label{eq:local-escape}
 \PP_W\big(\exists x\in W\cap B(q,r/16):\ \varphi(x)\le m,\
 \text{the branch from }x\text{ leaves } B(q,r)\big)
 \le \frac{C}{\log(r/(m\delta))}\,.
\end{equation}
\end{lemma}

\begin{proof}
\emph{Killing at an artificial boundary.}
Set~$t_0=2m\delta$ and~$t_1=r/9$. Take the faces with centers in~$\overline B(q,8t_1)$ and add every finite component of the omitted faces in the dual adjacency graph. All added centers are within~$8t_1+2\delta$ of~$q$, since farther away one can follow an outward ray through omitted faces. Intersect with~$W$ to obtain~$A$. Divide the outside neighbors of~$A$ into two sets,~$\partial$ for those outside~$W$ and~$\kappa$ for those in~$W\setminus A$. We count an exit at~$\kappa$ as a success. All neighbors of~$A$ have centers inside~$B(q,r)$.

For any set of starts in~$A$ the probability of at least one exit from~$A$ into~$W\setminus A$ can only increase when the forest on~$W$ is replaced by the wired forest on~$A$. To prove this, let~$Z(E)$ be the partition sum of the forest on~$E$. It is the principal determinant of the full conductance Laplacian by the matrix-tree theorem. For a prescribed union of branches reaching~$\partial$ with set of tails~$T\subset A$, its probability on~$E=A,W$ is the product of the prescribed weights times~$Z(E\setminus T)/Z(E)$. Indeed the remaining arrows need only avoid a cycle among themselves. The determinant inequality
\begin{equation*}
 Z(W) Z(A\setminus T)\le Z(A) Z(W\setminus T)
\end{equation*}
follows by taking the Schur complement of the common block on~$A\setminus T$ and bounding its determinant by the product of the two diagonal block determinants. Summing over the disjoint prescriptions proves the assertion by complementation. It suffices to work on~$A$.

\emph{A bound on the total current.}
Under the forest law on~$A$ let~$v(x)$ be the probability that the branch from~$x$ exits at~$\kappa$. It has boundary values zero on~$\partial$, one on~$\kappa$ and is harmonic in~$A$. We will also use harmonicity at unfixed sites after conditioning on any feasible assignment of some of the arrows. To check this, replace the outgoing weights at the fixed sites by point masses at the specified arrows. The law on acyclic assignments is then precisely the conditional law. To see harmonicity directly, at an unfixed~$x$ choose an extra outgoing edge~$x\to y$ with its conductance as weight. If the branch from~$y$ passes through~$x$, their labels agree. Otherwise exchange the extra edge with the outgoing edge of~$x$ in the forest. This is an involution preserving the product weight. The new label of~$x$ is the former label of~$y$, and the branch from the head of the new extra edge still has the former label of~$x$. Summing the difference of the two success indicators gives zero. This proves harmonicity even when paths can return through the fixed arrows.

Orient the primal edges arbitrarily and take the dual increment~$\Delta_e$ from right to left across~$e$. Write~$\mathcal E(u,w)=\sum_e a_e\Delta_e u\,\Delta_e w$ with each dual edge incident to~$A$ counted once, and put~$\mathcal E(u)=\mathcal E(u,u)$. Take~$0\le\psi\le1$ equal to one on~$B(q,2t_1)$, zero outside~$B(q,4t_1)$, linear in radius between. Then~$\mathcal E(\psi)\le C$ by the area bound and~$|\Delta_e\psi|\le C\delta/t_1$. For a sampled forest~$f$ define
\begin{equation*}
 N(f)=\sum_{z\in\partial,\,x\in A:\,z\sim x}
 a_{zx}\psi(z)^2\ind_{\{x\text{ exits at }\kappa\}}\,.
\end{equation*}
Since~$v\psi^2$ vanishes at all roots, harmonicity and the product identity
\begin{equation}\label{eq:tree-product}
 (a-b)(as^2-bt^2)=(as-bt)^2-ab(s-t)^2
\end{equation}
give~$\mathcal E(v\psi)\le\mathcal E(\psi)$. Summation by parts gives~$\E N=-\mathcal E(v,\psi^2)$, with the minus sign from the zero boundary. The identity~$(a-b)(s+t)=2(as-bt)-(a+b)(s-t)$ and Cauchy--Schwarz now give
\begin{equation}\label{eq:tree-upper}
 \E N\le 2\sqrt{\mathcal E(v\psi)\mathcal E(\psi)}+2\mathcal E(\psi)\le C\,.
\end{equation}

\emph{Selecting disjoint sides.}
At each face choose an arrow~$p$ decreasing~$\varphi$ by one. Let~$\Lambda$ be the union of the in-domain portions of these paths from the starts in~\eqref{eq:local-escape}. Each path has length at most~$t_0$, ends on~$\partial$, and stays within~$B(q,t_1)$ since~$r/16+t_0<t_1$. For a random forest~$f$ call~$x\in\Lambda$ a last visit if its branch exits at~$\kappa$ and never returns to~$\Lambda$ after leaving~$x$. A successful start gives such a visit. Write~$I_x$ for the~$p$-path from~$x$ to~$\partial$,~$\beta_x$ for the arrow~$f(x)$ and~$\gamma_x$ for the remainder from its head to~$\kappa$. The two paths~$I_x,\gamma_x$ are disjoint up to the identification of the roots.

Consider the plane graph of all primal edges incident to~$A$. Its bounded faces are precisely~$A$. Indeed every omitted face has a path to infinity through omitted faces crossing none of these edges. Its plane dual is the network just used with all exits identified. Use~$p$ on~$\Lambda$ and~$f$ elsewhere. These choices form a tree to the wired vertex since~$\Lambda$ is forward closed under~$p$ until exit. The complementary primal edges form a spanning tree in each primal component. For clarity, a primal circuit in the complement would disconnect a dual face from the root. Euler's formula then gives exactly the number of edges of a spanning forest. Denote this forest by~$H$.

For a last visit, adding~$\beta_x$ to the dual tree creates the cycle~$C_x$ consisting of~$I_x$ reversed,~$\beta_x$ and~$\gamma_x$. Fix a deterministic base vertex in each primal component, independently of the arrows. Delete the edge dual to~$\beta_x$ from~$H$ and let~$P_x$ be the resulting subtree away from the base. The edges from~$P_x$ to its complement are exactly those crossed by~$C_x$. Indeed their duals have even degree at every dual vertex by summing the changes of the indicator around faces. They lie in the dual tree with~$\beta_x$ added and include~$\beta_x$, so they form exactly its unique cycle. The side~$P_x$ is thus determined by~$C_x$ and the bases alone. In fact the indicator starts at zero at the base of each component and changes along a primal path precisely when the path uses an edge crossed by~$C_x$. Thus any completion giving the same cycle and the same fixed bases gives the same side. Along the oriented cycle the primal endpoint in~$P_x$ stays on the same side, since at each visited face the two changes of the indicator have opposite signs.

The sets~$P_x$ are rooted subtrees cut off by distinct edges of one forest. Each pair is nested or disjoint. Select the last visits with inclusion-maximal~$P_x$, and let~$S_x$ consist of the faces of~$A$ with every vertex in~$P_x$. The selected sides are disjoint. Here we test the last-visit condition at \emph{every} site of the deterministic set~$\Lambda$. We do not require that the random branch of a particular start first reach that site. We check that an outside conditioning is legitimate. Every face visited by~$C_x$ has vertices on both sides, so changing the arrows on~$S_x$ in any way consistent with acyclicity preserves this last visit and its side. If a new larger side~$P_y$ were to contain~$P_x$, we would have~$S_x\subset S_y$, and the path defining that side would avoid~$S_y$. More explicitly, the deterministic path~$I_y$ lies in~$\Lambda$, and the test on the random branch of~$y$ only reads arrows on its proposed cycle. Every face visited on that cycle has a vertex outside~$P_y$, hence outside~$P_x$. Those arrows were fixed. The same last visit and the same larger side would therefore already have been present before the change. Hence for fixed~$x$ its selected event splits into whole classes obtained by fixing its cut and all arrows off~$S_x$. Conversely this outside assignment forces selection of~$x$, so conditioning on a class imposes no further restriction on arrows in~$S_x$ beyond acyclicity. Within each class the harmonicity proved above applies on~$S_x$.

\emph{The cost of one cut.}
Fix such a class. For the harmonic calculation we use the distinct outside faces again, identifying exits only for planar duality. On~$S_x$ solve the harmonic equation with values one on~$\gamma_x$ and~$\kappa$, zero on~$I_x$ and~$\partial$, and denote this function by~$u$. These data include all the required neighbors. A face in~$A$ incident to an edge with both ends in~$P_x$ either belongs to~$S_x$ or has a change of side around its boundary, hence lies on~$C_x$. The conditional probability of exit at~$\kappa$ is one along~$\gamma_x$ and nonnegative on~$I_x$, so it dominates~$u$. Let~$T$ be the set of primal edges with both ends in~$P_x$ in our plane graph. Write~$\mathcal E_T$ for the sum over the corresponding dual edges.

Use distance from~$x$ and define on primal vertices
\begin{equation*}
 L(z)=\log\big(\max(3t_0,\min(|z-x|,t_1/4))\big)\,,\qquad
 J=\log\frac{t_1}{12t_0}\,.
\end{equation*}
It suffices to treat~$J\ge1$, increasing the constant in~\eqref{eq:local-escape} for bounded ratios. With~$d_e$ denoting the primal increment we have
\begin{equation}\label{eq:tree-tele}
 \left|\sum_{e\in T}d_e L\,\Delta_e u\right|=J\,.
\end{equation}
To verify this, collect the coefficient of each face value. It is the sum of increments of~$L$ on the part of its positively oriented boundary in~$T$. Full faces in~$S_x$ give zero. Faces on~$I_x$ and~$\partial$ have value zero and the increments at~$\kappa$ vanish by distance. At each face of~$\gamma_x$ the vertices on the selected side form a single interval of the face boundary, since the cut crosses exactly twice. The sum on that interval is the difference of~$L$ at the selected endpoints of the entering and leaving edges, with a common sign along the path. These differences telescope from the selected endpoint across~$\beta_x$, within~$2\delta$ of~$x$, to that across the last edge at~$\kappa$, beyond~$t_1/4$. This proves~\eqref{eq:tree-tele}.

On each dyadic ring of radius~$s$ meeting the variation of~$L$ there are~$O((s/\delta)^2)$ edges and increments at most~$C\delta/s$. Hence
\begin{equation*}
 \sum_{e\in T}a_e^{-1}(d_eL)^2\le C(1+J)\,,\qquad
 \sum_{e\in T:\,d_eL\ne0}a_e(\Delta_e u)^2\ge cJ
\end{equation*}
by Cauchy--Schwarz. Choose a radial cutoff~$\chi$ on face centers, supported between~$t_0$ and~$t_1$, one between~$2t_0$ and~$t_1/2$, linear on the two transition intervals. Its energy is bounded, and both incident values are one wherever~$d_eL\ne0$ since face radii are~$\delta$. It is zero on~$I_x$, and~$\chi\le\psi$ since~$x\in B(q,t_1)$.

Apply~\eqref{eq:tree-product} on~$T$ with~$F=1-u$. Summing by parts, the faces in~$S_x$ contribute zero since their entire stars occur, the faces on~$\gamma_x$ and~$\kappa$ have~$F=0$, and those on~$I_x$ have~$\chi=0$. Thus
\begin{align*}
 \sum_{\substack{z\in\partial,\,y\in A\\(zy)^*\in T}}
 a_{zy}\chi(z)^2 u(y)
 &=\mathcal E_T(F,F\chi^2)\\
 &\ge\mathcal E_T(F\chi)-\mathcal E_T(\chi)
 \ge cJ-C\,.
\end{align*}
In this sum~$(zy)^*$ is the primal edge crossed by~$zy$. In particular the cutoff is evaluated at the outside face. Define~$N_x$ by replacing~$u(y)$ in the sum by the indicator that~$y$ exits at~$\kappa$. If~$y$ is not in~$S_x$, it lies on the cut. Its conditional success probability is then one on~$\gamma_x$ and at least zero on~$I_x$. Thus the domination by~$u$ holds at every inner endpoint of the sum, even if~$S_x$ is empty. The conditional expectation of~$N_x$ is at least~$cJ-C$ on the class in question.

\emph{Summation.}
On each realization, the selected sets~$T$ are disjoint because membership requires \emph{both} primal endpoints to belong to the selected side. Each term uses the same outside site for~$\chi$ and for~$\psi$, so~$\sum_{x\ {\rm selected}}N_x\le N$. Sum the preceding conditional inequality over the classes and over~$x$. For~$J$ sufficiently large,~\eqref{eq:tree-upper} gives
\begin{equation*}
 (cJ-C)\PP_A(\text{some start exits at }\kappa)
 \le (cJ-C)\E_A\#\{x\text{ selected}\}\le \E_A N\le C'\,.
\end{equation*}
This proves~\eqref{eq:local-escape}, using the trivial bound one for the remaining ratios.
\end{proof}

\begin{proof}[Proof of Proposition~\ref{p:tree}]
A center within~$h$ of the exterior is at most~$C(1+h/\delta)$ steps from an omitted face. Follow a slightly perturbed segment to an exterior face and stop at the first omitted face. The faces met lie in a strip of width~$O(\delta)$ and have area at least~$c\delta^2$, which proves the bound. Cover~$B(0,1)$ by finitely many disks of radius~$r/16$ with~$r=b/4$. A branch of diameter greater than~$b$ leaves the corresponding disk of radius~$r$. Apply Lemma~\ref{lem:local-escape} with the preceding step bound rounded up. The resulting bound tends to zero since~$m\delta=O(h+\delta)$. This argument also applies to any~$W$ satisfying the exterior condition, with distance measured to the omitted faces.
\end{proof}

\begin{lemma}[Wired paths with an obstacle]\label{lem:stopped}
In a simple primal polygon in a fixed box, wire the exterior, retaining physical exit locations. Optionally wire also a deterministic family of dual tree paths joined to that exterior. Let~$F_\delta$ be the closed exterior together with those paths including their exit segments. Uniformly over these choices, for~$h,\delta\to0$ at arbitrary relative rates, the probability that \emph{some} unwired vertex within~$h$ of~$F_\delta$ has a path to first attachment of diameter greater than a given~$d>0$ tends to zero.
\end{lemma}
\begin{proof}
Remove the faces on the wired paths. They lead to the exterior along removed faces, so the remaining set satisfies the exterior condition. The relevant centers are within~$h+2\delta$ of the omitted faces. The preceding finite covering proof applies with that change. If the paths were revealed in an initial Wilson exploration, the conclusion holds conditionally on these arrows alone by the weight factorization in Lemma~\ref{lem:local-escape}.
\end{proof}

\paragraph{Individual walks.}
We record separately the walk estimate used for label probabilities. For a walk starting within~$s$ of a connected absorbing boundary, the probability of displacement~$t$ before absorption is at most
\begin{equation}\label{e:beurling}
 C\big((s+\delta)/t\big)^\beta
\end{equation}
for some~$\beta>0$, up to a fixed fraction of the diameter of that component. At each successive scale between a sufficiently large multiple of~$s+\delta$ and a small multiple of~$t$, force a circuit about a nearest boundary point. A path in a fixed tube making a turn and crossing its initial radial portion transversally forces such a circuit by planarity. The walk convergence in Section~\ref{sec:wind}, applied after dilation, gives a uniform positive probability for this event in an annulus with a fixed large scale ratio. The circuit hits the connected obstacle. Iterating the strong Markov property proves the bound, also for a connected obstacle of explored paths reaching the exterior.
\section{Independence in separated parts of a thin layer}\label{s:mix}

We use a coupling valid for every finite network with a root. For two lists of starting vertices let~$T_1,T_2$ be the unions of their paths to the root in the same random tree, with edge labels retained. Write~$\operatorname{Law}$ for distribution. Then
\begin{equation}\label{e:ratio}
 \big\|\operatorname{Law}(T_1,T_2)-\operatorname{Law}(T_1)\otimes\operatorname{Law}(T_2)\big\|_{\rm TV}
 \le\PP\{T_1,T_2\text{ have a common nonroot vertex}\}\,.
\end{equation}
Indeed run Wilson first on the first list. Give each start in the second list a fresh independent walk. Run this second list twice with the same walks, once with~$T_1$ already present and once with only the root initially present. The latter output is independent of~$T_1$. The two second-list constructions agree up to a first hit of~$T_1$ away from the root, including a start already in~$T_1$. At such a hit the branch in the joint construction joins~$T_1$ there, so the two lists in the joint tree have a common nonroot vertex. The coupling inequality proves~\eqref{e:ratio}.

\begin{proposition}\label{p:mix}
For fixed~$L<\infty$ and~$b>0$ take two deterministic subsets of~$B(0,L)\cap\{d_\delta\le h\}$ separated by distance at least~$b$. The joint law of the two matching restrictions, recording both replicas in each subset, differs from the product of its marginals by~$o(1)$ in total variation as~$h,\delta\to0$. The estimate holds uniformly in the domains, the sets and the boundary deletion. The restrictions can include all edges meeting the sets.
\end{proposition}

\begin{proof}
For each set select all interior dual ends of the dual edges corresponding to the white sites in question. This enlarges the sets by at most~$C\delta$. Explore the paths from the selected starts to the wired exterior in one dual tree. We keep the labels of the exit edges, but omit the common wired vertex from vertex sets. By Proposition~\ref{p:tree} the union of paths from each set stays within distance~$\tau$ of that set with probability tending to one, for any fixed~$0<\tau<b/8$. Scaling and a finite covering allow any fixed~$L$.

On this simultaneous localization event the two path collections are disjoint away from the wired vertex. Therefore~\eqref{e:ratio} gives the total variation assertion for the two lists of paths.

Finally use the weighted Temperley bijection~\cite[Theorem~1]{KPW}. The complementary primal tree has weights~$c_e$ and points toward the deletion. If the dual edge is present its arrow specifies the matching at that midpoint. Otherwise the dual edge together with the path between its ends gives the fundamental dual cycle. The primal edge points toward its endpoint on the side containing the deletion. If the cycle passes through the wired vertex, join the two exit labels in the exterior to determine that side. For a boundary edge one label can be the edge itself. The embedding and the deletion are deterministic, and all needed paths have been recorded. Thus the matching restriction is a function of its own list of paths. Taking two independent copies finishes the proof.
\end{proof}

\section{A signed traversal count}\label{s:sign}

For~$Q(z,r)=\{r<|x-z|<2r\}$ use the open-annulus traversals of Section~\ref{sec:reference-square}, without requiring the circles to avoid vertices or meet edges transversely. We include both ends in the traversal when measuring its depth. A traversal is thin at width~$w$ if all of it has~$d_\delta\le w$. Write~$m_\gamma$ for a count per loop,~$M=(\sum_\gamma m_\gamma^2)^{1/2}$, and denote by~$M(Q)$ the value for all traversals of~$Q$. We allow sums of counts over several annuli with multiplicities.

Use the orientation of Section~\ref{sec:model}. We distinguish the sign below from the orientation sign~$\sigma_\gamma$. At an interior point of an oriented edge take a point immediately on its left and put
\begin{equation*}
 \epsilon_\gamma=(-1)^{\#\{\text{loops surrounding the point on the left}\}}\,.
\end{equation*}
The sign~$\epsilon_\gamma$ is independent of the edge. It equals~$(-1)^{k+1}$ on a counterclockwise loop inside~$k$ other loops and~$(-1)^k$ on a clockwise one. Conditional on the unoriented superposition, including doubled edges, these signs are independent fair signs. Indeed interchanging the matching labels on any loop preserves the product weight.

For thin traversal counts the variable
\begin{equation}\label{e:sign}
 X=\sum_\gamma m_\gamma\epsilon_\gamma
\end{equation}
is locally observable, even though~$M$ need not be. One can follow each traversal using only edges meeting the closed annulus in the boundary layer, stopping at the circles or on leaving the layer. Each full thin traversal can be counted once by starting from its inner end. Tangencies can be treated by the open-component definition. Take a point in the relative interior of any edge portion on the traversal. If the point immediately to its left is already exterior, the parity is zero. Otherwise compute the parity there by intersecting a generic short segment or polygonal path to the exterior with all singly occupied edges, counting modulo two. Such a path lies within distance~$w+C\delta$ of the traversal and in the layer of width~$2w+C\delta$, by going to a nearest boundary point and then an arbitrarily short distance into the exterior. If the nearest point is a vertex of the cycle or the midpoint of a boundary edge, first move the contact slightly along an incident side as in Section~\ref{sec:access}, so that the path crosses the relative interior of a boundary half-edge and meets no site. Choices can be made on the finite graph, avoiding vertices and other edges at the starting displacement. The parity is valid also when the loop uses a boundary edge. Thus one reads both matchings in the deterministic~$(w+C\delta)$-neighborhood of the closed annulus intersected with~$\{d_\delta\le 2w+C\delta\}$. This does not require deciding which traversals belong to the same loop.

\subsection{Three separated groups}

For a parent~$Q=Q(z,r)$ cover each circle of radius~$1.2r,1.5r,1.8r$ centered at~$z$ by disks of radius~$r/200$ centered on that circle. Use at most~$L_0$ disks per circle for an absolute constant~$L_0$. At each center take a child annulus of inner radius~$r/100$ and outer radius~$r/50$. Sum the thin traversal counts at a common absolute width~$w$ within each group, giving counts~$m_{i,\gamma}$, norms~$M_i$ and signed sums~$X_i$,~$1\le i\le3$. For parent thin counts~$m_\gamma$ and norm~$M_*$,
\begin{equation}\label{e:children}
 m_{i,\gamma}\ge m_\gamma,\qquad
 M_i\le\sum_{Q'\text{ in group }i} M(Q')\,.
\end{equation}
Indeed each parent traversal visits an inner disk in each group and then leaves the corresponding outer disk before its end. Different parent traversals supply distinct child arcs. The second assertion is the triangle inequality. By Proposition~\ref{p:mix}, each pair~$(X_i,X_j)$, $i\ne j$, has joint law within~$\xi$ of its product law, where~$\xi\to0$ uniformly as~$(w+\delta)/r\to0$. Here we rescale by~$r$ and use the positive separation between the three enlarged groups.

\begin{lemma}\label{l:clip}
For every fixed~$B>1$ there is~$C_B<\infty$ such that, for every~$t>0$,
\begin{equation}\label{e:small}
 \PP(M_*\ge t,\ M_i\le Bt,\ M_j\le Bt)\le C_B\xi
 \qquad(i\ne j)\,.
\end{equation}
For every~$u>0$ and~$i\ne j$,
\begin{equation}\label{e:large}
 \PP(M_i>u,M_j>u)
 \le C\big(\PP(X_i>u/2)\PP(X_j>u/2)+\xi\big)
\end{equation}
with an absolute constant~$C$.
\end{lemma}

\begin{proof}
Condition on the unoriented superposition. The variables~$X_i$ are increasing functions of the same independent signs. Two increasing functions have nonnegative conditional covariance, as follows by conditioning on one sign at a time. Moreover
\begin{equation*}
 \E_\epsilon X_i X_j=\sum_\gamma m_{i,\gamma}m_{j,\gamma}\ge M_*^2,\quad
 \E_\epsilon X_i^2=M_i^2,\quad
 \E_\epsilon X_i^4\le3M_i^4\,.
\end{equation*}
Let~$Y_i$ be~$X_i$ clipped to~$[-Rt,Rt]$. Its conditional mean is zero by symmetry. On~$M_i,M_j\le Bt$, the conditional expectation of~$Y_iY_j$ differs from that of~$X_iX_j$ by at most~$2\sqrt3 B^3t^2/R$, since
$\E_\epsilon (X_i-Y_i)^2\le3M_i^4/(Rt)^2$.
Take~$R>4\sqrt3 B^3$. On the event in~\eqref{e:small} the conditional product expectation is at least~$t^2/2$. Elsewhere it is nonnegative. The unconditional expectation is at most~$2R^2t^2\xi$ by the total variation bound and centering, proving~\eqref{e:small}.

If~$M_i>u$, the second and fourth moments and Paley--Zygmund applied to~$X_i^2$ give~$\PP_\epsilon(X_i>u/2)\ge3/32$ by symmetry. The two one-sided events are increasing, so their joint conditional probability is at least~$(3/32)^2$ when both norms exceed~$u$. Average and apply the total variation estimate to the two observable events. This proves~\eqref{e:large}.
\end{proof}

\section{Uniform tightness and confinement}\label{s:end}

We now apply \textup{(H)} to polygons in a common box. No common kernel is needed for the unscaled sequence. Fix a bounded range of observation scales~$0<r\le r_{\max}$ and consider only annuli satisfying
\begin{equation}\label{e:near}
 \dist(z,\partial D_\delta)\le 3r\,.
\end{equation}
A child with a thin traversal satisfies this condition whenever~$w\le r/100$. This restriction avoids any hypothesis on whole-plane limits.

\begin{lemma}\label{l:thick}
For fixed~$\kappa>0$ the total number of traversals of~$Q(z,r)$ visiting~$d_\delta\ge\kappa r$ is tight uniformly under~\eqref{e:near} and along the mesh sequence.
\end{lemma}

\begin{proof}
If~$r/\delta$ is bounded, only a bounded number of edges meet the annulus, and each straight edge contributes a bounded number of components. Otherwise take a supposedly violating sequence with~$\delta/r\to0$, translate by~$z$ and divide by~$r$. By~\eqref{e:near} a boundary point stays within bounded distance of the origin. Pass to convergence of complements on the sphere. All possible visits in question eventually lie in a fixed compact subset of the open limiting complement of that closed set. Cover it by finitely many closed disks lying in components of this open set. The limiting closed set is connected, contains infinity and contains a finite point. Each complementary component is simply connected since its complement is connected. Each is the kernel from any of its points, by compact inclusion and convergence of the closed sets, so \textup{(H)} applies by translating again to an interior basepoint. Explicitly, the scales are~$r$ and the basepoints are~$z+ry$, where~$y$ is a point of the component that does not depend on the mesh, for instance the center of one of the covering disks in it. These basepoints lie in~$D_\delta$ for small mesh by compact inclusion.

Every counted passage belongs to a loop of rescaled diameter at least one. At any of the disks only a tight finite list of such loops is possible by the local matching in~\textup{(H)}, used with a slightly enlarged closed disk as the window and with diameter threshold~$1/2$. Indeed the partners eventually have diameter at least~$1/2$ and meet this window, which is a compact subset of the same kernel component. Each matched sequence has a bounded number of disjoint passages of displacement at least one, by uniform continuity of the limiting parametrization and uniform convergence after reparametrization. For example a time interval of a rescaled traversal must have endpoints separated in the limiting parametrization by at least~$1/2$ in space for small mesh. Uniform continuity gives a positive lower bound for the time length. Apply this to the finite list in each disk separately and use a union bound over disks. This proves tightness by the subsequence criterion.
\end{proof}

\begin{proposition}\label{p:tight}
The variables~$M(Q(z,r))$ are tight uniformly under~\eqref{e:near} in the stated range of scales.
\end{proposition}

\begin{proof}
Let~$p>0$ be sufficiently small. We prove the bound~$\PP(M(Q)>T)\le p$ by induction from small radii, with one threshold~$T$ for every scale. Take width~$w=\kappa r$ with~$\kappa<1/100$. Assume the bound at radius~$r/100$. A child violating~\eqref{e:near} has no thin traversal. Thus~\eqref{e:children} gives
\begin{equation*}
 \PP(M_i>L_0T)\le L_0p\,.
\end{equation*}
On~$M_i\le L_0 T$ we have~$\PP_\epsilon(X_i>BT/2)\le\exp(-B^2/(8L_0^2))$ by the exponential moment bound for independent signs. Consequently
\begin{equation}\label{e:one}
 \PP(X_i>BT/2)\le L_0p+\exp(-B^2/(8L_0^2))\,.
\end{equation}
If~$M(Q)>T$ and at most~$T/2$ traversals visit depth~$\kappa r$, then~$M_*>T/2$ by the triangle inequality. Among the three groups either two have~$M_i\le BT$, or two have~$M_i>BT$. Use~\eqref{e:small} with parameters~$T/2,2B$, and~\eqref{e:large} with~$u=BT$. Writing~$N_\kappa$ for the count in Lemma~\ref{l:thick}, we obtain
\begin{equation}\label{e:thin-induct}
 \PP(M(Q)>T)\le
 \PP(N_\kappa>T/2)+ C'_B\xi+
 3C\big(L_0p+\exp(-B^2/(8L_0^2))\big)^2\,.
\end{equation}
Choose~$p$ so small that~$3C(L_0+1)^2p^2<p/3$, then~$B$ large enough that the exponential in~\eqref{e:one} is at most~$p$. Fix~$\kappa$ small and~$A$ large so that~$C'_B\xi<p/3$ whenever~$r>A\delta$. Finally take~$T$ large enough for the first term to be below~$p/3$ by Lemma~\ref{l:thick}, and to bound deterministically all counts at~$r\le A\delta$ by packing. Induction on the intervals with endpoints~$100^j A\delta$ proves the assertion. The constants need no quantitative rate of mixing.
\end{proof}

\begin{proof}[Proof of Theorem~\ref{t:boundary}]
For annuli under~\eqref{e:near}, as~$(w+\delta)/r\to0$ the probability of even one thin traversal tends to zero. Indeed for every~$B>1$,
\begin{equation*}
 \PP(M_*\ge1)\le \PP(M_1>B)+\PP(M_2>B)+C_B\xi
\end{equation*}
by~\eqref{e:small}. The two tails are uniformly small for large~$B$ by Proposition~\ref{p:tight} applied to the children with nonzero thin counts. Now keep~$B$ fixed while taking the layer and mesh limits. This proves the claim.

Cover the fixed box by finitely many disks of radius~$r/2$ with~$r=a/10$. A loop of diameter at least~$a$ meets one disk and exits the concentric disk of radius~$2r$. If it lies entirely in the~$\eta$-layer it gives a thin traversal with~$w=\eta$, and~\eqref{e:near} holds for small~$\eta$. This proves~\eqref{e:strip}.
\end{proof}

\begin{proof}[Proof of Theorem~\ref{th:global}]
Under the assumptions of the theorem the polygons lie in a common bounded box for sufficiently small mesh. For fixed~$\eta>0$, points of~$\overline D_\delta$ at distance at least~$\eta$ from~$\partial D_\delta$ lie eventually in a fixed compact set~$K_\eta\Subset D$. Indeed the boundary distance differs from the distance to~$\partial D$ by~$o(1)$. A subsequential limit in the exterior could be joined to infinity through the exterior with a positive buffer, contradicting the common box and the boundary convergence. We can take~$K_\eta=\{x\in D:\dist(x,\partial D)\ge\eta/2\}$.

Couple on a subsequence by Theorem~\ref{th:local} at the original basepoint. All loops of diameter at least~$a$ meeting~$K_\eta$ are matched to entire target loops, with distances tending to zero. The target has almost surely only finitely many loops of diameter at least~$a/2$. Indeed this holds for the outermost generation by the defining local finiteness in the unit disk~\cite[Section~2.1]{SW} and uniform continuity of a Riemann map on the closed disk. Any further loop of this size lies inside one of those finitely many outer loops, since a fill has the same diameter as its trace. These fills are compact in~$D$, where finiteness follows from the proof of Theorem~\ref{th:recover} by compact exhaustion. Each of these loops is a compact subset of~$D$. Hence, for fixed~$\eta$, the probability that a discrete loop of diameter at least~$a$ meeting~$K_\eta$ comes within~$\lambda$ of~$\partial D$ tends to zero in the successive limits of vanishing mesh and~$\lambda\downarrow0$. The remaining discrete loops of this diameter lie entirely in the~$\eta$-layer of their own domain. Send~$\eta\downarrow0$ using~\eqref{e:strip} to get~\eqref{e:strong}.

To obtain the simultaneous matching of Section~\ref{sec:model}, fix the coupling just used. Let~$a_j=2^{-j}$. For each~$j$, choose~$\eta_j>0$ so that the probability of missing some target loop of diameter at least~$a_j$ with~$K_{\eta_j}$ is at most~$2^{-j}$, by finiteness. By~\eqref{e:strip}, decreasing~$\eta_j$ further makes the limsup of the corresponding probability for discrete loops less than~$2^{-j}$. For this fixed window and threshold the required local matching has error at most~$a_j$ with probability tending to one. Choose successively finer meshes on the coupled subsequence for which the total failure probability is at most~$4\cdot2^{-j}$. Almost surely all but finitely many of these matchings cover every loop of diameter at least~$a_j$ on either side with error at most~$a_j$. This proves global convergence.
\end{proof}

\enlargethispage{2\baselineskip}
\begin{remark}[Two squares joined by a thin passage]\phantomsection\label{prop:rooms}
Kernel convergence alone does not imply the global conclusion of Theorem~\ref{th:global}, even for the square grid and a square kernel.
\end{remark}

\begin{proof}
Use the primal square grid of step~$h=1/(2n)$, with~$\delta=h/\sqrt 2$, and take the interior of the union
\begin{equation*}
 [0,1]^2\ \cup\ \big([1,2]\times[1/2,1/2+h]\big)
 \ \cup\ \big([2,3]\times[0,1]\big)\,.
\end{equation*}
Delete the lower left corner of the first square. From the center of either square the kernel is the interior of that square. Indeed each compact subset is included, and a path in a larger kernel crossing the side would require a fixed open disk about a point of that side.

Take a point~$x$ in the second square off every grid line of every double graph. Almost surely an outermost~$\CLE$ loop in that square contains~$x$ in its interior by~\cite[Section~2.2]{SW}. Choose distinct deterministic points approaching~$x$, avoiding the same countable family of lines. The probability of common enclosure tends to one, so we can fix such a point~$y\ne x$ with positive probability of common enclosure. Apply Theorem~\ref{th:finite} from the center of the second square. With probability bounded away from zero a loop encloses both points. Its diameter is at least~$|x-y|$ and its maximum real part exceeds two. Against any collection in the first square the cost of a matching is then at least~$\min(1,|x-y|/2)$. The distance to the set of collections in the first square is a Lipschitz function of the collection. It is zero in the proposed limit but exceeds a fixed positive threshold with probability bounded away from zero along the approximations. This excludes global convergence from the first center.
\end{proof}

\clearpage
\part{Heights and currents in domains with holes}\label{part:currents}

We return to the two models with holes of Section~\ref{sec:holes-model}. In this part~$D$ denotes the height difference, and~$\sigma_\gamma$ is the orientation sign of Section~\ref{sec:model}. Sections~\ref{sec:factor}--\ref{sec:variance} treat the full overlay in an annulus. Sections~\ref{roots} and~\ref{curr} treat the marked graph. We then give deletion estimates for each graph and prove a common conditional identity for the field.

\section{The twisted determinant}\label{sec:factor}

We first compute the generating function of the flux in the unmarked annulus. Its characteristic function determines the sector probabilities in Section~\ref{sec:mass}, including the positive limits needed for conditioning.

With~$A,r,L,q$ as in Section~\ref{sec:one-hole}, use the conformal cylinder
\begin{equation*}
 \mathcal S_L=(\mathbb R/\mathbb Z)\times(0,L),\qquad
 \zeta=\exp(2\pi\ii(x+\ii y))\,,
\end{equation*}
where~$\zeta$ is the coordinate on~$\{r<|\zeta|<1\}$.
Thus increasing~$x$ runs counterclockwise and~$\omega=y/L$ is harmonic measure of the inner boundary. The boundary labels are preserved.

For the marked model the boundary deletions will require a different calculation in Section~\ref{roots}. In both models the one-hole Dirichlet energy of the harmonic measure is~$1/L$, since on the cylinder it is the integral of~$|\nabla(y/L)|^2$. This fixes the one-hole quadratic coefficient in Proposition~\ref{currlaw} without determining any lattice shift.
Use the incidence signs and diagonal matrix~$C$ of~\eqref{eq:K}, retaining all primal columns and setting the values on both complementary faces to zero. For~$z\ne0$ form~$d(z),d_*(z)$ by multiplying each incidence entry by~$z^{\iota(wb)}$, using the cut convention of Section~\ref{sec:holes-model}. Write
\begin{equation*}
 \mathcal K(z)=[Cd(z),d_*(z)],\qquad
 L_\delta(z)=d_*(z^{-1})^{\mathsf T}C^{-1}d_*(z).
\end{equation*}
For unit~$z$ this is the dual Hermitian Laplacian with killing at both boundaries. The full outgoing diagonal includes edges to the omitted faces.

\begin{lemma}\label{lem:factor}
For some integer~$j$ the matching generating function satisfies
\begin{equation}\label{eq:finite}
 \E u^{F_\delta}=u^j\frac{1+u}{2}
             \frac{\det L_\delta(-u)}{\det L_\delta(-1)}.
\end{equation}
\end{lemma}
\begin{proof}
The corner quadrilaterals have sign product~$-1$. The inner face has degree~$2m$ if the inner primal cycle has~$m$ edges. Its initial sign product is~$(-1)^m$ and the twist at~$-1$ reverses it. These are the planar Kasteleyn signs. Indeed multiplication over the faces inside a simple alternating cycle of length~$2s$ gives~$(-1)^{s-1}$ since the interior vertices are paired. Thus~$\det\mathcal K(-u)$ counts the weighted matchings with factors~$u^{F_\delta}$ up to one common sign.

Put~$B=d_*(z^{-1})^{\mathsf T}$. Then~$Bd(z)=0$ by cancellation at every corner, since the connection around each quadrilateral is flat. Choose a dual spanning tree with the two omitted faces wired to one vertex, and denote its row set by~$T$. Splitting the root gives two trees. Add one dual edge between the trees. The complement of this enlarged tree is a primal spanning tree by planar duality on the sphere. Restoring the primal edge dual to the added edge gives the graph on~$T^c$ with one cycle. This cycle separates the two omitted faces, since the path between them in the enlarged dual tree crosses it just once.

Leaf elimination gives~$\det B_{:,T}=\pm z^b$ and~$\det d(z)_{T^c,:}=\pm z^c(1-z)$ for integers~$b,c$. In the second formula the two remaining cycle terms differ by one unit of winding. For~$z\ne1$, express~$C^{-1}\mathcal K(z)$ in the basis~$[d(z),I_{:,T}]$. Its lower right block is~$B_{:,T}^{-1}L_\delta(z)$ by multiplication by~$B$. Taking determinants gives
\begin{equation*}
 \det\mathcal K(z)=\pm\det C\,z^{c-b}(1-z)\det L_\delta(z).
\end{equation*}
The identity extends as a Laurent polynomial. At~$-1$ the dual matrix is positive definite by accessibility of the roots. Thus the determinant at~$-1$ is nonzero, so the matching sum is positive. Dividing the weighted sum by this normalization proves~\eqref{eq:finite}.
\end{proof}

Transposition gives~$\det L_\delta(z)=\det L_\delta(z^{-1})$, so~$\E F_\delta=j+1/2$ and
\begin{equation}\label{eq:char}
 \phi_\delta(t)=\E e^{\ii tX_\delta}
 =\cos(t/2)\frac{\det L_\delta(-e^{\ii t})}{\det L_\delta(-1)}.
\end{equation}

\section{Winding mass and the limiting sectors}\label{sec:mass}

The finite determinant gives the half-integer centering exactly. The remaining dependence on the mesh is encoded by closed walks of nonzero winding.

\begin{theorem}[Single matching]\label{thm:flux}
The mean of~$F_\delta$ lies in~$\mathbb Z+1/2$. The law of~$X_\delta$ converges in total variation on this lattice to
\begin{equation}\label{eq:flux}
 p(h)=\frac{q^{h^2/2}}{\sum_{v\in\mathbb Z+1/2}q^{v^2/2}}\,.
\end{equation}
\end{theorem}

By the half-integer identity following Lemma~\ref{lem:factor}, it remains to prove the convergence in~\eqref{eq:flux}. We do this at the end of the section after computing the limit of the winding masses.
Use the dual walk with conductances~$a_{xy}=c_e^{-1}$, killed on exiting the face set. Give each rooted walk returning after~$m\ge1$ steps its transition product divided by~$m$. Let~$b_\delta(j)$ be this mass at signed winding~$j\ne0$ about the hole. The log determinant expansion gives
\begin{equation}\label{eq:log}
 \log\frac{\det L_\delta(-e^{\ii t})}{\det L_\delta(-1)}
 =\sum_{j\ne0}(-1)^j(1-e^{\ii jt}) b_\delta(j).
\end{equation}
Indeed the spectral radius of the unsigned killed transition matrix is less than one, and each twisted power is dominated by its unsigned counterpart.

\begin{lemma}\label{lem:mass}
On~$\mathbb Z\setminus\{0\}$ there is convergence in~$\ell^1$ to
\begin{equation}\label{eq:ann-mass}
 b(j)=\frac{1}{|j|(e^{\pi|j|/L}-1)}.
\end{equation}
\end{lemma}
\begin{proof}
Use the whole-plane dual walk with conductances~$a_{xy}=c_e^{-1}$, writing~$\lambda^\infty$ for its rooted walk measure without killing. Use the masses~$\mu_x$ and generator~$\mathcal A$ of Section~\ref{sec:wind} at mesh~$\delta$.
The representation~\eqref{eq:wind-ct}, the density bounds~\eqref{eq:wind-heat} and the return bridge convergence proved there apply without any boundary assumption. On compact time intervals away from zero and in a fixed disk of roots, the integrated measures converge weakly to the Brownian bridge integral with weight~$\dd^2 x\,\dd t/(2\pi t^2)$. We check the restriction to the annulus, allowing Jordan boundaries of positive area.
Require the path to stay in~$A_\delta$ and have winding~$j$, or simply have nonzero winding. For roots converging into~$A$ the events converge under the bridge coupling. A path compactly contained in~$A$ is stable under perturbation, as is a visit to either open complementary region. Brownian motion from a boundary point enters the adjacent open complementary region immediately. Indeed at each small scale a tube crossing followed by a circuit around the point inside the scaled disk has probability bounded below by scaling and the Brownian support property. One can force the circuit by traversing a rectangle first lengthwise and then transversally after going around the point. It must hit the connected open complementary region reaching from arbitrarily near the point to beyond the disk. The germ zero-one law gives immediacy. The strong Markov property and absolute continuity up to times strictly before the endpoint give the assertion for bridges hitting the boundary. For roots tending to the boundary the probability of staying thus tends to zero, including when the set of such limiting roots has positive area. These sequential statements justify integration in~\eqref{eq:wind-ct} on compact time intervals by splitting diamond areas into the two vertex shares and applying dominated convergence. Winding is stable on surviving paths.

The roots are in a bounded box and nonzero winding requires diameter at least a fixed~$d>0$. The mass for~$t>T$ is~$O(T^{-1})$. Applying the generator to~$|X-x|^4$ and using the second moment gives
$\E_x\sup_{s\le t}|X_s-x|^4\le C(t^2+\delta^2t)$ by Doob's inequality. For~$\delta^2\le t\le v$, a displacement of at least~$d/2$ on one half, reversing the second half, costs at most~$C_dt$ in return density by~\eqref{eq:wind-heat} at the midpoint. Its mass is~$O_d(v)$. For~$t<\delta^2$ at least~$m=\lfloor d/(2\delta)\rfloor$ jumps are needed. Poisson domination with mean~$Ct/\delta^2$ bounds the mass by~$O(\delta^{-2}C^m/(m\,m!))$. This proves convergence for each winding and for the sum over nonzero windings, hence in~$\ell^1$.

To compute the limit on~$\mathcal S_L$, use the change of root in~\cite[Section~4.1, Proposition~6]{LW}. For the conformal map~$F:A\to\mathcal S_L$ replace the factor~$1/t$ in the time integral of rooted bridge measures by~$|F'(\gamma(0))|^2/\int_0^t |F'(\gamma(s))|^2\,\dd s$. Its integral over cyclic choices of root is one. In translation charts the numerator gives the area Jacobian and the denominator is the new Brownian duration. These expressions agree on overlaps. Equivalently, lift the time-changed path to~$\mathbb R\times(0,L)$ with the root abscissa in~$[0,1)$. The endpoint for winding~$j$ is the translate of this root by~$(j,0)$. The local coordinates differ only by translations, so the occupation density and its area factor agree across a change of lift. Integrating the root abscissa over one period counts every choice of root once. The change of root retains the orientation, so we compute each signed winding separately. The horizontal heat kernel at displacement~$j$ and the vertical Dirichlet heat trace give
\begin{equation*}
 \int_0^\infty\frac{e^{-j^2/(2t)}}{\sqrt{2\pi t}}
       \sum_{l\ge1}e^{-\pi^2l^2t/(2L^2)}\,\frac{\dd t}{t}
 =\frac1{|j|}\sum_{l\ge1}e^{-\pi |j|l/L}.
\end{equation*}
This is~\eqref{eq:ann-mass}.
\end{proof}

\begin{proof}[Proof of Theorem~\ref{thm:flux}]
By~\eqref{eq:char}--\eqref{eq:ann-mass} and expansion of the logarithms,
\begin{equation}\label{eq:prod}
 \phi_\delta(t)\longrightarrow\phi(t)
 =\cos(t/2)\prod_{l\ge1}
 \frac{1+2q^l\cos t+q^{2l}}{(1+q^l)^2}
 =\sum_{h\in\mathbb Z+1/2} p(h)e^{\ii ht}.
\end{equation}
The last equality is the Jacobi triple product. Fourier inversion gives pointwise convergence of the probabilities. Their limit sums to one, giving total variation convergence.
\end{proof}

\section{Recoloring and Brownian bridges}\label{sec:recolour}

Kenyon~\cite[Section~9]{K} and Ghodratipour and Rouhani~\cite[Section~3]{GR} computed generating functions for the number of noncontractible double-dimer loops on square-lattice cylinders. Here we retain both single matching fluxes. This permits conditioning on any fixed pair of sectors before taking the mesh limit. At equal heights the signs sum to zero, but both an empty and a nonempty family of separating loops have positive limiting probability.

In this calculation for the unmarked annulus, abbreviate the number~$K_\delta$ of discrete essential loops to~$K$. Write~$\sigma_1,\ldots,\sigma_K\in\{-1,1\}$ for the winding numbers of the essential loops about the hole point, ordered from outside to inside. Use subscripts~$1,2$ for the two copies of~$X_\delta$. Put~$U=X_1+X_2$. By Section~\ref{sec:holes-model},~$D=X_1-X_2=\sum_j\sigma_j$. Denote the free pair law by~$\PP$ and its conditioning on~$(X_1,X_2)=(h_1,h_2)$ by~$\PP_{h_1,h_2}$ or~$\PP_h$. Theorem~\ref{thm:flux} ensures that the conditioning has positive probability at sufficiently fine meshes.

\begin{theorem}[Essential loops at fixed heights]\label{thm:count}
Condition on~$X_1=h_1$, $X_2=h_2$ for fixed~$h_i\in\mathbb Z+1/2$. Let~$n=h_1-h_2$ and~$a=\sqrt{\pi/2}$. On a Brownian bridge of duration~$L$ from~$0$ to~$an$, start at time zero and record a sign at each first displacement of~$+a$ or~$-a$ from the most recently recorded position. Stop when no further such displacement is completed. Then~$(K,\sigma_1,\ldots,\sigma_K)$ converges in total variation to the length and word of this record.

For~$h_1=h_2$ only even counts occur, every even count has positive limiting probability, and
\begin{equation}\label{eq:empty}
 \lim_{\delta\downarrow0}\PP_{h_1,h_1}(K=0)
 =\prod_{j\ge1}(1-q^{2j})(1-q^{2j-1})^2\in(0,1).
\end{equation}
\end{theorem}

The limiting word is already present in the continuum exploration of Aru, Lupu and Sep\'ulveda~\cite[Section~4.1, proof of Lemma~4.2]{ALS}. Their successive label increments have size~$2\lambda=a$, their terminal label is~$an$, and the extremal distance between the two boundary components is~$L$. Our argument derives the count and the ordered signs directly from the single matching sector law. It does not require convergence of the discrete curves.

The proof for the full overlay uses only the sector law and the following recoloring identity. We transfer the result to the marked annulus later, in the proof of Corollary~\ref{cor:annulus}.
Given the uncolored superposition including doubled edges,~$U$ is fixed and the assignments on distinct loops are independent fair choices. This is because the product of the two matching weights is unchanged. In particular
\begin{equation}\label{eq:transform}
 \E[e^{\ii sU}(\cos v)^K]=\phi_\delta(s+v)\phi_\delta(s-v).
\end{equation}
The signs conditionally on~$U,K,D$ are uniform over words of length~$K$ and sum~$D$, independently of the geometry. Conditioning on~$D$ at fixed~$U,K$ therefore preserves the uncolored law.

\begin{proof}[Proof of Theorem~\ref{thm:count}]
The joint law of~$(U,D)$ converges in total variation to probabilities proportional to
\begin{equation*}
 \mathbf 1_{\{u+d\ \mathrm{odd}\}} q^{(u^2+d^2)/4}.
\end{equation*}
Let~$S_0=0$ and let~$S_k$ be the sum of~$k$ independent fair signs for~$k\ge1$. Then~$\E S_k^2=k$ and~$\E S_k^4=3k^2-2k\le3k^2$. The contribution to the second moment from~$\{S_k^2<k/2\}$ is at most~$k/2$. By Cauchy--Schwarz on the complement,~$\PP(|S_k|\ge\sqrt{k/2})\ge1/12$. Conditional on~$K=k$ under the free law,~$D$ has this sign-sum law. Consequently~$\PP(K\ge m)\le12\PP(|D|\ge\sqrt{m/2})$ for~$m\ge1$.

This gives tightness of~$(U,K)$. In each subsequential limit,~\eqref{eq:transform} determines the power series in~$\cos v$ for each Fourier coefficient in~$s$. These series determine all masses of~$(U,K)$. On a countable discrete space this proves total variation convergence, which extends to the signs and~$D$ by the same conditional sign law at each mesh.

Here is the identification. Write~$g_L$ for the one-dimensional Gaussian density of variance~$L$, let~$\nu$ be the first exit time law from~$(-a,a)$ starting at zero, and let~$g_s^0$ be the killed transition density from zero to zero in this interval. Set
\begin{equation*}
 b_k^*=\int_{[0,L)}g_{L-t}^0\,\nu^{*k}(\dd t),\qquad
 \nu^{*0}=\delta_0 .
\end{equation*}
By symmetry of the exit side and the strong Markov property,
\begin{equation}\label{eq:exit}
 g_L(ad)=\sum_{k\ge0}b_k^*\,\PP(S_k=d)
       =g_L(0)q^{d^2/4}\qquad(d\in\mathbb Z).
\end{equation}
Indeed, under the bridge to~$ad$, after the last completed move the residual displacement has absolute value strictly less than~$a$. A first hit of the terminal level exactly at the terminal time has probability zero by time reversal and immediate oscillation. Only words ending at~$d$ can contribute. For each such word the bridge density at the last move, followed by survival in the interval about~$ad$, gives~$2^{-k}b_k^*/g_L(ad)$. This follows first for the last move before~$L-\varepsilon$ by the bridge Markov property, then by monotone convergence. Finiteness of the number of moves follows from uniform continuity.

Summing~\eqref{eq:exit} over all~$d$ of parity opposite to~$u$ gives~$\sum_{k:\,k+u\ {\rm odd}}b_k^*=\sum_{d:\,d+u\ {\rm odd}}g_L(ad)<\infty$ by nonnegativity and the parity of~$S_k$. Thus mixing~$S_k$ with weights proportional to~$b_k^*$ on~$k+u$ odd gives the limiting conditional law of~$D$ given~$U=u$. This mixing distribution is unique since its probability generating function is known at every~$\cos v$. Conditioning further on~$D=n$ proves the bridge assertion and gives the explicit probabilities
\begin{equation}\label{eq:count}
 \lim_{\delta\downarrow0}\PP_{h_1,h_2}(K=k)
 =\frac{b_k^*}{g_L(an)}\,2^{-k}\binom{k}{(k+n)/2}.
\end{equation}
Here a binomial coefficient with invalid lower index is zero. The killed density is strictly positive for positive times and each of~$k\ge1$ successive exits can occur in less than~$L/(2k)$ with positive probability. Hence~$b_k^*>0$ for every~$k$, including~$b_0^*=g_L^0$. When~$n=0$, evaluating the Fourier series in~\eqref{eq:exit} at~$\pi/2$ gives
$b_0^*/g_L(0)=\sum_{d\in\mathbb Z}(-1)^d q^{d^2}$.
The Jacobi triple product gives~\eqref{eq:empty}.
\end{proof}

\paragraph{Equal heights.}
Equation~\eqref{eq:empty} distinguishes the full limit at equal heights from the annular ensemble obtained by conditioning the soup to have no separating cluster~\cite[Section~3.1]{SWW}. In that ensemble all loops are contractible, including all descendants inserted by nesting. Here every essential loop has diameter bounded below by the diameter of a fixed disk in the hole. Under global matching to an interior ensemble, such loops must be matched for sufficiently small matching error. Absolute winding about the disk center agrees for close paired curves by straight-line homotopy. The count thus passes to the limit, where it is even at equal heights and is positive with positive probability. Theorem~\ref{thm:chambers}\clauseref{ch:fixed} describes precisely where the conditioned soup law enters.

\paragraph{Other annular conditionings.}
For~$8/3<\kappa\le4$, Ang, Remy and Sun~\cite[Theorem~1.9 and Corollary~1.10]{ARS} compute the generating function of the number of noncontractible loops for an annular law obtained by selecting a loop surrounding the origin in a nested disk ensemble with counting measure and conditioning on the resulting modulus. For a prescribed number of surrounding loops, Gwynne, Miller and Qian~\cite[Theorem~1.2]{GMQ} construct an annular law for~$4<\kappa<8$. For a prescribed count~$k$ and~$8/3<\kappa\le4$, Holden, Liu and Sun~\cite{HLS} announced a construction using the~$(k+1)$st loop surrounding the origin, counted from outside. Corollary~\ref{cor:annulus} takes the limit of the discrete contours given~$K_\delta=k$, both at fixed height difference and with only the count prescribed. We use no identification with the laws obtained by selecting a disk loop.

\section{The mean current under a twist}\label{sec:current}

The mean occupation of a single edge involves an inverse entry at the scale of the mesh. Taking a difference between two twists cancels the singular term. We compute the resulting current for use in Section~\ref{sec:variance}.
Let~$J$ be positive rotation by~$\pi/2$. For a chosen edge~$e$ abbreviate its unit tangent~$t_e$ and left normal~$n_e$ to~$\tau$ and~$\nu=J\tau$. A lifted section of holonomy~$z$ satisfies~$f(x+1,y)=z f(x,y)$ in cylinder coordinates by our white-to-black convention. The kernel source transforms with the inverse factor. For unit~$z\ne1$ let~$G_{D,z},G_{N,z}$ denote the Dirichlet and Neumann inverses of~$-\Delta$ with this holonomy, defined by conformal transport from the cylinder. There is no Neumann constant mode. Write~$[H]=H_z-H_{z'}$ for two fixed such holonomies, using the same local lift for both variables near the diagonal. The continuum kernel differences are smooth there.

\begin{lemma}\label{lem:inverse}
Let~$(P_e^z,Q_e^z)$ be column~$e$ of~$\mathcal K(z)^{-1}$ in a trivialization near the midpoint~$w=w_e$. For its primal neighbors~$v$ and dual neighbors~$f$, uniformly on compact subsets,
\begin{align}
 [P_e](v)&=|e|\,\partial_{2,\tau}[G_N](w,w)+o(\delta),\label{eq:P}\\
 [Q_e](f)&=|e|\,\partial_{2,\nu}[G_D](w,w)+o(\delta).\label{eq:ann-Q}
\end{align}
The derivatives act on the source before diagonal evaluation.
\end{lemma}

\begin{proof}
Write~$G_{\delta,z}=L_\delta(z)^{-1}$. In a flat chart at the source, denoting the left and right faces by~$f_+,f_-$, the incidence equations give
\begin{equation}\label{eq:col}
 Q_e^z(b)=c_e^{-1}\big(G_{\delta,z}(b,f_+)-G_{\delta,z}(b,f_-)\big),
 \qquad Cd(z)P_e^z=\mathbf e_e-d_*(z)Q_e^z.
\end{equation}

\emph{Convergence off the diagonal.}
The dual kernel converges on compact pairs of lifts whose projections stay a positive distance apart to~$G_{D,z}$. Indeed with the generator of Section~\ref{sec:mass}, this inverse is one half the time integral of the transition density with a phase for the winding of the path, killed at exit. The factor is one half because the generator is~$-(2\mu)^{-1}L_\delta(z)$. The phase equals~$z^j$ for a lift ending~$j$ translates beyond the chosen target lift, by the semigroup expansion. For endpoints~$b,b'$ the weight up to a time~$ut$, $0<u<1$, in Section~\ref{sec:wind} becomes
\begin{equation*}
 p_{(1-u)t}(X_{ut},b')/p_t(b,b').
\end{equation*}
On compact positive time intervals and compact sets of endpoints the denominator is bounded below by the locally uniform heat kernel limit. Apply the same argument with the endpoints exchanged after reversing time. This proves bridge convergence for distinct endpoints as well. The annular restriction then follows as in Lemma~\ref{lem:mass}. The lift index stabilizes for surviving paths. For endpoints at distance at least~$d>0$ the density near zero in time is bounded by~$C_d(t+\delta^2)$ by halfway splitting and the fourth moment bound, since displacement at least~$d/2$ is required on one half. For large times survival has a uniform exponential tail by the whole-plane walk limit in a fixed containing box and the Markov property at unit times. Use the heat bound at time one to control the remaining density. The limiting integral is the Dirichlet inverse with the prescribed lift rule by the killed Brownian semigroup. The conformal time change in this occupation integral cancels the area Jacobian.

\emph{Removal of the singularity.}
In a disk inside a flat chart,~$[G_\delta]$ is harmonic separately in both variables even at coincident sites, since the point sources cancel. For sources in a smaller disk the maximum principle on an intermediate circle bounds the difference by the separated estimate. Apply interior compactness and convergence of divided edge differences for harmonic functions~\cite[Proposition~3.1]{CS} to both variables. Apply these estimates to the real and imaginary parts in the fixed chart, taking convergent subsequences of edge directions. A first divided difference is locally bounded by the interior gradient estimate and harmonic in the other variable, so the argument applies also to mixed differences. The off-diagonal limits identify the continuous extensions. Away from the diagonal this reasoning applies to each kernel separately. Since~$|e^*|/c_e=|e|$, this proves~\eqref{eq:ann-Q}.

\emph{The primal component.}
For a source~$w$ the continuum functions
\begin{equation*}
 P(b)=\partial_{2,\tau}G_{N,z}(b,w),\qquad
 Q(b)=\partial_{2,\nu}G_{D,z}(b,w)
\end{equation*}
satisfy~$\nabla P=J\nabla Q$ off~$w$. Indeed, let~$T_z$ be the Green kernel of the flat torus of periods~$1,2\ii L$ with holonomies~$z,1$, written as a function of the difference. With~$S$ reflection in the horizontal axis, reflection and uniqueness on the cylinder give
\begin{equation}\label{eq:images}
 G_{N,z}(b,w)=T_z(b-w)+T_z(b-Sw),\qquad
 G_{D,z}(b,w)=T_z(b-w)-T_z(b-Sw).
\end{equation}
The Hessian~$H$ of~$T_z$ off its poles is traceless, so~$JHJ=H$, and~$SJ=-JS$. Differentiation proves the relation. Conformal pullback preserves it since conformal differentials commute with~$J$.

For clarity, take any sequence of sources and tangents converging in an interior disk. Away from the limiting source,~\eqref{eq:col} and convergence of mixed differences show that the edge increments of~$P_e^z/|e|$ equal the increments of the indicated continuum~$P$ up to~$o(\delta)$, uniformly on compact lifted paths. Here the continuum source and tangent may be taken at their current values. Integrate first on a fixed polygonal circuit of winding one avoiding the source, approximated by primal paths of~$O(\delta^{-1})$ edges. Following the faces met by its segments gives such paths by the area and diameter bounds. The error in the sum tends to zero. Both increments around this circuit are~$z-1$ times the initial value. This determines the additive constant, and integration to other separated compact sets gives convergence there. Uniformity follows by taking converging sequences and using a common finite system of charts and paths. Finally the difference~$[P_e]/|e|$ is primal harmonic throughout the source disk by subtracting~\eqref{eq:col} and applying the transposed primal incidence. The maximum principle and interior compactness extend convergence across the source, proving~\eqref{eq:P}.
\end{proof}

\begin{lemma}\label{lem:flow}
For real~$t$ with~$z=-e^{\ii t}\ne1$ put~$m(t)=-\ii\phi'(t)/\phi(t)$. Weight a single matching by~$e^{\ii tX_\delta}/\phi_\delta(t)$ and put its mean occupation on the oriented white-to-black segments as a vector measure~$j_{\delta,t}$, with unit tangent times arclength. For two such parameters~$t,t'$ one has in the interior
\begin{equation}\label{eq:flow}
 J(j_{\delta,t}-j_{\delta,t'})\ \longrightarrow\
             (m(t)-m(t'))\nabla\omega\,\dd^2 b
\end{equation}
weakly against continuous compactly supported tests. The difference of the occupation coefficients on each half-edge of a compact set is~$O(\delta)$.
\end{lemma}

\begin{proof}
Differentiating the matching determinant with respect to a single weight gives the occupation coefficient~$\mathcal K(z)_{wb}\mathcal K(z)^{-1}_{bw}$. The product is gauge invariant. In a flat chart Lemma~\ref{lem:inverse} gives the individual bound. The two primal halves contribute to the difference of currents, tested at the midpoint,
\begin{equation*}
 c_e |e|^2(\tau\otimes\tau)\nabla_2[G_N](w,w)+o(\delta^2),
\end{equation*}
since both incidence and tangent reverse on the negative half. The dual halves similarly give~$c_e|e|^2(\nu\otimes\nu)\nabla_2[G_D](w,w)+o(\delta^2)$. Replacing a continuous test by its midpoint value has total error~$o(1)$ by the individual bound. Each tensor measure with atoms~$c_e|e|^2\tau\otimes\tau$ or~$c_e|e|^2\nu\otimes\nu$ tends to area times the identity. Indeed splitting each atom equally between the primal endpoints gives~$\mu_v I$ at each interior vertex by the primal star identity and its rotation. Thus the limiting current before rotation is the source gradient of~$[G_N+G_D]$ on the diagonal.

In cylinder coordinates this is the gradient in the second variable of~$2[T](b-w)$ at~$b=w$. It is constant and horizontal by translation invariance and vertical symmetry. Set~$z=e^{\ii\theta}$, $\theta=\pi+t$. To compute its horizontal coefficient expand~$2T_z$ in vertical Fourier modes of period~$2L$, with horizontal difference~$u=x_b-x_w$. The mode zero has slope~$-1/(L(1-z^{-1}))$ for~$0<u<1$ by its derivative jump at zero and quasiperiodicity. For mode~$l\ne0$ the coefficient is
\begin{equation*}
 \frac1L\sum_{j\in\mathbb Z} z^j
   \frac{e^{-\pi|l||u-j|/L}}{2\pi|l|/L}.
\end{equation*}
In the difference the term~$j=0$ cancels, permitting termwise differentiation near zero. Applying~$-\partial_u$ and summing the two signs of~$l$ gives the difference at~$t,t'$ of
\begin{equation*}
 \frac1{L(1-z^{-1})}
 -\frac{2\ii}{L}\sum_{j\ge1}\sin(j\theta)\frac{q^j}{1-q^j}
 =\frac1{2L}-\frac{\ii}{L}\frac{\phi'(t)}{\phi(t)}.
\end{equation*}
The equality follows by logarithmic differentiation of~\eqref{eq:prod}. Rotation takes the horizontal unit vector divided by~$L$ to~$\nabla(y/L)$. Pulling back the two gradients to~$A$ proves~\eqref{eq:flow}.
\end{proof}

\section{Currents in the unmarked annulus}\label{sec:variance}

We use the unscaled height~$H_\delta$ from Section~\ref{sec:holes-model}. Its values on the loop traces do not affect integrated tests.

We now derive a second-moment estimate that also detects the harmonic degree of freedom. For a smooth compactly supported real one-form~$\alpha$ put~$\alpha_{wb}=\int_{[w,b]}\alpha$ and~$\rho_\alpha=\curl\alpha=\partial_x\alpha_y-\partial_y\alpha_x$. For a single matching~$M$ put~$Z_\delta(\alpha)=\sum_{wb\in M}\alpha_{wb}-\E\sum_{wb\in M}\alpha_{wb}$. We use this notation also in the marked model. Write~$G_A$ for the ordinary Dirichlet inverse of~$-\Delta$, and define
\begin{equation*}
 \ell(\alpha)=\int_A\omega\rho_\alpha\,\dd^2 b
 =\frac1L\int_{\mathcal S_L}\alpha_x\,\dd x\,\dd y ,
 \qquad V=\sum_h h^2p(h).
\end{equation*}
In the second expression the form is transported to the cylinder. The signed double-dimer current tested against~$\alpha$ equals~$\langle H_\delta,\rho_\alpha\rangle$ by Stokes' formula.

\paragraph{The whole-plane inverse.}
Write~$K_\infty,T_\infty$ for the whole-plane incidence matrix and its two-sided inverse in Section~\ref{sec:plane-inverse}. The formula there for~$T_\infty(b,w_e)$ in terms of differences of the symmetric Green kernels~$g,g_*$ and the estimate~\eqref{eq:free} give
\begin{equation*}
 |T_\infty(b,w_e)|\le C\delta/(\delta+|b-w_e|).
\end{equation*}
At fixed separation the primal and dual entries~$T_\infty(b,w_e)/|e|$ (including the factor~$c_e^{-1}$ in the dual entry) converge to the source derivatives of the plane logarithmic kernel in directions~$\tau,\nu$, respectively, with error~$O(\delta)$. The tangent~$\tau$ here is distinct from the site factor~$\tau_b$ in~\eqref{eq:second}.

\begin{proposition}\label{prop:cov}
For compactly supported smooth forms~$\alpha,\beta$,
\begin{align}
 \lim_{\delta\downarrow0}\E Z_\delta(\alpha) Z_\delta(\beta)
 &=\frac1\pi\langle\rho_\alpha,G_A\rho_\beta\rangle+
     V\ell(\alpha)\ell(\beta),\label{eq:cov}\\
 \lim_{\delta\downarrow0}\E[Z_\delta(\alpha)\mathbf1_{\{X_\delta=h\}}]
 &=h p(h)\ell(\alpha).\label{eq:mean}
\end{align}
\end{proposition}

\begin{proof}
Use the actual Kasteleyn matrix~$K_0=\mathcal K(-1)$ and its inverse~$T$. We first justify the passage from separated entries to covariance. For white rows indexed by~$w$ put~$B_\alpha(w,b)=K_0(w,b)\alpha_{wb}$ and similarly use the product of the two integrals for~$B_{\alpha\beta}$. Logarithmic differentiation gives
\begin{equation}\label{eq:hessian}
 \Tr B_{\alpha\beta}T-\Tr B_\alpha T B_\beta T .
\end{equation}
The bilinear form vanishes if the second argument is an exact compactly supported differential. More precisely for a single entry in the first argument it vanishes too, since the sum on a matching of a gradient is deterministic. Algebraically this is~$T(K_0g_B-g_WK_0)T=g_BT-Tg_W$ for compactly supported~$g$, where~$g_B,g_W$ denote diagonal multiplication by~$g$ on black and white sites, respectively. This proof also works for the whole-plane incidence inverse~$T_\infty$.

On each compact set the inverse entries are bounded by~$C\delta/(\delta+|b-w|)$. For the annulus subtract the whole-plane column in a fixed trivializing disk about its source. The difference has harmonic components there and is~$O(\delta)$ at fixed separation by the off-diagonal proof of Lemma~\ref{lem:inverse} and the estimate for~$T_\infty$. Apply the maximum principle and a finite covering. On separated pairs in local lifts the leading entries divided by source edge length are the two source derivatives of~$G_{N,-1}$ and~$G_{D,-1}$ from that same proof.

For each first row~$w$ subtract from~$\beta$ the gradient of a smooth compactly supported function equal near~$w$ to~$\beta(w)\cdot(b-w)$, with a uniform buffer and smooth bounds. Specifically, in row~$w$ use~$g_w(b)=\chi(b)\beta(w)\cdot(b-w)$ with a common compact cutoff equal to one near the first support. This is a separate gradient subtraction in each row. In the continuum, the action in the second argument at each fixed first point kills this gradient since the curl in the second variable is zero. The first trace now costs~$O(\delta)$ in total. In the second trace the modified integral on a half-edge near~$w'$ is bounded by~$C\delta(|w-w'|+\delta)$. The inverse bound and diamond packing give an~$O(\eta+\delta)$ total contribution from~$|w-w'|\le\eta$. Hence the off-diagonal continuum kernel determines the answer with this subtraction. In particular one may identify it with a candidate form vanishing on gradients and having the same off-diagonal kernel, provided that its singularity is a principal value of order~$|b-b'|^{-2}$ plus a diagonal multiplication term. Indeed the same subtraction kills the diagonal term and makes the principal value absolutely integrable. This applies to the mixed derivatives of the logarithmic Green kernel by integration by parts outside a disk and Taylor expansion on its circle.

\emph{The separated kernel.}
Work on the cylinder. The calculation transports conformally since at each argument the form and a gradient each acquire the conformal scale factor, their product absorbing the area Jacobian, and rotations commute with~$J$. For~$k=i,j$ let~$b_k=w_{e_k}$, write~$\tau_k=t_{e_k}$, $\nu_k=n_{e_k}$, and put~$\alpha_k=\alpha(b_k)$, $\beta_k=\beta(b_k)$. Write~$C_{ij}=\nabla_2G_{N,-1}(b_i,b_j)$ and~$E_{ij}=\nabla_2G_{D,-1}(b_i,b_j)$. In a common choice of lifts, the leading kernel of~$B_\alpha T$ at two separated white sites is
\begin{equation*}
 |e_i^*||e_j|\big((\alpha_i\cdot\tau_i)(C_{ij}\cdot\tau_j)
              +(\alpha_i\cdot\nu_i)(E_{ij}\cdot\nu_j)\big)
\end{equation*}
in the original coordinates. Products around a cycle cancel the gauge factors. Applying the tensor averaging of Lemma~\ref{lem:flow} in both variables to the negative second trace gives
\begin{align*}
 &-(\beta_j\cdot C_{ij})(\alpha_i\cdot C_{ji})
  -(\beta_j\cdot E_{ij})(\alpha_i\cdot E_{ji})\\
 &\quad +(J\beta_j\cdot C_{ij})(J\alpha_i\cdot E_{ji})
         +(J\beta_j\cdot E_{ij})(J\alpha_i\cdot C_{ji}).
\end{align*}
All averaging on separated sets follows first for product tests and then by uniform approximation. For~$T_-=T_{-1}$ in~\eqref{eq:images}, define
\begin{equation*}
 M(u)=2\begin{pmatrix}
 (T_{-,x})^2-(T_{-,y})^2&2T_{-,x}T_{-,y}\\
 2T_{-,x}T_{-,y}&(T_{-,y})^2-(T_{-,x})^2
 \end{pmatrix}(u).
\end{equation*}
Using~\eqref{eq:images} and evenness of~$T_-$ under each coordinate reflection, the displayed bilinear expression becomes
\begin{equation}\label{eq:matrixM}
 \alpha_i^{\mathsf T}
 \big(M(b_i-b_j)+M(b_i-Sb_j)S\big)\beta_j .
\end{equation}

Let~$T_+$ be the mean-zero ordinary torus Green function and~$H_+$ its Hessian. The traceless part of~$H_+/\pi$ differs from~$M$ by a constant diagonal traceless matrix. Indeed the complex number consisting of the first entry minus~$\ii$ times the off-diagonal entry of~$M$ is~$2(T_{-,x}-\ii T_{-,y})^2$. This is periodic and meromorphic. The corresponding expression for the traceless Hessian divided by~$\pi$ is~$2\partial_z^2 T_+/\pi$, where~$\partial_z=(\partial_x-\ii\partial_y)/2$. The Laplacian of~$T_+$ is constant off the pole, so this is holomorphic there as well. Both principal parts are~$1/(2\pi^2 z^2)$ by evenness and the common singularity~$-(2\pi)^{-1}\log|z|$. Their difference is constant by compactness and real by reflection.

The ordinary cylinder Dirichlet kernel is~$T_+(b_i-b_j)-T_+(b_i-Sb_j)$. Taking the mixed derivatives rotated at each end for~$\pi^{-1}\langle\rho_\alpha,G_A\rho_\beta\rangle$ gives~\eqref{eq:matrixM} with~$M$ replaced by~$-JH_+J^{\mathsf T}/\pi$. Since~$\Tr H_+$ is constant off the pole, the two expressions differ only by a constant horizontal-horizontal entry, because~$I+S$ projects to twice the horizontal direction.

To evaluate this constant take distinct heights~$y_i,y_j$ and integrate in horizontal difference over one period. The Fourier coefficient of~$T_-$ at~$p\in2\pi(\mathbb Z+1/2)$ is
\begin{equation*}
 \frac{\cosh(|p|(L-|y|))}{2|p|\sinh(|p|L)}\qquad (|y|\le L).
\end{equation*}
This solves the one-dimensional Green equation with a unit jump of negative derivative. By orthogonality the mean of~$M_{11}$ is~$\frac12\sum_p\sinh^{-2}(|p|L)$. There are two terms in~\eqref{eq:matrixM}. The ordinary Dirichlet contribution has horizontal mean~$-1/(\pi L)$ by the mixed vertical derivative of~$\min(y_i,y_j)-y_iy_j/L$. The difference is exactly
\begin{equation*}
 \frac1{\pi L}+\sum_p\sinh^{-2}(|p|L)=\frac{V}{L^2}.
\end{equation*}
Indeed Poisson summation in~\eqref{eq:flux} gives~$\phi(t)$ proportional to
$e^{-Lt^2/(2\pi)}\sum_{j\in\mathbb Z}(-1)^j e^{-2\pi Lj^2+2Ljt}$.
The negative second logarithmic derivative at zero, using the triple product, is~$L/\pi+8L^2\sum_{l\ge1}r_l/(1-r_l)^2$ with~$r_l=e^{-2\pi L(2l-1)}$. This proves~\eqref{eq:cov} by the subtraction argument.

For~\eqref{eq:mean}, Lemma~\ref{lem:flow} with~$t'=0$ gives
$\E[Z_\delta(\alpha)e^{\ii t X_\delta}]\to-\ii\phi'(t)\ell(\alpha)$
away from the zeros of~$\phi$. The second moments are bounded by~\eqref{eq:cov}, so dominated Fourier inversion gives the claimed limit.
\end{proof}

\section{Root labels and missing rows}\label{roots}
We now work in the marked model for any~$g\ge1$, including a marked annulus. Use~$d,d_*,C$ as in~\eqref{eq:K}, with zero at~$o$ in~$d$ and on all complementary faces in~$d_*$. Write~$R=\{r_1,\ldots,r_g\}$ for the deleted rows. The signed matrix is
\begin{equation*}
 K=[Cd,d_*]_{E\setminus R}.
\end{equation*}
One way to verify its signs is to restore the complementary face centers in the holes and all the white sites. On the sphere delete the exterior face center and~$o$. The usual incidence signing is Kasteleyn by the corner rule. Prescribe each restored face center to take its specified midpoint. Expansion along these entries gives~$K$ up to a constant sign and weight. The restored edges can be drawn inside the corresponding holes.

Wire all complementary faces together in the dual network with conductances~$c_e^{-1}$, retaining the label of every exit. Write~$T$ for the spanning tree law with weights proportional to products of conductances. Split the root back into faces, producing a forest. The dual allocation of a matching assigns to each retained face the outgoing dual arrow through its matched white midpoint. For~$1\le i\le g$ let~$f_i$ be the retained face next to~$r_i$ and~$r_i^*$ the dual arrow from hole~$i$ through~$r_i$ to~$f_i$. Set~$R^*=\{r_i^*:1\le i\le g\}$. For~$0\le j\le g$ write~$\omega_j^\delta(x)$ for the probability that the dual walk from~$x$ exits at boundary component~$j$. Let~$\mathcal A_{\rm root}$ require that the arrows from~$i$ to the exit label of~$f_i$, for~$1\le i\le g$, lead to zero with no cycle.

\begin{lemma}\label{forest}
The dual allocation of a matching has law~$T$ given~$\mathcal A_{\rm root}$. Adding~$R^*$ makes a dual tree. Its complementary primal tree is directed to~$o$. With $p_i=\omega_0^\delta(f_i)$,
\begin{equation*}
 \PP_T(\mathcal A_{\rm root})=\det(\delta_{ij}-\omega_j^\delta(f_i))_{i,j=1}^g
 \asymp\prod_i p_i>0 .
\end{equation*} For all sufficiently small meshes the constants in the last comparison depend only on~$\Om$ and the angle bound and not on the marks.
\end{lemma}
\begin{proof}
On the restored graph direct the edge chosen at each black site away from that site. Every primal or dual vertex has one outgoing arrow except the two roots~$o$ and face zero. No directed cycle can occur. Indeed the two roots are incident and may be joined across their common corner without crossing a cycle. On the side of a cycle away from both roots there is a vertex of the other type, for example the endpoint on that side of a crossing edge. Following its arrows there would produce a strictly smaller cycle, contrary to finiteness. Hence we obtain complementary trees, with prescribed outgoing edges at the holes. Conversely the complement of any such dual tree is a primal tree by planar duality. Orienting both towards their roots specifies all pairs, since every midpoint then receives one arrow. After removing the prescribed dual arrows the split forest has precisely the stated condition. Conversely that condition means that after restoring them all paths lead to face zero. Each remaining allocation has the product of the dual conductances as weight up to the common factor~$\prod_{e\notin R}c_e$. To compute its normalization let~$L_*$ be the retained dual Dirichlet matrix, $(J_{\rm exit})_{xj}$ the total conductance from~$x$ to component~$j>0$, and~$B_{ix}=\ind_{\{x=f_i\}}$. With a unit outgoing jump at each hole the directed matrix-tree theorem and block elimination give
\begin{equation*}
 \det\begin{pmatrix}L_*&-J_{\rm exit}\\-B&I_g\end{pmatrix}
   =\det L_*\,\det(I_g-BL_*^{-1}J_{\rm exit}).
\end{equation*}
The first factor counts the wired trees with their weights. The columns of~$L_*^{-1}J_{\rm exit}$ are the exit probabilities. Dividing by the first factor gives the claimed formula. The same argument applies after contracting prescribed tree edges or grounding prescribed wired branches with their attachment labels.

The determinant expands into rooted trees on the labels with transition weights~$\omega_j^\delta(f_i)$, $j\ne i$. The star into zero gives the lower bound. Put~$h_i=1-\omega_i^\delta$. To leave for any other component the walk must reach a fixed compact separating contour. On its mesh neighborhood~$\omega_0^\delta$ is bounded below by following finitely many tubes to the exterior. Thus~$h_i(f_i)\le C p_i$, which gives the upper bound. Connectivity of the face graph gives strict positivity.
\end{proof}

\paragraph{One hole.}
For~$g=1$ the event~$\mathcal A_{\rm root}$ is precisely the event that the branch from~$f_1$ exits at the outer boundary. Its probability is~$p_1$, and dividing the sole row of the label matrix by~$p_1$ gives~$[1]$. In this case the marked inverse below still has a missing row. The annular character~\eqref{eq:char} used the full matrix and will not be used for this model.

\paragraph{Walk estimates.}
We use the isotropic walk convergence, circuit escape bound and interior estimates of~\cite[Sections~2--3]{CS} and~Sections~\ref{sec:wind} and~\ref{sec:stopped}. In particular the chance of moving distance~$t$ before absorption from distance~$s$ of a boundary component is at most~$C((s+\delta)/t)^\beta$ for~$t$ below a fixed fraction of its diameter. A circuit about a nearest point of the component at an intermediate scale forces intersection, since the same connected component extends beyond the circuit. The constants persist under dilations. Stopped convergence follows by coupling unrestricted walks, stopping first on inner compact sets and applying this bound to the tails. This also gives convergence of label probabilities. For the dual Dirichlet Green matrix
$G^\delta=(d_*^{\mathsf T} C^{-1} d_*)^{-1}$
subtract the whole-plane fundamental solution and solve for the harmonic correction by stopping. The expansion of~\cite[Theorem~2.5]{CS} gives convergence to the positive Dirichlet Green function~$G$ with logarithmic coefficient~$1/(2\pi)$. Convergence on separated compact sets includes first differences divided by edge length, by interior harmonic compactness in each variable, successively for mixed differences.

\paragraph{Boundary charts.}
We will use a simply connected polygon coinciding locally with the given domain at a boundary point. Here are details of this convention. Choose a short boundary subarc containing the point in its relative interior. Close it by an interior crosscut in a contractible strip of a slightly larger subarc avoiding all other components. Its ends can be chosen on straight nearest-point accesses in small neighborhoods of the two ends of the subarc. Such contacts are dense by taking interior points tending to the boundary and their nearest points. Moving the interior points partway along their radii makes the contacts unique. Join the two accesses by a simple polygonal arc in the strip, shortening them if necessary. Approximate the compact part on primal edges along the faces it meets. At the ends use nearest segments to the moving boundary, stopping at the first boundary vertex along the approximating paths. The contact vertices tend to the chosen ends since every compact initial part lies inside. Erasing repetitions preserves uniform path approximation up to parametrization, since a simple limiting arc has a uniformly continuous inverse. Together with the corresponding boundary subarc this gives a primal polygon~$P_\delta$ tending in boundary parametrization to a Jordan domain~$P$. The selected side excludes all other components, by winding stability at the hole points. In a sufficiently small fixed neighborhood of the given point it coincides with the original region, including all incident faces away from the artificial cut. This follows from convergence of the complementary boundary subarc and separation from the crosscut.

Use a conformal coordinate~$\zeta$ in~$P$ sending the contact to zero and the domain locally to the upper half-plane. The chart extends homeomorphically over the boundary and can be extended topologically across it. For any fixed chart window we use this extension on approximants. In a conformal circular uniformization of~$\Om$ the transition across this boundary interval is analytic with nonzero derivative by reflection. In particular compact subwindows of the form~$\zeta/r\in K\Subset\mathbb H$ have physical scales comparable, within a fixed connected enlargement of~$K$, to~$r|(\zeta^{-1})'(\mathrm i r)|$ by distortion. Throughout, the mesh limit comes first for every fixed~$r$.

\section{The marked inverse and the law of currents}\label{curr}
Extract a subsequence with marked points tending to~$p_0^*,\ldots,p_g^*$. Let~$\partial_i$ denote inward differentiation at~$p_i^*$ in a boundary chart. Only ratios with the same differentiation occur. In addition to the inner harmonic measures of~\eqref{eq:shifted-field}, use~$\omega_0=1-\sum_{j=1}^g\omega_j$ for the outer boundary.

\begin{lemma}\label{ratio}
For~$i>0$ let~$u^\delta$ be uniformly bounded and harmonic locally near~$p_i^*$ on the retained dual network with zero exit values there, with interior limit~$u$. Then
\begin{equation*}
 \frac{u^\delta(f_i)}{p_i}\ \longrightarrow\
 \frac{\partial_i u}{\partial_i\omega_0}.
\end{equation*}
The assertion for Green functions with pole in a separated compact set uses only local boundedness in a fixed patch about the mark.
\end{lemma}
\begin{proof}
Use the polygon~$P_\delta$ above and a fixed interior normalization site~$v_\delta\to v$. For its killed dual Green matrix~$G_P^\delta$ the ratio
\begin{equation*}
 \Pi_\delta(z)=G_P^\delta(f_i,z)/G_P^\delta(f_i,v_\delta)
\end{equation*}
is the Poisson kernel for the specified exit edge, normalized at~$v_\delta$. The edge weight cancels. We give the argument following~\cite[Theorem~3.13]{CS} to allow for the convention on polygonal domains. The boundary sites of the dual walk are the split exterior neighbors, one per exit. Its physical exit arcs end at the crossing midpoints. We seek the normalized kernel~$\Pi=\partial_iG_P(\cdot,p_i^*)/\partial_iG_P(v,p_i^*)$.

For clarity one can obtain the required boundary bound directly. Harnack gives boundedness on compact subsets. If values away from the mark were unbounded there would be paths of at least these values to the marked exit by the maximum principle. They would have to stay in vanishing boundary layers. In closed disk coordinates of~$P$ centered at~$v$, extended by a homeomorphism outside, a subsequence of these paths crosses a fixed angular interval in that layer. A walk from~$v_\delta$ has probability bounded below to exit through a smaller intervening arc, staying angularly in the interval after first crossing a fixed inner buffer around this arc. Indeed one can follow a fixed interior tube to a point very close to the arc and use the circuit bound for the remaining displacement. Such a walk must cross the high path. To see this, take the subpath between the two angular sides, and close the rectangle by a fixed inner and a fixed outer radius. The walk can be extended from its exit midpoint through the complementary side to this outer radius within the angular interval. To justify the extension, follow the outside of the approximating boundary arc in the interval to an exterior access. Such an access exists by a radial segment from outside to its first boundary hit in the extended chart. The boundary parametrizations converge uniformly, so the intervening subarc stays inside the interval if both contacts are in a smaller arc. Use an arbitrarily close exterior parallel path on the discrete polygon. The interior part must therefore meet a high vertex by planarity, contradicting normalization by optional stopping. The circuit bound now gives uniform vanishing at boundary points away from the mark. Positive harmonic compactness and the Poisson representation on the disk identify the limit. This argument also explains the boundary order hypothesis.

Take a smooth plane cutoff~$\chi$ equal to one near the mark and supported strictly in the common patch. Write~$\Delta_+$ for the positive unnormalized dual Laplacian with full edge conductances~$a_{zy}$. Extend~$u^\delta$ by zero on exit neighbors. Green inversion gives
\begin{equation*}
 \frac{u^\delta(f_i)}{G_P^\delta(f_i,v_\delta)}
 =\sum_z \Pi_\delta(z)
 \left[u^\delta(z)\Delta_+\chi(z)
 -\sum_{y\sim z}a_{zy}(\chi(y)-\chi(z))(u^\delta(y)-u^\delta(z))\right].
\end{equation*}
Here values of~$\chi$ at the full neighboring centers are used. In the transition region the sums of~$|\Delta_+\chi|$ and squared edge increments of~$\chi$ are bounded by the star identities. The local energy of~$u^\delta$ is bounded by testing its equation against the product of~$u^\delta$ and a squared larger cutoff, absorbing half the gradient term by Cauchy--Schwarz. Thus the contribution near the true boundary is uniformly small by the preceding vanishing of~$\Pi_\delta$, without an area assumption on that boundary. In the interior the star identities and convergence of first differences give
\begin{equation*}
 \int_P \Pi\,(-u\Delta\chi-2\nabla u\cdot\nabla\chi).
\end{equation*}
The trace of~$u$ is zero there by the circuit bound. Reflection in the boundary chart gives finite local energy and the inward derivative. The integral equals~$\partial_i u/\partial_iG_P(v,p_i^*)$ by Green inversion of~$\chi u$ followed by differentiation in the chart. Equivalently, do this first in disk coordinates, using that the source is separated from the mark and integrable by the same energy bound. Divide by the formula for~$\omega_0^\delta$, whose limiting derivative is strictly positive. Green poles away from the patch give uniformly bounded values there by stopping on a separating interior circle.
\end{proof}

\paragraph{Separated columns.}
Orient~$r_i$ so that the left dual face is the hole. Let~$e$ be a bulk source with tangent~$\tau$ and left normal~$\nu$. Write~$(P_e,Q_e)$ for its inverse column and restore the missing rows with unknown right-hand sides~$t_i$. If~$b=\mathbf e_e+\sum_i t_i\mathbf e_{r_i}$, the full equations are
\begin{equation*}
 Q_e=G^\delta d_*^{\mathsf T} C^{-1} b,\qquad
 CdP_e=b-d_*Q_e,\qquad
 \langle d_*\omega_j^\delta,C^{-1} b\rangle=0\quad(1\le j\le g).
\end{equation*}
In the last formula the full boundary values are used in the differences. Indeed these harmonic gradients are orthogonal to the two blocks in the indicated weighted product, by telescoping and harmonicity. They are independent, and the codimension is~$g$ by Euler's formula. In particular, writing~$l=|e|$, $u_i=t_i p_i/(c_{r_i}l)$, one obtains
\begin{equation*}
 \sum_i\frac{\delta_{ij}-\omega_j^\delta(f_i)}{p_i}u_i
 =-\frac{d_*\omega_j^\delta(e)}{c_e l}.
\end{equation*}
The matrix with rows indexed by~$i$ is strictly diagonally dominant with diagonal excess one in every row. Lemma~\ref{ratio} applied to~$\delta_{ij}-\omega_j^\delta$ at mark~$i$ gives its limit and hence that of the~$u_i$, denoted~$u_i^0$. Uniformly on separated compact sets, with source~$y$,
\begin{equation*}
 Q_e(x)/l\ \longrightarrow\
 Q(x,y;\tau)=\partial_{\nu,y}G(x,y)
 -\sum_i u_i^0\,\frac{\partial_{i,z}G(x,z)|_{z=p_i^*}}{\partial_i\omega_0}.
\end{equation*}
The convergence includes interior first differences in~$x$. Away from the pole~$P_e/l$ converges to the harmonic conjugate~$P$ with~$\nabla P=J\nabla Q$, with the rotation~$J$ of Section~\ref{sec:current}. Indeed the increments agree to~$o(\delta)$ along each fixed compact polygonal path approximated by~$O(1/\delta)$ primal edges. Integration on generating circuits proves single-valuedness.

To check the additive constant take another nearest-point access to the outer boundary, away from the marked points and source, ending at a boundary vertex~$x_0^\delta$ in the approximation. For the counterclockwise outer arc from~$o$ to this vertex let~$H^\delta$ be its exit probability. Summing the second column equation along the arc as in~Lemma~\ref{lem:root} gives
\begin{equation*}
 P_e(x_0^\delta)/l=-d_*H^\delta(e)/(c_e l)+\sum_i u_i H^\delta(f_i)/p_i .
\end{equation*}
Exit positions converge by stopped walk convergence and the arc order assumption, since the endpoints have zero harmonic measure. The right side thus has the continuum value with the source difference replaced by~$\partial_\nu$ and the ratios by Lemma~\ref{ratio}. Near the access~$Q_e/l$ is uniformly bounded, by the separated bounds on a fixed inner contour and zero boundary values. Escape then bounds its size by~$C(s+\delta)^\beta$ at boundary distance~$s$. Along the nearest access the gradient bound and the direct bound in the last mesh layer give a total variation of~$P_e/l$ over terminal length~$h$ at most~$C(h+\delta)^\beta$ as in~Proposition~\ref{prop:sep}. Hence the arc formula fixes~$P$. It gives zero at~$p_0^*$ by shrinking the arc there, since the exit probabilities and their derivatives on compact sets and at the other components go to zero. Nearest contacts are dense, and~$P$ extends continuously there by reflection of~$Q$ in the outer boundary chart.

These formulas are covariant under a conformal change of variable. The source direction is pushed forward as a vector, the observation argument is scalar, the auxiliary boundary derivatives occur in ratios, and conjugacy with the zero at~$p_0^*$ is preserved. Subtracting the whole-plane column in a fixed disk about the pole and applying the maximum principle to both homogeneous components gives on each compact set
\begin{equation}\label{dec}
 |K^{-1}(x,w)|\le C\delta/(\delta+|x-w|).
\end{equation}

\begin{proposition}\label{currlaw}
On every sequence there is a further subsequence on which the centered single matching sums~$Z_\delta(\alpha)$ of Section~\ref{sec:variance}, for smooth real one-forms compactly supported in~$\Om$, converge jointly in moments and law to
\begin{equation*}
 \left\langle \pi^{-1/2}\Phi+\sum_{i=1}^g L_i\omega_i,\ \curl\alpha\right\rangle .
\end{equation*}
Here~$\Phi$ is the zero Dirichlet field and independently~$L$ has the law of~$N-\E N$, where
\begin{equation*}
 \PP(N=k)\ \propto\ \exp\{-\tfrac{\pi}{2}(k-e)^{\mathsf T} U(k-e)\},\qquad
 U=U_\Om,\qquad k\in\ZZ^g
\end{equation*}
for some~$e\in\RR^g$, with~$U_\Om$ as in~\eqref{eq:energy-matrix}. Thus~$N$ has masses~\eqref{eq:single-shift}. Changing the representative of~$e$ modulo~$\ZZ^g$ translates~$N$ by an integer vector and preserves~$N-\E N$. Reversing all height signs changes the class to~$-e$.
\end{proposition}

\begin{proof}
The following comparison uses the square-lattice theorem only at distinct points. We detail both the contact terms and the transport to that lattice.

\emph{Current cumulants.}
For a nonempty block~$I$ of tests put~$B_I(w,b)=K(w,b)\prod_{j\in I}\alpha_{j,wb}$. Logarithmic differentiation of the weighted determinant gives at order~$k\ge2$ the sum over ordered set partitions into~$m$ blocks of
\begin{equation*}
 \frac{(-1)^{m-1}}m\tr\prod_{l=1}^m(B_{I_l}K^{-1}).
\end{equation*}
For~$m=1$ the bound is~$O(\delta^{k-2})$. For~$m=2$ it is~$O(\delta^{k-2}\log(1/\delta))$. For~$m\ge3$ it is~$O(\delta^{k-m})$ by~\eqref{dec}. Indeed on a fixed box the majorant after taking out this power is a mesh area sum of products of~$(|x_j-x_{j+1}|+\delta)^{-1}$ around an~$m$-cycle. Spread the masses over disjoint balls of radius~$c\delta$ about the sites, using bounded overlap instead if necessary. The resulting integral is bounded by the product of inverse distances with a fixed constant. It is integrable by Young's convolution inequality with~$m$ factors in~$L^{m/(m-1)}$ on a larger ball. Thus diagonals can be discarded for~$k=m\ge3$.

For~$k=2$ subtract separately at every first row~$w$ from the second form the differential of~$\chi(z)\alpha_2(w)\cdot(z-w)$, where~$\chi$ is compactly supported and one near the first support. This leaves the row covariance unchanged since a gradient sums to a constant on matchings. The single trace is now~$O(\delta)$ in total and the factor~$O(|w-w'|+\delta)$ gained in the double trace makes the kernel integrable. This is the row subtraction of Section~\ref{sec:variance}.

For the singleton indexed by~$i$ write~$x_i=w_{e_i}$,~$c_i=c_{e_i}$ and evaluate the form~$\alpha_i$ at~$x_i$. At separated sites the singleton factor from~$e_i$ to~$e_j$, divided by~$c_i |e_i||e_j|$, tends to
\begin{equation*}
 (\alpha_i\cdot\tau_i)P(x_i,x_j;\tau_j)
 +(\alpha_i\cdot\nu_i)Q(x_i,x_j;\tau_j).
\end{equation*}
Around a cycle each direction enters twice. The tensor measures with atoms~$c_i|e_i|^2\tau_i\otimes\tau_i$ converge to area times identity by splitting equally between the ends and using the star identities. The rotated versions follow by linearity. Uniform approximation by products on separated compact sets now gives continuous off-diagonal kernels independent of the mesh. At an observation site both the form and the source vector from the previous factor transform with one conformal scale and the same rotation. Tensor contraction absorbs the area Jacobian. This proves covariance of the off-diagonal kernels.

\emph{Identification by a square reference.}
First use a fixed rectilinear polygonal domain with marked points inside straight sides. Take square primal grids of spacing~$2\epsilon$, rounding the sides to primal lines and the marks to a primal site or a boundary midpoint as appropriate. Their overlays are the even polyominoes of~\cite[Section~1.2]{Ni} before marking. In units of~$\epsilon$ place primal sites at~$(2m,2n+1)$, the black parity~$B_1$ of that paper, midpoints the two white parities and retained centers the other black parity. At either kind of corner the square on the interior angle bisector is primal. At a reentrant corner it lies diagonally opposite the missing face center of the other black parity. Before marking, each chosen site lies on a straight portion with a fixed positive buffer at both ends. Flatness refers to the side of the underlying even polyomino, apart from the single prescribed square removed or added at the mark. This flat portion contains a neighborhood with radius tending to zero as slowly as required in~\cite[Section~1.2]{Ni}. The side and mark errors are~$O(\epsilon)$, and the boundary directions coincide off corner neighborhoods. Remove the outer~$B_1$ square and add a~$B_0$ square across the boundary at each selected white midpoint. At small mesh the added square has just one neighbor, that midpoint. Removing these forced pairs is a bijection preserving the uniform law and leaves exactly the marked overlay. In the bulk give each open square face of the overlay the height at the polyomino vertex it contains, extending that height as a constant on the face. The sampling vertex is within~$O(\epsilon)$ of each point of the face. Values on the edges do not affect area integrals. A step with a white square on its left crosses the white-to-black half-edge from its right to its left. Its centered increment is four times the centered occupancy. Thus the centered domino height divided by four is the centered primitive of our current. In the notation of~\cite[eqs.~(2) and~(4)]{Ni} the quadratic form has matrix~$U/2$.

For a form supported in an interior disk, apply Stokes on each face of the overlay. The coefficient of the integral along a white-to-black edge is the height on its left minus that on its right. After centering and division by four this is precisely the centered occupancy, so integrating the piecewise constant height against the curl gives the current pairing in this normalization. Subtract its value at a fixed anchor in the disk since the curl has integral zero. Now take one such form in each of~$k$ disks with disjoint closures compact in the reference domain. The expectation of the product of one centered increment from each disk is bounded uniformly in the evaluation points. Connect each point to its anchor within the disk by a generic path crossing at most~$C/\delta$ edges. For one centered occupancy from each path, expand the product of centered indicators by inclusion and exclusion. The diagonal entry of the occupation kernel is the corresponding marginal. Thus terms with a fixed point cancel in pairs, and every surviving determinant monomial has~$k$ off-diagonal factors, each~$O(\delta)$ by separation. The sum over the~$O(\delta^{-k})$ edge tuples is bounded uniformly. The same argument works for each smaller list of disks. This bounds the absolute value of the mixed moment needed under the spatial integral. Thus dominated convergence permits integration of~\cite[Theorems~1.1 and~1.2]{Ni} at distinct points. In that reference the centered boundary heights have convergent moments of every order. The bounds at larger even orders give uniform integrability of each monomial. Thus the distributional identification of the boundary vector divided by four also identifies all its moments. In the centered interior covariance the factor~$16/\pi$ in~\cite[Theorem~1.1]{Ni} becomes~$1/\pi$ after this same division in both slots. We obtain exactly the cumulants stated in the proposition for these disjoint supports. Arbitrary forms in disjoint disks determine all entries of the continuous off-diagonal kernels.

For a circle domain approximate the circles by simple rectilinear staircases with marked side points tending to the desired points, in boundary parametrization. These continuum approximations are made after taking the square mesh limit for each fixed polygon. Green functions, harmonic measures and the normalized normal derivative ratios converge on compact sets. For the last assertion use conformal maps on the boundary patches above normalized at an interior point. They converge up to the boundary by uniform convergence of Jordan parametrizations. In disk coordinates the functions vanish on a common open arc about the marked point and are uniformly bounded there, so odd reflection and interior convergence give the ratios of derivatives. For harmonic measures subtract the constant boundary label first. The same argument or the outer arc formula fixes conjugate constants. The energy matrix converges by integrating normal fluxes on fixed interior contours. Pass to a subsequence of shifts modulo the integer lattice. Positive definiteness of the limiting matrix gives uniform Gaussian tails for bounded representatives. The identified kernels therefore converge to those claimed. Circular uniformization and the covariance above carry the identity to~$\Om$.

At order two the continuum kernel off the diagonal is the mixed rotated derivative of~$G/\pi$ plus the harmonic covariance term. The same row subtraction recovers its distributional action uniquely here because a gradient in the second slot has zero curl, and after subtraction the integrand is locally~$O(1/|x-y|)$. Integrate by parts in the second variable against the locally integrable first derivative of~$G$. On a circle of radius~$\epsilon$ the boundary term is~$O(\epsilon)$ since the modified second form vanishes at the first point and its curl in the second variable is unchanged. At higher orders only the smooth harmonic cumulants remain, by integrability already proved. The limiting law has exponential moments in every finite list of directions. This proves the assertion by moments.
\end{proof}

The proof just given allows the marks to move. When they converge, the current law determines the center of the lattice Gaussian modulo integer translations. It suffices to use currents in disjoint disks, so the argument does not require a new estimate at coinciding points.

\begin{corollary}[The shift at convergent marks]\label{cor:fixed-shift}
Suppose the deletion sites converge to~$p^*=(p_0^*,\ldots,p_g^*)$ with~$p_i^*\in B_i$. Use the white-to-black integrals and the curl of Section~\ref{sec:variance}. Then Proposition~\ref{currlaw} holds on the full sequence with a unique class~$e=e(\Om,p^*)\in\RR^g/\ZZ^g$. The class depends only on the marked domain with these conventions.
\end{corollary}

\begin{proof}
For a real smooth one-form~$\alpha$ of compact support in~$\Om$, define
\begin{equation*}
 T(\alpha)_i=\int_\Om\omega_i\,\curl\alpha\,\dd^2 z\qquad(1\le i\le g)\,.
\end{equation*}
We first show that forms supported in any given disk~$B\Subset\Om$ suffice to realize every value of~$T$ in~$\RR^g$. If~$v$ annihilates their image, put~$u=\sum_i v_i\omega_i$. Integration by parts gives
\begin{equation*}
 0=\int_B u\,\curl\alpha\,\dd^2 z
  =\int_B(\partial_y u\,\alpha_x-\partial_x u\,\alpha_y)\,\dd^2 z\,.
\end{equation*}
Varying the two components separately gives~$\nabla u=0$ in~$B$. Harmonic unique continuation makes~$u$ constant in the connected domain~$\Om$. Its outer boundary value is zero and its inner boundary values are the~$v_i$. Thus~$v=0$, proving surjectivity.

Fix~$k\ge2$ and arbitrary vectors~$v_1,\ldots,v_k\in\RR^g$, allowing repetitions. Choose~$k$ disks with pairwise disjoint closures compact in~$\Om$ and a form~$\alpha_j$ supported compactly in disk~$j$ with~$T(\alpha_j)=v_j$. Consider the joint cumulant of the~$Z_\delta(\alpha_j)$ in the original ordered partition expansion of Proposition~\ref{currlaw}, before any row subtraction. A block of size at least two vanishes for small mesh since a half-edge cannot meet two of the supports. All remaining cyclic products have their sites in separated compact sets.

The limits of these products after summation are the same for every approximation with the given limiting marks. Indeed Lemma~\ref{ratio} fixes each entry of the limiting system for~$u_i^0$ by a ratio of inward derivatives at~$p_i^*$. The matrix before transposition has diagonal excess one, so the system fixes the dual column~$Q$. The primal column~$P$ is its conjugate with additive constant fixed by the value zero at~$p_0^*$. The tensor sums in the proof of Proposition~\ref{currlaw} take the two occurrences of each edge direction to the area contraction. Uniform convergence on the separated compact sets therefore leaves no choice of lattice directions or of a subsequence in the limiting cumulant.

In the representation of Proposition~\ref{currlaw}, the harmonic term for test~$j$ is~$v_j^{\mathsf T}L$. By independence its joint cumulant is obtained from this limit by subtracting, when~$k=2$, the covariance
\begin{equation*}
 \pi^{-1}\big\langle\curl\alpha_1,(-\Delta_\Om)^{-1}\curl\alpha_2\big\rangle\,.
\end{equation*}
For~$k\ge3$ the Gaussian cumulant vanishes. Taking coordinate vectors for the~$v_j$ gives every cumulant of~$L$ of order at least two. The first cumulants vanish by centering. The Gaussian tails give a moment generating function analytic near zero, so these cumulants determine the law of~$L$.

Finally the support of~$L$ is exactly~$\ZZ^g-\E N$. If two centered laws agree, the means of the uncentered variables differ by an integer vector. Translate one variable by that vector to align the means. The uncentered laws are now equal and translation has shifted the Gaussian center by the same integer vector. For a coordinate unit vector~$u$ their mass ratios satisfy
\begin{equation*}
 \log\frac{\mu_e(k+u)}{\mu_e(k)}
 =-\pi u^{\mathsf T}U_\Om(k-e)-\frac{\pi}{2}u^{\mathsf T}U_\Om u\,.
\end{equation*}
The ratios determine the translated center since~$U_\Om$ is invertible. This proves uniqueness modulo~$\ZZ^g$. With the sign convention fixed, every subsequence thus has a further subsequence with the same limiting law and moments in Proposition~\ref{currlaw}, proving the assertion.
\end{proof}

\section{Interior deletion estimates}\label{sec:tight}
The local Ward identity will require a power saving when a black and a white site a positive distance apart are deleted. We first prove a stronger estimate for the unmarked annulus and then treat the extra boundary rows in the marked model.
\subsection{The unmarked annulus}
We use Lemma~\ref{lem:branch} for the local estimate. The new issue is that the primal Laplacian has no grounded vertex. We use an auxiliary pin for long walks and an uncut annular strip to remove the pin. As in Section~\ref{sec:hodge}, write~$B,W$ for the deleted black and white sites and~$Z(B,W)/Z$ for the unsigned partition ratio, now in the annulus.

\begin{proposition}\label{prop:transfer}
Use the mesh convention~$N=1/\delta$ of Section~\ref{sec:reference-square}. For~$k$ white and~$k$ black deletions in a fixed compact subset of~$A$ the unsigned partition ratio is at most~$N^{(1/2+\varepsilon)k}$. Under pairwise separation at least~$(\log N)^{-a_0}$ it is at most~$N^{(-1/2+\varepsilon)k}$ for any fixed~$a_0>0$ and~$\varepsilon>0$, for all sufficiently large~$N$ independently of~$k$.

\end{proposition}

\begin{proof}
\emph{Scalar determinants.}
Use the original sign holonomy~$\tau=-1$. Put marks in the interiors of corner quadrilaterals next to each deleted vertex, off the edges of both graphs, and pair them by cuts in a fixed connected compact core of the annulus. The cuts may be confined to finitely many disks compactly contained in~$A$, leaving a fixed smooth essential strip untouched. Let~$\chi$ be their parity sign. For either block of~$C^{-1/2}\mathcal K(-1)$ denote the scalar Gram matrix by~$M^\tau$ and its modification by~$M^{\tau\chi}$. For~$0<\alpha<1/2$ we claim
\begin{equation}\label{eq:scalarbound}
 \frac{\det M^{\tau\chi}}{\det M^\tau}\le
 (C_\alpha N^{1/2+\alpha})^k,\qquad
 ((M^{\tau\chi})^{-1})_{xx}\le C\log N
\end{equation}
on fixed interior compact sets, with the inverse bound also valid without cuts.

For the dual matrix the inverse bound follows by absolute domination by the killed walk and comparison with a containing disk. In the primal graph, the resistance between any two vertices in a fixed compact core is~$O(\log N)$. Cover a connected enlargement by finitely many overlapping disks with a buffer. In each disk send flows from the two vertices to a common random target in the disk along faces meeting straight segments. The probability of using an edge at distance~$s\ge\delta$ from a start is~$O(\delta/s)$ by angular projection. Expected flows have bounded energy per dyadic scale, and a finite chain gives the assertion, as in~Section~\ref{sec:wind}.

In the untouched strip pack~$c/\delta$ disjoint essential primal polygons of length at most~$C/\delta$ edges. Use parallel smooth curves at spacing~$10\delta$ in a tubular neighborhood and the face covers of their fills as in Section~\ref{sec:ann-boundary}. The edge count follows from the area of the corresponding strips. For a function~$u$ of signed energy~$E_0$, one polygon carries energy at most~$C\delta E_0$. Holonomy~$-1$ there and Cauchy--Schwarz bound the absolute value at any one of its vertices by~$C\sqrt{E_0}$. The ordinary energy of the absolute value is at most~$E_0$. The resistance bound gives~$|u(x)|^2\le C(\log N)E_0$, proving invertibility and the compact inverse bound by the variational formula.

Pin an auxiliary primal site~$o$ in a fixed disk at positive distance from the entire cut region, and write a subscript~$o$ for deletion of that row and column. The unpinned ratio is
\begin{equation*}
 \frac{\det M_o^{\tau\chi}}{\det M_o^\tau}
 \frac{((M^\tau)^{-1})_{oo}}{((M^{\tau\chi})^{-1})_{oo}} .
\end{equation*}
The last factor is~$O(\log N)$ since every inverse diagonal dominates the reciprocal of its original diagonal. For the pinned primal matrix and the killed dual matrix the logarithm of the signed ratio is bounded above by twice the unsigned walk mass with~$\chi=-1$. This follows by expanding the logarithms and bounding the pre-existing holonomy by one in modulus. A negative walk is negative for at least one cut.

We bound the cost per cut. Below a fixed diameter~$d>0$ all walks meeting it have the whole-plane weights. Odd winding about at least one endpoint is necessary. For either graph, by~\eqref{eq:wind-shell}, the mass in the diameter range~$[r,2r)$ with odd winding about one specified mark is at most~$(\tfrac18+\eta)\log 2$ when~$r/\delta$ is sufficiently large, uniformly in the mark. Walks of diameter at most a fixed multiple of~$\delta$ winding about a mark have bounded mass by killing on leaving a disk of comparable radius about it. This disk contains a bounded number of vertices with a uniformly positive probability of exit in a bounded number of steps. Summing shells at the two endpoints costs at most~$(1/4+2\eta)\log N+O_\eta(1)$.

For walks of diameter at least~$d$ cover the cut region by finitely many disks of radii below~$d/8$ whose concentric triples avoid the pin and are compact in~$A$. A walk meeting such a disk must leave its triple. Make this choice separately in each graph, taking centers at vertices within~$2\delta$ of fixed centers and leaving a fixed covering margin. Write~$I$ for the inner disk vertices, $J$ for the first exit layer of the triple, and~$H_{IJ},H_{JI}$ for the two substochastic first-hit matrices before killing. The mass visiting both sets is
\begin{equation*}
 \sum_{j\ge1} j^{-1}\Tr((H_{JI}H_{IJ})^j).
\end{equation*}
Indeed split a cyclic trajectory at the successive first hits of~$J$ following visits to~$I$. Each cyclic time origin has the same transition product. Replacing the average over all time origins by the average over the~$j$ marked ones preserves the mass, including for repetitions.

The entries of~$H_{IJ}$ are~$O(\delta)$ by the disk exit estimate and Harnack inequality~\cite[Propositions A.1 and 2.7]{CS}, and~$|J|=O(N)$. The row sums of~$H_{JI}$ are at most~$1-c/\log N$. In the dual case a walk can follow a tube to the exterior avoiding the inner disk. In the pinned primal case the conductance from the pin to the inner disk is at least~$c/\log N$ by the compact resistance estimate. The resistance between the layers is bounded below by a radial test function. Comparing the voltage at unit potential on the pin and zero on the inner disk with the voltage at its outer-layer maximum gives a maximum at least~$c'/\log N$ there. A fixed Harnack chain makes this a lower bound up to constants on the whole outer layer. The trace of the~$j$-th return matrix power is thus at most~$C(1-c/\log N)^j$ by retaining one outward factor. Summation with weight~$1/j$ gives the asserted bound. Taking~$\eta$ sufficiently small and absorbing the pin cost once for~$k\ge1$ proves~\eqref{eq:scalarbound}.

\emph{From the scalar bound to the disks.}
The punctured determinant counts the unsigned minor by the alternating-cycle sign argument of Lemma~\ref{lem:factor}. Each deleted vertex contributes precisely the parity of its mark. The two original column blocks after row normalization are orthogonal. For a submatrix omitting~$l$ black columns at sites in a fixed compact subset of the interior the Gram volume relative to the unpunctured determinant is at most
$(C_\alpha N^{1/2+\alpha})^k(C\log N)^{l/2}$
by the block determinant inequality, complementary minors and~\eqref{eq:scalarbound}. Adjoin the~$k$ deleted row coordinates for the first bound. For the separated bound omit also the~$k$ adjacent dual columns at the white marks. In disks of radius~$4s_0$ with~$s_0=(\log N)^{-a_0}/10$, the old connection is trivial after a sign gauge. Each disk contains only the one branch point and its omitted dual column. Let~$X$ contain the retained normalized columns with the cut signs. In the augmented determinant the missing coordinates are supplied by the~$k$ deleted row unit vectors and the~$k$ additional dual columns. Their projections onto~$\ker X^{\mathsf T}$ have norm at most
\begin{equation}\label{eq:projection}
 C_\alpha(\delta/s_0)^{1/2-\alpha}\qquad (0<\alpha<1/2).
\end{equation}
Indeed the old signs form a flat connection in the disk. A row and column sign change removes them there, since the product around every interior quadrilateral is one and the disk is simply connected. Equivalently, use the signs transported from a fixed site along paths within the disk, restricting to a slightly smaller disk if needed. The remaining signs come from the new cuts. Only the cut endpoint at the white mark lies in this disk. The matrix~$X$ still contains every white row, and the single missing local column is the neighboring dual column. Thus Lemma~\ref{lem:branch} applies, for example with~$s=s_0/2$, since~$\delta/s_0\to0$. This proves~\eqref{eq:projection} with a constant independent of~$k$.

If the retained columns are dependent, the augmented determinant is zero. Otherwise subtract the projections onto their span from the added columns. The determinant is unchanged, and Hadamard's inequality now costs the product of the~$2k$ bounds in~\eqref{eq:projection}. Taking~$l=2k$ in the volume bound and undoing the row normalization at cost at most~$C^k$ gives
\begin{equation*}
 \frac{Z(B,W)}{Z}
 \le \left[C_\alpha N^{1/2+\alpha}(\log N)
                    (\delta/s_0)^{1-2\alpha}\right]^k\,.
\end{equation*}
The power of~$N$ inside the brackets is~$-1/2+3\alpha$. Choose~$0<\alpha<\min\{1/2,\varepsilon/3\}$ to absorb the fixed powers of~$\log N$ and the constants for all sufficiently large~$N$, independently of~$k$.
\end{proof}

\subsection{The marked model}

\begin{lemma}\label{delete}
For a white and a black deletion in a fixed interior compact at a fixed positive separation, the unsigned partition ratio is~$O(\delta^\beta)$ for some~$\beta>0$, uniformly in the marks.
\end{lemma}
\begin{proof}
We supply the extra factors required in the projection proof of Proposition~\ref{prop:transfer}. Use the full normalized incidence matrix with the~$R$ rows restored and all boundary values of the dual columns zero,
\begin{equation*}
 X_0=[C^{1/2}d,C^{-1/2}d_*],\qquad
 H=(C^{-1/2}d_*\omega_j^\delta)_{1\le j\le g}.
\end{equation*}
In~$H$ take the actual boundary labels. Write~$V_0$ for the column volume of~$X_0$. Its two blocks are orthogonal. Its orthogonal complement is spanned by~$H$, so adjoining the coordinate columns of~$R$ gives absolute determinant
\begin{equation*}
 V_0\,|\det H_R|/\sqrt{\det H^{\mathsf T}H}
 \ \ge\ c V_0\prod_i p_i .
\end{equation*}
Indeed the numerator uses Lemma~\ref{forest} with bounded row factors, and each harmonic energy is bounded by testing a fixed smooth function constant near every boundary component.

Pair two corner marks at the extra deleted sites by a sign cut in a fixed compact connected core. The signed minor counts the unsigned punctured partition function up to a global sign by the parity calculation of~Lemma~\ref{lem:holes}. For a cycle surrounding holes restore the forced pairs of Section~\ref{roots} in the parity check. Each pair lies on one side of the cycle and contributes two vertices there. The cut thus corrects precisely the parity of enclosed additional deletions. Work throughout with normalized rows, whose restoration in the ratio costs a bounded factor. A difficulty is that resistance to the outer deletion need not be logarithmic in a rough approximation. Restore that primal column temporarily in the punctured matrix, which now has one more column than rows. Its vector of signed maximal minors lies in its kernel. In an uncut outer strip its primal component is harmonic including at the boundary vertices. Indeed multiplying the normalized rows by~$\sqrt{c_e}$ and summing with vertex incidence signs eliminates the dual term by telescoping, using exterior value zero. Neither a missing row nor an inner mark occurs there. By the maximum principle the modulus at~$o$ is at most the maximum on a discrete inner layer about a fixed compact separating curve. We may therefore estimate the signed determinant with the omitted primal column at a maximizing interior pin there. The untwisted volume~$V_0$ is unchanged by moving the pin, by the matrix-tree theorem.

For a pin in this layer, the twisted scalar Gram determinants relative to the ordinary ones are bounded by~$C_\alpha N^{1/2+\alpha}$ on each block, and the inverse diagonals on the compact core by~$C\log N$. To check the precise use of Proposition~\ref{prop:transfer} (scalar determinants), apply its pinned calculation with no initial twist. The two branch points give at most~$(1/4+\alpha/2)\log N+O_\alpha(1)$ negative loop mass with a slightly smaller loss if necessary. Small loops stay in the full plane, and large ones meeting the cut are counted by finitely many pairs of nested disks away from the pin. The return matrix has row sums at most~$1-c/\log N$ by compact chains of resistance flows to the pin or by dual killing, and the outward matrix has entries~$O(\delta)$. Hence the large-loop cost is~$O(1+\log\log N)$, absorbed by the slack. The inverse bound follows from those same compact resistance chains and absolute walk domination. Pin, compact core and boundary strips can be chosen with fixed positive separations, since the extra deletions stay in a fixed compact.

In the twisted matrix retaining all rows omit the extra black column and also a dual column at the face of the white branch point. The column volume is bounded by~$C_\alpha V_0 N^{1/2+\alpha}\log N$ by the block Gram inequality and complementary minors. Let~$X$ denote the retained columns. The omitted dual column and the additional deleted row coordinate each have projection on~$\ker X^{\mathsf T}$ of norm~$O_\alpha(\delta^{1/2-\alpha})$ by Lemma~\ref{lem:branch}. In fact the two extra deletions stay a fixed positive distance apart in a fixed interior compact set. We may take a disk of fixed radius about the white mark avoiding the black deletion, the moving pin and all boundary rows. The full rows have been restored and the only local column missing from~$X$ is the indicated dual column. The crossing signs have one endpoint in the disk. These are precisely the hypotheses of~\eqref{eq:hodge-project}.

It remains to project the~$g$ row coordinates of~$R$. In the uncut strip of component~$i>0$ a unit kernel vector~$v$ has the form~$C^{-1/2}d_*u$. In fact the circulation of~$C^{1/2}v$ on dual faces about primal vertices is zero, including boundary vertices upon retaining the complementary face center. The strip capped by that face is a disk, so integration is single-valued with~$u=0$ on the cap. The retained dual equations give harmonicity and the energy is at most one. The potential is bounded on an intermediate compact contour. To see this extend by zero in the hole in a slightly smaller strip. In the full dual tiling all increments from retained to omitted sites are included in the energy to the cap. Piecewise linear interpolation on the uniformly regular dual face fans has bounded gradient energy. On a fixed connected smooth neighborhood from a disk in the hole to the contour, Poincar\'e with that zero disk bounds the~$L^2$ norm. On a compact neighborhood of the contour this also bounds~$\sum_z\delta^2|u(z)|^2$. Indeed the integral of the square of an affine interpolant on each triangle is bounded below by a fixed multiple of its area times the sum of the squares of its vertex values, by equivalence of norms on the reference triangle.

Let~$\Gamma$ be the first crossing layer of this contour as seen from the hole. For~$x\in\Gamma$ choose a fixed~$s>0$ so that the disk of radius~$3s$ is in this neighborhood. Use concentric disks centered at~$x$ of radii in~$[s,2s]$ spaced by~$4\delta$. Their first exit layers are disjoint. At each exit site the probability from~$x$ is at most~$C_s\delta$ by~\cite[Proposition~A.1]{CS}. Average these exit laws over the~$\asymp_s\delta^{-1}$ disks to obtain a probability~$\pi_x$ with~$\max_z\pi_x(z)\le C_s'\delta^2$. Optional stopping for the signed harmonic function and Cauchy--Schwarz yield
\begin{equation*}
 |u(x)|^2=\left|\sum_z\pi_x(z)u(z)\right|^2
 \le\sum_z\pi_x(z)|u(z)|^2\le C_s'\sum_z\delta^2|u(z)|^2\le C.
\end{equation*}
The disks and the bound may be chosen uniformly along the compact contour. Let~$T_\Gamma$ be the first hitting time of~$\Gamma$ and~$T_i$ the first exit to hole~$i$. We have~$|u|\le C$ and~$\omega_0^\delta\ge c>0$ on~$\Gamma$. Stopping both harmonic functions there or on exit to the hole gives
\begin{equation*}
 |v_{r_i}|=c_{r_i}^{-1/2}|u(f_i)|
 \le C'\PP_{f_i}(T_\Gamma<T_i)\le (C'/c)p_i\,.
\end{equation*}
Taking the supremum over the unit kernel vectors bounds the projected coordinate even when~$p_i$ is arbitrarily small.

Hadamard on all the projected columns cancels~$\prod_i p_i$ against the lower bound for the original determinant. The remaining factor is~$O_\alpha(N^{-1/2+3\alpha}\log N)$, proving the claim.
\end{proof}

\section{A conditional Ward identity for both models}\label{sec:ann-ward}

Let~$\Om$ denote either domain, with~$\Om=A$ in the unmarked case. Write~$M_1,M_2$ for the two matchings in the order used to define~$H_\delta$ in Section~\ref{sec:holes-model}. Locally we use the common incidence signing on disks and the separated deletion estimates of Section~\ref{sec:tight}. We compare both models with a simply connected square on the same ambient graph. The current law of Proposition~\ref{currlaw} is not used in this section. For real~$f\in C_c^\infty(\Om)$ set~$\alpha_f=-J\nabla f$ as a one-form, using the rotation of Section~\ref{sec:current}. With~$\alpha_{wb}=\int_{[w,b]}\alpha$ as in Section~\ref{sec:variance}, put
\begin{equation*}
 Y_\delta(f)=\langle H_\delta,-\Delta f\rangle
 =\sum_{w,b}(\alpha_f)_{wb}
       (\mathbf1_{\{wb\in M_1\}}-\mathbf1_{\{wb\in M_2\}}).
\end{equation*}
Let~$U_0\Subset\Om$ be open containing the support, and let~$\mathcal E_\delta(U_0)$ be generated by the two flux vectors and the two matching restrictions to half-edges disjoint from~$U_0$.

\begin{proposition}\label{prop:ann-ward}
For every~$T<\infty$,
\begin{equation}\label{eq:ann-ward-main}
 \sup_{|t|\le T}\E\left|
 \E\big[e^{\ii tY_\delta(f)}\mid\mathcal E_\delta(U_0)\big]
     -\exp(-t^2\|\nabla f\|_2^2/\pi)
 \right|\longrightarrow0 .
\end{equation}
The assertion persists under any conditioning measurable in the two flux vectors whose probability has positive lower limit.
\end{proposition}

\subsection{A reference square on the same graph}

The limit in~\eqref{eq:ann-ward-main} depends on~$f$ only through its Dirichlet energy. Indeed~$-\Delta f$ integrates to zero against every harmonic function, so the harmonic part of the height does not contribute. This suggests computing the limit in a simply connected domain containing~$\supp f$. We use a square on the same graph. Its inverse matrix has an explicit limit, and Lemma~\ref{lem:holes} supplies the deletion estimate needed below.

Fix an open square~$Q$ centered at zero with sides parallel to the axes and~$\overline\Om\subset Q$. On the given ambient graph take the reference polygon~$Q_\delta$ of Section~\ref{sec:reference-square} with the boundary deletion prescribed there. The normalization of lengths in that section only rescales the mesh by a fixed factor. For small mesh all edges in a fixed neighborhood of~$\overline U_0$ are common to the two models. Extend~$f$ by zero to~$Q$. Let~$Y^\star_\delta(f)$ be the sum~$Y_\delta(f)$ formed with two independent matchings of the double graph of~$Q_\delta$. Write~$\E_\star$ for their expectation and put
\begin{equation*}
 G_0(t)=\E_\star e^{\ii tY^\star_\delta(f)} .
\end{equation*}
Li~\cite{LiH} proved convergence of the height to a Gaussian free field in a simply connected domain whose boundary contains a straight segment, when the discrete boundary has a corresponding straight part and the deleted vertex tends to a point of it. These conditions need not hold for~$Q_\delta$. We derive the limit from the inverse in Proposition~\ref{prop:sep}, without using any convergence of curves.

\begin{lemma}\label{lem:ward-square}
The variables~$Y^\star_\delta(f)$ converge in moments and law to a centered normal variable of variance~$2\|\nabla f\|_2^2/\pi$. In particular, for each fixed~$T$,
\begin{equation}\label{eq:ward-reference}
 \sup_{|t|\le T}
 \left|G_0(t)-\exp(-t^2\|\nabla f\|_2^2/\pi)\right|\longrightarrow0 ,
\end{equation}
and~$|G_0|$ is bounded away from zero on~$[-T,T]$ for sufficiently small mesh.
\end{lemma}

\begin{proof}
Let~$\kappa_k$ be the cumulants of the sum of~$(\alpha_f)_{wb}$ over the edges of a single matching. By independence those of~$Y^\star_\delta(f)$ are~$(1+(-1)^k)\kappa_k$. We show that~$\kappa_2\to\|\nabla f\|_2^2/\pi$ and that~$\kappa_k\to0$ for~$k\ge3$. A normal law is determined by its moments, so both convergence assertions follow. The second moments are then bounded, hence the functions~$G_0$ are equicontinuous and converge uniformly on~$[-T,T]$.

\emph{Bounds for the inverse and the cumulants.}
The polygons~$Q_\delta$ converge to~$Q$ in the kernel sense, so Section~\ref{sec:green} applies to their matrices~$K$ of~\eqref{eq:K}. As in Section~\ref{sec:access}, pass to a subsequence along which the normalized root images converge. By~\eqref{eq:lim} the entries of~$K^{-1}$ are~$O(\delta)$ at every fixed separation on compact subsets of~$Q$. In a fixed disk about~$w$ the difference of~$K^{-1}(\cdot,w)$ and the whole-plane column~$T_\infty(\cdot,w)$ of Section~\ref{sec:variance}, with the same edge orientations, solves the homogeneous incidence equation. Its two components are harmonic. The maximum principle and the bound for~$T_\infty$ therefore give, on each compact subset of~$Q$,
\begin{equation}\label{eq:ward-square-inverse}
 |K^{-1}(b,w)|\le C\frac{\delta}{\delta+|b-w|}\,.
\end{equation}

Put~$B_j(w,b)=K(w,b)(\alpha_f)_{wb}^j$. Logarithmic differentiation of the weighted determinant gives
\begin{equation*}
 \kappa_k=\sum_{m=1}^k\frac{(-1)^{m-1}}m
 \sum_{\substack{j_1+\cdots+j_m=k\\ j_1,\ldots,j_m\ge1}}
 \frac{k!}{j_1!\cdots j_m!}\,
 \tr\prod_{l=1}^m\big(B_{j_l}K^{-1}\big).
\end{equation*}
The entries of~$B_j$ are~$O(\delta^j)$ and only~$O(\delta^{-2})$ rows are nonzero. By~\eqref{eq:ward-square-inverse} and diamond packing the terms with~$m=1$, $m=2$ and~$m\ge3$ are~$O(\delta^{k-2})$, $O(\delta^{k-2}\log(1/\delta))$ and~$O(\delta^{k-m})$, respectively. For~$m\ge3$ the product of the inverse distances around an~$m$-cycle is integrable on bounded sets by Young's inequality, with all~$m$ factors in~$L^{m/(m-1)}$. The same inequality shows that in the term~$m=k\ge3$ the products with two successive rows at distance at most~$\eta$ contribute an amount tending to zero with~$\eta$, uniformly for~$\delta\le\eta$. For~$k\ge3$ only this term can have a nonzero limit, and
\begin{equation*}
 \kappa_k=(-1)^{k-1}(k-1)!\,\tr\big(B_1K^{-1}\big)^k+O(\delta\log(1/\delta)) .
\end{equation*}

\emph{The separated kernel.}
Let~$\phi:Q\to\mathbb H$ be the uniformization in~\eqref{eq:complex}. We regard a real one-form~$a_1\,\dd x_1+a_2\,\dd x_2$ as the complex function~$a_1+\ii a_2$ and an edge~$e$ as a complex number. For a smooth real one-form~$\beta$ with compact support in~$Q$ put~$B_\beta(w,b)=K(w,b)\beta_{wb}$. Thus~$B_1=B_{\alpha_f}$. Let~$w,w'$ be the midpoints of~$e,e'$. In the~$(w,w')$ entry of~$B_\beta K^{-1}$ the two primal halves of~$e$ contribute~$c_e\Re(\beta(w)\bar e)$ times the primal part of the column~$K^{-1}(\cdot,w')$ near~$w$. The two dual halves contribute~$c_e\Im(\beta(w)\bar e)$ times its dual part. By~\eqref{eq:complex} and~\eqref{eq:lim}, uniformly on separated compact pairs,
\begin{equation}\label{eq:ward-square-kernel}
 (B_\beta K^{-1})(w,w')
 =\frac{c_e}{2\pi}\Re\left[\beta(w)\bar e\left(
 \frac{\phi'(w')e'}{\phi(w)-\phi(w')}
 +\frac{\overline{\phi'(w')e'}}{\phi(w)-\overline{\phi(w')}}
 \right)\right]+o(\delta^2).
\end{equation}

Multiply the entries~\eqref{eq:ward-square-kernel} around a cycle of rows and write each real part as half the sum of the bracket and its conjugate. The row of an edge~$e$ with midpoint~$w$ contributes the factor~$c_e$, with~$\beta(w)\bar e$ or its conjugate from its own bracket and~$\phi'(w)e$ or its conjugate from the preceding one. It thus enters through~$c_e|e|^2$, $c_ee^2$ or~$c_e\bar e^2$. Here~$c_e|e|^2$ is twice the area of the diamond of~$e$, and the sum of~$c_ee^2$ over the edges at an interior primal vertex vanishes by the star identity of~\cite[Lemma~2.2]{CS}. Splitting each mass equally between the endpoints of its edge, we see that the measures with atoms~$c_e|e|^2$ and~$c_ee^2$ at the midpoints converge weakly to twice area and to zero. Only the terms in which every row enters through~$c_e|e|^2$ survive. In these terms~$\beta(w)\bar e$ and~$\phi'(w)e$ are both conjugated or both not, and~$w$ enters the two adjacent denominators through~$\overline{\phi(w)}$ or through~$\phi(w)$, respectively. To record this choice extend a form to~$\mathbb C\setminus\mathbb R$ by
\begin{equation*}
 \widehat\beta(\phi(x))=\beta(x)/\overline{\phi'(x)}\,,\qquad
 \widehat\beta(\bar\zeta)=\overline{\widehat\beta(\zeta)}\,.
\end{equation*}
The Jacobian of~$\phi$ is~$|\phi'|^2$. Fix~$\eta>0$ and smooth compactly supported forms~$\beta_1,\ldots,\beta_k$. By uniform approximation by products on separated compact sets, the part of~$\tr\prod_{j=1}^k(B_{\beta_j}K^{-1})$ in which successive rows are at distance at least~$\eta$ converges to the integral of
\begin{equation}\label{eq:ward-square-limit}
 \prod_{j=1}^k\frac{\widehat\beta_j(\zeta_j)}{2\pi(\zeta_j-\zeta_{j+1})}\,,
 \qquad \zeta_{k+1}=\zeta_1\,,
\end{equation}
over the points in~$(\mathbb C\setminus\mathbb R)^k$ that correspond to such rows, where~$\phi(x)$ and~$\overline{\phi(x)}$ both correspond to~$x$. The sharp restriction is harmless, since~$|c_ee^2|=c_e|e|^2$ and the points with a successive distance equal to~$\eta$ have zero volume.

\emph{Cumulants of order at least three.}
Let~$k\ge3$ and let all the forms be~$\alpha_f$. By the bound for nearby rows we may let~$\eta\to0$, and~$\tr(B_1K^{-1})^k$ converges to the absolutely convergent integral of~\eqref{eq:ward-square-limit}. Symmetrize the integrand. For distinct points consider
\begin{equation*}
 \sum_{\rho}\prod_{j=1}^k
 \frac1{\zeta_{\rho(j)}-\zeta_{\rho(j+1)}}\,,
\end{equation*}
where~$\rho$ runs over the permutations of~$\{1,\ldots,k\}$ and~$\rho(k+1)=\rho(1)$. Since~$k\ge3$, every difference~$\zeta_i-\zeta_j$ occurs at most once in each denominator. The product of the sum with~$\prod_{i<j}(\zeta_i-\zeta_j)$ is thus an alternating polynomial and is divisible by that product. The sum is therefore a polynomial. It is homogeneous of degree~$-k$, so it is zero, and~$\kappa_k\to0$.

\emph{The variance.}
For~$k=2$ the limiting kernel is not absolutely integrable. We use the row subtraction of Section~\ref{sec:variance}. Fix~$\chi\in C_c^\infty(Q)$ equal to one near~$\supp f$, and for a row~$w$ put
\begin{equation*}
 g_w(y)=\chi(y)\,\alpha_f(w)\cdot(y-w)\,,\qquad
 \beta_w=\alpha_f-\dd g_w\,.
\end{equation*}
The sum of a gradient over a matching is deterministic. The occupation variable of a half-edge at~$w$ therefore has the same covariance with the sums formed from~$\alpha_f$ and~$\beta_w$, and
\begin{equation*}
 \kappa_2=\sum_w\sum_bK(w,b)(\alpha_f)_{wb}(\beta_w)_{wb}K^{-1}(b,w)
 -\sum_w\big(B_{\alpha_f}K^{-1}B_{\beta_w}K^{-1}\big)(w,w)\,.
\end{equation*}
For small mesh~$\beta_w(w)=0$ at every nonzero row~$w$ of~$B_{\alpha_f}$, so the integral of~$\beta_w$ over a half-edge at~$w'$ is~$O(\delta(|w-w'|+\delta))$. The first sum is~$O(\delta)$, and pairs of rows at distance at most~$\eta$ contribute~$O(\eta+\delta)$ to the second. Since~$\beta_w$ depends smoothly on~$w$, the approximation by products applies again. Letting~$\delta\to0$ and then~$\eta\to0$ in~\eqref{eq:ward-square-limit} with~$k=2$, we find that~$\kappa_2$ converges to
\begin{equation*}
 \frac1{4\pi^2}\int_{\mathbb C}\widehat\alpha_f(\zeta)
 \int_{\mathbb C}\frac{\widehat\beta_\zeta(\xi)}{(\zeta-\xi)^2}
 \,\dd^2\xi\,\dd^2\zeta\,,
\end{equation*}
where~$\widehat\beta_\zeta$ is the extension of~$\beta_w$ for~$\phi(w)\in\{\zeta,\bar\zeta\}$.

Let~$\widehat f$ be the extension of~$f\circ\phi^{-1}$ that is odd in the real axis, and~$\widehat g_\zeta$ the extension of~$g_w\circ\phi^{-1}$ that is even. Put~$\partial=(\partial_1-\ii\partial_2)/2$ and~$\bar\partial=(\partial_1+\ii\partial_2)/2$. As complex functions~$\alpha_f=-2\ii\,\bar\partial f$ and~$\dd g_w=2\bar\partial g_w$. The chain rule in the upper half-plane and the two parities in the lower one give
\begin{equation*}
 \widehat\alpha_f=-2\ii\,\bar\partial\widehat f\,,\qquad
 \widehat\beta_\zeta=-2\ii\,\bar\partial F_\zeta\,,\qquad
 F_\zeta=\widehat f-\ii\widehat g_\zeta\,.
\end{equation*}
Only~$\zeta\in\supp\widehat f$ contribute, and there~$\bar\partial F_\zeta(\zeta)=0$ because~$\beta_w(w)=0$. Since~$\widehat f$ and~$\widehat g_\zeta$ are real, conjugation gives~$\partial\widehat g_\zeta(\zeta)=\ii\,\partial\widehat f(\zeta)$ and hence~$\partial F_\zeta(\zeta)=2\,\partial\widehat f(\zeta)$. Green's formula outside a small disk about~$\zeta$ yields
\begin{equation*}
 \int_{\mathbb C}\frac{\bar\partial F_\zeta(\xi)}{(\zeta-\xi)^2}\,\dd^2\xi
 =-\pi\,\partial F_\zeta(\zeta)=-2\pi\,\partial\widehat f(\zeta)\,.
\end{equation*}
The limit of~$\kappa_2$ is therefore
\begin{equation*}
 \frac2\pi\int_{\mathbb C}|\partial\widehat f|^2\,\dd^2\zeta
 =\frac1{2\pi}\int_{\mathbb C}|\nabla\widehat f|^2\,\dd^2\zeta
 =\frac1\pi\|\nabla f\|_2^2
\end{equation*}
by conformal invariance of the Dirichlet energy in the two half-planes. These limits do not depend on the subsequence, so they hold along the full sequence of meshes.
\end{proof}

\subsection{The interior equation}

Write~$p=x_+-x_-$ for an oriented primal edge, $q=y_+-y_-=c_eJp$ for its dual and~$w_e$ for their common midpoint. On a disk in the bulk take the incidence signs
\begin{equation*}
 (K_0u)(w_e)=c_e\big(u_P(x_+)-u_P(x_-)\big)
                      +u_D(y_+)-u_D(y_-)\,,
\end{equation*}
where~$P,D$ refer to the primal and dual sites. For real~$s$ in a bounded interval set~$K_s(w,b)=K_0(w,b)e^{\ii s(\alpha_f)_{wb}}$. We use the whole-plane inverse~$T_0$ of~$K_0$. These are the matrices~$T_\infty$ and~$K_\infty$ of Section~\ref{sec:variance}. The Green function difference formula of Section~\ref{sec:plane-inverse} and~\cite[Theorem~2.5]{CS} give
\begin{equation}\label{eq:ann-ward-inverse}
 |T_0(b,w)|\le C\frac{\delta}{\delta+|b-w|}\,,\qquad
 \sup_b\sum_{w\in B_r(z)}|T_0(b,w)|\le Cr/\delta\qquad(r\ge\delta)\,.
\end{equation}
The second estimate follows by summing over distance scales using the area lower bound for diamonds.

At a primal site interpolate the dual values by a convex combination of the incident face centers with barycenter the site. At a dual site interpolate from the primal vertices of its face. Such coefficients exist since successive neighbors around either site have angular separation less than~$\pi$. Write~$I_P,I_D$ for the two interpolations and define
\begin{equation*}
 (Su)_P=-I_Pu_D\,,\qquad (Su)_D=I_Du_P\,.
\end{equation*}

\begin{lemma}\label{lem:ann-ward-swap}
Let~$u$ solve~$K_su=0$ in a fixed disk, with~$|u|\le M$ there. On each smaller concentric disk for sufficiently small mesh,
\begin{equation}\label{eq:ann-ward-swap}
 |K_sSu|\le CM\delta^2\log(1/\delta)\,.
\end{equation}
With~$g$ smooth and~$[K_s,g]=K_sg_B-g_WK_s$, one also has
\begin{equation}\label{eq:ann-ward-comm}
 \left|\sum_b K_s(w,b)(\alpha_g)_{wb}u(b)
             -([K_s,g]Su)(w)\right|\le CM\delta^2\,.
\end{equation}
The bounds are uniform for bounded~$s$.
\end{lemma}

\begin{proof}
An affine pair~$\ell=(\ell_P,\ell_D)$ with complex coefficients solves the incidence equation on every mesh if~$\nabla\ell_P=J\nabla\ell_D$. We first approximate~$u$ by such a pair after removing a constant phase gradient. Fix a white site~$z$ in the smaller disk, put~$L(x)=\nabla f(z)\cdot J(x-z)$ and write~$v(x)=e^{\ii sL(x)}u(x)$.

Choose a smooth cutoff~$\chi$ equal to one on a fixed neighborhood of~$z$ and supported inside the larger disk, with bounds uniform over~$z$. Set~$h=K_0(\chi v)$, extending the cutoff product by zero. The phase difference on~$wb$ satisfies
\begin{equation*}
 |(\alpha_f)_{wb}-L(b)+L(w)|\le C\delta(|w-z|+\delta).
\end{equation*}
Since~$K_su=0$, this gives~$|h(w)|\le CM\delta(|w-z|+\delta)$. The extra term from the cutoff is~$O(M\delta)$ only at a fixed positive distance from~$z$. We have~$\chi v=T_0 h$ exactly.

Choose~$C_0$ so that all black sites needed for the row and its interpolations satisfy~$|b-z|\le C_0\delta$. The bounded number of sources with~$|w-z|\le4C_0\delta$ contribute~$O(M\delta^2)$ there by~\eqref{eq:ann-ward-inverse}. For a dyadic shell~$r<|w_e-z|\le2r$ outside that disk, the rescaled estimate~\eqref{eq:second} and first-order Taylor expansion give
\begin{equation*}
 T_0(b,w_e)=\frac1{2\pi}\Re\left[
 \tau_b e\left(\frac1{z-w_e}-\frac{b-z}{(z-w_e)^2}\right)\right]
       +O((\delta/r)^3).
\end{equation*}
The two leading affine functions are the real part and the negative imaginary part of the same holomorphic function, up to a common factor. Their gradients satisfy the required relation by the Cauchy--Riemann equations, which remains true after multiplication by the possibly complex~$h(w_e)$.

There are at most~$C(r/\delta)^2$ rows in the shell and~$|h|\le CM\delta r$ there. The shell thus contributes~$O(Mr^2)$ to the affine value at~$z$, $O(Mr)$ to its gradient and~$O(M\delta^2)$ to the error. Summing the shells gives an affine pair~$\ell$ with value and gradient at~$z$ bounded by~$CM$ and
\begin{equation*}
 v(b)=\ell(b)+O(M\delta^2\log(1/\delta))
 \qquad (|b-z|\le C_0\delta).
\end{equation*}

Barycentric interpolation reproduces affine functions. Applying it to~$e^{-\ii sL}\ell$ incurs an error at most~$CM\delta^2$ by Taylor's formula. Thus~$Su$ agrees at the row neighbors with~$e^{-\ii sL}(-\ell_D,\ell_P)$ up to~$O(M\delta^2\log(1/\delta))$. The swapped affine pair solves the incidence equation and the phase error at this row is~$O(\delta^2)$. This proves~\eqref{eq:ann-ward-swap}.

For~\eqref{eq:ann-ward-comm}, replace~$u$ and~$Su$ by their constant pairs at~$z$, and~$K_s$ by~$K_0$. These replacements cost~$O(M\delta^2)$ since the other factor in each sum is of order~$\delta$. Up to this error both expressions equal
\begin{equation*}
 \nabla g(z)\cdot q\,\ell_P(z)-c_e\nabla g(z)\cdot p\,\ell_D(z)\,.
\end{equation*}
Indeed~$c_eJp=q$ and~$Jq=-c_ep$.
\end{proof}

\subsection{Cancellation of the source}

\begin{proof}[Proof of Proposition~\ref{prop:ann-ward}]
Let~$F_{\rm out}$ be complex, measurable with respect to~$\mathcal E_\delta(U_0)$, with modulus at most one. Set
\begin{equation*}
 H(t)=\mathbb E[F_{\rm out}e^{\ii tY_\delta(f)}]\,.
\end{equation*}
We prove that~$G_0H'-HG_0'$ tends to zero uniformly in this observation and in~$|t|\le T$. Partition~$f$ as a finite sum of smooth functions~$g$ each supported in a disk with two fixed concentric enlargements compactly contained in~$U_0$. Take the disks small enough that each hole can be joined to the exterior avoiding the largest closed enlargement of each individual disk. Indeed removing a closed interior disk leaves the domain connected, by detouring in a slightly larger disk. A system of generic cuts may be chosen separately for every summand. The cuts may intersect one another. The phases in the original and reference matrices remain those of the full test~$f$.

\emph{Cofactors.}
Fix one summand and a replica with sign~$\sigma=1$ or~$-1$, and put~$s=\sigma t$. Gauge both Kasteleyn matrices to the whole-plane incidence signs on the largest disk. This is possible since the two signings have the same face signs there, so their quotient factors into vertex signs on a simply connected patch containing a slightly smaller disk. Allow a fixed buffer for this reduction. Define~$C_H(b,w)$ by differentiating the determinant expression for~$H$ in this replica with respect to entry~$(w,b)$ of the phased matrix, keeping the normalizing constants fixed. Allow the entry to be a formal variable even when the sites are nonadjacent. Define~$C_G$ by the same entry differentiation for the corresponding replica of the free reference pair. In the reference calculation the exterior observation is identically one.

To make the first differentiation precise, include among the observed edges all half-edges crossing any of the chosen cuts. Their states determine the two fluxes up to deterministic offsets by conservation of the matching difference. The new observations are away from the disk. Decompose the expectation over all assignments to the observed edges, multiplying by the value of~$F_{\rm out}$ on each assignment. Extend this value by zero on assignments with no completion. For each replica and assignment, forbid the absent edges by setting entries to zero and expand the determinant along the prescribed occupied edges, retaining only their terms. This leaves a signed product of entries times a determinant with their rows and columns removed. Divide by the original signed partition function at zero phase for each replica. The Kasteleyn signs ensure that this expression gives the stated expectation at the physical entries.

The rows and columns strictly inside the disk are unaffected by the prescriptions. The two adjugate identities on the remaining matrices give, in this interior,
\begin{equation*}
 K_sC_H=H I_W\,,\qquad C_HK_s=H I_B\,,
\end{equation*}
and likewise for~$C_G$ with source~$G_0$. These are identities for entries with both indices in the disk and the products use only incident sites. No invertibility at nonzero phase is needed. The modulus of~$C_H(b,w)$ is bounded by the unsigned deletion ratio~$Z(b,w)/Z$. Indeed each pair consisting of a punctured matching and an ordinary matching determines at most one assignment, and every phase has modulus one. For~$C_G$ take the empty observation list. This gives the reference deletion ratio as an upper bound, again with no inverse at nonzero phase.

Consequently the local matrix~$R=G_0C_H-HC_G$ satisfies
\begin{equation}\label{eq:ann-ward-hom}
 K_sR=0\,,\qquad RK_s=0\,,
\end{equation}
and~$|R(b,w)|=O_d(\delta^\beta)$ on separated pairs for some~$\beta>0$ by Proposition~\ref{prop:transfer} for the unmarked model, Lemma~\ref{delete} for the marked model and Lemma~\ref{lem:holes} with~$k=1$ for the reference square. Here~$|G_0|,|H|\le1$ throughout the real interval. The same bound, with a fixed constant, holds on all pairs in the middle disk. To prove this, fix~$w$ there and write~$u=R(\cdot,w)$. Choose a small fixed~$r$ with~$B_{3r}(w)$ in the largest disk, and let~$M$ be the supremum of~$|u|$ on~$B_{2r}(w)$. On~$B_r(w)$ we have~$|K_0u|\le C\delta M$ by~\eqref{eq:ann-ward-hom}. Subtract~$T_0(1_{B_r(w)}K_0u)$, of norm at most~$CrM$ by~\eqref{eq:ann-ward-inverse}. The difference has harmonic components in~$B_{3r/4}(w)$. The maximum principle on the graph disks of radius~$r/2$ and the separated bound at distances at least~$r/3$ imply
\begin{equation*}
 M\le C_r\delta^\beta+2CrM\,.
\end{equation*}
Choose~$r$ so that~$2Cr<1/2$ and absorb the last term.

\newpage
\emph{The trace.}
By the chain rule the contribution of this summand and replica to~$G_0H'-HG_0'$ is
\begin{equation*}
 \ii\sigma\sum_{w,b} K_s(w,b)(\alpha_g)_{wb}R(b,w)\,.
\end{equation*}
The support and all interpolation neighborhoods lie in the middle disk for small mesh. By~\eqref{eq:ann-ward-comm}, summing the error over~$O(\delta^{-2})$ rows, this equals
\begin{equation*}
 \ii\sigma\operatorname{tr}\big([K_s,g]SR\big)+O(\delta^\beta)
 =-\ii\sigma\operatorname{tr}(g_WK_sSR)+O(\delta^\beta)\,.
\end{equation*}
Indeed the omitted trace is~$\operatorname{tr}(g_BSRK_s)=0$ by~\eqref{eq:ann-ward-hom}. One may extend all local matrices by zero outside the largest disk when cycling the trace, since the nonzero terms only use entries within a bounded number of mesh steps of the support of~$g$. Now~\eqref{eq:ann-ward-swap} applied to each column bounds the remaining trace by~$C\delta^\beta\log(1/\delta)$, since there are~$O(\delta^{-2})$ rows. Sum over the two replicas and the finitely many summands.

By~\eqref{eq:ward-reference} we can integrate on the whole interval~$[-T,T]$. Since~$G_0(0)=1$,
\begin{equation*}
 H(t)-G_0(t)\E[F_{\rm out}]
    =G_0(t)\int_0^t\frac{G_0 H'-H G_0'}{G_0^2}(v)\,\dd v=o(1)
\end{equation*}
uniformly for~$|t|\le T$ and all admissible observations. Substitute~\eqref{eq:ward-reference} and take the supremum over the observations to get~\eqref{eq:ann-ward-main} by~$L^1$ duality. An event in the flux vectors is an allowed observation. Multiply by its indicator and divide by its probability to obtain the conditional assertion.
\end{proof}

\clearpage
\part{Global convergence with holes and the conditional loop law}\label{part:limit}

The deletion estimates entered the preceding proof only through bounds on signed cofactors at separated pairs. The resulting identity tests the field against Laplacians of compactly supported functions and therefore annihilates every harmonic term. We first obtain geometric control up to the boundary in Sections~\ref{sec:poly}--\ref{boundary}. With that control we can restore the missing boundary data in Sections~\ref{sec:field} and~\ref{sector}. Sections~\ref{sec:small} and~\ref{sec:identify} identify the fixed-height curves. Section~\ref{sec:chambers} determines the chamber law at each fixed difference. Section~\ref{sec:free-heights} first establishes convergence for the two independent matchings and for each parity class, then identifies the signs and chamber law in those mixtures.

\section{Simply connected comparison domains}\label{sec:poly}
The cuts used in the comparisons below can produce test polygons that have no prescribed kernel. We first pass from confinement of an entire loop to control of even a single visit to the moving boundary. The branch comparisons use the simultaneous bound of Proposition~\ref{p:tree} and its version with explored paths, Lemma~\ref{lem:stopped}.

For a test polygon~$P_\delta$ use the finite graph construction of Section~\ref{sec:simply}, with the same arbitrary primal boundary deletion in both copies. No kernel convergence is assumed. The estimates concern two free independent matchings. They are uniform in the choice of graphs and deletions in the sequential sense.

Write~$Q_\delta(x,R)$ for the filled polygon of faces meeting~$\overline B(x,R)$, with any one boundary primal deletion. The construction in Section~\ref{sec:reference-square} works for a disk by the same edge-connectivity argument. Its boundary lies within~$2\delta$ of the circle, and its interior contains the open disk.
\begin{description}
\item[(P)] In any sequence of test polygons~$P_\delta$ in a common box, for each~$d>0$ the probability that a loop of diameter at least~$d$ visits the~$\eta$-neighborhood of the moving polygon boundary tends to zero as first~$\delta\downarrow0$ and then~$\eta\downarrow0$.
\item[(D)] For the approximations~$Q_\delta(x,R)$ of a fixed disk, the reference collections are tight for global matching of curves. Every subsequential limit consists almost surely of mutually disjoint Jordan curves with area-zero traces, with no multiple traversals or repeated copies.
\end{description}

\begin{lemma}\label{lem:patch}
The estimates \textup{(P)} and \textup{(D)} hold. In addition, for boundary parametrizations converging uniformly up to reparametrization to a Jordan curve, the whole ensemble converges globally to nested~$\CLE$ in its interior.
\end{lemma}
\begin{proof}
Use Theorem~\ref{t:boundary} in the common box. To control the loops that leave the boundary layer we apply Theorem~\ref{th:local} after choosing basepoints separately in each kernel component. A trace meeting a window has its fill meeting that window. This direction of the implication suffices here.

For a fixed~$s>0$ first consider loops visiting points at distance at least~$s$ from~$\partial P_\delta$. On any subsequence take a further subsequence with the closed complements converging on the sphere to~$F$. This set is connected and contains the exterior of the box. Each complementary component is simply connected and is the kernel from any one of its points. All the possible visits at depth~$s$ eventually lie in finitely many closed disks compactly contained in these components. This follows by covering the compact set in the box at distance at least~$s/2$ from~$F$ with the interiors of such disks. For each disk, the trace version of the matching in Theorem~\ref{th:local} matches the loops of diameter at least~$d$ meeting it to a finite list of limit loops of diameter at least~$d/2$ meeting a slightly larger compact disk. Each of the latter loops has positive distance from~$F$. Hausdorff convergence of the complements and the coupling therefore exclude visits within a vanishing distance of~$\partial P_\delta$ by the matched loops, in probability. A finite union bound suffices. The remaining loops lie entirely in the layer of width~$s$, so~\eqref{e:strip} applies as~$s\downarrow0$. This argument needs no regularity of a limiting polygon.

For a fixed limiting Jordan domain, uniform convergence of the boundary parametrizations gives kernel convergence by winding and compact inclusion, and Hausdorff convergence of the boundaries. Theorem~\ref{th:global} gives the global assertion. The polygons~$Q_\delta(x,R)$ have kernel convergence and Hausdorff boundary convergence by the inner and outer concentric disk bounds, so Theorems~\ref{th:global} and~\ref{th:local} give \textup{(D)}. We record one further consequence for Proposition~\ref{prop:regular}. The disk limit misses any given interior point almost surely. Indeed the countable union of traces has zero area, so Fubini gives the assertion at almost every point. Disk automorphisms make the hit probability constant. A homeomorphism of a closed Jordan domain onto the closed disk, extended across the boundary, preserves the asserted curve convergence by uniform continuity on a compact neighborhood.
\end{proof}

\section{Boundary visits in an annulus}\label{sec:ann-boundary}

A local comparison near either boundary component suffices to exclude visits by macroscopic loops. We first compare the dual branches to a wired tree. Their law changes by a factor determined by the odd winding walks that hit the branches. We then cut the annulus away from the observation window and recover the primal arrows from the same branches.

\begin{proposition}\label{prop:ann-boundary}
Assume \textup{(P)}. Suppose the two boundary cycles of~$A_\delta$ converge in Hausdorff distance to the corresponding Jordan curves of~$A$ and that the inner cycle eventually surrounds a fixed point of the open hole. For the loop collection~$\mathcal L_\delta$ of two independent matchings and every~$a>0$,
\begin{equation}\label{eq:ann-visit}
 \lim_{\eta\downarrow0}\limsup_{\delta\downarrow0}
 \mathbb P\big(\exists\gamma\in\mathcal L_\delta\colon
 \operatorname{diam}\gamma\ge a,\ 
 \operatorname{dist}(\gamma,\partial A)\le\eta\big)=0\,.
\end{equation}
The same conclusion holds with the matchings conditioned on any fixed~$X_1=h_1$, $X_2=h_2$ as in Theorem~\ref{thm:count}.
\end{proposition}

\begin{proof}

\emph{The dual forest.}
Keep the two omitted faces as distinct dual roots, recording the actual edge at each exit. In a matching direct each primal or interior dual vertex across the edge whose midpoint it uses. The dual edges selected this way form a forest with rooted tree components and possibly unicyclic components. Every cycle is essential. In fact, a contractible directed cycle of either color traps vertices of the other color. Their outgoing paths cannot cross the cycle and hence produce a strictly enclosed cycle. Iteration contradicts finiteness.

If the unoriented dual forest~$F_*$ has~$m$ essential cycles, its probability is
\begin{equation}\label{eq:ann-crsf}
 \frac{4^m}{\det L_\delta(-1)}\prod_{e^*\in F_*}c_e^{-1}\,.
\end{equation}
To verify the converse needed in this formula, use the primal and dual incidence matrices with holonomy~$-1$ and both dual roots omitted. Their column spaces are orthogonal complements by the corner cancellation and Euler's formula. The square dual minor on~$F_*$ has absolute determinant~$2^m$, by removing tree leaves and evaluating each remaining cycle. Hence the complementary primal minor is invertible. Indeed a vector in the primal column space vanishing on the complementary rows would be supported on~$F_*$ and orthogonal to the invertible dual minor there. The same leaf calculation, or the incidence ranks component by component, gives one essential cycle in each primal component. There are~$m+1$ such components. The faces of the complementary primal graph correspond to the~$m+2$ dual components including the two rooted trees, and the primal graph has equally many vertices and edges. Euler's formula gives the count. Thus the independent cycle orientations give~$2^{2m+1}$ matchings, each with the same weight proportional to~$\prod_{e^*\in F_*}c_e^{-1}$. Cauchy--Binet for the dual minors gives the normalization in~\eqref{eq:ann-crsf}. In this expansion a nonzero square minor must have as many edges as nonroot vertices in each component, leaving only rooted trees and unicycles with nontrivial holonomy.

\emph{Comparison of rooted branches.}
For a deterministic set of dual starts prescribe their branches all the way to the roots, requiring them all to reach a root. Denote the prescribed arrows by~$W$ and their nonroot vertices by~$V(W)$. Compare with an ordinary weighted spanning tree with the two roots wired together and the exit edges retained. Write~$L_\delta^W(z)$ for the principal submatrix outside~$V(W)$. After fixing the outgoing arrows on~$W$, every vertex of~$V(W)$ acts as an additional root for the remaining choices. A path entering~$W$ necessarily reaches a true root. The prescribed edge weights cancel from the ratio of the two probabilities. Thus, for every prescription of positive wired probability,
\begin{equation}\label{eq:ann-ratio}
 \frac{\mathbb P_{\rm ann}(W)}{\mathbb P_{\rm wired}(W)}
 =\frac{\det L_\delta^W(-1)}{\det L_\delta^W(1)}
  \frac{\det L_\delta(1)}{\det L_\delta(-1)}
 =\exp\big(-2\lambda_\delta\{\text{odd winding walks hitting }V(W)\}\big)\,.
\end{equation}
Here~$\lambda_\delta$ is the loop measure of the killed dual walk, with each rooted closed walk of length~$n$ weighted by its transition product divided by~$n$. The last identity follows by expanding the logarithms of the four determinants. Deleting vertices removes exactly the walks meeting them.

Write~$d_\delta(x)=\operatorname{dist}(x,\partial A_\delta)$. We shall use
\begin{equation}\label{eq:ann-odd}
 \lim_{s\downarrow0}\limsup_{\delta\downarrow0}
 \lambda_\delta\{\text{odd winding walks visiting }d_\delta\le s\}=0\,.
\end{equation}
For this, exhaust~$A$ by the images~$B$ of concentric subannuli compactly contained in a circular uniformization. Approximate the two smooth boundary curves of each fixed~$B$ by simple primal cycles. One construction takes, for each curve, the outer cycle of all faces meeting its closed Jordan fill. The faces meeting the open fill are connected across edges by polygonal paths. At a boundary contact include all incident faces, which attach successively along edges. Their union graph is two-vertex-connected since each face cycle attaches along an edge. Its outer cycle surrounds the fill and lies within~$2\delta$ of it. This gives annuli~$B_\delta$ eventually contained with a fixed buffer in~$A_\delta$. Walks staying in~$B_\delta$ have the same weights and windings in both domains. For sufficiently small~$s$ the mass in~\eqref{eq:ann-odd} is bounded by the difference of the two total odd winding masses. Each total equals half the logarithm of the determinant ratio at~$-1$ and~$1$. By Lemma~\ref{lem:mass}, their limits are continuous functions of the conformal modulus. As~$B$ exhausts~$A$ the moduli converge, proving~\eqref{eq:ann-odd}.

\emph{Cutting away from a window.}
Fix~$x\in\partial A$ and choose a disk~$U=B(x,r)$ so small that~$B(x,4r)$ misses both the fixed point in the hole and the opposite boundary and two disjoint crosscuts can be drawn away from this larger disk. To obtain the discrete cuts, take two disjoint polygonal paths in the plane from the interior of the hole to the unbounded exterior, avoiding~$\overline B(x,4r)$. Such paths can be chosen in a thin tube about one simple path, on reducing~$r$ if necessary. Approximate them by primal paths in disjoint fixed tubes, following the boundaries of successive faces met by each path and erasing loops. Keep the part up to the first hit of the outer cycle starting at the last preceding hit of the inner cycle. The paths may start near the fixed point surrounded by the inner cycles and finish outside a common box. The endpoints of the untrimmed paths then stay strictly in the respective complementary components. Planarity thus gives two vertex-disjoint crosscuts. The two regions between them are simple primal polygons, denoted by~$P_\delta^1,P_\delta^2$. Keep both polygons, since either can meet~$U$. In each delete a primal vertex on its boundary arc belonging to the opposite component of~$\partial A_\delta$.

For~$t>0$ inspect all white vertices in~$U$ with~$d_\delta\le t$. Take as starts all their incident nonroot dual vertices. Run Wilson's algorithm~\cite[Chapter~4]{LP} first from these starts, coupling the wired annular tree with independent wired trees in the two polygons. Use the same walks in each portion until they hit a cut, stop on a previously drawn branch or exit at a true boundary. The common wired root retains the exit labels, and walks in distinct portions cannot meet before reaching a cut or a root. In each polygon the starts have boundary distance at most~$t+2\delta$. By Lemma~\ref{lem:stopped} with no added paths, for each fixed~$0<b<r$ all their branches have diameter at most~$b$ with probability tending to one as~$t,\delta\downarrow0$ jointly. A first stop at a cut would leave its exit on the corresponding polygon branch, contradicting the diameter bound. The coupling therefore succeeds with probability tending to one. In particular all wired branches under consideration exit on the observed boundary component and stay in~$B(x,3r)$.

On this event~$V(W)$ lies in the layer of width~$t+2\delta+b$. By~\eqref{eq:ann-ratio} the two branch laws have common mass at least the wired probability of this event times the exponential in~\eqref{eq:ann-ratio} with the whole layer in place of~$V(W)$. More precisely one may sum the smaller probabilities over the wired prescriptions with all branch diameters at most~$b$. Taking~$t,\delta\downarrow0$ and then~$b\downarrow0$ in~\eqref{eq:ann-odd} shows that the total variation error tends to zero, including the possibility that an annular branch reaches a cycle. We may thus couple these annular branches to the two polygon trees with the same error.

\emph{Recovering the primal arrows.}
The branches decide every observed midpoint used by a dual arrow. At any remaining midpoint the primal edge~$e$ belongs to the complementary graph. Add~$e^*$ to the dual paths from its endpoints. If they merge before exit, stop at their first meeting. Otherwise join the distinct exits by a simple arc in the true complementary component, using the crossing points on the boundary. This includes the case of a boundary edge, when one end is already an exit. The resulting Jordan curve~$J$ meets the complementary primal graph only across~$e$. It works for both the annulus and its polygon, since the closing arc stays outside both.

Consequently~$e$ is a bridge in its primal component. In the annulus it points to the side of~$J$ containing that component's essential cycle~$C$. This is the side containing the opposite boundary. Indeed, in the merger case~$J$ lies in~$B(x,3r)$, which cannot contain~$C$ since the disk misses a fixed point of the hole. In the exit case, for outer exits~$J$ meets the exterior and is disjoint from~$C$, so the closed Jordan fill of~$C$ connects~$C$ to the inner boundary without meeting~$J$. For inner exits~$J$ meets the hole and is disjoint from~$C$, so it lies inside~$C$ and the closed exterior of~$C$ connects the cycle to the outer boundary. The deleted vertex in the polygon is on this same side. Its complementary primal tree points to the deletion, so the arrow at~$e$ agrees as well. For this correspondence, the complement of a polygonal primal tree is a tree to the wired dual root. Orienting the two trees to their roots gives the unique matching with these allocations. Conversely the descent argument excluding contractible cycles forces both trees. The weight is the primal tree weight, or equivalently the dual tree weight times the product of all~$c_e$. Thus the observed matching edges agree with those of the polygons with probability tending to one. The comparison holds for two independent copies by taking the two couplings independently.

\emph{A visit forces a visible arc.}
Cover~$\partial A$ by finitely many disks~$B(x,r/2)$ as above. Fix a window and fix~$0<t<r/4$. A loop of diameter at least~$a$ visiting~$y\in B(x,r/2)$ with~$d_\delta(y)\le\eta<t/4$ has a subarc from~$y$ to distance~$q=\min(a/4,t/4,r/4)$ from~$y$, stopped at the first such point. All incident midpoints along this arc lie in~$U$ at depth at most~$t$ for small mesh. On successful comparison the arc therefore belongs to a loop in a single polygon, of diameter at least~$q$ and within~$\eta$ of its own boundary. At fixed~$t$, the simply connected estimate proved above makes this probability vanish as~$\delta\downarrow0$ and then~$\eta\downarrow0$. Now send~$t\downarrow0$ to remove the comparison error. Summing over the windows and using Hausdorff convergence of the boundaries gives~\eqref{eq:ann-visit}. Conditioning the two matchings costs at most the factor~$[\mathbb P(X_\delta=h_1)\mathbb P(X_\delta=h_2)]^{-1}$, bounded by Theorem~\ref{thm:flux}.
\end{proof}

\section{Local comparison by directed edges}\label{sec:regularity}

For comparisons on a fixed interior window see~\cite[Theorem~5.3]{BL} for one matching and~\cite[Lemma~3.5 and its proof in Appendix~C]{Goel} for a pair on the square grid. We compare both multiply connected models with a simply connected polygon on the same graph. A prescription of directed edges has a determinant. On an interior disk its kernel differs from a wired Green kernel by a harmonic function. We first bound the cost of that difference independently of the number of prescribed edges. We then show that, throughout a compact set at once, one of the two colors of arrows determines the matching in a small disk. The choice of color may vary with the center and with the matching.

In this section and Section~\ref{sec:metric} write~$\mathsf X$ for the free single-matching law in the unmarked annulus or the marked domain. Compare it with the disk model~$Q_\delta(x,R)$ of Section~\ref{sec:poly} on the same ambient graph. Let~$\ell_{x,\rho}$ record the partner of every white midpoint in~$B(x,\rho)$.

\begin{theorem}[Local comparison]\label{th:picture}
Fix a compact set~$K$ in the limiting open domain and take~$b>0$ so small that its closed~$40b$-neighborhood is interior. There is~$C<\infty$ such that for every~$\varepsilon>0$ one can choose~$0<t<b/10$ and, at every sufficiently fine mesh, a single event~$G$ with~$\PP_{\mathsf X}(G^c)\le\varepsilon$. For all~$x\in K$ and all local configurations~$\lambda$,
\begin{equation}\label{eq:picture}
 \PP_{\mathsf X}(G,\ \ell_{x,t/2}=\lambda)
 \le C\PP_{Q_\delta(x,16b)}(\ell_{x,t/2}=\lambda)\,.
\end{equation}
The constant may depend on the compact set, the domain,~$b$ and the angle bound. The ratio~$t/b$ may be taken arbitrarily small.
\end{theorem}

For two independent matchings use~$G$ in both copies. Multiplication and summation over pairs of configurations give the same comparison for every event in the pair of restrictions, with constant~$C^2$ and exceptional probability at most~$2\varepsilon$. In particular there is only one exceptional event when a finite cover is chosen after~$t$.

\subsection{Prescribing arrows in a disk}

Use either the primal or the dual network with conductances~$a$ equal to~$c_e$ or~$c_e^{-1}$ respectively. Write~$L$ for its positive Laplacian. Take a set of sites~$B$ containing those within~$8b$ of~$x$ and contained within~$17b$, with outside neighbors~$\Gamma$. In this paragraph the radius~$8b$ specifies an open disk. Take~$Y\subset B(x,3b)$ and prescribe a neighbor~$g(y)$ for each~$y\in Y$. Denote the difference~$u(y)-u(g(y))$ by~$D_g u(y)$. Let~$G_B$ be the Dirichlet inverse, extended by zero, and~$H(z,u)$ the probability of exit at~$u\in\Gamma$.

\begin{lemma}\label{lem:arrow-det}
Suppose that~$L\psi_{y'}=\ind_{\{y'\}}$ on~$B$ for each~$y'\in Y$. For each~$u\in\Gamma$ suppose the values~$\psi_{y'}(u)$ as functions of~$y'$ extend to a harmonic function~$F_u$ on the sites in~$B_1=B(x,5b)$, bounded by~$M$ there and on their outside neighbors. For all sufficiently small~$\delta/b$,
\begin{equation*}
 \big|\det(D_g\psi_{y'}(y))_{y,y'\in Y}\big|
 \le C(M,\theta_0)\det(D_gG_B(\cdot,y')(y))_{y,y'\in Y}\,.
\end{equation*}
\end{lemma}

\begin{proof}
The right determinant times~$\prod_{y\in Y}a_{y,g(y)}$ is the probability of the arrows under the wired law on~$B$. Replace the rows of~$L_B$ at~$Y$ by the prescribed single-edge rows and multiply on the right by~$G_B$. The other rows become identity rows, and the matrix-tree theorem gives the assertion. If the walk forced to take~$g$ on~$Y$ and ordinary elsewhere has a closed class inside~$B$, take a stationary measure of that class. Pairing it with the drift of~$\psi_{y'}$ gives a left null vector of the matrix on the left, since the drift vanishes off~$Y$ on this closed class. No boundary term occurs there, as a step from the class cannot exit. In detail, for the forced transition matrix~$P$ and a stationary probability~$\pi$ supported on the class,
\begin{equation*}
 0=\pi(I-P)\psi_{y'}=\sum_{y\in Y}\pi(y)D_g\psi_{y'}(y)
 \qquad (y'\in Y).
\end{equation*}
The measure charges~$Y$, as the ordinary killed walk has no closed class. This deals also with impossible prescriptions.

Otherwise let~$S(z,u)$ be the exit kernel of the forced walk and set~$h=H-S$ on~$Y$. Put~$M_Y=G_B[Y,Y]$ and~$T=(D_g G_B)M_Y^{-1}$, restricting the columns to~$Y$. The preceding probability is positive, so~$T$ is invertible. The functions~$H-S$ are zero at exit and harmonic off~$Y$. Such a function with values~$v$ on~$Y$ equals~$G_B(\cdot,Y)M_Y^{-1}v$. Since~$D_g S=0$, we get~$Th=D_g H$. Writing~$F=(F_u(y'))_{u,y'}$ gives
\begin{equation*}
 D_g\psi=D_gG_B+(D_gH)F=T(I+hFM_Y^{-1})M_Y\,.
\end{equation*}
It remains to bound~$|\det(I+hQ)|$ with~$Q=FM_Y^{-1}$.

Choose a site~$x_0$ nearest~$x$ and put~$\lambda_u=H(x_0,u)$. The interior Harnack inequality~\cite[Proposition~2.7(ii)]{CS} on this disk gives~$H(z,u)\le C\lambda_u$ throughout~$B_1$ and its outer neighbor layer~$\Gamma_1$. From~$\Gamma_1$ the probability of leaving~$B$ before hitting~$Y$ is at least~$c>0$. Indeed stop the submartingale~$|X_n-x|^2$ on these two sets. Its initial value is at least~$25b^2$, and the stopped values are at most~$9b^2$ on~$Y$ and~$(17b+2\delta)^2$ on exit. Thus one can take~$c=16b^2/((17b+2\delta)^2-9b^2)$. Let~$m_u=\max_{\Gamma_1} S(\cdot,u)$. From~$Y$ the forced walk must visit~$\Gamma_1$ before exiting. Stopping the ordinary part from~$\Gamma_1$ on hitting~$Y$ or exiting gives~$m_u\le C\lambda_u+(1-c)m_u$. Thus~$|h(y,u)|\le C'\lambda_u$.

Let~$\mu(y)=\sum_{z\sim y}a_{yz}\PP_z(T_{\Gamma_1}<T_Y)$, with hitting times allowing time zero. This is the equilibrium charge of~$Y$ in~$B_1$. The sum is its capacity, bounded by the energy of a cutoff equal to one up to radius~$3b$ and zero beyond~$5b$, hence by a constant. The column~$\widehat F_u=G_B(\cdot,Y)Q(u,\cdot)^{\mathsf T}$ equals~$F_u$ on~$Y$, vanishes on~$\Gamma$ and has modulus at most~$M$ by the maximum principle. In~$B_1\setminus Y$ the difference~$F_u-\widehat F_u$ is harmonic and vanishes on~$Y$. Consequently
\begin{equation*}
 |Q(u,y)|=\left|\sum_{z\sim y}a_{yz}(F_u-\widehat F_u)(z)\right|
 \le 2M\mu(y)\,.
\end{equation*}
Thus the entries in column~$y$ of~$hQ$ are bounded by~$C M\mu(y)$ since~$\sum_u\lambda_u=1$. Expand the determinant in principal minors. By Hadamard's inequality the sum of their absolute values at order~$k\ge1$ is at most
\begin{equation*}
 k^{k/2}(CM)^k\sum_{|I|=k}\prod_{y\in I}\mu(y)
 \le \frac{k^{k/2}}{k!}\left(CM\sum_y\mu(y)\right)^k\,.
\end{equation*}
The series converges independently of~$|Y|$, proving the estimate.
\end{proof}

\subsection{Comparing the two colors}

Use the incidence gauge~$[Cd,d_*]$, with the missing rows and columns of the marked model, or the annular character~$-1$ trivialized on the disk under consideration. In this comparison~$K_{\mathsf X}$ denotes that signed matrix. We will use just one analytic hypothesis on a disk with center~$x$,
\begin{equation}\label{eq:picture-kernel}
 |K_{\mathsf X}^{-1}(y,e)|\le M_0\,\delta/b
 \quad\text{if } y,w_e\in B(x,19b),\quad |y-w_e|\ge b\,.
\end{equation}
Here~$y$ may be of either color, primal or dual, among black sites. We require the disk of radius~$20b$ to be interior and unmodified. On the fixed compact sets of Theorem~\ref{th:picture} this estimate holds by the separated bound in the proof of Proposition~\ref{prop:cov} for the annulus and by~\eqref{dec} for the marked model. The local changes of gauge in the annulus have modulus one. For marked points one may first extract convergent boundary positions. A violation of uniform boundedness would persist on such a subsequence, contradicting the separated estimate.

\begin{lemma}\label{lem:arrows}
Under~\eqref{eq:picture-kernel}, a prescription of dual arrows at any subset of the faces centered in~$B(x,3b)$ has probability under~$\mathsf X$ at most a constant times its probability in~$Q_\delta(x,16b)$. The same conclusion holds for primal arrows in~$B(x,b)$ when following the prescribed arrows from every prescribed vertex first leaves their set at the same vertex. The constants depend only on~$M_0$ and the angle bound for sufficiently small~$\delta/b$.
\end{lemma}

\begin{proof}
\emph{A local potential.}
A prescription using a midpoint twice has probability zero in both models. Assume the prescribed midpoints are distinct. For primal arrows orient the corresponding edges from tail to head. For dual arrows choose the primal orientation so that the dual arrow goes from right to left. For fixed~$y'$ of the prescribed color there is a potential~$\psi_{y'}$ with increments
\begin{equation*}
 \psi_{y'}(\mathrm{head})-\psi_{y'}(\mathrm{tail})
 =
 \begin{cases}
 K_{\mathsf X}^{-1}(y',e)&\text{on primal edges},\\
 c_e K_{\mathsf X}^{-1}(y',e)&\text{on dual edges}.
 \end{cases}
\end{equation*}
Indeed the opposite block of~$K_{\mathsf X}^{-1}K_{\mathsf X}=I$ says that the increments sum to zero around every elementary face of the chosen network. A simple circuit in the disk bounds a union of these faces because the disk is interior and contains no modification. This proves path independence, using paths in~$B(x,19b)$, and the same-color block gives~$L\psi_{y'}=\ind_{\{y'\}}$. The signs follow from the negative incidence at the tail.

For the dual network take~$B$ to be the retained faces of~$Q_\delta(x,16b)$. For the primal network take all vertices of~$B(x,8b)$ with killing on exit. Set the potential to zero at one fixed point of~$\Gamma$. For each other~$u\in\Gamma$ choose a path from that point to~$u$ at radii between~$7b$ and~$18b$, of at most~$Cb/\delta$ steps. Follow a circular arc and short radial links along the boundaries of faces met by them, using the area bound in a strip of width~$O(\delta)$. These choices are independent of~$y'$. The path sum extends the boundary value as a function of~$y'$ on~$B_1$ and its outside neighbors. Each summand is harmonic there by~$K_{\mathsf X} K_{\mathsf X}^{-1}=I$, applying the weighted incidence transpose on the complete stars away from its source. Its modulus is at most~$C M_0\delta/b$ by~\eqref{eq:picture-kernel}. The required harmonic extension thus has bound~$CM_0$.

The probability of a prescription is
\begin{equation*}
 \left(\prod_{y\in Y}a_{y,g(y)}\right)
 \big|\det(D_g\psi_{y'}(y))_{y,y'\in Y}\big|\,.
\end{equation*}
Indeed all matching terms have one sign by Sections~\ref{sec:factor} and~\ref{roots}. Expanding along the specified entries and applying the complementary minor identity gives the inverse subdeterminant. The tail entries are~$-c_e$ and~$-1$ respectively, giving exactly the displayed conductances with our increments. Lemma~\ref{lem:arrow-det} now compares the law with the wired one on~$B$. For dual arrows this is precisely the desired polygon law.

\emph{Changing the primal boundary.}
The primal polygon tree is free with one boundary vertex grounded. Denote its ungrounded set by~$A$ and let~$B$ be the killed primal disk above. For~$E=A,B$ let~$G_E$ be the corresponding inverse and put
\begin{equation*}
 M_E=G_E[Y,Y]\,,\qquad
 \phi_E(z)=\PP_z(T_{E^c}<T_Y)\,,\qquad
 k_E=\boldsymbol1^{\mathsf T}M_E^{-1}\boldsymbol1\,.
\end{equation*}
For~$A$ the exit means hitting the ground in the free polygon network. We may assume~$Y\ne\varnothing$. The equilibrium potential is~$1-\phi_E=G_E(\cdot,Y)M_E^{-1}\boldsymbol1$, by its values on~$Y$ and harmonicity. Taking its charge shows that~$k_E=\sum_{y\in Y,z\sim y}a_{yz}\phi_E(z)>0$.

Let~$d$ be the common first exit from~$Y$ under the prescription. The matrix~$P_g$ of prescribed moves remaining in~$Y$ is nilpotent, since all trajectories leave. The matrix of differences factors as
\begin{equation*}
 D_gG_E=(I-P_g)\big(M_E-\boldsymbol1 G_E(d,Y)\big)\,.
\end{equation*}
Indeed the subtracted row is used only at vertices pointing out of~$Y$. The rank-one determinant formula gives~$\det(D_gG_E)=\det M_E\,\phi_E(d)$. This remains true if the probability is zero.

We compare the two factors after inserting~$k_E$. Extending a test function on~$B$ by zero to~$A$ preserves its Dirichlet energy. Maximizing twice the pairing with charges on~$Y$ minus that energy gives~$M_B\le M_A$ in quadratic form order. For~$s>0$ add~$s\boldsymbol1\boldsymbol1^{\mathsf T}$ to both sides and compare determinants. These determinants are~$\det M_E(1+s k_E)$. Divide by~$s$ and send it to infinity to obtain
\begin{equation*}
 \det M_B\, k_B\le\det M_A\, k_A\,.
\end{equation*}
Put~$U=B(x,3b)$ on the primal sites and~$\vartheta=\PP_\cdot(T_{U^c}<T_Y)$. On the outer neighbor layer of~$U$,~$\phi_B\ge c>0$ by stopping squared distance as in Lemma~\ref{lem:arrow-det}. On the same layer~$m\le\phi_A\le C m$ by a Harnack chain in the annulus of radii~$2b,4b$. Here~$m>0$, since otherwise the maximum principle would give~$k_A=0$. Thus on~$U$,
\begin{equation*}
 c\vartheta\le\phi_B\le\vartheta\,,\qquad
 m\vartheta\le\phi_A\le C m\vartheta\,.
\end{equation*}
Use these inequalities at~$d$ and at all the neighbors in the charge sums. They give~$\phi_B(d)/k_B\le (C/c)\phi_A(d)/k_A$. When~$\vartheta(d)=0$ both determinants vanish, so the comparison does not divide by an escape probability that may be zero. Multiplying by the determinant comparison and the common product of arrow weights proves the claim.
\end{proof}

\subsection{A simultaneous choice of color}

We first establish the geometric estimate under the wired disk law. We give the details of the passage from finitely many branches to all centers. This is where the estimate with an explored obstacle is needed. Lengths in this subsection can be divided by~$b$, with the mesh divided by the same number. The separation of the two trees is related to the argument of~\cite[Sections~10--11]{Sch}.

\begin{lemma}\label{lem:finite-tree}
Take a wired forest on a face set~$W$ in a fixed box satisfying the exterior condition of Section~\ref{sec:stopped}. Let~$T$ be the union of the branches from at most~$n$ deterministic starts. Fix~$d,\kappa>0$. Uniformly over these choices, with probability tending to one as first~$\delta\downarrow0$ and then~$h\downarrow0$, any two sites~$v,y$ of~$T$ with~$v$ at distance at least~$\kappa$ from the exterior and~$|y-v|\le h$ are joined in~$T$ within~$B(v,d)$.
\end{lemma}
\begin{proof}
\emph{Returns of one branch.}
We first exclude three sites in order on a single branch, the first and last within~$h$ of one another, with the first at depth at least~$\kappa$ and the middle one at distance at least~$d$ from the first. A bound on ordinary returns of the walk would allow returns erased from the final branch. We keep track of the parts still present in the chronological loop erasure.

Put~$l=d/4$. Use finitely many disks of radius~$l/2$ covering the box. For one center~$z$ let~$B$ be the closed disk of radius~$l$ on the face centers and~$O$ the set of face centers in the closed disk of radius~$2l$ with finite complementary components filled as in Lemma~\ref{lem:local-escape}. For~$h<l/2$ and small mesh the first and last sites of a violation lie in some such~$B$ and the intervening part leaves~$O$. Start Wilson's raw walk at the prescribed site and stop it on leaving~$W$. A visit begins on entering~$B$ and ends on leaving~$O$ or on killing. A further visit requires reentry into~$B$ after leaving~$O$. The probability of at least~$i$ visits is at most~$(1-q)^{i-1}$ for some~$q>0$. Indeed from outside~$O$ stop the squared-distance submartingale about~$z$ at~$B$ or killing. Its starting value is at least~$4l^2$, its value on~$B$ is at most~$l^2$ and all values up to killing are bounded by a fixed number. This gives the claim by the strong Markov property.

Cut the current erased path into maximal consecutive runs in~$O$. Count only runs that meet~$B$. A run followed by a site outside~$O$ is completed. The run containing the tip, when inside~$O$, is current. Take~$h<\kappa/2$, so a killing endpoint cannot be the later site in a close pair. A close pair consists of two sites in~$B$ in distinct runs, the earlier at depth at least~$\kappa$ and the later within~$h$ of it. Stop at the first time two completed runs contain a close pair, or at killing if such a pair involves the current run. In the latter convention we inspect the path just before the killing step as well. A violation on the final branch forces one of these events.

During visit~$i$ let~$J$ be the union of the completed counted runs. There are at most~$i-1$ such runs at the beginning, since each alternation from~$B$ to outside~$O$ along the surviving path uses a distinct earlier visit of the raw walk. Before the terminal step of the visit, completed counted runs can only lose a suffix. A return to one of them makes it current and removes the later runs. A return to an intervening run which missed~$B$ can also delete later counted runs. In the latter case either no counted run changes or at least one is deleted. In particular no completed counted run can be shortened and still remain completed in the same visit, since this would require a new step out of~$O$. Each change of~$J$ therefore decreases their number by at least one. Thus there are at most~$i$ successive intervals of constancy of~$J$ in this visit.

At the first creation of a close pair between the current run and~$J$ in such an interval, the new tip is the later point of the pair. Indeed a truncation within the current run adds no point. A truncation back to a completed run leaves a prefix of it, which cannot already make a close pair with a preceding run since we would have stopped earlier. Between visits no new point in~$B$ is added. In particular a close pair cannot first be created by completing a run without a preceding close pair involving the current run.

At this first creation time the conditional probability of leaving~$W\cap O$ before hitting~$J$ is at most~$\eta(h,\delta)$ with~$\lim_{h\downarrow0}\limsup_{\ddt}\eta(h,\delta)=0$. To see this, freeze~$J$. Each of its runs is followed by a step to the outside of~$O$. Thus~$(W\cap O)\setminus J$ satisfies the exterior condition. The tip is within~$h$ of an omitted face, but at distance at least~$\min(\kappa,l)/2$ from the outside of~$W\cap O$ for small~$h,\delta$. The exit law of the walk in this set is the exit law of a wired branch by Wilson's algorithm. An exit away from~$J$ forces that branch to have diameter at least~$\min(\kappa,l)/2$. Proposition~\ref{p:tree} in its face-set form gives the asserted uniform bound. This application concerns a fresh walk from the current tip, as allowed by the strong Markov property.

Consider the last interval of constant~$J$ before the terminal step of the first visit producing the stopping event. Its current run must acquire a close pair within that interval, since a change of~$J$ leaves no such pair. The ensuing exit occurs before the next hit of this frozen~$J$, since a hit would start a new interval. A terminal step erasing the path back outside~$O$ cannot create a new pair of completed runs. We do not stop at the beginning of the \emph{last} interval, which need not be a stopping time. Instead, in visit~$i$ enumerate the starts of the intervals in chronological order. In each, stop at the first creation described above if it occurs before the interval ends. All these tests use the erased path up to the current time. For each index~$j\le i$ the probability that this stop exists and the walk subsequently exits before hitting the frozen~$J$ is at most~$\eta(h,\delta)\PP(\text{visit }i\text{ occurs})$. A union bound therefore gives at most
\begin{equation*}
 \eta(h,\delta)\sum_{i\ge1}i(1-q)^{i-1}=\eta(h,\delta)/q^2
\end{equation*}
for this disk. The finite cover finishes the return estimate.

\emph{Adding one branch.}
Reveal the first~$n-1$ branches and remove their sites from~$W$. The remaining forest satisfies the exterior condition and has the ordinary wired law given the revealed arrows. For a prescribed error choose, by induction, a distance~$h'$ for connections in the old tree at depth~$\kappa/2$ and displacement~$d/2$. Fix~$a<\min(h',\kappa,d)/8$. By the simultaneous estimate of Section~\ref{sec:stopped}, there is~$h''>0$ such that, except with the prescribed small error, all starts within~$h''$ of the new exterior attach within displacement~$a$. This bound is conditional on the revealed arrows alone.

For~$h<\min(h'',a)/2$ a new site close to an old one at the indicated depth must then attach to the old tree, since it cannot reach the true exterior. The attachment and the old site are within~$h'$ of each other and the induction hypothesis applies, including when the new site is the one at depth~$\kappa$. If both sites are on the new branch, take the earlier one. When it is within~$h''$ of the new exterior, its remaining segment has diameter at most~$a$ on the same good event. Otherwise apply the one-branch estimate with depth~$h''$ and displacement~$d/2$, decreasing~$h$ last. This also proves the base case, with the old tree empty. The error at each step can be made arbitrarily small for fixed~$n$.
\end{proof}

For a center~$z$ say that the dual condition holds if the outgoing paths from all faces centered in~$B(z,t)$ meet by their first exits from~$B(z,b)$. More precisely, for each pair the paths up to and including the first outside site intersect. All tails used are inside the disk. For the primal condition require that all primal vertices in~$B(z,t)$ are connected inside~$B(z,b)$ by primal edges not used by dual arrows, with both ends inside. In a matching these edges carry primal arrows. The two stopped paths from the ends of such an edge intersect, and intersection is an equivalence relation because paths share their remaining part after they meet. Thus the primal condition implies the analogous meeting property for primal paths.

\begin{lemma}[Simultaneous cover]\label{lem:cover}
In a reference polygon~$Q_\delta(x,16b)$ the probability that some~$z\in\overline B(x,b)$ fails both conditions tends to zero as first~$\delta/b\to0$ and then~$t/b\to0$.
\end{lemma}
\begin{proof}
Rescale~$b$ to one. For~$\delta\le t$ and small~$t$, failure of the primal condition implies that some dual branch from outside~$B(z,1/2)$ passes within~$\sigma t$ of~$z$, where~$\sigma$ is a fixed constant. Indeed join two primal starts along boundaries of faces meeting a perturbed segment between them. All adjacent centers are within~$\sigma t$. For each crossed edge let~$f$ be the tail of the crossing dual arrow. In the absence of such a distant branch the set of faces whose paths reach~$f$ lies inside~$B(z,1/2)$. Only the arrow from~$f$ crosses the boundary of this set, since an entering arrow would add its tail to the set. Sum around its faces the differences of the indicator of the open primal component of one endpoint of the crossed edge, using as open edges the uncrossed edges in~$B(z,1)$. Interior differences cancel and every other boundary difference is zero. Thus this edge also has its ends in the same component. Doing this at every step proves the implication without any simplicity assumption on the boundary of the face set.

Fix a small error. Choose~$h_1$ for the simultaneous attachment estimate with displacement~$1/16$ and reveal the branches from an~$h_1$-net of the polygon faces. The net can be deterministic with bounded cardinality by packing. Denote their union by~$T$. Choose~$h_3$ in Lemma~\ref{lem:finite-tree} for this cardinality with depth one and displacement~$1/4$. Put~$s=\min(h_3,1)/32$. Choose~$h_2$ for the simultaneous attachment estimate with displacement~$s$. Apply both attachment estimates to the remaining forest conditionally on~$T$ alone, allowing a third of the error for each and a third for the finite-tree estimate. No conditioning on either attachment event is needed.

Take~$(1+\sigma)t<\min(h_1,h_2,s)/4$ and sufficiently fine mesh. On these three good events, if the primal condition fails then a distant branch as above reaches a site~$v$ within~$\sigma t$ of~$z$. It has joined~$T$ by then, because its start was within~$h_1$ of the net. Every face within~$t$ of~$z$ is consequently within~$h_2$ of~$T$ and attaches to it within~$s$. Its attachment cannot be at the true boundary. All attachments are at depth at least one and are within~$h_3$ of one another. They are joined in~$T$ within distance~$1/4$ of one of them. The unique tree paths between them therefore stay in~$B(z,1)$, which gives the dual condition. This reasoning works simultaneously for all~$z$.
\end{proof}

\begin{proof}[Proof of Theorem~\ref{th:picture}]
\emph{A common good event.}
Cover~$K$ by a fixed finite number of disks~$B(x_i,b)$ centered in~$K$. In each such disk the event that some center fails both conditions is decided by dual arrows in~$B(x_i,3b)$. Indeed the last step of a stopped path requires only its tail, and the faces adjacent to an observed primal edge are within~$2\delta$ of it. There are finitely many patterns at a fixed mesh. Summing the first comparison in Lemma~\ref{lem:arrows} over them bounds each failure probability by a constant times that in the corresponding polygon. The constants and the number of disks have been fixed before choosing~$t$. By Lemma~\ref{lem:cover} we can make their sum at most~$\varepsilon$. Take~$G$ to be the complement of these failures.

\emph{Reading a matching from paths of one color.}
Fix~$x\in K$ and a successful color there. Take all paths of that color from~$B(x,t)$ stopped on leaving~$B(x,b)$. All such paths have the same first outside site. Indeed two stopped paths meeting at an inside vertex agree thereafter, and a meeting at an outside vertex already identifies the exits. The set of tails therefore satisfies the common-exit hypothesis even when the first meeting is at the last vertex. There is no cycle inside the disk by the descent argument in Section~\ref{sec:ann-boundary} and the tree description of Section~\ref{roots}. A midpoint in~$B(x,t/2)$ has both ends of the chosen color among the starts. If one uses it, the partner is known. Otherwise the two paths up to their first meeting, together with the unused edge of this color, form a simple circuit in~$B(x,b+2\delta)$. The complementary edge at this midpoint crosses the circuit exactly once and has one endpoint on either side. It is the only edge that can carry an arrow of the other color across the circuit. It must point outwards, for otherwise the vertices on the inside, including its inner endpoint, have no exit and force an interior cycle. There is no root or missing edge there. Thus the local picture is determined in every matching containing the prescribed paths, including a matching of the reference polygon.

For either color sum over all stopped arrow unions realized with picture~$\lambda$ and successful condition for that color. These prescriptions are disjoint for that color, since following arrows from the specified starts determines the union uniquely. Lemma~\ref{lem:arrows} applies to every one, including the primal prescriptions because of their common exit. In the reference polygon their total probability is bounded by the probability of~$\lambda$. Adding the two color bounds proves~\eqref{eq:picture}.
\end{proof}
\section{Global tightness and simplicity}\label{sec:metric}
We use the same compactness and simplicity argument for the two models. For the marked model we separate the geometric conclusion from the estimates on the probabilities of the conditioning events.
\begin{description}
\item[(R)] In the limit all positive-diameter loops are mutually disjoint interior Jordan curves with area-zero traces. No loop is traversed more than once or repeated.
\end{description}

\paragraph{The space of curves.}
Extend the metric of Section~\ref{sec:model} to nonconstant continuous maps of the circle into a common closed box, identifying maps at distance zero. Keep the same finiteness condition at each positive diameter threshold, the multiplicities and the partial matching cost. The triangle inequality follows by composition since half the diameter is 1-Lipschitz. Distance zero gives equality of multisets by finite matching above successively smaller thresholds. Constant intervals may be collapsed by the ordered circle quotient, approximating the monotone quotient map by homeomorphisms. This preserves the order of nonconstant pieces.

The space is separable by truncation and polygonal approximation, and complete. In a Cauchy sequence take a subsequence with successive matchings of summable costs~$e_i$. On each chain of partners choose parametrizations consecutively within~$e_i+2^{-i}$ in uniform distance. An infinite chain converges uniformly. Keep its limit with multiplicity if nonconstant. A chain born after step~$j$ has limiting half-diameter at most~$\sum_{i\ge j}e_i$, and one dying after that step has half-diameter at step~$j$ bounded by the same tail if present there. Chains with positive limiting diameter above a fixed threshold therefore pass through a common finite list at a sufficiently late step. Matching along the chains, including the cost of discarding constant limits, proves convergence.

\paragraph{Which laws are compared.}
Let~$\nu_\delta$ be any probability law on pairs of matchings with density bounded by a fixed~$L$ relative to the two independent free copies of~$\mathsf X$. Say that confinement holds if for every~$d,\eta>0$ there is a compact set in the limiting open domain which contains all loops of diameter at least~$d$ with probability at least~$1-\eta$ for all sufficiently fine meshes. Theorem~\ref{th:picture} gives an event in the pair with exceptional probability at most~$2L\varepsilon$. On that event the subprobability of each pair of local pictures is at most~$LC^2$ times its reference probability. In particular, the bound applies with the same event at all centers of a cover chosen after fixing~$t$. The unmarked law at a fixed pair of sectors has bounded density by Theorem~\ref{thm:flux}, and satisfies confinement by Proposition~\ref{prop:ann-boundary} applied with \textup{(P)} from Lemma~\ref{lem:patch}. For the marked application we use Proposition~\ref{conf} and the probability lower bounds established in the first part of the proof of Proposition~\ref{field}.

\begin{corollary}\label{cor:tight}
Under \textup{(D)}, the laws~$\nu_\delta$ satisfying confinement are globally tight for the uniform loop matching metric. In particular this holds in the unmarked annulus at every fixed pair of sectors.
\end{corollary}
\begin{proof}
Fix~$d>0$ and discard an event of arbitrarily small probability so that every loop of diameter at least~$d$ is contained in a fixed compact set~$K$. Take~$0<s<d/10$. Apply Theorem~\ref{th:picture} with~$t<s/10$ and exceptional probability in the pair as small as desired. Now cover~$K$ by finitely many disks~$B(x,t/8)$ centered in~$K$.

Every passage beginning in such a disk and moving distance~$s$ crosses from radius~$t/6$ to~$t/3$. The two radii can be changed slightly to be generic along the mesh sequence. Disjoint passages give distinct traversals of this annulus, even when they belong to one loop. The number of traversals is read from the matched edges of the two copies in~$B(x,t/2)$ since all half-edges meeting the closed annulus have their midpoints there. Under the reference law this number is tight. Indeed on any subsequence take a further subsequence coupled with almost sure global convergence by \textup{(D)}. Only a finite list of limit curves above half the annular width can be involved eventually. After reparametrization, uniform closeness to these curves and their uniform continuity give a positive minimum parameter length for each traversal. This bounds the sum of the counts on that realization.

The joint local comparison transfers this tail bound at each of the finitely many centers. The exceptional probability is counted once, and the count threshold is chosen after the cover. Thus the sum of the numbers of successive displacements of size~$s$ on the loops of diameter at least~$d$ is tight. This also bounds their number since each such loop makes at least one displacement from any choice of initial point.

For a fixed bound on this sum, interpolate linearly at the successive displacement times, including the closing segment. The uniform error after reparametrization is at most~$2s$. Rounding the vertices to a finite net in the box gives finitely many approximations, with constant approximants discarded at the cost of half the original diameter. Loops smaller than~$d$ cost at most~$d/2$ each in the supremum metric. Taking~$d,s$ down to zero with summable exceptional probabilities gives a totally bounded set carrying arbitrarily high probability. At each scale the finite supports at the finitely many earlier meshes can be added to its covering net. Completeness gives compact containment.
\end{proof}

\begin{proposition}\label{prop:regular}
Under \textup{(D)} and confinement, every subsequential limit of the loop collections under~$\nu_\delta$ satisfies~\textup{(R)}. Almost surely no limiting loop passes through a given deterministic interior point.
\end{proposition}
\begin{proof}
Fix an interior compact set~$K$ and an error~$\eta>0$. Use Theorem~\ref{th:picture} in both copies with~$2L\varepsilon<\eta$. Record a single bit for the joint good event and cover~$K$ by finitely many disks~$B(x,t/8)$ as above. On success attach at each center a whole reference pair sampled from its conditional law given the observed pair of restrictions in~$B(x,t/2)$. The comparison ensures that these conditional laws are defined on every pattern used. On failure attach a fresh reference pair. By summing over the patterns the law of each attachment is bounded by~$1+LC^2$ times its reference law. The attachments need not be independent.

By \textup{(D)} and tightness take a joint subsequential limit of the ensembles and the bit, along a sequence giving the original subsequential limit. Each attached limit is absolutely continuous with respect to the corresponding disk limit, as follows by testing domination on nonnegative bounded continuous functions. Only joint tightness of a fixed finite list of ensembles is needed. Use a coupling with almost sure joint convergence, retaining the discrete pair and all the attachments by their conditional law given this list and the bit. With probability at least~$1-\eta$ the bit is eventually good, and the matched edges then agree throughout each~$B(x,t/3)$ for all sufficiently fine meshes.

We explain why this rules out even a contact at a random point of~$B(x,t/8)$. Consider a positive-diameter limit loop visiting such a point and a nonconstant parameter interval about this visit staying inside the larger ball. The matched discrete subarc belongs to a reference loop of diameter bounded below by a fixed positive displacement of the subarc. After extraction it lies on a sequence matched to one fixed reference Jordan loop. Hence its limiting image belongs to that trace. If the entire visiting loop stays in the larger ball, the same argument uses the whole loop, which agrees with an entire discrete reference loop. Here we use the parametrizations without pauses described above.

Two distinct visits with the same image point, whether on the same or on different loops, would give two disjoint discrete subarcs in the larger ball each with displacements bounded below on both sides of its central visit. Choose parameter intervals with disjoint closures, shortening them first if necessary. The reference partners must have the same limit by disjointness of reference traces, hence must be the very same discrete reference loop for large indices by one-to-one matching. In a parametrization converging uniformly to the reference Jordan curve, the central parameters must approach each other on the circle. Yet on each side of each central parameter a fixed displacement occurs before leaving its own subarc. Uniform continuity of the limiting parametrization bounds those parameter lengths below. This contradicts disjointness. Thus no distinct visits can have a common point there. The argument also shows that the traces in this smaller ball lie in a countable union of reference null traces.

The same inclusion of arcs excludes a visit to a prescribed point of~$K$, since each of the finitely many disk reference limits misses that point almost surely by the disk convergence and point avoidance proved in Lemma~\ref{lem:patch}. For this last assertion one uses point avoidance at that deterministic point in addition to the area statement in \textup{(D)}. Let~$\eta$ decrease to zero and use a countable compact exhaustion. Confinement places all positive-diameter limits in the interior. Indeed on a coupling with uniform convergence of partners, any limiting loop of diameter greater than~$2d$ leaving a given closed compact forces a loop of diameter greater than~$d$ to leave it at every sufficiently fine mesh. Taking the confinement error to zero and then~$d$ to zero finishes the proof.
\end{proof}

\section{Windows approaching a marked boundary}\label{loc}

The comparison in Section~\ref{sec:regularity} is uniform on fixed compact sets. Near a marked point we shall need to see both sides of a loop on windows whose distance from the boundary and diameter decrease together. The only estimate in that comparison which is not already expressed in rescaled units is~\eqref{eq:picture-kernel}. We prove the required bound for the marked matrix, retaining the small escape probabilities of the marked faces throughout the calculation.

\begin{lemma}\label{lem:moving-inverse}
Fix~$\kappa>0$ and~$C_0<\infty$. In the marked model take disks with~$B(x,20d)\subset\Om_\delta$,~$\dist(x,\partial\Om_\delta)\le C_0d$,~$d\to0$ and~$\delta/d\to0$. Uniformly for black sites~$y$ and midpoints~$w_e$ in~$B(x,5d)$ with~$|y-w_e|\ge\kappa d$,
\begin{equation}\label{eq:moving-inverse}
 |K^{-1}(y,e)|\le C\,\delta/d\,.
\end{equation}
The constant may depend on~$\kappa,C_0$, the limiting domain and the angle bound, and is independent of the positions of the deletions.
\end{lemma}

\begin{proof}
Use the notation of Sections~\ref{roots} and~\ref{curr}. With~$h_j$ from the proof of Lemma~\ref{forest}, put~$q_j=h_j(f_j)$ for~$1\le j\le g$. The proof of Lemma~\ref{forest} gives~$p_j\le q_j\le C p_j$. At a dual site~$y$ put~$z=y$, and at a primal site choose an incident face~$z$. Write~$m=\min_{1\le j\le g} h_j(z)>0$. On the disk of radius~$8d$ the interior gradient estimate and Harnack give
\begin{equation}\label{eq:small-harmonic}
 |d_*\omega_j^\delta(e)|\le C(\delta/d)m\quad(1\le j\le g)\,.
\end{equation}
Indeed for a minimizing index~$i$ use the gradient of~$h_i$ itself. Every other~$\omega_j^\delta$ is nonnegative and at most~$h_i$. A bounded Harnack chain through the disk bounds~$h_i$ there by~$Cm$. All these estimates concern full stars.

\emph{The dual rows.}
We first check that the killed dual Green function~$G^\delta(z',z)$ is bounded for points in the disk of radius~$9d$ at separation at least~$c d$, for each fixed~$c>0$. Use~$a_z(v)=g_*(z,z)-g_*(v,z)$ from Section~\ref{sec:plane-inverse}. This whole-plane potential with pole~$z$ satisfies
\begin{equation*}
 a_z(v)=(2\pi)^{-1}\log((|v-z|+\delta)/\delta)+O(1)
\end{equation*}
by~\cite[Theorem~2.5]{CS}, with the additive normalization at the pole. Take the actual first omitted face center at exit. The Green function is the expected potential at exit minus~$a_z(z')$. The initial distance of~$z'$ from a boundary component is at most~$(C_0+10)d$. The probability of a displacement of order~$2^k d$ before killing is at most~$C 2^{-\beta k}$ by~\eqref{e:beurling} up to a fixed fraction of the component diameter. The remaining dyadic scales up to the common box are bounded in number since component diameters are bounded below. Summing this tail bounds the positive part of the expected logarithmic increase by a constant. In particular the source difference of~$G^\delta(z,\cdot)$ across~$e$ is bounded by~$C_\kappa\delta/d$ by the interior gradient estimate on a disk of radius comparable to~$\min(\kappa,1)d$.

For the restored right-hand sides of Section~\ref{curr} put~$\sigma_i=-t_i/c_{r_i}$, with the hole on the left of~$r_i$. Writing~$l(e),r(e)$ for the two incident faces, the column equations give
\begin{align*}
 Q_e(z)&=c_e^{-1}\big(G^\delta(z,l(e))-G^\delta(z,r(e))\big)
                   +\sum_i\sigma_i G^\delta(z,f_i)\,,\\
 \sigma_j&=c_e^{-1}d_*\omega_j^\delta(e)+\sum_i\omega_j^\delta(f_i)\sigma_i\,.
\end{align*}
Take absolute values in the second identity and sum over~$j$. The sum of the inner exit probabilities from~$f_i$ is~$1-p_i$, so
\begin{equation*}
 \sum_i p_i|\sigma_i|\le C(\delta/d)m\,.
\end{equation*}
From~$f_i$ stop on reaching a circle of radius~$d$ about~$z$, or on absorption. On its mesh layer~$h_i\ge c h_i(z)\ge cm$ by Harnack. Thus the hitting probability is at most~$q_i/(cm)$. The separated Green bound on that layer and symmetry give~$G^\delta(z,f_i)\le C p_i/m$. In particular
\begin{equation*}
 \left|\sum_i \sigma_i G^\delta(z,f_i)\right|
 \le \frac C m\sum_i p_i|\sigma_i|\le C'\delta/d .
\end{equation*}
This proves~\eqref{eq:moving-inverse} for dual rows even along sequences with~$m\to0$.

\emph{A primal row and its periods.}
Now let~$y$ be primal. Take the free primal Laplacian of the entire region including all marked edges, grounded at~$o$. Write~$g_y$ for its Green potential of unit source at~$y$ and put~$J_0(e)=c_e\nabla_e g_y$, where~$\nabla_e$ denotes the head value minus the tail value. Extend~$V(e)=K^{-1}(y,e)$ by zero at the deleted rows~$r_i$. By~$K^{-1}K=I$, the current with entries~$c_e(V(e)-\nabla_e g_y)$ has zero divergence at all vertices, including~$o$ by summation. On the sphere it equals~$d_*\phi$ for a function of all the faces, including the holes, with exterior value zero. Indeed integrating this current along dual paths is independent of the path by summing the divergences enclosed by each simple dual cycle. The dual block equation gives~$d_*^{\mathsf T}V=0$ on retained faces, and~the increment of~$g_y$ sums to zero around them. Thus~$\phi$ is dual harmonic there. With~$T_j$ its value at hole~$j$, we have
\begin{align*}
 V(e)&=\nabla_e g_y+c_e^{-1}\sum_j T_j d_*\omega_j^\delta(e)\,,\\
 T_i-\sum_j\omega_j^\delta(f_i)T_j&=-J_0(r_i)\,.
\end{align*}
The second line is the zero value of~$V$ at~$r_i$. At an index maximizing~$|T_i|$ the left side has modulus at least~$p_i\max_j|T_j|$. We show that~$|J_0(r_i)|\le Cq_i/m$ for every~$i$.

The current~$J_0$ is the expected signed path current from~$y$ to~$o$ in the weighted primal spanning tree, with the sign chosen to give divergence one at~$y$ for our incidence convention. To see this, remove an edge used by the path. One obtains a spanning forest with two components separating~$y$ and~$o$. For any fixed such forest, adding any edge between the components gives a tree, and the contribution to the expected current divided by that edge's conductance is the same forest weight times the signed increment of the indicator of the component of~$y$, divided by the tree sum. Hence the expected current divided by conductance is a gradient, and its divergence determines it uniquely.

If the path uses~$r_i$, its complementary dual tree has a path from~$f_i$ to hole~$i$ which, closed by~$r_i^*$, separates~$y$ from~$o$. Here the tree uses distinct complementary face vertices on the sphere. Its weight is the product of reciprocal conductances up to a common factor by planar duality. By Wilson's algorithm rooted at hole~$i$ this path is the erasure of a walk from~$f_i$ stopped at that hole. On the event that the resulting cycle separates~$y$ from~$o$, we claim that before its first visit to any complementary face the raw walk must have met~$\{h_i\ge c h_i(z)\}$.

Choose a fixed interior Jordan circuit separating just hole~$i$ from the other components. On a compact neighborhood of it~$h_i$ has a positive lower bound by the walk estimates of Section~\ref{roots}. To reach another complementary face the walk must first visit this neighborhood. The same is true if the path leaves the region between the hole and the circuit. Otherwise the separating dual cycle has all other complementary faces on the side of~$o$. The segment from~$y$ to the incident center~$z$ crosses no dual edge, so~$z$ lies on the cycle or on the side of~$y$. On that side there is no other boundary value, and the value at hole~$i$ is zero. If~$z$ is off the cycle, every dual path from~$z$ to a different complementary face must pass through a cycle vertex, by the embedding. Stop the walk there. The maximum principle gives a site of the cycle with~$h_i\ge h_i(z)$. This site cannot be the hole itself. Unless the raw walk first reached a different complementary face, all retained vertices of the erased path were visited before the first complementary face. In the other case the raw walk had already visited the fixed circuit neighborhood. Taking~$c$ no larger than the positive lower bound there and using~$h_i(z)\le1$ proves the claim in both cases. The dual arcs representing complementary faces can be drawn within those faces, with their incident edges ending at the corresponding boundary crossings.

Stop~$h_i$ at the indicated level or the first complementary face. Optional stopping bounds the probability by~$q_i/(c h_i(z))\le Cq_i/m$. This bounds~$|J_0(r_i)|$ as asserted. Consequently~$\max_j|T_j|\le C/m$, and~\eqref{eq:small-harmonic} bounds the correction in~$V(e)$ by~$C\delta/d$.

\emph{The free gradient.}
Put~$s=d\min(1,\kappa/8)$ and let~$\alpha,\beta$ be the extreme values of~$g_y$ on the vertices in~$B(w_e,s)$. The disk of radius~$4s$ misses the source and ground. The component of~$\{g_y\ge\beta\}$ through a maximizer reaches the source, and that of~$\{g_y\le\alpha\}$ through a minimizer reaches the ground, by the maximum principle on the free network. Put~$u=\max(\alpha,\min(g_y,\beta))$. Monotonicity and the unit Lipschitz bound for truncation give
\begin{equation*}
 \sum_a c_a(\nabla_a u)^2\le\sum_a c_a\,\nabla_a u\,\nabla_a g_y
 =u(y)-u(o)\le\beta-\alpha\,.
\end{equation*}
Between radii~$2s$ and~$3s$ pack at least~$c s/\delta$ disjoint primal circuits around the small disk. Take the outer boundaries of the face covers of concentric disks spaced by~$6\delta$, leaving~$3\delta$ at either end. Each circuit has at most~$Cs/\delta$ edges by area comparison in the boundary strip. Each meets both of the preceding connected level sets by planarity. Cauchy--Schwarz on each circuit gives energy at least~$c(\delta/s)(\beta-\alpha)^2$. Summing shows~$\beta-\alpha\le C$. The harmonic gradient estimate~\cite[Corollary~2.9]{CS} applied to~$g_y-\alpha$ in the small disk gives~$|\nabla_e g_y|\le C\delta/s$. This finishes the proof.
\end{proof}

\paragraph{A uniform comparison after dilation.}
Use coordinates~$(z-x)/d$ in the setting of Lemma~\ref{lem:moving-inverse}. For the compact unit disk choose~$b=1/64$ in these coordinates. The~$20b$-disks around its centers are contained in the disk of radius five. Lemma~\ref{lem:moving-inverse} with~$\kappa=b$ gives~\eqref{eq:picture-kernel} there with mesh~$\delta/d$ and a uniform constant. Lemma~\ref{lem:arrows} and the simultaneous cover now apply verbatim. More explicitly, all reference polygons have fixed rescaled radius~$16b$, and the only use of the bound on the ambient inverse is on the paths of length~$O(bd/\delta)$ in the proof of Lemma~\ref{lem:arrows}. Thus the event and inequality of Theorem~\ref{th:picture} hold in these coordinates with~$t$ chosen independently of the shrinking disk. The same assertion for fixed interior windows already follows from that theorem.

\paragraph{Two sides of a crossing.}
For clarity we specify the coupling used below. Cover a compact subwindow by finitely many disks of radius~$t/8$, taking~$t$ small enough that the disks of radius~$t/2$ lie in a fixed enlargement. We record the midpoints in~$B(x,t/2)$ and observe the curves in~$B(x,t/3)$. At fine mesh every half-edge meeting the latter closed disk has its midpoint in the recording disk. Attach one whole reference pair per center on the common good event as in Proposition~\ref{prop:regular}, sampling fresh reference pairs on failure. The error can be chosen arbitrarily small before the finite cover is fixed. Each attached law has a uniformly bounded density relative to the corresponding disk law. This construction uses no tightness of the original curves.

We record a further consequence. In a compact subwindow in normalized units, consider loops visiting that subwindow and leaving a fixed enlargement. Given any error tolerance, there is a radius~$\rho>0$ such that, except with at most that error in mesh limsup, each such loop has a ball of radius~$\rho$ on each side in a slightly enlarged subwindow. We can work in a finite cover by observation disks lying within the enlargement, with visits in strictly smaller concentric disks.

To prove this, suppose that for radii decreasing to zero the failure probabilities stay above~$\epsilon>0$ along a sequence of meshes tending to zero. Fix the cover and the couplings just constructed with total exceptional probability below~$\epsilon/2$. Couple the finitely many attached reference ensembles along a subsequence with almost sure global convergence, and sample the original configurations and good-event bit by their joint conditional law given the attachments. Tightness and absolute continuity of the attached limits follow from \textup{(D)} and the density bound, exactly as in Proposition~\ref{prop:regular}. Only the reference ensembles need to be tight at this stage. The probability of the limsup of events is at least the limsup of their probabilities. Thus with probability at least~$\epsilon/2$ there are infinitely many failures on successful couplings. Fix such a realization and pass to one observation disk and visit points tending to~$z$.

Every portion of a violating loop coming close to~$z$ belongs locally to a reference loop of diameter bounded below by the buffer to the observation circle. Indeed the original curve must leave this disk and agrees with the reference along the entire portion up to its exit. Only finitely many limiting reference loops can arise. At least one contains~$z$ by convergence of the visit points. Disjointness makes it unique, say~$C$. Shrink a ball about~$z$ to exclude all other members of this finite list. By uniform convergence and the one-to-one matching, only the single discrete partner of~$C$ can carry a portion of the violating loop in that ball for large indices. Choose a short parameter interval about this visit of~$C$ whose closed image is inside the observation disk. Simplicity puts the image of the complementary closed parameter arc a positive distance from~$z$. Thus in some ball about~$z$ all pieces of the violating loop agree with the corresponding reference loop, and conversely. For the converse, the matched parameter interval lies entirely inside the observation disk, contains the original visit for large indices and can be followed from it in both directions.

Inside this ball choose two smaller closed balls at positive distance from~$C$, one on each side. Winding stability puts them on opposite sides of the matched reference loop. Join their centers inside the first ball by a path transverse to the discrete edges. Both discrete loops have the same intersection parity with this path because their traces agree there. The two balls therefore lie on opposite sides of the violating loop as well. Their radii are fixed along the subsequence, a contradiction.

Use the boundary chart~$\zeta$ of Section~\ref{roots} centered at an inner mark. For the windows needed in Section~\ref{boundary} put~$\ell_r=r|(\zeta^{-1})'(\ii r)|$. On a fixed compact window in the upper half-plane in coordinates~$\zeta/r$, distortion and the Koebe quarter theorem give physical boundary distance comparable to~$\ell_r$. Indeed the chart domain agrees with~$\Om$ near the marked point. Cover the window by a bounded number of physical disks of radii~$d=c\ell_r$ with~$c$ small enough that their fortyfold enlargements stay in a fixed larger chart window. Allocate to each disk the error tolerance divided by a common upper bound on the number of disks. For each fixed~$r$ take the mesh small enough that the Hausdorff error of the boundaries is less than~$d$ and~$\delta/d$ is small. Compact inclusion at fixed~$r$ puts the twentyfold enlargements in~$\Om_\delta$. The upper distance bound in Lemma~\ref{lem:moving-inverse} follows from the Hausdorff estimate, with~$C_0$ independent of~$r$. The derivative bounds on a compact enlargement transfer the balls back to chart units. If uniformity failed in the iterated limit, we could choose~$r_j\downarrow0$ and then meshes with those boundary errors and~$\delta_j/d_j\to0$ witnessing the failure. The rescaled argument just given excludes that sequence.

\section{Boundary visits in the marked model}\label{boundary}
\begin{proposition}\label{conf}
For every~$d>0$, in the unconditioned double model,
\begin{equation*}
 \lim_{s\downarrow0}\limsup_{\ddt}
 \PP(\exists\gamma:\ \diam\gamma\ge d,\ \dist(\gamma,\partial\Om)<s)=0 .
\end{equation*}
\end{proposition}

\begin{proof}
Work on a subsequence with convergent marks and with the current limit of Proposition~\ref{currlaw}.

\emph{Rooted prescriptions.}
Fix a component~$B_i$,~$0\le i\le g$, and first consider a closed interval of~$B_i$ missing all inner marks. On the outer boundary it can include~$p_0^*$. Use the polygon of Section~\ref{roots} on sufficiently short intervals. We also need intervals near~$p_i^*$, $i>0$, which in the chart centered there have
\begin{equation}\label{window}
 1/2<|\Re\zeta|/r<3,\qquad |\Im\zeta|/r<t .
\end{equation}
Use fixed enlargements in the horizontal direction still separated from zero, say~$(1/4,4)$ for the absolute real coordinate. Negative imaginary parts outside the limiting domain are allowed in shrinking mesh errors. We show, in this second case, that for any fixed~$q>0$ the probability of a loop arc in this window with displacement~$q r$ in chart units tends to zero as~$t\downarrow0$, uniformly for small~$r$ in the sense of first taking the mesh limsup for each~$r$. The corresponding assertion in the first case uses a fixed chart interval and fixed displacement.

First explore the polygon wired branches from all retained dual ends of the midpoints in a slightly larger window. For~\eqref{window} take~$3/8<|\Re\zeta|/r<7/2$ and~$|\Im\zeta|<2tr$. At fixed~$r,t$ this includes the midpoints of every half-edge meeting the test window at fine mesh by uniform continuity. Use the same buffers at fixed scale elsewhere. We need all these branches to exit on the observed component and stay within height~$br$ in the enlarged interval, with failure probability tending to zero as~$t\downarrow0$ for any fixed small~$b$. For a fixed unscaled interval this follows from Proposition~\ref{p:tree} and uniform continuity. For the marked windows the order of limits requires a uniform estimate in chart coordinates.

\emph{The wired estimate in chart coordinates.}
Choose the half-plane chart on~$P$ and use the disk coordinate~$w=(\zeta-\ii r)/(\zeta+\ii r)$. For a fixed~$r$ use the homeomorphic extension of~$\zeta$ from Section~\ref{roots} followed by the same fractional linear map. The indicated starts have distance at most~$C t$ from the unit circle in this coordinate. Leaving the allowed buffer before exit would require a displacement at least~$c b$ for small~$t$, since on the bounded scaled interval the fractional linear map and its inverse have bounded derivatives. We show that the mesh upper limit of the probability of such a displacement tends to zero uniformly in~$r$.

We first replace~$w$ by a conformal coordinate~$w'$ smooth on a neighborhood of~$\overline P$, mapping a larger domain to the disk. It can be chosen to differ from~$w$ by less than~$t$ throughout~$\overline P$. Indeed take the outer Jordan domains bounded by level circles of the exterior Riemann map tending down to~$\partial P$, and normalize the inverse disk maps at~$w^{-1}(0)$ with the corresponding rotation. Their boundary curves converge uniformly in parametrization by the Jordan extension theorem. For clarity, the disk maps into these domains are equicontinuous up to the circle. About any circle point, among concentric arcs inside the disk of radii~$s$ to~$\sqrt{s}$ one has image length at most~$C/\sqrt{\log(1/s)}$ by Cauchy--Schwarz and the uniform area bound. Its ends cut off a boundary arc of uniformly small diameter, by uniform convergence of the boundary parametrizations to an embedding. That small arc and the short image crosscut bound the side missing the fixed interior normalization point. Thus the image of the cap of radius~$s$ has uniformly small diameter. Interior kernel convergence now gives uniform convergence on the closed disk. Inverting on~$\overline P$ gives the assertion by compactness and injectivity of the limiting map. At fixed~$r,t$ the polygons and their incident stars lie in this larger domain at fine mesh, with~$|w'-w|<2t$ on them.

We explain the changes in the proof of Lemma~\ref{lem:local-escape} for the embedded centers~$w'(x)$. Only the energy estimates and the short paths to the boundary used Euclidean distances. Choose a radius~$R$ a sufficiently small fixed multiple of~$b$. Cover the unit circle by~$O(1/R)$ disks of radius~$R/32$. For each center use only the indicated strip starts within~$R/16$, with~$t_1=R/9$. In the image take all retained faces with centers within~$8t_1$, filling bounded missing components in the dual graph. No face outside the polygon can be added, by the exterior condition. All added faces have images within~$8t_1+o(1)$ of the center. Indeed a point farther away can be joined to the outside of the unit disk along an outward ray from the center avoiding the selected closed face images, whose maximal diameter tends to zero. Pull back up to the first exit of the polygon and perturb to a chain across edges. This gives the same separation of the two exit labels as before.

Starting in the strip of distance~$C't$ from the unit circle choose at each face a dual step increasing~$|w'|$ by at least a fixed fraction of its image length. The angles between consecutive outgoing directions are at most~$\pi-2\theta_0$, so one has outward projection at least~$\sin\theta_0$ times its length after applying the differential. Conformality and the nonvanishing derivative allow half this fraction for the actual step. For this fixed map the linear approximation is uniform on the compact set of incident stars once the mesh is fine enough. Continue to the first omitted face. The radii strictly increase and, for this fixed map and fine mesh, the polygon and the first omitted neighbors have images in the unit disk. Thus each of these paths has total image length at most~$C''t$. Use these common arrows for~$p$ and put~$t_0=C''t$, increasing the constant to absorb the mesh error and taking~$t$ so small that~$C''t<R/100$. This gives the forward-closed set~$\Lambda$ and the same last-visit construction.

Use the cutoffs and the truncated logarithm in the image coordinates. On every diamond incident to a retained face, the image area is comparable to the square of its image diameter, with constants depending only on the angle bound. This follows by linear approximation on each diamond, making the relative derivative variation less than~$1/2$ before using the estimates. Image interiors are disjoint. Hence for any ring of radius~$s\ge t_0$ the sum of squared image lengths of its incident edges is at most~$Cs^2$, since at fine mesh their diamonds lie in a disk of radius~$O(s)$. This gives both cutoff energy bounds and the bounded logarithmic energy per dyadic ring. Make the largest image diameter smaller than~$t_0/10$. Whenever the truncated logarithm varies on an edge, its two incident face centers in the image are then at radii between~$2t_0$ and~$t_1/2$ from the last visit, for~$t$ small enough. The cutoff is one at both centers. The selected primal endpoints at the first and last crossings are in the two constant ranges of the logarithm. Equation~\eqref{eq:tree-tele} uses only incidence and these endpoint values and is unchanged. Neither the comparison of conditional exit probabilities nor the disjointness of the selected sets of edges depends on the coordinates. Consequently the mesh upper limit of the probability in question is at most
\begin{equation*}
 \frac{C}{R\log(R/(C''t))}
\end{equation*}
for all sufficiently small~$t$ relative to~$R$. A branch moving~$cb$ has to leave one of the indicated radius~$R$ disks even after the coordinate error. The constants are independent of~$r$. Only the mesh threshold depended on the smooth coordinate chosen for~$r,t$. This proves the required localization, with the mesh limit first.
Couple to the ordinary wired forest on~$\Om_\delta$ using the same Wilson walks throughout~$P_\delta$ up to attachment, true exit or first crossing of the artificial crosscut. A walk may leave the chart window and erase that excursion. At a first discrepancy it must cross the artificial crosscut. The polygon walk is killed there and its erased branch retains this exit, contrary to localization. This proves the comparison.

If~$W$ is such a successful ordinary branch prescription, its density after conditioning on~$\mathcal A_{\rm root}$ is the ratio of the label determinants after and before grounding its vertices with label~$i$. A change in any entry of row~$j$ has absolute value at most
\begin{equation*}
 \PP_{f_j}(T_W<T_{\partial})\sup_W(1-\omega_i^\delta).
\end{equation*}
For~$j\ne i$ the first factor is~$O(p_j)$ by the unchanged strip at the start. For~$j=i>0$ it is~$O(p_i/r)$ in~\eqref{window}. Indeed first hit a small closed neighborhood of this window, separated from the mark at chart distance~$c r$. Apply Lemma~\ref{ratio} to the hitting probability with absorption on all components. In the extended chart take a finite union of closed disks centered on the real axis, of radii comparable to~$r$, covering the prescription with a margin and staying at distance at least~$c r$ from zero. This includes possible visits just below the real axis. Absorb at the actual discrete boundary. In the limiting patch these disks cut out half-disks. The interior limit follows by stopped convergence, since the junction endpoints are polar and the open arcs are regular. The limiting bounded function vanishes on an interval of radius~$c r$ around zero and has inward derivative~$O(1/r)$ by reflection. The same proof gives~$O(p_i)$ at fixed separation. The hitting estimate is simultaneous in the successful prescriptions, since the covering disks used to bound it are deterministic. On~$W$ the second factor is at most~$Cbr+o_\delta(1)$ by boundary regularity in the chart and stopped convergence including starts tending to the boundary. At an ordinary interval the corresponding bounds are~$C p_j$ and~$Cb+o_\delta(1)$.

To make the order of limits explicit, let~$M$ have entries~$(\delta_{jk}-\omega_k^\delta(f_j))/p_j$ for~$1\le j,k\le g$ and let~$M_W$ be its version with the prescribed arrows grounded, using the \emph{original} divisors~$p_j$. For each sufficiently small fixed~$r$ the product of the two estimates gives
\begin{equation*}
 \limsup_{\ddt}\ \sup_{W\ {\rm successful}}\|M_W-M\|_\infty\le Cb.
\end{equation*}
In the row at the nearby mark the factor~$1/r$ in the hitting estimate cancels against the factor~$r$ in the boundary estimate. We take the mesh limit before varying~$r$. The bound on the right is independent of~$r$. By Lemma~\ref{forest}, the entries of~$M$ are bounded and~$\det M\ge1$. Multilinearity in the fixed number of rows gives the same bound, with a new constant, on the mesh limsup of~$\sup_W|\det M_W/\det M-1|$ over successful prescriptions. Summing the smaller of the two masses of each such prescription loses at most the ordinary failure probability and this uniform relative error. First choose~$b$ small, then~$t$ sufficiently small for this~$b$.

At an inner interval take the polygon deletion on the remote artificial crosscut. For an outer interval include the actual deletion if in the patch and otherwise take a remote deletion. For outer contacts choose patches with the limiting mark away from the two ends. The matching in the window is determined by the successful paths. Indeed the dual paths either meet or exit on the same face, where one can join their exits through the complement. The resulting fundamental cycle cuts off the same side locally in both graphs. For two exits use the short intervening boundary subarc in the patch, which stays there by boundary order and the buffer. The primal root is on the remote side except when it is on this same subarc in both graphs. In the merger case the local cycle contains no root. These conclusions hold because the paths lie in the patch and the completion by~$R^*$ is a tree. Thus the arrows agree, including at boundary edges. Take independent couplings in the two copies.

A visible arc in the smaller window is therefore an arc of a polygon loop. By Lemma~\ref{lem:patch} this polygon ensemble converges globally to nested~$\CLE(P)$. For each fixed~$r$ the normalized disk map is uniformly continuous on the closure and one may use a homeomorphic extension for the approximations. In disk units the arc has displacement bounded below in terms of~$q$ and is near the boundary within~$O(t)$. The limiting disk law is independent of~$r$ by conformal invariance. Its large loops are finite in number and interior. Using slightly relaxed inequalities proves the assertion about~\eqref{window}. At ordinary boundary points the same argument for a short arc from a near-boundary visit, with the whole inspected layer fixed before letting the visit depth tend to zero, gives confinement as in Section~\ref{sec:ann-boundary}. More explicitly at fixed layer width take a displacement less than a quarter of that width and of the buffers. A visit tending to the boundary on a large loop supplies such an arc, and its reference partner thus approaches the boundary at fixed positive diameter. Then decrease the layer width to remove the coupling error.

\emph{The marked point.}
If the proposition fails, choose shrinking layer widths and a subsequence of meshes along which the probabilities of the displayed events stay bounded away from zero. Ordinary confinement on finite covers of the boundary outside fixed neighborhoods of the inner marks excludes the portion there. Shrink those neighborhoods successively and extract a diagonal subsequence. Since there are only finitely many inner marks, for one~$i$ there exist~$\epsilon>0$ and~$\eta_\delta\downarrow0$ along this subsequence such that
\begin{equation*}
 \PP\big(\exists\gamma:\ \diam\gamma\ge d,\
                   \dist(\gamma,p_i^*)<\eta_\delta\big)\ge\epsilon .
\end{equation*}
A loop witnessing this event crosses every sufficiently small fixed chart half-ring~$r<|\zeta|<2r$ for sufficiently fine mesh. If it does not visit a compact part with~$\Im\zeta\ge tr$, the crossing supplies an arc in~\eqref{window} of displacement at least~$r/2$, for~$t$ small. By the preceding estimate choose~$t$ so this alternative costs less than~$\epsilon/8$ in mesh limsup for each small~$r$. A point of the same loop a fixed distance from all marks exists by connectedness and finiteness of the marks, choosing disjoint small neighborhoods of diameter less than~$d/2$. Ordinary confinement puts some such point in a fixed interior compact with loss less than~$\epsilon/8$.

Use the two-sided ball conclusion of Section~\ref{loc} in the compact part of the scaled ring and in that fixed compact, covering the latter by finitely many subwindows whose enlargements have diameter less than~$d$. The enlarged windows around the mark also have diameter less than~$d$ for small~$r$, by continuity at the mark. Thus the loop must leave each enlargement it visits. Let~$U_\gamma$ be the side of~$\gamma$ not containing the chosen point of hole~$i$. We can choose a smooth probability density~$B$ supported in the fixed interior, smooth probability densities~$A_r$ obtained from one fixed bump in the scaled chart, and~$c>0$ independent of~$r$ such that with probability at least~$\epsilon/2$ along the subsequence at sufficiently fine meshes,
\begin{equation*}
 \int_{U_\gamma} A_r\ge c,\qquad \int_{U_\gamma} B\ge c
\end{equation*}
for one such loop. For~$A_r$ push a fixed smooth probability density~$\varrho$ in the scaled half-plane forward under~$u\mapsto\zeta^{-1}(ru)$. Its physical density is~$r^{-2}|\zeta'|^2\varrho(\zeta/r)$. Take~$\varrho$ strictly positive on the compact enlargement in those coordinates, and~$B$ strictly positive on the fixed enlarged windows. In each case either side contains a ball of fixed radius in the corresponding coordinates, so its mass has a uniform positive lower bound. Here the two errors in the ball estimates can each be taken below~$\epsilon/8$. The two supports are disjoint for small~$r$. The ball radius is chosen before decreasing~$r$.

Let~$C_s$ be a smooth probability spread along a fixed unmarked arc of the \emph{same} boundary~$B_i$, in a conformal strip of depths~$s$ to~$2s$. Choose the arc away from both supports. For a domain~$V$ write~$\|\rho\|_{-1}^2=\langle\rho,(-\Delta_V)^{-1}\rho\rangle$ for the squared Dirichlet dual norm. For~$V=\Om$ this norm tends to zero on~$C_s$. In a straight boundary chart integrate a zero-trace test along normals and apply Cauchy--Schwarz, obtaining~$O(\sqrt s)$ times its energy norm for a bounded longitudinal density. Consider the two tests
\begin{equation*}
 X_r=\langle H_\delta,A_r-C_s\rangle,\qquad
 Y=\langle H_\delta,B-C_s\rangle .
\end{equation*}
On any connected plane domain~$V$, every smooth compactly supported test~$\rho$ of integral zero is the curl of a smooth compactly supported one-form. Cover its support by finitely many open rectangles compactly contained in~$V$, adding rectangles to make the overlap graph connected. Split~$\rho$ by a partition of unity. Pass the integral of each piece to its parent along a spanning tree, starting at the leaves, by subtracting a multiple of a unit-mass bump in the overlap and adding it to the parent. The pieces now all have integral zero. For such a piece~$f$ put~$m(y)=\int f(x,y)\,\dd x$ and take a unit-mass bump~$\chi$ in the horizontal interval. The horizontal primitive of~$f-\chi m$ and the vertical primitive of~$\chi m$, taken from the left and bottom edges, have compact support in the rectangle. Use the first as the coefficient of~$\dd y$ and the negative of the second as the coefficient of~$\dd x$, then sum the forms.

Given the uncolored overlay~$\mathcal U$, the loop signs are independent fair signs. Put~$a_\gamma,b_\gamma,c_\gamma$ equal to the masses of~$A_r,B,C_s$ on~$U_\gamma$, respectively. Replacing a bounded interior by its other side negates its coefficient in both zero-integral tests. Consequently
\begin{equation*}
 \E[X_rY\mid\mathcal U]
    =\sum_\gamma(a_\gamma-c_\gamma)(b_\gamma-c_\gamma).
\end{equation*}
Fix~$r$ now. Choose a diameter threshold~$d'<d$ below the distances of the interior supports to the chosen hole point and below all three pairwise support separations for all sufficiently small~$s$. This is possible because the strip shrinks to a closed arc disjoint from both interior supports.

Outside an event~$E_s$ whose probability tends to zero as~$s\downarrow0$ after the mesh limit, every loop of diameter at least~$d'$ has~$c_\gamma=0$. Indeed ordinary confinement excludes such traces from a small neighborhood of the arc with arbitrarily high probability. Within that neighborhood follow the extended chart down to a sufficiently small fixed negative depth. The segment at that depth and a path in the open hole to the chosen point form a compact subset of the hole. They belong to the discrete hole at fine mesh. This joins every strip point to the chosen point without crossing any of the indicated traces.

For a smaller loop the bounded fill has diameter less than~$d'$. If it excludes the hole point, at most one of the three masses on its bounded side is nonzero and the product is zero or~$c_\gamma^2$. If it surrounds the point, its bounded side misses both interior supports and its product is~$(1-c_\gamma)^2$. Thus every summand is nonnegative off~$E_s$, and on the common-loop event one of them is at least~$c^2$. The absolute contribution from~$E_s$ is at most
\begin{equation*}
 (\E X_r^4\,\E Y^4)^{1/4}\PP(E_s)^{1/2}.
\end{equation*}
For each fixed~$r,s$, Proposition~\ref{currlaw} gives the fourth moment limits by taking the difference of the two independent copies. Their limits stay bounded as~$s\downarrow0$ at this fixed~$r$, since the strip has vanishing Dirichlet dual norm, its harmonic averages are bounded, and the lattice variable has finite fourth moment. Consequently
\begin{equation*}
 \liminf_{s\downarrow0}\liminf_{\ddt}\E[X_rY]\ge c^2\epsilon/2
\end{equation*}
along our subsequence. On the other hand the current limit gives, on sending~$s\downarrow0$,
\begin{equation*}
 2\pi^{-1}\langle A_r,G B\rangle+
 2\Cov\left(\sum_j L_j\big(\langle A_r,\omega_j\rangle-\delta_{ij}\big),
             \sum_j L_j\big(\langle B,\omega_j\rangle-\delta_{ij}\big)\right).
\end{equation*}
Both terms tend to zero as~$r\downarrow0$ by boundary continuity. Indeed~$GB$ is harmonic near the chosen component with zero trace there, while~$\omega_j$ tends to~$\delta_{ij}$ uniformly on the support of~$A_r$. This contradiction excludes the marked visit. Compactness and finiteness of the marks prove the proposition.
\end{proof}

\section{Fixed sectors in the unmarked annulus}\label{sec:field}

\begin{theorem}[Annular field limit]\label{thm:gff}
Assume \textup{(P)}. For tests of integral zero this hypothesis is unnecessary. For~$n=h_1-h_2$ and~$a=\sqrt{\pi/2}$ one has, jointly on any finite list of real smooth compactly supported tests in~$A$,
\begin{equation}\label{eq:field}
 aH_\delta\ \xrightarrow{\ \mathrm{law}\ }\ \Phi_A+an\omega
 \qquad\text{given } X_1=h_1,\ X_2=h_2.
\end{equation}
Here~$\Phi_A$ is the zero-Dirichlet Gaussian free field with covariance~$G_A$.
\end{theorem}

\begin{proof}
\emph{Tests of integral zero.}
For a smooth compactly supported test~$\rho$ of integral zero on~$A$, use the rectangle construction in Section~\ref{boundary} to choose a smooth compactly supported one-form~$\alpha$ with~$\rho_\alpha=\rho$.

Use the Dirichlet dual norm of Section~\ref{boundary} on~$A$. For the fixed pair of sectors~$E_h=\{X_1=h_1,X_2=h_2\}$ we claim
\begin{equation}\label{eq:resid}
 \limsup_{\delta\downarrow0}
 \E\big[\mathbf1_{E_h}
  |\langle H_\delta,\rho\rangle-n\langle\omega,\rho\rangle|^2\big]
 \le (2/\pi)\|\rho\|_{-1}^2 .
\end{equation}
Indeed the free second moment tends to~$(2/\pi)\|\rho\|_{-1}^2+2V\ell(\alpha)^2$ by independence and~\eqref{eq:cov}. On each pair of sectors the conditional mean tends to~$(h_1-h_2)\ell(\alpha)$ by~\eqref{eq:mean}. More explicitly, put~$Y=\langle H_\delta,\rho\rangle$ and~$m_j=\E[Y\mid E_j]$ for a sector pair~$j$. For any fixed finite list~$J$ containing~$h$, at fine mesh
\begin{equation*}
 \E[\ind_{E_h}(Y-m_h)^2]
 \le \E Y^2-\sum_{j\in J}\PP(E_j)m_j^2 .
\end{equation*}
Replacing~$m_h$ on the left by its limit adds only the sector mass times the squared difference of the means. Take the mesh limsup at this finite list. Exhausting all pairs removes precisely~$2V\ell(\alpha)^2$, which proves~\eqref{eq:resid}.

Approximate~$G_A\rho$ in Dirichlet energy by smooth compactly supported~$f_j$. Then~$\|\rho+\Delta f_j\|_{-1}\to0$. The difference has zero integral and its pairing with~$\omega$ is~$\langle\omega,\rho\rangle$. Apply~\eqref{eq:resid} to the difference and use the strictly positive limiting sector probabilities. Proposition~\ref{prop:ann-ward} gives the Gaussian limit on~$-\Delta f_j$ with variance~$(2/\pi)\|\nabla f_j\|_2^2$. This proves~\eqref{eq:field} on integral-zero tests.

\emph{Fixing the additive constant.}
Take nonnegative smooth probability densities~$\eta_j$ uniform in the horizontal coordinate of the cylinder, supported at heights~$1/j<y<2/j$, transported as measures to~$A$ for large~$j$. Then~$\|\eta_j\|_{-1}^2\le 2/j$ by the horizontal zero mode, and~$\langle\omega,\eta_j\rangle\to0$. Put~$B_j=\langle H_\delta,\eta_j\rangle$. We show that~$B_j$ tends to zero in probability in the successive limits~$\delta\downarrow0$, $j\to\infty$.

Call the geometry good if no essential loop encloses any point of either support and no contractible loop encloses points of both supports for~$\eta_j,\eta_l$, with~$l>2j$. Here enclosure may include the trace. The probability of failure vanishes in the order~$\delta\downarrow0$, $l\to\infty$, $j\to\infty$. Indeed an essential loop reaching around a point at height~$y$ must meet a path from there towards the exterior. The entire outer strip of heights at most~$2/j$ is uniformly close to the outer boundary by continuous extension of the conformal map. The path can be prolonged a short distance into the open exterior, to a point outside the discrete domain for all small meshes. One may use a finite cover of the outer boundary by small balls each containing such an exterior point. Essential loops have a fixed diameter lower bound. For fixed~$j$ a loop enclosing points of both supports has diameter bounded below as~$l\to\infty$ and must visit the analogous outer strip neighborhood for~$l$. Proposition~\ref{prop:ann-boundary} applies in both cases.

Given the geometry and sectors on the good event,~$B_j$ and~$B_l$ use disjoint sets of independent fair contractible signs. In particular
\begin{equation*}
 \PP_h(|B_j|>c)\le\PP_h(\text{bad geometry})+
                          2\PP_h(|B_j-B_l|>c).
\end{equation*}
Indeed, if~$|B_j|>c$, a symmetric independent~$B_l$ has probability at least one half of giving the opposite weak sign. The difference is an integral-zero test. Apply the closed-set bound for weak convergence to~$\{|x|\ge c\}$ for this difference. The limiting Gaussian has mean~$n\langle\omega,\eta_j-\eta_l\rangle$ and variance~$(2/\pi)\|\eta_j-\eta_l\|_{-1}^2\le (2/\pi)(4/j+4/l)$, both tending to zero in the specified order. This uses no convergence of conditional second moments. This proves the claim. Now subtract~$\eta_j\int\rho$ from any test, pass to the limit at fixed~$j$, and let~$j$ tend to infinity. Linear combinations give the joint assertion.
\end{proof}

\section{Free fluxes and fixed sectors in the marked model}\label{sector}
\begin{proposition}\label{field}
In the free marked model with convergent marks, take a representative of the class~$e$ in Corollary~\ref{cor:fixed-shift}. The median-centered vector~$X$ is tight and every subsequential limit has law~$N+j$ for some~$j\in\ZZ^g$, where~$N$ has mass function~$\mu_e$. The difference~$D$ converges in total variation to the difference of two independent copies of~$N$.

Allow arbitrary moving marks and fix~$n\in\ZZ^g$. Prescribe either~$D=n$ alone or both single matching sectors with difference~$n$. For the latter take fixed integer offsets from the coordinate medians or two integer flux vectors at bounded distance from their respective means. The probabilities of these events have positive lower limits. Let~$\Psi_n$ be the field in~\eqref{eq:shifted-field}. Under either conditioning we have, jointly on every finite list of smooth compactly supported tests,
\begin{equation*}
 aH_\delta\ \Longrightarrow\ \Psi_n .
\end{equation*}
The curves are globally tight, and all subsequential limits consist of mutually disjoint interior Jordan loops with zero-area traces, each traversed once and with no repeated copies.
\end{proposition}
\begin{proof}
\emph{Approximating the boundary labels.}
Begin on a subsequence with convergent marks. Use the free law and the current limit of Corollary~\ref{cor:fixed-shift}. In a fixed chart avoiding the limiting marks on component~$i$, including~$i=0$, use for~$C_{i,k}$ the pushforward into the physical domain of~$\rho(x)s_k^{-1}\eta(y/s_k)\,\dd x\,\dd y$ with fixed smooth compactly supported probability densities, $\supp\eta\subset(1,2)$ and~$s_k\downarrow0$. The normal integration bound of Section~\ref{boundary} gives dual norm~$O(\sqrt{s_k})$. In comparing strips take the mesh limit first, then~$l\to\infty$, then~$k\to\infty$. Put~$D_0=0$. We claim
\begin{equation*}
 \langle H_\delta,C_{i,k}\rangle-D_i\longrightarrow0
 \quad\text{in probability as first }\ddt\text{ and then }k\to\infty .
\end{equation*}
Choose~$d>0$ below the common lower diameter bound for essential loops, using one closed disk in each open hole. Write~$K_k=\supp C_{i,k}$ and~$r_k=\dist(K_k,\partial\Om)>0$. In the extended boundary chart take the closed strip over the support of~$\rho$ from depth~$-s_k$ to~$2s_k$. With probability tending to one in the stated order, no trace of diameter at least~$d$ meets this strip by Proposition~\ref{conf}. For fixed~$k$ its negative edge lies in the appropriate discrete complementary component at fine mesh. Connecting down to that edge as in Section~\ref{boundary} shows that all large loops together contribute exactly~$D_i$ on both~$K_k$ and~$K_l$ for~$l$ large.

If the fill of a smaller loop meets both supports, its diameter is at least~$r_k/2$ for sufficiently large~$l$, since~$K_l$ is uniformly close to~$\partial\Om$. It is contractible and hence excludes the chosen hole point, or infinity in the outer case. A path from its point in~$K_l$ down to depth~$-s_l$ and then through the corresponding complementary component must cross its trace in the strip of index~$l$. At fixed~$k$, Proposition~\ref{conf} at threshold~$r_k/2$ excludes this event as~$l\to\infty$ after the mesh limit. Conditional on any such uncolored configuration the two errors are independent symmetric sums, since they use disjoint sets of loop signs. If the first error has modulus greater than~$c>0$, the second has the opposite weak sign with conditional probability at least~$1/2$. Integrating gives the bound
\begin{align*}
 \PP\big(\big|\langle H_\delta,C_{i,k}\rangle-D_i\big|>c\big)
 &\le \PP(\text{exceptional geometry})\\
 &\quad+2\PP\big(\big|\langle H_\delta,C_{i,k}-C_{i,l}\rangle\big|>c\big).
\end{align*}
The difference of the tests has integral zero. Its pairing with~$H_\delta$ tends to zero in the stated iterated limits by Proposition~\ref{currlaw}, since both test energies vanish and their harmonic averages have the same limit. This proves the claim.

\emph{Recovering the integer fluxes.}
For~$1\le i\le g$ put~$\rho_{i,k}=C_{i,k}-C_{0,k}$, identifying each measure with its smooth density. This test has integral zero. The rectangle construction in Section~\ref{boundary} gives a smooth compactly supported form~$\alpha_{i,k}$ with~$\curl\alpha_{i,k}=\rho_{i,k}$. The two centering constants cancel under subtraction. By Stokes' formula in Section~\ref{sec:variance},
\begin{equation*}
 W_{\delta,i,k}^{(1)}-W_{\delta,i,k}^{(2)}
 =\langle H_\delta,\rho_{i,k}\rangle,\qquad
 W_{\delta,i,k}=Z_\delta(\alpha_{i,k})\,.
\end{equation*}
For each fixed~$k$ these differences are tight by Proposition~\ref{currlaw}. The estimates on the two strips show that they approximate~$D_i$ in probability in the iterated limit. Given~$\eps>0$, first choose~$k$ with
\begin{equation*}
 \limsup_{\ddt}\PP\big(|D_i-\langle H_\delta,\rho_{i,k}\rangle|>1\big)<\eps/2\,.
\end{equation*}
For this fixed~$k$ choose~$M$ with~$\limsup_{\ddt}\PP(|\langle H_\delta,\rho_{i,k}\rangle|>M)<\eps/2$. Then~$\limsup_{\ddt}\PP(|D_i|>M+1)<\eps$. This proves tightness of each coordinate and hence of~$D$.

Write~$m_{\delta,i}$ for the chosen integer median of~$S_i$. On~$\{S_i^{(1)}>m_{\delta,i}+T,\ S_i^{(2)}\le m_{\delta,i}\}$ one has~$D_i>T$. Independence and the median property give
\begin{equation*}
 \PP(X_i>T)\le 2\PP(D_i>T),\qquad
 \PP(X_i<-T)\le 2\PP(D_i<-T)\,,
\end{equation*}
where the second bound uses~$\{S_i^{(1)}<m_{\delta,i}-T,\ S_i^{(2)}\ge m_{\delta,i}\}$. Thus~$X$ is tight.

Pass to a joint limit of one copy of~$X$ and the countable array~$(W_{\delta,i,k})$, retaining also the currents for any further countable family of zero-integral tests. This is possible by coordinate tightness, choosing compact sets with summable error probabilities. Denote the limiting integer vector by~$X_\infty$. By Proposition~\ref{currlaw} the limiting array has the joint law of
\begin{equation*}
 W_{i,k}=\pi^{-1/2}\langle\Phi,\rho_{i,k}\rangle
       +\sum_{j=1}^g L_j\langle\omega_j,\rho_{i,k}\rangle\,.
\end{equation*}
The first term has variance~$O(s_k)$ by the dual norm bound. The harmonic averages tend to~$\ind_{\{i=j\}}$ by continuity of the boundary values. The array thus recovers~$L_i$ as the~$L^2$ limit of~$W_{i,k}$. In particular this vector is defined on the same space as~$X_\infty$, even though the current limit alone initially specifies no coupling with the integer fluxes.

Take two independent copies of the joint limit. For fixed~$k$ the expectation of
\begin{equation*}
 1\wedge\big|X_{\infty,i}^{(1)}-X_{\infty,i}^{(2)}
                 -W_{i,k}^{(1)}+W_{i,k}^{(2)}\big|
\end{equation*}
is the limit of the corresponding discrete expectation, by convergence of product laws and bounded continuity. The latter limit tends to zero as~$k\to\infty$ by the strip approximation. Replacing the~$W_{i,k}$ by their~$L^2$ limits gives almost surely
\begin{equation}\label{eq:flux-coupling}
 X_\infty^{(1)}-X_\infty^{(2)}=L^{(1)}-L^{(2)}\,.
\end{equation}
Two independent copies of~$X_\infty-L$ therefore agree almost surely. Every Borel set has probability equal to its square under this law. Applying this to half-lines with rational endpoints in each coordinate shows that~$X_\infty=L+b$ for a deterministic vector~$b$. Write~$L=N-\E N$ in this representation. Since~$N$ and~$X_\infty$ are integer-valued,~$j=b-\E N\in\ZZ^g$ and~$X_\infty=N+j$.

When the marks converge, Corollary~\ref{cor:fixed-shift} fixes the class of~$e$ on every extraction. The translation~$j$ may depend on the extraction and the choice of medians. It cancels in~\eqref{eq:flux-coupling}. Thus every subsequence gives the same further limit~$N^{(1)}-N^{(2)}$ for~$D$. Convergence on~$\ZZ^g$ is in total variation. Indeed probabilities of individual lattice points converge by testing on open cubes of radius less than~$1/2$ and both tails outside a sufficiently large finite box are small. This proves the free assertions for convergent marks.

\emph{Conditioning and the field.}
For arbitrary moving marks start from any sequence and extract convergent marks by compactness. Every integer vector has strictly positive probability under~$N+j$, hence also under the difference of two copies. Independence gives strictly positive probabilities for each prescribed pair. Applying the extraction to any sequence on which one of these probabilities tends to zero proves the lower bounds for fixed median offsets and fixed differences. The same cubes about lattice points pass the joint current limits through the conditioning.

In the joint limit the centered Gaussian current is independent of~$L$ and hence of~$X_\infty=L+b$. On every zero-integral test~$\rho$ the harmonic part of the difference under either conditioning is~$\sum_i n_i\langle\omega_i,\rho\rangle$. The difference of the two independent Gaussian terms, multiplied by~$a$, has Dirichlet covariance since~$2a^2/\pi=1$. This gives the asserted field limit on such tests. For a general test subtract~$C_{0,k}$ times its integral. The outer strip error tends to zero in probability in the iterated limit even after conditioning, by the positive lower bound. The limiting field on this strip tends to zero in~$L^2$ by the dual norm estimate and the zero outer boundary values. Taking~$k\to\infty$ proves the joint assertion on each finite list.

We justify also the formulation relative to the means. Every one-coordinate marginal~$p$ of the uncentered flux has interval support and is log-concave. Indeed in two independent samples fix the unoriented superposition. The sum in that coordinate is fixed, and the difference is a sum of independent fair signs, one per loop surrounding that hole. Swapping those signs realizes every intermediate allocation between the observed values. With sum~$2j$, the central allocation has conditional mass at least that of the allocation~$(j-1,j+1)$ by the binomial formula. Integrating gives~$p(j)^2\ge p(j-1)p(j+1)$. To see why tightness after median centering gives uniform exponential tails, first choose a fixed interval~$[-M,M]$ of probability at least one half. It contains an atom of mass at least~$1/(4M+2)$, and within a further~$8M+8$ sites on either side some mass is below half this bound. Monotonicity of the successive ratios then gives geometric decay beyond those sites, including when the support ends. Thus means and medians differ by bounded amounts. For sectors in a bounded window extract constant offsets from the integer medians on subsequences.

By the lower bounds just proved, each conditioning gives a density bounded independently of the mesh relative to the free pair. Proposition~\ref{conf} therefore gives confinement under both conditionings. Corollary~\ref{cor:tight} and Proposition~\ref{prop:regular} give the tightness and regularity assertions.
\end{proof}

\section{The field and the small loops}\label{sec:small}
Here and in the identification argument in Section~\ref{sec:identify} we fix both sectors in the unmarked annulus. In the marked model we prescribe the difference alone or both sectors as in Proposition~\ref{field}. In particular~$n$ always denotes the prescribed difference. For~$g=1$ vectors of length one are identified with scalars. We abbreviate the field~$\Psi_n$ of~\eqref{eq:shifted-field} to~$\Psi$.

\begin{corollary}\label{ward}
In each case~$aH_\delta$ converges to~$\Psi$ on finite lists of compact smooth tests. For~$U_0\Subset\Om$ open, real~$f\in C_c^\infty(U_0)$ and any complex random variable~$F_\delta^{\rm out}$ of modulus at most one measurable in~$\mathcal E_\delta(U_0)$,
\begin{equation*}
 \E\big[F_\delta^{\rm out}\exp(\ii\langle aH_\delta,-\Delta f\rangle)\big]
 -\E[F_\delta^{\rm out}]\exp(-\|\nabla f\|_2^2/2)\longrightarrow0
\end{equation*}
in the indicated law, uniformly over the observations.
\end{corollary}
\begin{proof}
Theorems~\ref{thm:flux} and~\ref{thm:gff} supply positive sector mass and the field law in the unmarked annulus. Proposition~\ref{field} supplies both in the marked model. Apply Proposition~\ref{prop:ann-ward} with~$t=a$, using the lower probability bounds.
\end{proof}

\newpage
\begin{corollary}[Small contractible loops]\label{cor:dust}
For each compact~$K\Subset\Om$, with~$|\cdot|$ denoting area,
\begin{equation*}
 \limsup_{\ddt}\E
 \sum_{\substack{\gamma:\ \diam\gamma\le s\\
                  \fillset(\gamma)\cap K\ne\varnothing}}
     |\fillset(\gamma)|^2\le C_Ks^2
\end{equation*}
for all sufficiently small~$s$, both freely and under the indicated conditionings, where~$C_K$ may also depend on the conditioning. The contribution of these loops to a bounded test on~$K$ tends to zero in~$L^2$ in the same order of limits.
\end{corollary}
\begin{proof}
Cover~$K$ by~$O_K(s^{-2})$ squares of side~$s$. For each square take a smooth cutoff equal to one on its~$2s$-neighborhood, supported in its~$3s$-neighborhood. Subtract its horizontal translate by~$12s$, obtaining a zero-mass test~$\psi$ supported in the interior. For a loop in the sum whose fill meets this square, the integral of~$\psi$ over its fill equals the area of the fill. Given the free unoriented overlay the signs are independent and fair, so the expected sum for the square is at most~$\E\langle H_\delta,\psi\rangle^2$. This has mesh limsup at most~$C_Ks^4$. Indeed a horizontal primitive supported in the strip between the two bumps has~$L^2$ norm~$O(s^2)$, and the harmonic averages are~$O(s^2)$. Apply~\eqref{eq:cov} in the unmarked case and Proposition~\ref{currlaw} on subsequences in the marked case. In the latter the covariance matrices of the lattice term are uniformly bounded over shifts modulo~$\ZZ^g$ by positive definiteness of~$U$. Sum over the squares. Conditioning costs a bounded factor. For small~$s$ the loops in the sum cannot surround any fixed disk in a hole and their signs remain independent fair signs under all the stated conditionings. Conditional variance proves the last assertion.
\end{proof}

\section{Identification by exploring separating loops}\label{sec:identify}
The preceding analyses give the same data in both cases. The jump across a loop is~$\pm a$, the difference vector fixes the total jump towards each hole, and the field on tests of the form~$-\Delta f$ is asymptotically independent of exterior observations. We now show why these data determine the law of the entire collection. A conditional test with a compactly supported Laplacian cannot see the harmonic part. To recover this part we shall also need the unobserved signs.

\begin{theorem}[Conditional identification]\label{thm:identify}
In the laws of Section~\ref{sec:small}, every subsequential curve limit with property \textup{(R)} has law~$\cL(\Om,n)$. Jointly with that collection the limiting signed field is the field of the recursive two-valued set construction.
\end{theorem}
\begin{proof}
\emph{The signed series.}
Use a coupling giving almost sure convergence in the complete separable space of Section~\ref{sec:metric}. At fine mesh every essential loop surrounds a fixed disk in some hole and has a deterministic positive lower diameter bound. By confinement and \textup{(R)}, in the limit every loop is interior and no pair of loops touches. Winding stability at the chosen points of the holes gives eventual bijective matching of all essential loops, including their enclosed hole sets. Nesting of any finite collection of matched loops stabilizes. Indicators of bounded interiors of matched loops converge in~$L^1$ by winding stability off the null limiting trace.

Condition on the unoriented double matching, including doubled edges. Its product weight and the sum of the flux vectors are fixed. Swapping replicas along a loop changes only its sign. Given the flux conditions the essential signs are consequently uniform on the solutions of
\begin{equation}\label{eq:sign}
 \sum_{\gamma\ {\rm essential}}\sigma_\gamma
  \big(\ind_{\{i\text{ inside }\gamma\}}\big)_{i=1}^g=n .
\end{equation}
Indeed at a fixed sum the difference vector determines the individual fluxes, so all solutions are allowed. The contractible signs are independent fair signs independent of the essential choices. The same conditional laws hold given just the loops because these prescriptions use no other data of the overlay. Couple signs using a common uniform choice on the eventually identical finite solution sets and shared independent signs for matched contractible loops. This can first be done on finite truncations at continuity thresholds decreasing to zero, or by taking the limit sign at each matched partner and fresh signs on unmatched loops.

On each compact subset the sum of squared areas of contractible fills intersected with that subset is almost surely finite. Indeed apply Fatou on fixed diameter ranges inside~$(0,2s)$ bounded away from zero, enlarging the compact slightly in Corollary~\ref{cor:dust}, and then exhaust the range. Larger loops give a finite sum. The signed indicator series defines a random distribution. After a compact cutoff, its independent centered summands have summable conditional second moments in~$H^{-s_0}(\RR^2)$ for~$s_0>1$, since the norm is bounded by a constant times the~$L^1$ norm. Use Hilbert space martingale convergence and a countable compact exhaustion. The essential sum is finite. By the same small-loop estimate and convergence on each finite truncation, this series multiplied by~$a$ represents the field limit~$\Psi$ of Corollary~\ref{ward}, jointly with the curves. No pointwise height limit is required.

\emph{The finite tree of chambers.}
In a current parent domain subtract its outer label~$b$. Cut along every still present loop separating its boundary components. The chambers are vertices of a finite tree, and edges are these separating loops. Indeed each Jordan cut increases the number of chambers by one. Each old boundary is incident to exactly one vertex. Every inner boundary of a multiply connected parent contains at least one of the original holes on its excluded side, so these cuts always come from the original essential list. Orient edges away from the outer chamber. Assign it value zero and add~$a\sigma_\gamma$ across the edge for~$\gamma$ in the forward direction. This value agrees with the subtracted data on every incident old boundary by the flux constraints. Inductively each inner boundary of a multiply connected child represents a nonempty group of original holes. Every remaining essential loop surrounds whole groups. Passing to the child restricts the tree path to each of its inner boundaries to the part between the two child boundary values, subtracting a common outer offset. The path sum in the child is therefore exactly the difference of its inherited labels.

Mark every vertex incident to an old boundary of value zero. The outer vertex is marked and two marked vertices cannot be adjacent since the jump magnitude is~$a$. Expose all edges incident to marked vertices. In each marked chamber expose also all maximal contractible loops there. Retain as children their disk interiors and, for each connected component of the unmarked forest, the region obtained by restoring the cuts internal to that component. In a disk this just exposes all outermost loops. Record only the selected loops, their signs and generations, the parent relations and inherited labels. Do not record unselected cuts or the size of the tree.

Every exposed separating edge bounds one unmarked child on its other side. Each new child boundary has value~$\pm a$ in subtracted coordinates. Each retained old component has absolute value at least~$a$ by integrality and the marking rule. The new closed set is the complement of the open children in the closed parent. Each marked chamber closure with the exposed disk interiors removed is connected by decreasing compact intersection starting with finite removals. It touches an old boundary. Old boundary components not already included are adjoined separately. There are only finitely many such connected pieces, all nondegenerate. Each unexposed loop eventually appears since every step toward it past a marked outer chamber removes an enclosing loop unless it is itself exposed. The number of ancestors of at least its diameter is finite.

The sign on an exposed edge determines the new boundary label on the child side. Starting at its marked side, the change is~$a\sigma_\gamma$ when the child is inside the loop and~$-a\sigma_\gamma$ when it is outside. The analogous change into an exposed disk is~$a\sigma_\gamma$. A still hidden separating loop in a different child may enclose the entire child under consideration. Its fill need not be confined to the region containing its trace. What matters is the sum of all these external contributions. It is constant throughout the child and equals the inherited outer label, by following the tree path from the original outer vertex to the child and using~\eqref{eq:sign} at any marked endpoint reached from an inner boundary. Equivalently, restrict the potential on the tree to the unmarked subtree. Its value at the outer vertex of that subtree is determined at the cut adjoining it to the marked vertex above. The other boundary values follow by the same restriction. Only the unexposed \emph{contractible} fills must be confined individually to their own open children.

In an annulus this tree is a chain. With nonzero difference one exposes the outermost separating loop. With zero difference and a nonempty chain one exposes its two ends, which are distinct since~\eqref{eq:sign} forces an even count. For an empty chain both boundaries meet the same marked chamber. In each case maximal contractible loops in the marked chambers are included.

\emph{Conditional tests.}
After any fixed number of generations in all current cells, let~$\mathcal R$ be the record and~$O$ the union of the remaining open cells. We claim that for almost every record, under its regular conditional law,
\begin{equation}
\label{eq:localward}
 \E[\exp(\ii\langle\Psi,-\Delta f\rangle)\mid\mathcal R]
   =\exp(-\|\nabla f\|_2^2/2),\qquad f\in C_c^\infty(O).
\end{equation}

Take a deterministic test and fix a finite union~$B$ of closed disks and an open set~$U_0$ such that
\begin{equation*}
 \supp f\subset U_0\Subset\operatorname{int} B,\qquad B\Subset\Om .
\end{equation*}
Use the indicator of~$B\subset O$ times a bounded continuous function of the record truncated at a positive diameter. On the mesh first implement every stage in the sphere punctured at the fixed points of the holes and infinity, with earlier exposed curves as the new boundaries. Only for testing containment intersect the remaining open regions with~$\Om_\delta$. Contact with a polygonal boundary might otherwise split a region.

We verify that this product, zero on failure, is an exterior observation. Compare two matching pairs with equal data in~$\mathcal E_\delta(U_0)$ and suppose the first succeeds. For small mesh all edges that can change, including their endpoints, lie strictly inside~$B$. The selected cycles remain intact in the second pair since their occupied edges are fixed and saturate their vertices. A modification behind such a cycle cannot pass through it. The success test puts every possible change strictly inside one of the final open cells, hence in an open child at every preceding stage. For the induction, suppose the two configurations have the same record up to the start of a stage. Their old boundary labels then agree. Cut the parent only along the first configuration's selected separating curves at this stage. These curves are preserved. The pieces incident to old zero boundaries are exactly the marked chambers, since every separating edge adjacent to such a chamber was selected and no edge joins two marked chambers. In each such piece every possible change is inside one of the selected contractible disks, whose boundaries are preserved as well. Any change within an unmarked child can only alter the cuts internal to that child. It cannot put a zero-valued old boundary there, since the old labels are prescribed and every such boundary belongs to a marked chamber. Even an internal chamber of value zero is unmarked unless it is incident to such a boundary. Inside a selected contractible disk no new maximal loop of the parent can arise. Hence the selection at this stage, including signs and inherited values, is unchanged. The open children therefore agree, with the same boundary values. This is the induction assertion for the next stage and proves agreement through the last step, including success. Interchanging the two pairs proves measurability, including on failure.

For limit records the same success event is continuous along the coupling for generic disk radii. To see this for one disk, a strictly containing contractible cell must have diameter at least that of the disk. The same lower bound applies to all its ancestors. Essential loops have a separate deterministic lower bound. Thus only finitely many matched loops can determine inclusion, or do so along any subsequence. Their selection and nesting stabilize by \textup{(R)}. The exceptional equality of radius and distance from the disk center to a cell boundary can be avoided by taking a countable dense family of radii excluding atoms for each center and generation. Truncate below the uniform essential diameter bound and away from diameter atoms. All essential loops and the contractible ancestors of every retained loop are then retained, since the diameter of a Jordan fill equals that of its trace. Thus the truncated records converge. The record can be encoded by these finite lists with their discrete marks, up to permutation. They generate its sigma field. Apply Proposition~\ref{prop:ann-ward} at parameter~$a$ and pass to the joint limit. A monotone class argument over record truncations, and the countable cover by disk tests, give~\eqref{eq:localward} on a countable dense family of smooth functions on a basis of finite unions of disks. Indeed, take the intersection of the full-measure statements for the countably many unions, dense tests and rational linear combinations first. For each such record the conditional law is supported on distributions. Any compact test in~$O$ has support in the interior of one of the successful unions, so continuity in the test-function topology and bounded convergence extend the identity to every such test. In particular we may now use functions selected for that fixed record. Linear combinations give joint Gaussianity. This argument is needed because \emph{a priori} the record contains information about geometry at every scale.

\emph{Recovering the field by one Dirichlet problem.}
Laplacian tests alone cannot detect a harmonic function on the unexplored region. We recover the missing information by solving a Dirichlet problem on the union of the children. The original test on the parent may cross the exposed set, so the calculation will determine the field there as well.

Fix the record, work in a parent~$P$ after subtracting its outer value and denote the resulting field by~$Z$. Write~$O$ now for the union of its open children. We use two properties which we verify below.
\begin{itemize}
\item The field~$Z$ is the sum of a bounded function~$q$ and a series of signed indicators of compact fills in~$O$ with jump size~$a$. Given the record, all geometry and the signs entering~$q$, the remaining signs are independent and fair. The series is locally square summable in the sense proved above.
\item There are bounded functions~$F,H$ on~$P$, fixed by the record, such that~$H$ is harmonic in~$O$, $F=H$ off~$O$ and~$(F-H)|_O\in H^1_0(O)$. Almost surely~$q=F$ up to area-zero sets outside a possibly random compact subset of~$O$.
\end{itemize}
For real~$g\in C_c^\infty(P)$, let~$v=G_O(g|_O)$ be the weak Dirichlet solution. We claim that~\eqref{eq:localward} and these two properties imply
\begin{equation}\label{eq:recover-full}
 \E[\exp(\ii\langle Z,g\rangle)\mid\mathcal R]
 =\exp\left(\ii\langle H,g\rangle-\tfrac12\|\nabla v\|_2^2\right).
\end{equation}
The Green operator acts separately on the components of~$O$. No regularity of their boundaries is needed in this implication.

Take~$v_j\in C_c^\infty(O)$ tending to~$v$ in~$H^1_0(O)$ and agreeing with~$v$ on a neighborhood of each fixed compact subset for all sufficiently large~$j$. Indeed take~$\eta_j\in C_c^\infty(O)$ equal to one near the~$j$th set of a compact exhaustion and put
\begin{equation*}
 v_j=\eta_jv+(1-\eta_j)w_j .
\end{equation*}
Interior regularity gives smoothness of~$v$ in~$O$. For each fixed~$\eta_j$ choose~$w_j\in C_c^\infty(O)$ approximating~$v$ closely enough that~$\|(1-\eta_j)(w_j-v)\|_{H^1}<1/j$. Extend~$v_j$ by zero and put~$\xi_j=g+\Delta v_j$ on~$P$. This test eventually vanishes on every compact subset of~$O$.

In particular, almost surely for all sufficiently large~$j$,
\begin{align*}
 \langle q,\xi_j\rangle
 &=\langle F,\xi_j\rangle\\
 &=\langle H,g\rangle+
       \int_O \nabla(F-H)\cdot\nabla(v-v_j)
 \ \longrightarrow\ \langle H,g\rangle .
\end{align*}
We used harmonicity against~$\Delta v_j$ and the weak equation for~$v$ with test~$F-H$. No derivative across the exposed set occurs.

By~\eqref{eq:localward} and linear combinations, the pairings of~$Z$ with~$-\Delta v_j$ are centered and Cauchy in conditional~$L^2$, since the variance of their difference is~$\|\nabla(v_j-v_k)\|_2^2$. It follows that~$\langle Z-q,\xi_j\rangle$ has a limit in conditional probability. With~$\mathcal R$ fixed, choose a subsequence converging almost surely under this conditional law. Only now disintegrate over the geometry and the signs entering~$q$. For almost every such further conditioning the same subsequence still converges almost surely under the product law of the remaining signs. Each fixed remaining fill has zero coefficient eventually. Thus changing finitely many remaining signs leaves the limit unchanged, almost surely simultaneously for the countably many such changes. For any finite initial group of signs, averaging over their flips gives a version depending only on the signs beyond the group. The limsup of these versions as the group increases is tail measurable and agrees almost surely with the limit. Thus the limit belongs to the completed tail sigma field. The independent-sign tail law makes it constant at fixed geometry and fixed preceding signs. Reversing all remaining signs preserves the conditional law and negates the limit, so it is zero.

Consequently~$\langle Z,g\rangle-\langle H,g\rangle$ is the conditional probability limit of~$\langle Z,-\Delta v_j\rangle$. This proves~\eqref{eq:recover-full}. The same proof for a finite sum of tests on distinct parents gives the joint identity, since the approximating tests have disjoint supports and their energies add. Countable determining tests give the joint conditional laws. In particular the identity rules out any extra distribution carried by~$P\setminus O$.

\emph{Checking the boundary values.}
Take~$q$ to consist of the inherited offset after subtraction, all separating jumps in the parent and the newly exposed contractible contributions. Contributions from outside the parent are included just once through its inherited value. All hidden contractible fills in the parent are compact in individual children and the record did not inspect their signs. The tree calculation gives~$q=0$ on the exposed part up to null traces and the prescribed constant on each disk child. In every other child~$q$ equals the corresponding boundary value in a neighborhood of each boundary component, since the remaining separating curves are finite and interior. The record need not determine the sizes of these neighborhoods.

Set~$H=F=0$ on the exposed part and give both functions the prescribed constant in every disk child. In each of the finitely many other children take~$H$ to be the harmonic interpolation and choose~$F$ smooth and constant with those same labels in disjoint boundary neighborhoods, with gradient compactly supported in the child. For example, use cutoffs separating the boundary components by finite unions of rational disks and smooth at rational radii. For~$d=F-H$, continuity up to the Jordan boundaries gives compact support in the child to~$(d-\varepsilon)_+$ and~$(-d-\varepsilon)_+$. Testing~$-\Delta d=-\Delta F$ against these truncations with the respective signs bounds their gradient norms by~$\|\nabla F\|_2$. Weak closure as~$\varepsilon\downarrow0$ gives~$d\in H^1_0$ there. This proves the two properties used in~\eqref{eq:recover-full}.

\emph{Area of the exposed part.}
Condition only on the preceding generations. In~$P$ the field then has Dirichlet covariance, initially by Theorem~\ref{thm:gff} or Proposition~\ref{field} and subsequently by~\eqref{eq:recover-full}. The absolute conditional means of unit positive averages at the next generation are bounded by the largest absolute subtracted parent label or~$a$, whichever is larger. Let~$\rho_{s,x}$ be a smooth nonnegative unit-mass mollifier at scale~$s$ centered at~$x$ in a compact subset of~$P$, and write~$m_s(x)=\int_O\rho_{s,x}$. The variance before revealing this generation is~$(2\pi)^{-1}\log(1/s)+O(1)$ by the interior Green singularity. Given the new record, the variance is at most
\begin{equation*}
 (2\pi)^{-1}m_s(x)^2\log(1/s)+O(1).
\end{equation*}
Indeed dominate the Green kernel by that of a containing disk and rescale both variables. The remaining logarithmic singularity has bounded integral against the rescaled densities. The errors are uniform on the compact set and independent of the new record. Total variance and the bound on the means imply~$\E[1-m_s(x)]\le\E[1-m_s(x)^2]=O(1/\log(1/s))$ under the preceding conditioning. Integrate against any nonnegative compactly supported smooth function and let~$s\downarrow0$. Approximation by convolution gives zero area to~$P\setminus O$ almost surely.

\emph{Identification.}
Condition on the preceding generations. Denote an open parent by~$P$, its inherited interpolation after outer subtraction by~$u_P$, and the newly exposed closed set by~$C$. For the zero-boundary field in~$P$ the harmonic part on a child~$V$ is
\begin{equation*}
 h_C|_V=u_V-u_P|_V ,
 \qquad \|h_C\|_\infty\le 2M,
\end{equation*}
where~$u_V$ uses the same subtraction and~$M$ is the larger of~$a$ and the maximum absolute subtracted label on the parent boundary. It is a locally integrable function on the parent, up to a null set, with no further distribution supported on~$C$. The conditional law of the remainder given the whole new record is that of the zero-boundary field on~$P\setminus C$ extended by zero. This kernel depends only on~$C$. The tower property gives the same law given~$(C,h_C)$, as required in~\cite[Definition~2.2]{FPS}. This proves locality and thinness. The deterministic bound for the fixed parent data, absence of isolated points and attachment of each connected component to the old boundary give the other requirements of~\cite[Definition~3.1]{FPS}.

The conditional covariance kernel just used is measurable in the closed set. For a real test its quadratic form is the supremum of twice the source pairing minus the Dirichlet energy over smooth functions supported in the complement. Use countably many finite unions of rational balls compactly inside the complement and on each a countable dense set of tests. Polarization gives the cross terms.

For~$h_C+u_P$ the new boundary values on each child are~$\pm a$. A surviving old component has its inherited subtracted label~$ma$ for an integer~$m$ with~$|m|\ge1$. If~$|m|=1$ this is an allowed level. If~$|m|>1$ the component belongs to the exceptional part of the old boundary and retains its data. A zero old boundary cannot survive on an open child. Thus the inequalities of~\cite[Section~3.4, condition preceding Theorem~3.21]{FPS} hold separately on every boundary component, allowing different signs on different components. The two levels are separated by~$2a=4\lambda$, and zero on the outer boundary lies strictly between them.

By~\cite[Theorem~3.21]{FPS} the resulting set is the unique two-valued set coupled with the parent field, and is measurable in it. Equality of closed sets here uses the convention of adjoining the old parent boundary to both. By~\cite[Lemma~2.3(1)]{FPS} the harmonic part is intrinsic to the field and the set. The complementary boundaries recover the new loops by \textup{(R)}, omitting old boundaries, and their values recover the jumps. Enumerate the open cells by their first points in a fixed countable dense list. To see measurability of the curve record, fix the preceding record and draw two conditionally independent copies of the next record in~$P$ given its centered field. The two copies have the same closed set and harmonic part almost surely by uniqueness. By \textup{(R)} a Jordan trace determines its curve up to reparametrization and reversal, and the boundary labels give its sign, so the two records agree. On this standard Borel space the conditional distribution is therefore a point mass, as one sees by testing a countable separating family. This proves measurability in the field of the individual parent without requiring continuity of recovery from the trace. At the next generation the centered fields in those cells are conditionally independent Dirichlet fields. Applying this argument conditionally at every finite generation, starting with Theorem~\ref{thm:gff} or Proposition~\ref{field}, identifies all exposed curves and hence every loop. More explicitly, to compare two possible limits, disintegrate first over the common previous record. The uniqueness theorem gives the same law at the next step for almost every such record in the two disintegrations. Induction on the generation and the fact that every loop is eventually exposed give uniqueness. The construction thus has the asserted boundary regularity under the field law itself, since it agrees with a subsequential realization and admissible approximations exist by Section~\ref{sec:approximation}. This proves Theorem~\ref{thm:identify}.
\end{proof}

\begin{proof}[Proof of Theorem~\ref{main}\clauseref{case:pair} and the marked case of~\clauseref{case:diff}]
Theorems~\ref{th:local} and~\ref{t:boundary} give the simply connected comparison estimates through Lemma~\ref{lem:patch}. Lemma~\ref{lem:local-escape} and its consequences in Section~\ref{s:tree} apply before and after revealing branches. In particular Lemma~\ref{lem:patch} supplies both \textup{(P)} and \textup{(D)} before we use any curve limit in a multiply connected domain.

In the unmarked annulus fix the two half-integer sectors. By independence and Theorem~\ref{thm:flux} their joint probability tends to~$p(h_1)p(h_2)>0$. Proposition~\ref{prop:ann-boundary}, Corollary~\ref{cor:tight} and Proposition~\ref{prop:regular} give confinement, global tightness and property~\textup{(R)}. The field input for this pair is Theorem~\ref{thm:gff}.

In the marked model Proposition~\ref{field} gives the lower bounds, the field limit and global tightness with~\textup{(R)}, both for the difference alone and for the two prescribed sectors. This includes the moving flux vectors in the stated bounded windows about the means. Confinement follows from Proposition~\ref{conf} by dividing by the lower bound on the conditioning probability. The argument works on every sequence of marks since every sequence admits a further subsequence with convergent marks and the identified law at difference~$n$ uses only~$\Om$ and~$n$.

In each of these cases Theorem~\ref{thm:identify} identifies every subsequential limit jointly with the field pairings as the recursive construction from~$\Psi_n$. The matching of the separating loops in the proof of that theorem also gives joint convergence of their full subcollection. This proves the claimed cases. To pass from a fixed pair to the difference alone in the unmarked annulus we next sum over the possible pairs.
\end{proof}

\begin{corollary}[Fixing the difference alone]\label{cor:difference}
In the unmarked annular model, conditioning only on~$X_1-X_2=n$ for fixed~$n\in\mathbb Z$ gives the same global curve law in the limit as any fixed pair with that difference. The analogous statement for the essential count and sign word follows independently from Theorem~\ref{thm:count}.
\end{corollary}
\begin{proof}
Write~$p_\delta$ for the mass function of one centered flux. By independence the masses of the pairs~$(h+n,h)$ before conditioning are~$p_\delta(h+n)p_\delta(h)$. Theorem~\ref{thm:flux} gives
\begin{equation*}
 \sum_{h\in\ZZ+1/2}\big|p_\delta(h+n)p_\delta(h)-p(h+n)p(h)\big|
 \le 2\sum_{h\in\ZZ+1/2}|p_\delta(h)-p(h)|\longrightarrow0\,.
\end{equation*}
Indeed one may subtract and add~$p(h+n)p_\delta(h)$ and bound each remaining mass factor by one. Summing the pair masses gives the probability of the difference event. The limiting sum is positive since every half-integer has positive mass in~\eqref{eq:flux}. Hence the conditioning probability is bounded away from zero at fine mesh. Dividing by these sums gives total variation convergence of the conditional pair weights to
\begin{equation*}
 \frac{p(h+n)p(h)}{\sum_{v\in\mathbb Z+1/2}p(v+n)p(v)}\,.
\end{equation*}
Restrict first to finitely many pairs and apply Theorem~\ref{main}\clauseref{case:pair} to each of them, testing the joint law of the whole curves, their separating subcollection and finitely many signed field pairings. Their limiting laws agree since the field construction uses only~$n$. For a bounded continuous test the contribution of the discarded pairs is bounded by its supremum norm times their total conditional mass. The total variation convergence of the weights makes this bound arbitrarily small by enlarging the finite set. This proves Theorem~\ref{main}\clauseref{case:diff} for the unmarked annulus and completes both fixed-height parts.

For the count and sign word the same truncation applies to Theorem~\ref{thm:count}. On a fixed finite set of pairs the largest conditional total variation error tends to zero. The omitted mass again tends to zero as the set increases, giving the claimed total variation convergence. This argument does not assert that the uncolored laws at finite mesh are independent of the sum of the heights.
\end{proof}

\section{The contractible loops given all separating loops}\label{sec:chambers}

In an annulus the separating loops are totally ordered. The conditional fields between successive loops were identified by Aru, Lupu and Sep\'ulveda~\cite[Proposition~4.18 and Corollary~4.20]{ALS}. We compare the two explorations in Section~\ref{sec:ann-proof}. With several holes the tree in Section~\ref{sec:identify} can branch. Even after all its edges have been revealed, a chamber can have several holes. Identifying the law in each chamber separately would still leave open the question of dependence between them.

The exploration in Section~\ref{sec:identify} also reveals some contractible loops. Independence in its open children therefore does not give the conditional law given just the separating loops. We stop exploring a child as soon as it is a disk. We then retain, in addition to the separating loops, only the maximal contractible loops meeting a cut. Resampling simultaneously in all the chambers determines their joint law.

\subsection{Cuts and the loop soup}

Let~$V$ be a bounded finitely connected Jordan domain. For a compact connected set~$K$, the fill~$\fillset(K)$ of Section~\ref{sec:model} has the same diameter as~$K$, since it lies in the convex hull of~$K$. A cut~$S$ is a compact connected set in the plane meeting the interior of every component of~$\widehat{\mathbb C}\setminus V$, including the exterior. We use closed neighborhoods of finite connected polygonal graphs. A configuration~$X$ of outermost loops in~$V$ consists of Jordan curves with pairwise disjoint closed fills compact in~$V$, finitely many of diameter above each positive threshold. Write
\begin{equation}\label{eq:cut-domain}
 X_S=\{\gamma\in X:\gamma\cap S\ne\varnothing\},\qquad
 R_S(X)=V\setminus\left(S\cup\bigcup_{\gamma\in X_S} \fillset(\gamma)\right).
\end{equation}
A fill meeting~$S$ has its boundary meeting~$S$, since~$S$ reaches the exterior. The deleted set is relatively closed, as any accumulation from distinct deleted fills lies in~$S$. The spherical complement of~$R_S(X)$ is connected, since every deleted fill and every complementary component of~$V$ meets~$S$. Thus every open component of~$R_S(X)$ is simply connected. Each unrecorded fill lies compactly in one of them.

We say that a law satisfies the resampling rule at~$S$ if, given~$X_S$, the remaining loops are independent nonnested~$\CLE$ samples in the components of~$R_S(X)$. Write~$K_{S,V}$, or~$K_S$ when the domain is fixed, for the kernel that keeps~$X_S$ and draws these samples. We first check this rule for the soup law and then prove uniqueness.

Let~$\mu_V^{\rm loop}$ be Brownian loop measure with the bridge weight~$\dd^2z\,\dd t/(2\pi t^2)$ of Section~\ref{sec:mass}, restricted to loops in~$V$. The intensity in Section~\ref{sec:intro} is thus~$\tfrac12\mu_V^{\rm loop}$. The parameter~$c=1$ of the disk~$\CLE$ correspondence in~\cite[Theorems~1.5 and~1.6]{SW} is the central charge. The factor relating the two parameters is explained in~\cite[Section~1]{Lupu}. This convention applies also to the annular comparison below.

For each cluster write~$K$ for the closure of the union of its traces. Separation always refers to~$K$. We verify below that separation of a hole can already be witnessed by finitely many traces in that cluster.
The convention in~\cite[Section~9]{SW} first replaces each Brownian trace by its outer boundary. In a disk the resulting frontier clusters have disjoint closures compactly contained in the disk and are finite in number above each positive diameter, by~\cite[Lemmas~9.4 and~9.7, Proposition~10.3 and Section~11]{SW}, including the critical endpoint. Their closed fills are disjoint or nested, and every fill has a maximal ancestor by finiteness. Each trace lies in the maximal fill of its frontier. Intersecting traces therefore have the same maximal ancestor. Conversely a chain of intersecting frontiers gives a chain of intersecting traces, since a frontier is contained in its trace. Thus every trace cluster is contained in a maximal frontier fill, and each maximal frontier fill is attained by the trace cluster containing its frontier cluster. This gives the same collection of maximal fills. It also proves compact containment of every trace cluster. By conformal invariance and restriction of the Brownian soup~\cite{LW}, compact containment holds in any simply connected domain conformally equivalent to the disk. For a domain on the sphere one may first send a point of its complement to infinity. In a simply connected plane domain, filling a compact continuum amounts to adjoining the relatively compact components of its complement in that domain. Thus the disk correspondence for outermost boundaries transports by conformal maps even without a boundary extension.

\begin{lemma}\label{lem:small-soup}
In a bounded disk, for every~$d>0$ there is positive probability that all cluster closures have diameter less than~$d$. In any open subset of the disk the soup has almost surely only finitely many clusters of diameter at least~$d$.
\end{lemma}
\begin{proof}
Use restriction of a single soup in a larger disk. Cover the original closed disk by finitely many balls~$B(z,r/4)$ with~$r<d/8$, taking the larger disk to contain every~$\overline B(z,r)$. Almost surely for all sufficiently small~$\eta>0$ no chain of traces of diameter at most~$\eta$ in the original disk has diameter greater than~$d/2$. Otherwise, along a sequence~$\eta\downarrow0$ we can take a subchain between two points more than~$d/2$ apart, starting in the same~$B(z,r/4)$ and leaving~$B(z,r)$. Stop just before its first trace not contained in~$B(z,r)$. The preceding trace meets that trace, hence comes within~$\eta$ of the boundary. The soup restricted to~$B(z,r)$ would have clusters of diameter at least~$r/2$ coming arbitrarily close to its boundary. This contradicts compact containment and finiteness of the maximal frontier fills of that size in the disk.

There are almost surely finitely many traces of diameter greater than any fixed~$\eta>0$ in a bounded disk. Indeed the Brownian bridge integral for their mean is bounded by a constant times the area times~$\int_0^\infty t^{-2}\min(1,C\exp(-c\eta^2/t))\,\dd t$ by the bridge maximum bound. Thus every cluster of diameter at least~$d$ in any restriction must use one of finitely many such traces, with~$\eta$ chosen as above. Finally choose a deterministic~$\eta$ for which the event excluding the small-trace chains has positive probability. This event in the original disk is independent of the absence there of all traces larger than~$\eta$, which also has positive probability.
\end{proof}

For the soup in~$V$ put
\begin{equation*}
 E_V=\{\fillset(K)\subset V\text{ for every cluster closure }K\}.
\end{equation*}
Thus~$E_V$ is the conditioning event in the definition of~$\nu_V$ preceding Theorem~\ref{thm:chambers}. In an annulus this is the definition in~\cite[Section~3.1]{SWW}. See~\cite[Proposition~3.3]{SWW} for a componentwise annular Markov property given the remaining domain and~\cite[Corollary~4.22]{ALS} for the identification with a connected two-valued set. We need joint independence given the hit loops themselves and prove it directly.

\begin{lemma}\label{lem:soup-rule}
The event~$E_V$ has positive probability. The law~$\nu_V$ is a law on outermost configurations as in~\eqref{eq:cut-domain}, and satisfies the resampling rule at each fixed cut.
\end{lemma}
\begin{proof}
\emph{Compact containment and disjointness.}
For each complementary component of~$V$ dominate the soup by restriction from the simply connected domain obtained by deleting just that component from the sphere. Each cluster is contained in one of the larger clusters. This gives compact containment simultaneously at all the finitely many boundary components. A fill leaving~$V$ must therefore contain a whole bounded complementary component. Lemma~\ref{lem:small-soup} with~$d$ smaller than the diameter of each hole proves positivity.

\emph{Finite witnesses for separation.}
Fix a point~$z$ in an open hole. If~$z\in \fillset(K)$, it has positive distance from the unbounded component of~$\mathbb C\setminus K$, since~$z\notin K$. For a cluster in a disk, the exteriors of finite connected subcollections approximate that unbounded component in Hausdorff distance by~\cite[Theorem~4.1]{BCL}. Thus, in a disk, some finite subcollection already separates any such point from infinity.

To apply this result, complete the soup of~$V$ to one in a containing disk by adding the independent loops not contained in~$V$. For each integer~$m\ge1$, the event that no added loop has diameter at least~$1/m$ is independent of the original soup and has positive probability. On this event every original cluster at distance greater than~$1/m$ from~$V^c$ persists unchanged. Indeed the first added loop in a chain attaching to it would have to reach both that cluster and~$V^c$. Hence any positive probability of a failure for such a cluster would contradict the disk result. The failure event is measurable by enumerating clusters and their finite subcollections. Compact containment and a countable union over~$m$ finish the argument. Since the whole hole is connected and misses all traces, one point per hole suffices. In particular using the union of traces in each cluster or using its closure gives the same event~$E_V$.

\emph{Poisson exploration.}
Starting with a deterministic closed set, reveal all soup loops hitting it, then all remaining loops intersecting any already revealed trace, and continue. Given the entire exploration the remainder is Poisson on loops avoiding the starting set and every revealed trace. Indeed the finite stages follow by Poisson restriction. For a nonnegative function supported on a set of finite loop measure, the Laplace functional of the remaining process at stage~$j$ is given conditionally by the Poisson formula on the current allowed set. The allowed sets decrease. Multiply the identity by a bounded observation of a fixed earlier stage and pass to the limit by bounded convergence. A monotone class argument and a countable determining family on a finite-measure exhaustion give the assertion.

Almost surely no individual trace meets the closure of a different cluster. To see this, insert one deterministic nonconstant loop~$\ell$ into an independent soup. All clusters unrelated to~$\ell$ are contained in clusters of the soup restricted to traces avoiding~$\ell$. Each component of the spherical complement of its trace is simply connected. Domination there as above keeps these closures away from~$\ell$. The Poisson insertion formula now gives the assertion simultaneously for every sampled loop. This formula follows on any finite-measure set of possible inserted loops by conditioning on the Poisson count there and summing over the choice of one loop, then by exhaustion.

Next explore starting at the inserted trace~$\ell$, including~$\ell$ in its cluster. For loop-measure almost every insertion the preceding almost sure assertion still holds after insertion. Indeed, for a null event~$N$ of the soup~$\Pi$ and a finite intensity set~$B$ the insertion formula with~$\rho=\tfrac12\mu_V^{\rm loop}$ gives
\begin{equation*}
 \int_B\PP\{\Pi+\delta_\ell\in N\}\,\rho(\dd\ell)
 =\E\big[\Pi(B)\ind_{\{\Pi\in N\}}\big]=0 .
\end{equation*}
Apply this with~$N$ the event of a trace meeting a different cluster closure and exhaust the loop space. Every remaining trace thus avoids the entire closed cluster~$K$ of~$\ell$. Given the exploration we may restrict the conditional Poisson process further to traces avoiding~$K$ without changing it almost surely. Its intensity there is the original one. Domination on each component of the spherical complement of the continuum~$K$ shows that the remaining cluster closures avoid~$K$ as well. Applying the insertion formula again proves disjointness of all distinct cluster closures.

\emph{Outermost boundaries.}
For disjoint compact connected sets their closed fills are disjoint or one contains the other, by considering the complementary component containing the other set. By Lemma~\ref{lem:small-soup} every cluster has an outermost ancestor. On~$E_V$ each outermost fill is a full compact connected subset of~$V$. It lies in a simply connected subdomain of~$V$ chosen from a deterministic countable family. Indeed join points in the complementary components of~$V$ by polygonal paths in the open connected complement of the fill and remove a sufficiently thin closed neighborhood of those paths from~$V$. Rational vertices and rational widths suffice. Take the component containing the fill. The cluster remains outermost in this restriction, since any enclosing cluster there would be part of an enclosing cluster in~$V$. The simply connected soup theorem, simultaneously in this countable family, gives Jordan outer boundaries. This proves the configuration assertion.

\enlargethispage{\baselineskip}
\emph{Exploration from the cut.}
Explore from~$S$. Every cluster whose closure meets~$S$ is discovered. Indeed an undiscovered cluster belongs to the restriction to~$V\setminus S$, and the components of that set are simply connected, so its closure stays away from~$S$. As~$S$ reaches the exterior, every cluster whose fill meets~$S$ has closure meeting~$S$. In particular every separating cluster is discovered. The event~$E_V$ is measurable in this exploration. Every ancestor of a discovered cluster is discovered too.

On~$E_V$ the maximal discovered fills are exactly the fills recorded by~$X_S$. Every undiscovered cluster closure avoids~$S$ and the boundaries of these fills by disjointness. It lies either inside a deleted fill or in~$R_S(X)$. Conversely the soup restricted to~$R_S(X)$ loses no part of a cluster there. Its clusters cannot enclose any of the deleted fills, since each component is simply connected. Given the exploration this restriction is a fresh soup in that open set by the Poisson calculation above. Its outermost boundaries give precisely~$X\setminus X_S$. The law depends on the exploration only through~$X_S$, so conditioning on that smaller record proves the rule.
\end{proof}

\subsection{Uniqueness from resampling}

Consider a countable family~$\mathcal S$ of cuts with two properties.
\begin{enumerate}
\item Any finite family of disjoint closed Jordan disks compact in~$V$ is avoided by some~$S\in\mathcal S$.
\item For some~$S,T\in\mathcal S$ the sets~$S\cap\overline V$ and~$T\cap\overline V$ are nonempty and have positive distance.
\end{enumerate}
For simply connected~$V$ one can instead take a cut disjoint from~$\overline V$, in which case the rule specifies the law directly.

\begin{proposition}\label{prop:unique-cuts}
The only law satisfying the resampling rule at every cut of such a family is~$\nu_V$. More generally, let~$V_1,\ldots,V_j$ be finitely many disjoint domains and use common cuts admissible in all of them. Suppose one can avoid finite lists of disjoint configuration fills across the domains by a common cut, and that the same pair~$S,T$ satisfies the separation property in every domain, allowing empty intersections. The unique invariant probability for the family of simultaneous updates~$\bigotimes_i K_{U,V_i}$, as~$U$ ranges over the common cuts, is~$\bigotimes_i\nu_{V_i}$.
\end{proposition}
\begin{proof}
Implement~$K_S$ by restricting an independent critical soup in a disk containing~$\overline V$ to~$R_S(X)$ and adjoining the new outermost boundaries to~$X_S$. Each new fill is compact in one of the simply connected components of~$R_S(X)$, so the record at~$S$ is preserved. The output is a configuration even with infinitely many open components, by Lemma~\ref{lem:small-soup}. These operations give measurable kernels also for varying domains. Enumerate components by first rational points, testing connectivity by rational polygonal paths. Enumerate soup loops by finite intensity ranges. Intersection, finite chains, closure of a countable union and filling by testing connection to the exterior are measurable. For the passage from a Jordan trace to a curve, normalize the Riemann map of its interior to send zero to the first interior rational point and have positive derivative there. The maps extended to the closed disk form a Borel set in the uniform topology. Indeed holomorphicity in the interior, injectivity on the closed disk and this normalization are Borel conditions, using winding to test the interior. The continuous boundary trace map on this set is injective by uniqueness. Its inverse is Borel by the Lusin--Souslin theorem. Restricting to the circle then gives the unoriented curve. Conditioning on~$E_V$ uses division by its positive probability.

The rule is equivalent to invariance~$\mu K_S=\mu$. In fact the kernel depends only on~$X_S$ and leaves it fixed. If~$\mu K_S=\mu$, then for bounded measurable~$f,h$,
\begin{equation*}
 \int h(X_S)f(X)\,\mu(\dd X)
 =\int h(X_S)K_Sf(X)\,\mu(\dd X),
\end{equation*}
which is the claimed conditional expectation. The converse follows by integration.

\emph{Simultaneous resampling.}
Write~$K_U$ for the product of the update kernels at~$U$, using independent containing soups in the different domains. The case of one factor gives the single-domain assertion.

Give every cut~$U$ in the countable family positive probability~$p_U$ and put~$Q=\sum_U p_U K_U$. Choose~$\varepsilon>0$ such that every nonempty pair of intersections above has distance greater than~$4\varepsilon$. Let~$A$ be the event that all configuration fills have diameter less than~$\varepsilon$. For every input~$x$,
\begin{equation}\label{eq:all-small}
 Q(x,A)>0 .
\end{equation}
Indeed one cut avoids all the finitely many large fills in~$x$. Choose it and require all clusters of the independent containing disk soups to have diameter less than~$\varepsilon$, an event of positive probability by Lemma~\ref{lem:small-soup}. Every restricted cluster and its fill then have diameter less than~$\varepsilon$.

\emph{A common part of the transition laws.}
For an update at~$S$, use the same containing soups to compare an input~$x\in A$ to the empty input. Again let~$E$ be the event that all containing clusters have diameter less than~$\varepsilon$. On~$E$ the two outputs have identical records at~$T$. To see this in one domain~$V$, put~$T_0=T\cap\overline V$. If~$T_0$ is empty there is nothing to check. Otherwise all retained fills miss the~$2\varepsilon$-neighborhood of~$T_0$, so the two restriction domains agree there. For a restricted cluster with closure~$C$ and parent cluster closure~$\widehat C$ in the containing disk, monotonicity of filling gives
\begin{equation}\label{eq:couple-cuts}
 \fillset(C)\cap T_0\ne\varnothing\quad\Longrightarrow\quad
 \widehat C\subset \fillset(\widehat C)
       \subset\{z:\dist(z,T_0)<\varepsilon\}.
\end{equation}
All traces of this parent are therefore subject to the same restriction in the two updates, even when it crosses~$\partial V$. They split into identical clusters, since chains cannot use traces from another parent. This also covers any possible enclosing cluster, whose fill would meet~$T_0$ too. Thus the outermost status of each hit agrees. No retained fill meets~$T$.

The next update at~$T$ depends only on that record. Let~$\lambda$ be the subprobability law of the two updates from the empty input with the indicator of~$E$ inserted in the first update and an independent second update. Its mass is~$\PP(E)>0$. For every input, the three-step kernel satisfies
\begin{equation*}
 (QK_SK_T)(x,\cdot)\ \ge\ Q(x,A)\lambda(\cdot).
\end{equation*}
No uniform lower bound in~$x$ is needed. Indeed for two different probability laws remove their common part. Both residual measures have equal positive mass and, after these three steps, each dominates a positive multiple of~$\lambda$ by~\eqref{eq:all-small}. Their images overlap, so the total variation distance strictly decreases. Two laws invariant under all updates would keep the same distance. This proves uniqueness. The product of the soup laws is invariant by Lemma~\ref{lem:soup-rule}.
\end{proof}

\paragraph{One family of cuts for all chambers.}
Fix the hole points of~$\Om$ and one point well outside~$\overline\Om$ and all fine approximations. Use all finite connected polygonal graphs with rational vertices, allowing also these fixed points as vertices and requiring that they be joined by the graph. For each such graph take closed neighborhoods with radii in a countable dense subset of~$(0,\infty)$. For the fixed law~$\cL(\Om,n)$ choose the radii to avoid atoms of distances from the graph to individual loops, enumerated by diameter ranges. This is possible before observing any curves.

Every essential curve meets every such cut. For each chamber~$V$ of the essential curves, every complementary component of~$V$ has at least one fixed point in its interior. Indeed each inner boundary is an original hole boundary or encloses a nonempty group of holes, and the exterior contains the outside point. The graph can avoid any finite family of disjoint closed Jordan disks in~$V$, since their complement in the plane is open and path connected. A sufficiently small thickening still avoids them.

For the second property one pair of cuts works simultaneously in every multiply connected chamber. Join all the fixed points by straight segments to a rational point off the lines through any two of them, giving an embedded finite tree~$G$. The plane minus~$G\cap\overline\Om$ is open and connected, since it contains the dense connected complement of~$G$. It contains all the fixed points. Join them in this open set by a second polygonal network~$G'$ with rational auxiliary vertices. By compactness sufficiently small closed thickenings of~$G,G'$ have disjoint intersections with~$\overline\Om$. Choose their widths in the prescribed dense sets. Both networks must cross each chamber having a hole, and the intersections of the thickenings with its closure are separated by a positive distance. Every chamber has a hole, since its outer boundary is~$B_0$ or an essential loop.

\subsection{What a cut reveals in the contour limit}

Fix~$n$ and use the signed construction of Section~\ref{sec:identify} at this difference. Denote the separating collection by~$\mathcal A$ and the components left after deleting its traces by~$\mathcal V(\mathcal A)$. Write~$\mathcal A^\pm$ for the same loops with their signs in the realization of Theorem~\ref{thm:identify}. There are finitely many such domains, each bounded by finitely many disjoint Jordan curves. For~$V\in\mathcal V(\mathcal A)$ let~$X(V)$ consist of the maximal contractible loops there. Every contractible fill lies compactly in its chamber. Indeed it cannot contain an essential curve or a hole and its boundary is interior and disjoint from all other curves. Each contractible loop has a unique maximal ancestor, possibly itself, since all ancestors have at least its diameter.

\begin{lemma}\label{lem:cut-ward}
Fix a cut~$S$ from the preceding family. Given~$\mathcal A^\pm$ and all~$X(V)_S$, the families~$X(V)\setminus X(V)_S$ are jointly independent nonnested~$\CLE$ samples in the components of all the~$R_S(X(V))$, taken component by component. Given~$\mathcal A^\pm$ and all~$X(V)$, the strict descendants in their interiors are independent ordinary nested~$\CLE$ samples.
\end{lemma}
\begin{proof}
\emph{Stop at the first disk on each branch.}
Run the exploration of Section~\ref{sec:identify}, continuing in every multiply connected child and leaving disk children unexplored. A disk child here means a Jordan interior bounded by a contractible loop. A remaining child on the other side of a separating cut still has a hole, since its inner boundaries represent nonempty groups of the original holes. Each continued branch either exposes a new separating loop or terminates with no multiply connected child. Thus after at most~$\#\mathcal A+1$ generations the stopped record~$\mathcal F$ consists of~$\mathcal A^\pm$ and all signed maximal contractible loops. Indeed each marked chamber exposes its maximal contractible loops when it is processed. Conversely the tree, the boundary labels and these maximal loops determine the stages of the exploration.

At each generation the fields in the open children, after subtracting their harmonic means, are conditionally independent Dirichlet fields by~\eqref{eq:recover-full}. The next generation in a continued child is measurable in its own field. Hence, conditional on the stopped record, the centered fields in all the reserved disks are independent Dirichlet fields. Formally, at any deterministic generation the transition in the continued children leaves the conditional product in the reserved disks unchanged. For example, test the fields of any finite list of reserved disks by a product of bounded functions. Given the current record, integrating this product against any bounded observation of the next continued explorations factors off its expectation under the product of the disk laws. The newly reserved fields then contribute the additional independent factors by~\eqref{eq:recover-full}. Induct on the generation and restrict to the event of first having no continued child at that generation, which is decided by the record at that time. Summing over these disjoint termination events proves the assertion for all finite lists, hence for their countable product. This uses no information about the future stopping time. Ordinary nesting inside the disks gives the second assertion, since these centered laws do not depend on the maximal signs. The union of the open maximal interiors has full area in every chamber by the zero-area conclusion of Section~\ref{sec:identify}. Indeed a point outside these open disks must belong to the exposed set at some processed parent, since otherwise it would follow a continued branch past the stopping generation. There are only finitely many processed parents.

\emph{One record at the cut.}
Let~$\mathcal R_0\subset\mathcal F$ record~$\mathcal A^\pm$ and just the signed maximal contractible loops meeting~$S$. Write
\begin{equation*}
 O_0=\bigcup_{V\in\mathcal V(\mathcal A)} R_S(X(V)).
\end{equation*}
In a component~$P$ of~$O_0$, the maximal loops are exactly the members of~$X(V)\setminus X(V)_S$ lying there. We will identify the field in~$P$ at the smaller record~$\mathcal R_0$ and use the stopped disk law at~$\mathcal F$ to identify its two-valued set.

\emph{The exterior test.}
We claim that for almost every such record
\begin{equation}\label{eq:cut-ward}
 \E\big[\exp(\ii\langle\Psi,-\Delta f\rangle)\mid\mathcal R_0\big]
 =\exp(-\|\nabla f\|_2^2/2),\qquad f\in C_c^\infty(O_0).
\end{equation}
As in~\eqref{eq:localward} the assertion is simultaneous in the tests at almost every record. Here are the details that change. On the mesh use the same hole points and exterior point. Classify hits by the actual polygonal traces and compute maximality among contractible polygons by planar inclusion. For~$O_0$ remove from~$\Om_\delta$ the cut, the essential traces and the closed maximal hit fills.

Take~$\supp f\subset U_0\Subset\operatorname{int} B$ with~$B\Subset\Om$ a finite union of closed disks. On success~$B\subset O_0$, all changed edges in a comparison with fixed~$\mathcal E_\delta(U_0)$ lie strictly in~$B$ at fine mesh. Then~$B$ misses~$S$ and all hit traces. Every hit cycle stays fixed with its sign since its vertices are saturated. No new hit cycle can occur. On every half-edge meeting~$S$ both matching indicators are fixed. An occupied one belonged to a preserved cycle or was doubled, and a vacant one stays vacant. This preserves all essential curves as well, since they must hit~$S$. Every contractible ancestor of a hit also meets~$S$, since~$S$ is connected and reaches the exterior. Maximality among hits therefore suffices to determine the required list. Thus~$\mathcal R_0$ and success are preserved. Interchanging the pairs proves exterior measurability of the success indicator times any truncated record observation.

Use the coupling of Section~\ref{sec:identify}. For the closed thickening of a graph the hit condition is a distance inequality. At each positive diameter truncation avoiding atoms, it stabilizes on all matched loops by the choice of widths. Maximality also stabilizes since every ancestor is at least as large as its descendant. We may take the truncations below the lower diameter bound on essential curves.

For~$O_0$ a closed testing disk meeting~$S$ fails automatically. Otherwise any hit fill reaching the disk has diameter at least the positive distance of that disk to~$S$. Hence only finitely many matched curves can affect the decision, including along any subsequence. For each rational center use a countable dense set of radii avoiding atoms of the distances to the matched limiting traces, enumerated by diameter ranges. Away from equality, distances to traces and winding on disks disjoint from them determine the decisions stably. The testing disks are eventually inside~$\Om_\delta$. This proves convergence of each success indicator and of the truncated records, without convergence of the shapes or number of the components of the cut domains.

For a bounded continuous function~$Y$ of the truncated record, Corollary~\ref{ward} and joint convergence give
\begin{equation*}
 \E\!\left[\ind_{\{B\subset O_0\}}Y
 \left(\exp(\ii\langle\Psi,-\Delta f\rangle)
       -\exp(-\|\nabla f\|_2^2/2)\right)\right]=0 .
\end{equation*}
The truncations generate~$\mathcal R_0$. A monotone class argument gives the identity for every bounded observation of this record. Use the countable disk unions and dense rational test spaces of Section~\ref{sec:identify} to obtain~\eqref{eq:cut-ward} for almost every record simultaneously on all compact smooth tests in its open set. Only after this step do we choose tests depending on the record.

\emph{The constants and the full fields.}
In a component~$P$ of~$O_0$ lying in~$V$, the essential sum is the known constant
\begin{equation*}
 b_V=a\sum_{\gamma\in\mathcal A}\sigma_\gamma
                  \ind_{\{V\text{ inside }\gamma\}} .
\end{equation*}
The remaining contributions come from contractible fills compact in~$P$. Conditional on~$\mathcal R_0$ and the geometry, their signs are independent and fair. Apply the implication~\eqref{eq:recover-full} with the test domain and the open set both equal to~$P$ and~$q=F=H=b_V$. In this case there is no boundary interpolation. For tests in finitely many such components,~\eqref{eq:cut-ward} holds for their sum. Hence
\begin{equation}\label{eq:chamber-dirichlet}
 \E\left[\exp\left(\ii\sum_P\langle\Psi-b_{V(P)},g_P\rangle\right)
                 \,\middle|\,\mathcal R_0\right]
 =\exp\left(-\tfrac12\sum_P\langle g_P,G_Pg_P\rangle\right),
\end{equation}
where~$V(P)$ is the chamber containing~$P$. The argument works even for a component with non-Jordan boundary.

\emph{Identifying the maximal loops.}
Now condition further on~$\mathcal F$. In~$P$ let~$D_\gamma$ range over the open maximal interiors, put~$O=\bigcup_\gamma D_\gamma$ and set~$h=\sum_\gamma a\sigma_\gamma\ind_{D_\gamma}$. The stopped disk law gives the conditional Laplacian identity on~$O$ directly. Indeed a compact subset of~$O$ is covered by finitely many of its components, and the centered fields there are independent. Every remaining descendant fill is compact in one such disk, and its sign is still fair and independent given the geometry and~$\mathcal F$.

Apply~\eqref{eq:recover-full} to~$Z=\Psi-b_V$ on~$P$ with~$q=F=H=h$. The function~$h$ is constant on each component of~$O$, and~$F-H$ vanishes identically. We obtain, for every~$g\in C_c^\infty(P)$,
\begin{equation*}
 \E[\exp(\ii\langle\Psi-b_V-h,g\rangle)\mid\mathcal F]
 =\exp\left(-\tfrac12\sum_\gamma
       \langle g|_{D_\gamma},G_{D_\gamma}(g|_{D_\gamma})\rangle\right).
\end{equation*}
Thus even for a test crossing the closed set we have the required extension by zero. The full-area assertion at the start of the proof applies in~$P$ as well.

Transport this decomposition to the unit disk. Compact tests transport smoothly, and the images of the individual recorded closed fills are disjoint compact Jordan disks. Their open interiors removed from the closed unit disk leave a connected set by decreasing intersection of finite removals. The centered conditional means on its complementary domains are~$\pm a$. The conditional kernel of the remainder given~$\mathcal F$ depends only on the open complement in this disk. The tower property therefore gives the same kernel given the closed set and its harmonic function, under the law at fixed~$\mathcal R_0$. Thus the locality, thinness and boundary conditions checked in the identification step of Section~\ref{sec:identify} hold in the disk. By~\cite[Theorem~3.21]{FPS} and~\cite[Theorem~2.20]{ALS} the new boundaries are the nonnested~$\CLE$ measurable in that component's field. Each ensemble is thus a function of its own centered field at fixed~$\mathcal R_0$, giving joint independence. The product kernel uses only the domains~$R_S(X(V))$. They are determined by~$\mathcal A^\pm$ and the maximal hit lists. The tower property now permits us to forget the maximal hit signs.
\end{proof}

\begin{proof}[Proof of Theorem~\ref{thm:chambers}\clauseref{ch:fixed}]
For a fixed~$n$, use the marked model at difference~$n$ or, in the unmarked annulus, choose a fixed pair of sectors with this difference. By Theorem~\ref{main}\clauseref{case:diff}--\clauseref{case:pair} these choices give the same limiting curve law~$\cL(\Om,n)$ whenever both models apply. By~\eqref{eq:sign}, given these curves the separating signs are uniform on the assignments with signed sum~$n$. This specifies the same signed separating record in either realization. No averaging over different values of~$n$ is involved.

Conditional on~$\mathcal A^\pm$, the joint law of all~$X(V)$ is invariant under the product update at each cut by Lemma~\ref{lem:cut-ward}. Indeed the update retains exactly the lists on which the lemma conditions. Use the finitely many chambers ordered by first rational points, a countable determining class in the ambient collection space and the countability of the cuts to obtain simultaneous invariance for almost every~$\mathcal A^\pm$.

The family constructed above satisfies the hypotheses of the simultaneous argument in Proposition~\ref{prop:unique-cuts}. In particular the large fills of the maximal contractible loops in the lists~$X(V)$ are pairwise disjoint closed disks, even across chambers, so one cut avoids them together. The two fixed thickenings have separated intersections with every chamber closure whenever both intersections are nonempty. Thus the conditional law is~$\bigotimes_V\nu_V$. The descendant assertion of Lemma~\ref{lem:cut-ward} supplies independent nesting. The resulting law depends only on~$\mathcal A$, so forgetting the separating signs proves~\eqref{eq:chambers}.
\end{proof}

\subsection{Conditioning on the count in an annulus}\label{sec:ann-proof}

We return to the notation of Section~\ref{sec:one-hole}. We compare the two boundary conventions at fixed difference using Theorem~\ref{main}\clauseref{case:diff}--\clauseref{case:pair}. For the annuli between consecutive loops we then use Theorem~\ref{thm:chambers}\clauseref{ch:fixed}.

\begin{proof}[Proof of Corollary~\ref{cor:annulus}]
\emph{Matching the essential loops.}
Use the point fixed in the hole in Section~\ref{sec:holes-model}. A closed disk of some radius~$d>0$ about it lies in the hole of~$A$ and in every sufficiently fine discrete hole. Indeed the inner boundaries stay uniformly away from this disk and surround its center by the approximation hypotheses. Every essential loop therefore has diameter at least~$2d$.

Along any sequence of meshes tending to zero, apply the Skorokhod representation theorem to the convergence in Theorem~\ref{main}\clauseref{case:diff}--\clauseref{case:pair} in the complete separable space of Section~\ref{sec:metric}. Almost surely we can choose partial matchings with costs tending to zero. Once the cost is below~$d$, all essential loops on both sides are matched. For each pair choose parametrizations at uniform distance less than~$d$. The straight-line homotopy misses the chosen center, so the two loops have equal absolute winding there, even if one parametrization was reversed. Thus~$K_\delta=K$ eventually, proving joint convergence.

\emph{The count and the signs in the two models.}
The coupling bounds the total variation distance of the count laws by~$\PP(K_\delta\ne K)$, which tends to zero. In the unmarked model Theorem~\ref{thm:count} identifies the Brownian bridge record for a fixed pair, and Corollary~\ref{cor:difference} gives it for the difference alone. To compare with a marked annulus, keep its two approximating boundary cycles and restore the two deleted sites. The uniform boundary approximation implies the Hausdorff convergence and winding condition required in the unmarked model. Choose the unmarked pair~$(n+1/2,1/2)$. By Theorem~\ref{main}\clauseref{case:diff}--\clauseref{case:pair} its limiting curve law is exactly~$\cL(A,n)$, the law under either marked conditioning. Thus the count has the same limit in all cases.

In either discrete model, condition on the unoriented superposition including doubled edges. It fixes the sum of the two fluxes. Recoloring an essential loop changes its sign and preserves the product weight. With the difference fixed at~$n$, all assignments of sum~$n$ are therefore equally likely, also when the individual sectors are specified, since the sum and difference determine both sectors. This is the argument of~\eqref{eq:sign}. In particular, given~$K_\delta=k$ the word in order from outside to inside is uniform among the length~$k$ words with sum~$n$. The bridge has the same conditional distribution by the exit decomposition in Section~\ref{sec:recolour}. Whenever the coupled counts agree we can draw the same word for both. This proves joint total variation convergence of the count and word. The possible counts satisfy~$k\ge |n|$ and~$k-n$ even. Formula~\eqref{eq:count} gives positive probability to every such count, and~\eqref{eq:empty} gives the product at~$n=0$.

\emph{Conditioning on the count.}
For each admissible~$k$ and every bounded continuous function~$F$ of the curve collection, bounded convergence in the coupling gives
\begin{equation*}
 \frac{\E[F(\Gamma_\delta)\ind_{\{K_\delta=k\}}]}{\PP(K_\delta=k)}
 \ \longrightarrow\
 \frac{\E[F(\Gamma)\ind_{\{K=k\}}]}{\PP(K=k)}\,.
\end{equation*}
The denominators are bounded away from zero for fine meshes. This proves~\eqref{eq:ann-fixed-count}.

The limiting essential loops are disjoint Jordan curves surrounding the same point. Their interiors are therefore nested, so the components in~\eqref{eq:chambers} are precisely~$A_0,\ldots,A_k$. Theorem~\ref{thm:chambers}\clauseref{ch:fixed} gives the product law. For~$k=0$ the separating record is empty and the only component is~$A$ itself. Hence~$\operatorname{Law}(\Gamma\mid K=0)=\nu_A^{\rm nest}$, proving~\eqref{eq:ann-no-essential}.

\emph{Removing the height condition at a fixed count.}
Now sample a free pair. Write~$\Gamma_\delta$ for its unoriented curves and~$D$ for its discrete height difference. Fix~$k\ge0$. For every admissible~$n$, Theorem~\ref{main}\clauseref{case:diff} gives a positive lower bound on~$\PP_{\rm f}(D=n)$. The positive conditional limit at~$D=n$ just proved therefore gives a positive lower bound on~$\PP_{\rm f}(D=n,K_\delta=k)$. In particular taking~$n=k$ works for every~$k$.

Given the unoriented superposition under the free law, each essential loop can be assigned either alternating coloring with equal probability, independently of the other loops. The product of the two matching weights is unchanged by each swap. The sum of the signs on these loops is~$D$. Since this argument uses only the number of essential loops, it gives
\begin{equation*}
 \PP_{\rm f}(D=n\mid\Gamma_\delta)
   =2^{-k}\binom{k}{(k+n)/2}\quad\text{on }\{K_\delta=k\}\,.
\end{equation*}
For admissible~$n$ this is a strictly positive constant on that event. Multiply by a bounded function of the curves times~$\ind_{\{K_\delta=k\}}$, take expectations and divide by the joint event probability. We obtain the exact identity
\begin{equation}\label{eq:count-only}
 \operatorname{Law}_{\rm f}(\Gamma_\delta\mid K_\delta=k)
 =
 \operatorname{Law}_{\rm f}(\Gamma_\delta\mid D=n,K_\delta=k)\,.
\end{equation}
The right side converges by~\eqref{eq:ann-fixed-count} with the difference alone prescribed. Thus the limiting curve law depends only on~$k$ and the annulus. For two prescribed single matching sectors we use their convergence in~\eqref{eq:ann-fixed-count} to that same law. We do not use~\eqref{eq:count-only} with the two sectors fixed separately. The argument for the count alone requires no convergence of the unconditioned parity probabilities.
\end{proof}

\paragraph{Comparison with the two boundary explorations.}
We explain how the separating loops and the maximal contractible loops above correspond to the continuum exploration of Aru, Lupu and Sep\'ulveda~\cite[Sections~4.1--4.4]{ALS}. Their step size is~$2\lambda=a$ and the inner boundary value is~$an$. In the exploration from outside let~$\gamma_1,\ldots,\gamma_K$ be the successive separating loops, with~$\gamma_0=B_0$ and~$\gamma_{K+1}=B_1$. Here~$K$ is almost surely finite by~\cite[Lemma~4.2]{ALS}. Write~$A_j$ for the annulus between~$\gamma_j$ and~$\gamma_{j+1}$, and~$\alpha_j$ for the label on the inner side of~$\gamma_j$, with~$\alpha_0=0$.

After any fixed numbers of steps from the two ends, as long as the boundaries remain disconnected, the next step from either end is the first step from that end for the field in the remaining annulus~\cite[Corollary~4.12]{ALS}. Use this statement simultaneously for the countably many pairs of step counts. When the inherited labels differ, Section~\ref{sec:identify} explores from outside. When they agree, it takes the components attached to both boundaries. By~\cite[Corollary~2.17]{ALS} these exhaust the two-valued set. They give two disjoint steps if disconnected and a single common step if connected. Thus one can follow the exploration of Section~\ref{sec:identify} by taking steps from the corresponding ends, counting a connecting step only once.

On~$\{K=k\}$ the exploration from inside encounters the same~$k$ loops in reverse order~\cite[Theorem~4.4]{ALS}. After~$p$ steps from outside and~$\ell$ from inside with~$p+\ell\le k$, the remaining annulus lies between~$\gamma_p$ and~$\gamma_{k+1-\ell}$. In particular for~$p=j$ and~$\ell=k-j$ it is~$A_j$. The next outer step connects its boundaries. By commutativity~\cite[Proposition~4.6]{ALS}, the completed set is the same for all~$0\le j\le k$ and agrees with the set obtained by taking all~$k+1$ steps from outside. This also identifies the set reached by the rule of Section~\ref{sec:identify} before recursing in the disks. The two labels on~$A_j$ differ by an integer multiple of~$a$, so a connecting step is possible only when they agree~\cite[Proposition~2.18]{ALS}. Both therefore equal~$\alpha_j$. Since the preceding~$k$ steps did not enter~$A_j$, the restriction of the completed set to~$A_j$ is the connecting two-valued set of~$\Psi_n-\alpha_j$ there. Its complementary disk boundaries are exactly the maximal contractible loops in that chamber.

For the field interpretation fix a deterministic~$k\ge1$. On~$\{K\ge k\}$ condition on the first~$k$ separating loops from outside and their labels. The completed annuli carry independent fields. Subtracting~$\alpha_j$ in~$A_j$ for~$j<k$ gives the zero-boundary Gaussian free field conditioned on connectedness of its two-valued set at levels~$-a,a$~\cite[Corollary~4.20]{ALS}. Iterating~\cite[Proposition~4.18]{ALS} leaves an independent Gaussian free field between~$\gamma_k$ and~$B_1$ with boundary values~$\alpha_k$ and~$an$. Conditioning further on~$K=k$ requires~$\alpha_k=an$ and imposes the same connectedness event on this last field after subtraction of~$\alpha_k$~\cite[Lemma~4.2 and Corollary~2.17]{ALS}. For fixed loops and labels this event involves only the remaining field. For~$k=0$ this applies directly in~$A$ with~$n=0$. Corollary~4.22 of~\cite{ALS} identifies the corresponding first layer with~$\nu_{A_j}$ of~\cite[Section~3.1]{SWW}. Inside each complementary disk the recursion gives ordinary nested~$\CLE$ by~\cite[Theorem~2.20]{ALS}. For the joint law in all the annuli we use Theorem~\ref{thm:chambers}\clauseref{ch:fixed}.

\section{Random heights and the parity criterion}\label{sec:free-heights}

We now sample two independent matchings without any height constraint. The single matching calculation determines the relative weights of heights of the same parity even when the marked sites move. We first compute these weights and mix the fixed-difference curve laws. Only after obtaining joint convergence do we use the fixed-height chamber law of Section~\ref{sec:chambers}. We use the notation of Section~\ref{sec:free-intro}. In particular~$D_\delta$ is the discrete difference denoted by~$D$ in the fixed sector proofs.

\begin{proof}[Proof of Theorem~\ref{main}\clauseref{case:free} and~\clauseref{case:parity}]
\emph{The free difference law.}
In the marked case first take a sequence with convergent marks. Corollary~\ref{cor:fixed-shift} and Proposition~\ref{field} give convergence of~$D_\delta$ in total variation to~$N^{(1)}-N^{(2)}$, with independent copies of law~$\mu_e$. In the unmarked annulus add~$1/2$ to each of the two centered variables of Theorem~\ref{thm:flux}. They are then integer-valued and their difference is unchanged. By~\eqref{eq:flux}, their limiting mass at~$k$ is proportional to~$q^{(k-1/2)^2/2}$. This is~$\mu_{1/2}$ after normalization since~$U_\Om=1/L$ by Section~\ref{sec:factor}. The two-copy law also converges in total variation, by the triangle inequality applied to the two factors, and taking a difference cannot increase that distance.

For either model set
\begin{equation*}
 \Theta_\Om(x)=\sum_{k\in\ZZ^g}\exp\big(-\pi\|k-x\|_\Om^2\big)\,.
\end{equation*}
Positive definiteness gives absolute and locally uniform convergence, and translating the summation index gives periodicity under~$\ZZ^g$. Expanding the quadratic forms yields
\begin{equation*}
 \|k+n-e\|_\Om^2+\|k-e\|_\Om^2
   =2\|k+n/2-e\|_\Om^2+\tfrac12\|n\|_\Om^2\,.
\end{equation*}
Consequently the limiting mass of the difference is
\begin{equation}\label{eq:free-square}
 \eta_e(n)=\sum_{k\in\ZZ^g}\mu_e(k+n)\mu_e(k)
       =\frac{\beta_n}{Z_e^2}\,\Theta_\Om(e-n/2)\,.
\end{equation}
The theta factor in~\eqref{eq:free-square} is constant when~$n$ ranges over a class~$r$ modulo two. For any integer representative of~$r$ we obtain
\begin{equation}\label{eq:parity-weights}
 \sum_{n\equiv r}\eta_e(n)=\frac{C_r}{Z_e^2}\Theta_\Om(e-r/2)>0,\qquad
 \frac{\eta_e(n)}{\sum_{m\equiv r}\eta_e(m)}
       =\frac{\beta_n}{C_r}\quad(n\equiv r)\,.
\end{equation}
Thus the conditional probabilities do not depend on~$e$.

\emph{Arbitrary motion of the marks.}
In the marked case the boundary approximations imply that every sequence has a subsequence on which all marks converge to points on their respective limiting components. If a parity probability tended to zero along some sequence, the first formula in~\eqref{eq:parity-weights} on such a subsequence would contradict it. For each~$r$ division by the converging positive probability passes total variation convergence to the conditional law on that subsequence. Its limit is the second formula in~\eqref{eq:parity-weights}, the same for every extraction. This proves convergence in total variation given~$R_\delta=r$ on the full sequence. In the unmarked case the conclusion follows directly. In fact~\eqref{eq:finite} at~$u=-1$ gives~$\E(-1)^{F_\delta}=0$. Independence gives~$\E(-1)^{D_\delta}=0$, so each parity has probability~$1/2$ at every mesh.

\emph{Mixing the fixed heights.}
Fix real smooth compactly supported tests~$f_1,\ldots,f_m$ and write~$Y_\delta$ for the vector of pairings with~$aH_\delta$. For a bounded continuous function~$F$ of the integer difference, the full curve collection and this vector, the conditional expectation given~$R_\delta=r$ is
\begin{equation*}
 \sum_{n\equiv r}\PP(D_\delta=n\mid R_\delta=r)
       \E\big[F(n,\Gamma_\delta,Y_\delta)\mid D_\delta=n\big]\,.
\end{equation*}
Omit terms of zero mass. For~$|n|\le M$ the sum is finite and each conditioning is available at fine mesh by Theorem~\ref{main}\clauseref{case:diff}, proved in Section~\ref{sec:identify}. This fixed-difference result gives the joint limit at each such~$n$, including the field pairings. The absolute value of the discarded sum is bounded by~$\|F\|_\infty\PP(|D_\delta|>M\mid R_\delta=r)$. Its limsup tends to zero with~$M\to\infty$ by the conditional total variation limit. This proves the joint convergence in each parity class, with curve marginal~$\mathsf M_r$ from~\eqref{eq:parity-mixture}. The zero-boundary field in every term has the same law, so it may be sampled independently of~$D$ before constructing the curves from~$\Psi_D$.

If the parity probabilities converge, sum these limits over the finitely many classes to obtain~\eqref{eq:free-limit}. For the integer marginal the same argument in total variation applies, since the sum of the absolute errors in the class probabilities tends to zero. When the marks converge, substituting~\eqref{eq:parity-weights} gives the mixture~\eqref{eq:free-convergent}. The unmarked limit follows with~$e=1/2$.

\emph{Reading the parities from the curves.}
We verify that the parity probabilities must converge if the unoriented curve laws do. Around the chosen point~$z_i$ in each open hole take a closed disk of common radius~$2d>0$ contained in that hole. These disks remain in the corresponding discrete holes at fine mesh by Section~\ref{sec:holes-model}. All discrete traces then stay at distance at least~$d$ from every~$z_i$.

In the space of Section~\ref{sec:metric} the collections satisfying these distance bounds form a closed subspace. Indeed every positive-diameter loop of a limit has partners converging uniformly up to reparametrization, so the bounds pass to each trace. On this subspace assign to a loop the vector whose~$i$th entry is one if its absolute winding about~$z_i$ is nonzero, and zero otherwise. This agrees with~$v(\gamma)$ on the Jordan loops. A loop of nonzero winding meets both rays of any straight line through the point, since missing a ray would give a continuous single-valued argument on its complement. It therefore has diameter at least~$2d$. Only finitely many loops have nonzero vector.

At matching distance less than~$d$, take a matching of cost less than~$d$. No loop of nonzero vector can be omitted. For each pair take parametrizations at uniform distance less than~$d$. The straight-line homotopy between them avoids every chosen point, so the vectors agree, independently of reversal. This also makes the definition well defined on maps at distance zero. The finite multiset of nonzero vectors is locally constant, and the restriction to the corresponding full curves is continuous in the matching metric since their matching costs can be made arbitrarily small as the original distance tends to zero.

For the discrete loops the sum of these vectors modulo two is~$R_\delta$ by~\eqref{eq:free-parity}. Convergence in law on the ambient space implies convergence on the closed subspace supporting the entire tail of the sequence and hence its limit. The continuous mapping theorem gives necessity, and also proves the asserted joint convergence of the separating subcollections in all the cases above. This proves the equivalence without assuming the parity probabilities have limits in advance. Together with the finite truncation argument this completes the proof of Theorem~\ref{main}\clauseref{case:free} and~\clauseref{case:parity}.
\end{proof}

\begin{proof}[Proof of Theorem~\ref{thm:chambers}\clauseref{ch:mix}]
Use the joint law of~$D$ and~$\Gamma$ just obtained in Theorem~\ref{main}\clauseref{case:free} and~\clauseref{case:parity} under free sampling with a convergent parity law, or under conditioning on a fixed parity class. Given~$D=n$ of positive mass, use the signed realization of Section~\ref{sec:identify} for~$\cL(\Om,n)$.

\emph{The difference given the unoriented curves.}
Condition first on the discrete unoriented superposition including the doubled edges. On any loop the two alternating assignments have the same product weight. All choices on distinct loops can be made independently, and doubled edges cancel from~$D_\delta$. Thus given just the curves the signs are still independent fair signs. Conditioning further on a parity event preserves this statement since that event is a function of the curves.

For a bounded function~$f$ on~$\ZZ^g$ define
\begin{equation*}
 J_f(\mathcal A)=2^{-|\mathcal A|}
 \sum_{\varepsilon\in\{-1,1\}^{\mathcal A}}
 f\left(\sum_{\gamma\in\mathcal A}\varepsilon_\gamma v(\gamma)\right)\,.
\end{equation*}
For an empty collection this means~$f(0)$. In either the free law or a parity class, multiply the discrete conditional expectation identity by any bounded continuous function~$G$ of the full curve collection. The preceding continuity argument applies to~$J_f$ because it depends only on the multiset of vectors. Passing to the joint limit gives
\begin{equation*}
 \E[f(D)G(\Gamma)]=\E[J_f(\mathcal A)G(\Gamma)]\,.
\end{equation*}
Bounded continuous functions determine finite measures on the curve space. The identity therefore holds for every bounded measurable~$G$, which identifies the conditional law of~$D$ given all curves.

\emph{The individual signs.}
The signed sum need not determine the signs of the individual loops. We recover their conditional law using the fixed-difference calculation. For measurability, order the finite separating collection by the lexicographic order of the distances from a countable dense sequence of points to each trace. These distances are Borel functions of the curves and distinguish the distinct compact traces. For an assignment~$s\in\{-1,1\}^{\mathcal A}$ set
\begin{equation*}
 T_{\mathcal A}(s)=\sum_{\gamma\in\mathcal A}s_\gamma v(\gamma),\qquad
 m_n(\mathcal A)=\#\{s:T_{\mathcal A}(s)=n\}\,.
\end{equation*}
Taking~$f$ to be the indicator of~$\{n\}$ above gives
\begin{equation*}
 \PP(D=n\mid\Gamma)=2^{-|\mathcal A|}m_n(\mathcal A)\,.
\end{equation*}
For each~$n$ with positive conditional mass, given~$\Gamma$ and~$D=n$ the sign vector~$\sigma$ is uniform on those~$m_n(\mathcal A)$ assignments by~\eqref{eq:sign}. These conditional identities hold simultaneously for almost every collection because the set of heights is countable. For a given assignment~$s$ the only possible height is~$n=T_{\mathcal A}(s)$, with~$m_n(\mathcal A)\ge1$. Thus
\begin{equation*}
 \PP(\sigma=s\mid\Gamma)
   =2^{-|\mathcal A|}m_n(\mathcal A)\,\frac{1}{m_n(\mathcal A)}
   =2^{-|\mathcal A|}\,.
\end{equation*}
This computation applies on each event~$\{|\mathcal A|=k\}$, including the empty assignment at~$k=0$. It gives independent fair signs given all the unoriented curves. In particular the law of~$(\sigma,D)$ given~$\Gamma$ depends only on~$\mathcal A$.

\emph{The chamber law.}
In each mixture term~$D=n$ the conditional chamber law given~$\mathcal A$ is the product in~\eqref{eq:chambers} by Theorem~\ref{thm:chambers}\clauseref{ch:fixed}. To check that exceptional sets in these identities cause no ambiguity, let~$\lambda_n$ be the law of the separating record in this term. Let~$\lambda=\sum_n w(n)\lambda_n$ be its mixture with the height probabilities~$w(n)$ of the law under consideration. For~$w(n)>0$ the conditional weight of the term given the record is~$w(n)\,\dd\lambda_n/\dd\lambda$. A~$\lambda_n$-null exceptional set has conditional weight zero for~$\lambda$-almost every record. Countability therefore gives the same product law in every term of positive conditional weight for almost every record. Summing over the terms proves~\eqref{eq:chambers} for the mixture.

Finally let~$B$ be a bounded measurable function of the separating signs and the difference, and let~$G$ be a bounded measurable function of the chamber ensembles, ordered by first rational points as in Section~\ref{sec:chambers}. Since~$G$ is determined by~$\Gamma$ and~$\E[B\mid\Gamma]=\E[B\mid\mathcal A]$, the tower property gives
\begin{equation*}
 \E[BG\mid\mathcal A]=\E[G\,\E[B\mid\Gamma]\mid\mathcal A]
                 =\E[B\mid\mathcal A]\,\E[G\mid\mathcal A]\,.
\end{equation*}
This proves the conditional independence and preserves the product law when the signs are also given.
\end{proof}

\phantomsection\label{sec:free-count}\emph{The free count in an annulus.}
For either annular model assume that the two parity probabilities converge to~$\Pi_0,\Pi_1$. Write~$D$ and~$K$ for the difference and count in the free limit. Theorem~\ref{main}\clauseref{case:parity} gives total variation convergence of the difference. At every fixed difference Corollary~\ref{cor:annulus} gives total variation convergence of the count and ordered sign word. Thus the joint law of all three quantities converges in total variation. Indeed, on retaining only~$|n|\le M$ the error is bounded by the sum of the absolute errors of the difference probabilities and the largest conditional total variation error in this finite range. The two discarded tails tend to zero as~$M\to\infty$ after the mesh limit. We can therefore sample~$D$ from~\eqref{eq:free-limit} and then use the Brownian bridge at that difference.

Recall the Gaussian density~$g_L$ and the exit coefficients~$b_k^*$ of Section~\ref{sec:recolour}. For~$k\ge0$ put~$s=k\bmod 2$. Only~$|n|\le k$ with~$n\equiv s$ can contribute. Since~$U_A=1/L$ by Section~\ref{sec:factor}, we have~$\beta_n=q^{n^2/4}=g_L(an)/g_L(0)$ by~\eqref{eq:exit}. Substituting~\eqref{eq:count} gives
\begin{align*}
 \PP(K=k)
 &=\sum_{\substack{|n|\le k\\ n\equiv s}}
    \Pi_s\frac{\beta_n}{C_s}\,
    \frac{b_k^*}{g_L(an)}\,2^{-k}\binom{k}{(k+n)/2}\\
 &=\Pi_s\frac{b_k^*}{C_s g_L(0)}\,.
\end{align*}
Indeed~$(k+n)/2$ runs once through~$0,\ldots,k$, so the binomial probabilities sum to one. In particular the free probability of no separating loop is the equal-height probability in~\eqref{eq:ann-no-essential} multiplied by~$\Pi_0/C_0=\PP(D=0)$. Conversely, convergence of the free count law implies convergence of the parity probabilities since~$R_\delta=K_\delta\bmod 2$ in an annulus. The conditional curve limit at a prescribed count in Corollary~\ref{cor:annulus} holds without it.

\begin{remark}[Random common marks]\phantomsection\label{cor:random-marks}
On a deterministic sequence of approximating graphs in the marked model, sample the tuple of deletion sites first and use these same deletions for both copies. Conditional on the tuple, sample the two matchings independently. If the tuple converges in law to a probability measure~$\mu$ on~$B_0\times\cdots\times B_g$, the joint law of the marks, difference, curves and field pairings converges to the law obtained by drawing~$p^*$ from~$\mu$ and using Theorem~\ref{main}\clauseref{case:free} at~$p^*$.
\end{remark}

\begin{proof}
Regard the tuples as points in the common Euclidean space~$\mathbb C^{g+1}$. For measurability of the limiting law as a function of~$p^*$, choose at each mesh a nearest admissible site on each component to the corresponding~$p_i^*$, breaking ties in a fixed enumeration. These choices are Borel. They converge to~$p^*$ since the boundary curves converge and each edge length is at most~$2\delta$. For every bounded continuous test of the joint variables, the expectations at these deterministic choices are Borel functions of~$p^*$ converging pointwise to the desired conditional expectation by Theorem~\ref{main}\clauseref{case:free}.

Now couple the actual random tuples to converge almost surely using the Skorokhod representation theorem. For every convergent realization the conditional expectation of the test converges by the same deterministic theorem, including the converging tuple as one coordinate. Bounded convergence gives the integral against~$\mu$ and proves the joint assertion.
\end{proof}

\subsection{Changing the outer deletion}\label{sec:free-example}

\begin{proposition}\label{prop:free-example}
For every~$g\ge1$ there are two marked approximations of a polygonal domain with~$g$ holes on the same triangular lattices, differing only in the outer deletion. Deleting the top outer vertex gives~$\PP(R_{\delta,i}=1)=1/2$ at every mesh for every~$i$. Deleting the bottom outer vertex gives~$\lim_{\ddt}\PP(R_{\delta,i}=1)<1/2$ for every~$i$. Both free curve laws converge, but alternating the two deletions gives no global limit.
\end{proposition}

\begin{proof}
\emph{The domains.}
Let~$h=\sqrt3/2$ and let~$m$ run through the positive odd integers. Take the equilateral triangular lattice with sites
\begin{equation*}
 \left((i+j/2)/m,jh/m\right),\qquad i,j\in\ZZ\,.
\end{equation*}
Its circumradius is~$\delta=1/(m\sqrt3)$ and every diamond has~$\theta_e=\pi/6$. Use the outer rhombus with vertices~$(0,\pm4gh)$ and~$(\pm2g,0)$. For~$1\le i\le g$ take the hole centered at~$z_i=(0,4(i-1)h)$ with the six vertex offsets
\begin{equation*}
 (\pm1,0),\qquad (\pm1/2,\pm h)
\end{equation*}
in all sign combinations. These regular hexagons have disjoint vertical ranges. At every height occupied by a hole, the rhombus has horizontal half-width at least~$3/2$, while the holes have half-width at most one. The sides of all the polygons follow lattice directions and their vertices belong to every lattice in the sequence. Thus the retained faces give exactly these boundary curves.

Each upper horizontal side of a hole has~$m$ edges. Delete the white midpoint of its central edge, which lies on the vertical axis. Delete either the top or the bottom outer apex, a primal black site. Reflection in the vertical axis maps the lattice indices~$(i,j)$ to~$(-i-j,j)$ and preserves the retained faces, the deletions and all edge weights of each model.

\emph{Reflection of a single matching.}
For each~$z_i$ take two rays from it to infinity, one just to the right and the other just to the left of the upward vertical, exchanged by reflection. Choose the rays generically so they miss every site of the retained overlay and meet edges transversely. They are cuts in the plane as in Section~\ref{sec:holes-model}. A portion passing through the interior of another hole meets no edges there. Use the same rays for the two deletions. Let~$S_i^+,S_i^-$ be the signed intersection counts for the right and left rays, directed outwards.

Write~$c_i=S_i^+-S_i^-$. With the cut tangent first, an oriented edge entering the open wedge contributes one to this difference, and a departing edge contributes minus one. An edge crossing both rays contributes zero. Since the matching is oriented from white to black and covers every site once,~$c_i$ is the number of black sites minus the number of white sites in the wedge. In particular it does not depend on the matching. Reflection exchanges the cuts and reverses intersection signs, so with~$S=S^+$ we have
\begin{equation}\label{eq:reflect-flux}
 S\ \stackrel{\rm law}{=}\ -S^-=c-S\,.
\end{equation}

\emph{Counting the axial sites.}
Off the axis every site in the wedge is paired with its reflection of the same color. Modulo two we need only count the sites on the axis strictly above~$z_i$. They lie on the closed intervals from the top of each hole at or above~$z_i$ to the bottom of the next hole, with the last interval ending at the top outer apex.

Measure heights in units of~$h/m$. Consider one such interval from row~$a_0$ to row~$a_0+s$. Before deletions, each of its~$s+1$ integer rows contains one axial site. This is a primal vertex on an even row and the midpoint of a horizontal edge on an odd row. No oblique edge has midpoint on the axis, since the horizontal displacement along it is~$1/(2m)$ and the horizontal coordinates of both endpoints are multiples of~$1/(2m)$. In each intervening open strip there is exactly one axial face center. Indeed the odd row supports a unique horizontal edge centered on the axis and the even row has the opposite axial vertex. These form the unique triangle in the strip whose center lies on the axis. It is retained since its interior meets the portion of the axis between the two boundaries. This accounts also for the first and last strip of the interval.

The total before deletions is therefore~$(s+1)+s=2s+1$. The lower endpoint of each interval is a deleted white midpoint. If the bottom apex is deleted there are no further deletions in these intervals. If the top apex is deleted the last interval loses one more site. We have proved, coordinate by coordinate,
\begin{equation*}
 c_{\rm bottom}\equiv 0,\qquad c_{\rm top}\equiv\mathbf 1\pmod2\,.
\end{equation*}
For the top deletion~\eqref{eq:reflect-flux} exchanges the two parities of each~$S_i$. Taking the difference of independent copies gives~$\PP(R_{\delta,i}=1)=1/2$ for every mesh. No assertion of independence between holes is needed.

\emph{The limiting centers.}
For each deletion the marks are constant, so Theorem~\ref{main}\clauseref{case:free} gives convergence. We identify the two centers to compare the limiting probabilities. Put~$X=S-m_\delta$ with the integer medians of Section~\ref{sec:holes-model}. By~\eqref{eq:reflect-flux},~$X$ and~$c-2m_\delta-X$ have the same law. Both are tight by Proposition~\ref{field}, so their deterministic sum is bounded. Pass to a subsequence along which the sum is a constant integer vector~$d$ and~$X$ has a limit. The limit has law~$\mu_{e'}$ for some~$e'\in e+\ZZ^g$ by that proposition. It is invariant under~$k\mapsto d-k$.

Equality of the two positive masses at~$k$ and~$d-k$ gives equality of their quadratic exponents. Subtracting this equality at~$k$ from the one at~$k+u$ for each coordinate unit vector~$u$ gives~$u^{\mathsf T}U_\Om(d-2e')=0$. Thus~$2e'=d$. Since~$d\equiv c$ modulo two, the two classes have representatives
\begin{equation*}
 e_{\rm top}=\tfrac12\mathbf 1,\qquad e_{\rm bottom}=0\,.
\end{equation*}

\emph{Strict inequality for the bottom deletion.}
For either limit independence gives
\begin{equation*}
 1-2\PP(R_i=1)=\E(-1)^{D_i}
       =\left(\sum_{k\in\ZZ^g}(-1)^{k_i}\mu_e(k)\right)^2\,.
\end{equation*}
At~$e=0$ the sum inside the square is strictly positive. To see this let~$u_i$ be the~$i$th coordinate vector and periodize the function
\begin{equation*}
 f(x)=\exp\big(-\tfrac{\pi}{2}\|x\|_\Om^2\big)\exp(\pi\ii x_i)
\end{equation*}
over~$\ZZ^g$. The sum and its derivatives converge uniformly on the unit cube by Gaussian decay. Unfolding the cube gives the Fourier coefficient at~$\ell\in\ZZ^g$ as the integral of~$f(x)e^{-2\pi\ii\ell\cdot x}$ on~$\RR^g$. Diagonalizing~$U_\Om$ and applying the one-dimensional Gaussian transform, the coefficient is
\begin{equation*}
 \frac{2^{g/2}}{\sqrt{\det U_\Om}}\,
 \exp\!\left(-2\pi(\ell-u_i/2)^{\mathsf T}U_\Om^{-1}(\ell-u_i/2)\right)>0\,.
\end{equation*}
The Fourier series converges absolutely and equals the periodization. At zero its sum is~$Z_0\sum_k(-1)^{k_i}\mu_0(k)>0$. This proves the strict inequality. The two limiting curve laws differ on the event that an odd number of loops surrounds hole~$i$, so alternating the two marks prevents convergence by Theorem~\ref{main}\clauseref{case:parity}.
\end{proof}

For a single hole the upper deletion gives the same free limit as the unmarked annulus. For the lower deletion~$\Theta_\Om(r/2)=C_r$ by the substitution~$n=2k-r$ in the series, so~\eqref{eq:parity-weights} gives
\begin{equation*}
 \PP(K\text{ odd})=\frac{C_1^2}{C_0^2+C_1^2}<\frac12\,.
\end{equation*}
The two limits nevertheless agree after conditioning on either parity.

\subsection{The shift in terms of the marks}\label{sec:shift-formula}

Corollary~\ref{cor:fixed-shift} determines the class~$e(\Om,p^*)$ from the cumulants of the currents. On the square lattice Nicoletti~\cite[eq.~(3)]{Ni} expresses the shift~$e$ in terms of the Abel map of the marks and the vector of Riemann constants of the double of~$\Om$. For~$g\ge2$, Basok~\cite[eqs.~(5.10)--(5.11)]{Ba} expresses his shift~$c_0$ as a sum of boundary integrals from reference points~$q_i\in B_i$ to the inner marks and shows that~$c_0=-e$ in Nicoletti's notation. The choice of the~$q_i$ uses the outer mark and a spin structure on the double.

We compute~$e$ directly from the boundary tangent angles and the harmonic measures. The proof uses the current cumulants of Section~\ref{curr} and the example of Proposition~\ref{prop:free-example}.

\paragraph{The formula.}
Since the marks will vary we write~$p=(p_0,\ldots,p_g)$, with~$p_j\in B_j$, in place of~$p^*$. Suppose first that each~$B_j$ is a smooth Jordan curve or a polygon. Orient~$\partial\Om$ so that~$\Om$ lies on its left. Let~$t$,~$\mathsf n$ and~$s$ denote the unit tangent, the outward unit normal and the arclength. On~$B_j\setminus\{p_j\}$ choose a function~$\vartheta_j$ such that~$2\pi\vartheta_j$ is a continuous determination of the angle of~$t$. At a corner of a polygon this angle changes by the turn of the tangent, which lies in~$(-\pi,\pi)$. For~$1\le i\le g$ put
\begin{equation}\label{eq:shift-b}
 b_i(p)=\sum_{j=0}^g\int_{B_j}\vartheta_j\,\partial_{\mathsf n}\omega_i\,\dd s\,.
\end{equation}
On a polygon~$\vartheta_j$ is constant on each side, except that a side containing~$p_j$ in its interior is cut at this point. The integral is then a finite combination of the fluxes of~$\omega_i$ through these segments. Green's formula gives for~$1\le i,j\le g$
\begin{equation}\label{eq:shift-flux}
 \int_{B_j}\partial_{\mathsf n}\omega_i\,\dd s=(U_\Om)_{ij}\,,\qquad
 \int_{B_0}\partial_{\mathsf n}\omega_i\,\dd s=-\sum_{l=1}^g(U_\Om)_{il}\,.
\end{equation}
Hence adding integers~$m_j$ to the functions~$\vartheta_j$ changes~$-U_\Om^{-1}b(p)$ by the integer vector with coordinates~$m_0-m_j$, where~$1\le j\le g$.

\begin{theorem}\label{thm:shift}
Let every component of~$\partial\Om$ be a smooth Jordan curve or a polygon. Then the class of Corollary~\ref{cor:fixed-shift} is
\begin{equation}\label{eq:shift-formula}
 e(\Om,p)=-U_\Om^{-1}b(p)\qquad\text{in }\RR^g/\ZZ^g\,.
\end{equation}
For arbitrary Jordan boundaries the class is conformally invariant. If~$\psi$ maps~$\Om$ conformally onto~$\Om'$ and carries each~$B_j$ to the component of~$\partial\Om'$ with the same label, then~$e(\Om,p)=e(\Om',\psi(p))$.
\end{theorem}

By circular uniformization the theorem determines the class of every marked domain. The formula also describes the motion of the marks. If a mark moves clockwise along an arc~$I$ of its component, a continuous determination of~$U_\Om e$ changes by the flux~$\int_I\partial_{\mathsf n}\omega\,\dd s$ of~$\omega=(\omega_1,\ldots,\omega_g)$.

For circles the formula takes the following form. Let~$B_j$ have center~$c_j$ and radius~$\rho_j$, and write~$p_j=c_j+\rho_je^{2\pi\ii x_j}$. For~$z\in B_j\setminus\{p_j\}$ let~$v(z)\in(0,1)$ be the counterclockwise angle from~$p_j$ to~$z$ in turns. One can take~$\vartheta_0=x_0+v+\frac14$ and~$\vartheta_j=x_j+v-\frac14$ for~$j\ge1$. By~\eqref{eq:shift-flux} the coordinates of the shift are
\begin{equation}\label{eq:shift-circles}
 e_j\equiv\tfrac12+x_0-x_j-(U_\Om^{-1}a)_j\pmod 1\,,\qquad
 a_i=\sum_{j=0}^g\int_{B_j}v\,\partial_{\mathsf n}\omega_i\,\dd s\,.
\end{equation}

The theorem has a formal interpretation. For~$k\in\ZZ^g$ put~$k_0=0$ and consider the harmonic function with boundary values~$\vartheta_j+k_j$ on~$B_j$. Its Dirichlet energy is infinite because of the jumps at the marks. Remove small disks about the marks and subtract the energy for~$k=0$. As the disks shrink, the difference tends to~$2b(p)\cdot k+\|k\|_\Om^2=\|k-e\|_\Om^2-\|e\|_\Om^2$ with~$e=-U_\Om^{-1}b(p)$. Thus the masses~\eqref{eq:single-shift} are formally proportional to~$\exp(-\frac{\pi}{2}\times\text{energy})$.

\begin{corollary}\label{cor:shift-annulus}
Let~$g=1$ and~$U_\Om=1/L$. Map~$\Om$ conformally onto~$\{e^{-2\pi L}<|z|<1\}$ with~$B_0$ corresponding to the unit circle. Let~$x\in\RR/\ZZ$ be the counterclockwise angle in turns from the image of~$p_1$ to the image of~$p_0$. Then~$e(\Om,p)=\frac12+x$. In the limit of Theorem~\ref{main}\clauseref{case:free}, with~$\varrho=e^{-2\pi L}$,
\begin{equation}\label{eq:shift-parity}
 \PP(D\text{ odd})=\frac12-2e^{-\pi L}\sin^2(\pi x)
 \prod_{m=1}^\infty\left(\frac{1-2\varrho^{2m}\cos(2\pi x)+\varrho^{4m}}
 {1-2\varrho^{2m-1}\cos(2\pi x)+\varrho^{4m-2}}\right)^2\,.
\end{equation}
This probability is strictly decreasing in~$x\in[0,\frac12]$. Two choices of the marks on the same annulus, with angles~$x$ and~$x'$, give the same limiting law of the free curves if and only if~$x'=\pm x$.
\end{corollary}

\begin{proof}
On the annulus~$\partial_{\mathsf n}\omega_1$ is constant on each circle. By~\eqref{eq:shift-flux} we get~$a_1=\frac12(U_\Om-U_\Om)=0$ in~\eqref{eq:shift-circles}, hence~$e=\frac12+x_0-x_1=\frac12+x$. If~$N$ has law~$\mu_e$, independence of the two copies gives~$\PP(D\text{ odd})=\frac12(1-(\E(-1)^N)^2)$. The Fourier transform of~$\exp(-\pi u^2/(2L))$ at~$\xi$ is~$\sqrt{2L}\,\varrho^{\xi^2}$. Poisson summation and the value of~$e$ yield
\begin{equation*}
 \E(-1)^N=\frac{\sum_{k\in\ZZ}(-1)^ke^{-\pi(k-e)^2/(2L)}}{\sum_{k\in\ZZ}e^{-\pi(k-e)^2/(2L)}}
 =-\frac{\sum_{l\in\ZZ}(-1)^l\varrho^{(l+1/2)^2}\sin((2l+1)\pi x)}{\sum_{l\in\ZZ}(-1)^l\varrho^{l^2}\cos(2\pi lx)}
 =-\frac{\theta_1(\pi x)}{\theta_4(\pi x)}\,,
\end{equation*}
with the Jacobi theta functions of nome~$\varrho$. Their product formulas give~\eqref{eq:shift-parity}. The quotient~$\theta_1(\pi x)/\theta_4(\pi x)$ is a positive multiple of~$\operatorname{sn}(2\mathbf Kx)$, where~$\mathbf K$ is the complete elliptic integral. It increases strictly from zero on~$[0,\frac12]$, which proves the monotonicity. The probability is an even function of~$x$ of period one. By Theorem~\ref{main}\clauseref{case:parity} the limiting law of the curves determines the parity probabilities and is determined by them. This proves the last assertion.
\end{proof}

At~$x=0$ both parities have probability~$1/2$, as in the unmarked annulus. For every~$x$ the deviation from~$1/2$ is at most~$2e^{-\pi L}$. For cylinders in the square lattice the linear dependence of the shift on the angle between the marks is obtained in~\cite[Section~5.1]{Ba}.

\paragraph{Plan of the proof.}
When a mark moves, both sides of~\eqref{eq:shift-formula} change by the same flux. For the right side this is elementary. For the left side we show that an infinitesimal motion of the mark has the same effect on the cumulants as one additional current. The difference of the two sides is therefore independent of the marks. For suitable pairs of marks the limiting inverse matrices are related by exchanging rows and columns, and this reverses the sign of both sides. Hence the difference has order two in~$\RR^g/\ZZ^g$. By continuity it depends only on~$g$, and Proposition~\ref{prop:free-example} shows that it is zero.

\paragraph{The tangent angle.}
We first characterize the right side of~\eqref{eq:shift-formula}. Let~$f$ be a bounded function on~$\partial\Om$ that is continuous off a finite set, and let~$h$ be its bounded harmonic extension. Then~$h$ has a single-valued harmonic conjugate if and only if
\begin{equation}\label{eq:shift-conjugate}
 \int_{\partial\Om}f\,\partial_{\mathsf n}\omega_i\,\dd s=0\qquad(1\le i\le g)\,.
\end{equation}
Indeed the integral is the flux of~$h$ towards~$B_i$ through a loop in~$\Om$ that separates~$B_i$ from the other components. For smooth~$f$ on a domain bounded by circles this is Green's formula for~$h$ and~$\omega_i$. The general case follows by bounded approximation of~$f$, since the flux and the measures~$\partial_{\mathsf n}\omega_i\,\dd s$ are conformally invariant. Now take~$f=\vartheta_j+E_j$ on~$B_j$ with~$E_0=0$. By~\eqref{eq:shift-flux} the integrals in~\eqref{eq:shift-conjugate} are the coordinates of~$b(p)+U_\Om E$. Thus~$E=-U_\Om^{-1}b(p)$ is the only vector for which the bounded harmonic function with boundary values~$\vartheta_j+E_j$ has a single-valued conjugate. We write~$\mathsf E(\Om,p)\in\RR^g/\ZZ^g$ for its class, which does not depend on the choice of the functions~$\vartheta_j$.

\emph{Conformal maps.} Let~$\psi$ be a conformal map of~$\Om$ onto a domain~$\Om'$ bounded by circles that preserves the labels. We claim that
\begin{equation}\label{eq:shift-invariant}
 \mathsf E(\Om,p)=\mathsf E(\Om',\psi(p))\,.
\end{equation}
The derivative~$\psi'$ has no zeros. If~$\gamma$ is a smooth simple loop in~$\Om$ separating~$B_j$ from the other components, the tangents of~$\gamma$ and~$\psi(\gamma)$ turn by the same angle, so~$\arg\psi'$ has no increment along~$\gamma$. Hence~$\log\psi'$ is single-valued, and~$\arg\psi'$ is a harmonic function with a single-valued conjugate. Away from the corners~$\psi'$ extends continuously and without zeros to~$\partial\Om$, by reflection in the sides of a polygon and by the Kellogg--Warschawski theorem on a smooth curve. Let~$t'$ be the unit tangent of~$\partial\Om'$. Then~$\arg t'(\psi(z))=\arg t(z)+\arg\psi'(z)$ modulo~$2\pi$. At a corner~$z_0$ of interior angle~$\pi\beta$ reflection shows that near~$z_0$ the map~$\psi$ is an analytic function of~$(z-z_0)^{1/\beta}$ whose derivative at zero does not vanish. Thus~$\psi'(z)$ is the product of~$(z-z_0)^{1/\beta-1}$ and a continuous function without zeros. When~$z$ passes~$z_0$ along the oriented boundary, the angle of~$z-z_0$ decreases by~$\pi\beta$. Hence~$\arg\psi'$ changes by~$-\pi(1-\beta)$, and this is the opposite of the turn of~$t$ at~$z_0$. It follows that~$\vartheta_j+(2\pi)^{-1}\arg\psi'$ is continuous on~$B_j\setminus\{p_j\}$ and differs by an integer constant from the corresponding function on~$\psi(B_j)$ composed with~$\psi$. Since~$\arg\psi'$ is bounded and has a single-valued conjugate, the characterization of~$\mathsf E$ proves~\eqref{eq:shift-invariant}.

\emph{Motion of a mark.} The angle of~$t$ increases by~$2\pi$ on a counterclockwise circuit of any component. If~$p_c$ moves clockwise along an arc~$I\subset B_c$ and the other values of~$\vartheta_c$ are kept, then~$\vartheta_c$ decreases by one on~$I$. This holds for every~$0\le c\le g$. By~\eqref{eq:shift-b} a continuous determination of~$U_\Om\,\mathsf E(\Om,p)=-b(p)$ then changes by
\begin{equation}\label{eq:shift-move}
 \int_I\partial_{\mathsf n}\omega\,\dd s\,,\qquad\omega=(\omega_1,\ldots,\omega_g)\,.
\end{equation}

\paragraph{The columns as holomorphic functions.}
We call~$\Om$ a \emph{circular domain} if its boundary components are circles. Let~$G$ be the Dirichlet inverse of~$-\Delta$ on~$\Om$. For the marks put~$\mathsf H_i(x)=-\partial_{\mathsf n,z}G(x,z)|_{z=p_i}$, a positive harmonic function that vanishes on~$\partial\Om\setminus\{p_i\}$. We regard a complex number as the real-linear map of~$\mathbb C=\RR^2$ given by multiplication, so a product of complex numbers and real-linear maps is a composition. Traces are taken over~$\RR^2$, and~$\bar\partial=\frac12(\partial_1+\ii\partial_2)$.

\begin{lemma}\label{lem:shift-column}
Let~$\Om$ be a circular domain with marks~$p$. For~$y\in\Om$ and~$\sigma\in\mathbb C$ there is a unique holomorphic function~$x\mapsto\mathsf F_p(x,y)\sigma$ on~$\Om\setminus\{y\}$ with the following properties.
\begin{enumerate}
\renewcommand{\theenumi}{\alph{enumi}}
\renewcommand{\labelenumi}{\textup{(\theenumi)}}
\item\label{col:pole} The function~$\mathsf F_p(x,y)\sigma-\sigma/(2\pi(x-y))$ is bounded near~$y$.
\item\label{col:real} It extends continuously to~$\partial\Om\setminus\{p_1,\ldots,p_g\}$, is real there and vanishes at~$p_0$.
\item\label{col:marks} For~$1\le i\le g$ the product~$(x-p_i)\mathsf F_p(x,y)\sigma$ is bounded near~$p_i$.
\end{enumerate}
The map~$\mathsf F_p(x,y)$ is real-linear in~$\sigma$. It depends real-analytically on the marks, and continuously on the circles and the marks, locally uniformly in~$x\ne y$. Let~$k\ge2$, let~$\alpha_1,\ldots,\alpha_k$ be smooth real one-forms with disjoint compact supports in~$\Om$, and put~$a_j=\alpha_{j,x}+\ii\alpha_{j,y}$. If the deletion sites converge to~$p$, the joint cumulant of~$Z_\delta(\alpha_1),\ldots,Z_\delta(\alpha_k)$ converges to
\begin{equation}\label{eq:shift-trace}
 \kappa_p(\alpha_1,\ldots,\alpha_k)=(-1)^{k-1}\sum_{(j_1,\ldots,j_k)}\int_{\Om^k}
 \tr\Big(\prod_{l=1}^ka_{j_l}(x_{j_l})\,\mathsf F_p(x_{j_l},x_{j_{l+1}})\Big)\,\dd^2x_1\cdots\dd^2x_k\,.
\end{equation}
The sum is over the~$(k-1)!$ cyclic orders of~$1,\ldots,k$. The factors are multiplied from left to right, and~$j_{k+1}=j_1$.
\end{lemma}

\begin{proof}
\emph{Uniqueness.}
Let~$f$ be the difference of two functions with these properties. It is holomorphic in~$\Om$. Reflection in the circles extends it across the boundary with at most simple poles at~$p_1,\ldots,p_g$. Since~$f$ is real on the boundary near~$p_i$, its residue there is a real multiple of~$t(p_i)$. For suitable real~$c_i$ the function~$\operatorname{Im}f-\sum_ic_i\mathsf H_i$ is therefore bounded. It vanishes on the boundary off the marks, so it is zero. The flux of~$G(\cdot,z)$ towards~$B_j$ through a loop about~$B_j$ is~$-\omega_j(z)$, or~$1-\omega_j(z)$ if~$z$ lies between the loop and~$B_j$. Hence the flux of~$\mathsf H_i$ towards~$B_j$ is~$\partial_{\mathsf n}\omega_j(p_i)$. As~$f$ is single-valued, the fluxes of~$\operatorname{Im}f$ vanish and
\begin{equation*}
 \sum_{i=1}^gc_i\,\partial_{\mathsf n}\omega_j(p_i)=0\qquad(1\le j\le g)\,.
\end{equation*}
For~$j\ne i$ we have~$\partial_{\mathsf n}\omega_j(p_i)<0$, while~$\sum_{j=1}^g\partial_{\mathsf n}\omega_j(p_i)=-\partial_{\mathsf n}\omega_0(p_i)>0$. The matrix is strictly diagonally dominant and~$c=0$. Thus~$f$ is a real constant. It vanishes at~$p_0$.

\emph{Existence.}
First let~$|\sigma|=1$. Write~$\partial_{\ii\sigma}$ for the derivative in the direction~$\ii\sigma$. Let~$c\in\RR^g$ solve~$\sum_ic_i\partial_{\mathsf n}\omega_j(p_i)=-\partial_{\ii\sigma}\omega_j(y)$ for~$1\le j\le g$ and put
\begin{equation}\label{eq:shift-Q}
 Q(x)=\partial_{\ii\sigma,y}G(x,y)-\sum_{i=1}^gc_i\mathsf H_i(x)\,.
\end{equation}
This is the function~$Q(x,y;\sigma)$ of Section~\ref{curr} for the tangent~$\sigma$ and the left normal~$\ii\sigma$. It vanishes on~$\partial\Om\setminus\{p_1,\ldots,p_g\}$. It has no flux towards the inner components by the choice of~$c$, and none through small circles about~$y$. Hence there is a unique function~$P$ on~$\Om\setminus\{y\}$ with~$\nabla P=J\nabla Q$ and~$P(p_0)=0$, the limiting primal column. The Cauchy--Riemann equations show that~$P-\ii Q$ is holomorphic. Near~$y$ the function~$Q$ differs by a bounded harmonic function from
\begin{equation*}
 -\frac1{2\pi}\,\partial_{\ii\sigma,y}\log|x-y|=-\frac1{2\pi}\operatorname{Im}\frac{\sigma}{x-y}\,.
\end{equation*}
Thus~$P-\ii Q$ has the three properties. Multiplication by real numbers and addition preserve them, so uniqueness gives existence and real linearity for all~$\sigma$.

The functions~$G(x,\cdot)$ and~$\omega_j$ extend harmonically across the circles by reflection. Hence~$\mathsf H_i$, the coefficients~$c_i$ and the normalization at~$p_0$ are real-analytic in the marks. The solution of the Dirichlet problem and its derivatives up to the boundary depend continuously on the circles. This proves the asserted dependence.

\emph{Cumulants.}
In the proof of Corollary~\ref{cor:fixed-shift} only the ordered partitions into singletons contribute. For~$|\tau_i|=1$ and~$\nu_i=\ii\tau_i$ the numbers~$\alpha_i\cdot\tau_i$ and~$\alpha_i\cdot\nu_i$ are the real and imaginary parts of~$\overline{\tau_i}a_i$. The limit of the singleton factor in the proof of Proposition~\ref{currlaw} is therefore
\begin{equation*}
 (\alpha_i\cdot\tau_i)P(x_i,x_j;\tau_j)+(\alpha_i\cdot\nu_i)Q(x_i,x_j;\tau_j)
 =\operatorname{Re}\big(\overline{\tau_i}\,a_i\mathsf F_p(x_i,x_j)\tau_j\big)\,,
\end{equation*}
the real inner product of~$\tau_i$ and~$a_i\mathsf F_p(x_i,x_j)\tau_j$. As in that proof the tensors~$\tau_i\otimes\tau_i$ contract to area times the identity, which turns the cyclic products into traces. The coefficient of an ordered partition is~$(-1)^{k-1}/k$ and each cyclic order occurs~$k$ times.
\end{proof}

We combine the lemma with Proposition~\ref{currlaw}. For~$v_1,\ldots,v_k\in\RR^g$ let~$\Lambda_k(e)[v_1,\ldots,v_k]$ be the joint cumulant of~$v_1\cdot N,\ldots,v_k\cdot N$ for~$N$ of law~$\mu_e$. As in the proof of Corollary~\ref{cor:fixed-shift} put~$T(\alpha)_i=\int_\Om\omega_i\curl\alpha\,\dd^2z$. For~$e=e(\Om,p)$ and forms with disjoint supports
\begin{equation}\label{eq:shift-cumulants}
 \kappa_p(\alpha_1,\ldots,\alpha_k)=\Lambda_k(e)[T(\alpha_1),\ldots,T(\alpha_k)]
 +\ind_{\{k=2\}}\,\pi^{-1}\big\langle\curl\alpha_1,(-\Delta_\Om)^{-1}\curl\alpha_2\big\rangle\,.
\end{equation}
By that proof the forms supported in any given disk realize all values of~$T$, and the arrays~$\Lambda_k(e)$ with~$k\ge2$ determine~$e$ modulo~$\ZZ^g$. The mass~$\mu_e(l)$ is proportional to~$\exp(-\frac{\pi}{2}\|l\|_\Om^2+\pi\,l^{\mathsf T}U_\Om e)$ in~$l\in\ZZ^g$. Hence~$\Lambda_k(e)$ is the~$k$th derivative at~$\pi U_\Om e$ of the function~$\log\sum_{l\in\ZZ^g}\exp(-\frac{\pi}{2}\|l\|_\Om^2+u\cdot l)$ of~$u\in\RR^g$. This function is even and real-analytic. For~$w\in\RR^g$ we get
\begin{equation}\label{eq:shift-hierarchy}
 \frac{\dd}{\dd r}\Lambda_k(e+rw)[v_1,\ldots,v_k]\Big|_{r=0}=\Lambda_{k+1}(e)[v_1,\ldots,v_k,\pi U_\Om w]\,,\qquad
 \Lambda_k(-e)=(-1)^k\Lambda_k(e)\,.
\end{equation}

\begin{lemma}\label{lem:shift-motion}
On a circular domain the class~$e(\Om,p)-\mathsf E(\Om,p)$ does not depend on~$p$.
\end{lemma}

\begin{proof}
Let one mark~$p_c$ move clockwise along~$B_c$ while the others are fixed. Let~$s$ be the distance it has covered, write~$p=p(s)$ and put~$w(s)=\partial_{\mathsf n}\omega(p_c(s))$. Then~$p_c'(s)=t$ if~$c\ge1$ and~$p_0'(s)=-t$ if~$c=0$, with~$t$ the unit tangent at the moving mark.

\emph{A function with one pole.}
Fix a closed disk~$B\subset\Om$ and forms~$\beta_1,\ldots,\beta_g$ supported in~$B$ for which~$T(\beta_1),\ldots,T(\beta_g)$ are the coordinate vectors. Let~$\alpha^s=-\pi\sum_jw_j(s)\beta_j$, so that~$T(\alpha^s)=-\pi w(s)$, and let~$a^s=\alpha^s_x+\ii\alpha^s_y$. We construct a function~$\varphi_s$ on~$\Om$ with~$2\bar\partial\varphi_s=-a^s$ that is real on~$\partial\Om\setminus\{p_c\}$ and for which~$\varphi_s(x)-t/(x-p_c)$ is bounded near~$p_c$.

Put~$h(x)=\int_\Om G(x,z)\curl\alpha^s(z)\,\dd^2z-\pi\mathsf H_c(x)$. Then~$h$ vanishes on~$\partial\Om\setminus\{p_c\}$. Its flux towards~$B_j$ is~$-T(\alpha^s)_j-\pi w_j(s)=0$. Since~$-\Delta h=\curl\alpha^s$, the vector field~$-J\nabla h-\alpha^s$ has zero curl. Its integral along a loop about~$B_j$ that avoids~$B$ is, up to sign, the flux of~$h$, which vanishes. Hence~$-J\nabla h-\alpha^s=\nabla\tilde h$ for a function~$\tilde h$ on~$\Om$. Then~$\varphi_s=\tilde h+\ii h$ satisfies~$2\bar\partial\varphi_s=-a^s$ and is real on~$\partial\Om\setminus\{p_c\}$. In the upper half-plane with boundary point~$0$ and~$t=1$ the kernel~$\mathsf H_c(x)$ is~$-\pi^{-1}\operatorname{Im}(1/x)$. Therefore~$h(x)-\operatorname{Im}(t/(x-p_c))$ is bounded near~$p_c$ and has smooth boundary values there. It is smooth up to the boundary near~$p_c$, and so is its conjugate. This is the required behavior at~$p_c$.

\emph{The derivative of the columns.}
For~$y\in\Om\setminus B$ and~$\sigma\in\mathbb C$ we claim that
\begin{equation}\label{eq:shift-derivative}
 \partial_s\mathsf F_p(x,y)\sigma=\varphi_s(x)\mathsf F_p(x,y)\sigma-\mathsf F_p(x,y)\varphi_s(y)\sigma
 +\int_B\mathsf F_p(x,z)a^s(z)\mathsf F_p(z,y)\sigma\,\dd^2z\,.
\end{equation}
We show that the difference of the two sides has the properties of Lemma~\ref{lem:shift-column} with~$\sigma=0$. At~$y$ the poles of the first two terms on the right cancel. The left side has no pole there, since the singular part of~$\mathsf F_p(x,y)\sigma$ does not depend on~$s$. The operator~$2\bar\partial$ in the variable~$x$ sends~$1/(2\pi x)$ to the unit mass at zero. It therefore sends the integral to~$a^s(x)\mathsf F_p(x,y)\sigma$ and the first term to~$-a^s(x)\mathsf F_p(x,y)\sigma$. Hence the right side is holomorphic in~$\Om\setminus\{y\}$. Both sides are real on the boundary off the marks. At the fixed inner marks they have at most simple poles.

It remains to examine~$p_c$ and~$p_0$. If~$c\ge1$, then~$\mathsf F_p(x,y)\sigma-r_st/(x-p_c)$ is bounded near~$p_c$ for some real~$r_s$, and~$p_c'(s)=t$. Both sides of~\eqref{eq:shift-derivative} are equal to~$r_st^2/(x-p_c)^2$ up to a simple pole, and both vanish at~$p_0$. If~$c=0$, we differentiate~$\mathsf F_p(p_0(s),y)\sigma=0$ using~$p_0'(s)=-t$. At~$x=p_0$ the left side is thus~$t$ times the complex derivative of~$x\mapsto\mathsf F_p(x,y)\sigma$. The right side has the same value, since~$\varphi_s$ has the pole~$t/(x-p_0)$ and the other two terms vanish. Lemma~\ref{lem:shift-column} now gives~\eqref{eq:shift-derivative}.

\emph{The cumulants.}
Let~$\alpha_1,\ldots,\alpha_k$ have disjoint supports outside~$B$. Differentiate~\eqref{eq:shift-trace} and insert~\eqref{eq:shift-derivative}. Since multiplications by complex numbers commute, the first two terms cancel between neighboring factors of each cyclic product. The integral inserts a factor~$a^s\mathsf F_p$ at one place of a cyclic order of~$1,\ldots,k$. All cyclic orders of~$k+1$ elements arise in this way, each once. In view of the sign in~\eqref{eq:shift-trace},
\begin{equation*}
 \partial_s\kappa_p(\alpha_1,\ldots,\alpha_k)=-\kappa_p(\alpha_1,\ldots,\alpha_k,\alpha^s)\qquad(k\ge2)\,.
\end{equation*}
The vectors~$T(\alpha_j)$ and the last term of~\eqref{eq:shift-cumulants} do not depend on the marks. For~$e(s)=e(\Om,p(s))$ and all~$v_1,\ldots,v_k\in\RR^g$ we conclude that
\begin{equation}\label{eq:shift-ode}
 \partial_s\Lambda_k(e(s))[v_1,\ldots,v_k]=\Lambda_{k+1}(e(s))[v_1,\ldots,v_k,\pi w(s)]\qquad(k\ge2)\,.
\end{equation}

\emph{Comparison.}
Let~$\tilde e(s)$ be the solution of~$U_\Om\tilde e'(s)=w(s)$ for which~$\tilde e(0)$ represents~$e(0)$. By~\eqref{eq:shift-hierarchy} it also satisfies~\eqref{eq:shift-ode}. Iteration of~\eqref{eq:shift-ode} expresses every derivative of~$\Lambda_k(e(s))$ at~$s=0$ by the arrays~$\Lambda_l(e(0))$ with~$l>k$ and the derivatives of~$w$ at zero. Hence~$\Lambda_k(e(s))$ and~$\Lambda_k(\tilde e(s))$ have the same derivatives of all orders at~$s=0$. Both are real-analytic in~$s$, the first by Lemma~\ref{lem:shift-column} and~\eqref{eq:shift-cumulants}. They agree for all~$s$ and all~$k\ge2$, so~$\tilde e(s)$ represents~$e(s)$. By~\eqref{eq:shift-move} the class~$\mathsf E(\Om,p(s))$ changes by the same amount. Any two choices of marks are connected by moving one mark at a time.
\end{proof}

\begin{lemma}\label{lem:shift-reversal}
Let~$p$ and~$p'$ be marks of a circular domain with~$\mathsf E(\Om,p)+\mathsf E(\Om,p')=0$. Then~$e(\Om,p)+e(\Om,p')=0$.
\end{lemma}

\begin{proof}
\emph{A differential with zeros and poles at the marks.}
Let~$\vartheta_j$ and~$\vartheta_j'$ belong to~$p$ and~$p'$. By assumption~$U_\Om^{-1}(b(p)+b(p'))$ is an integer vector. Adding integers to the functions~$\vartheta_j'$ we can achieve~$b(p)+b(p')=0$. By~\eqref{eq:shift-conjugate} the bounded harmonic function~$h$ with boundary values~$\frac12(\vartheta_j+\vartheta_j')$ on~$B_j$ then has a single-valued conjugate~$\tilde h$. Put~$W=\exp(-2\pi\ii(h+\ii\tilde h))$. This is a holomorphic function without zeros in~$\Om$. Since~$2\pi\vartheta_j$ and~$2\pi\vartheta_j'$ are determinations of the angle of~$t$, the number~$2\pi h$ equals this angle modulo~$\pi$. Hence~$Wt$ is real on~$\partial\Om$ off the marks.

In the direction of~$t$ the function~$h$ jumps at~$p_j$ and at~$p_j'$ by~$\frac12$ if~$j\ge1$ and by~$-\frac12$ if~$j=0$. Let~$\zeta$ be a conformal coordinate sending such a point to zero and~$\Om$ locally to the upper half-plane. If the point is not a mark of both~$p$ and~$p'$, then~$h+(2\pi)^{-1}\arg\zeta$ for~$j\ge1$, and~$h-(2\pi)^{-1}\arg\zeta$ for~$j=0$, is smooth up to the boundary. Thus~$W$ has simple zeros at~$p_j$ and~$p_j'$ for~$j\ge1$ and simple poles at~$p_0$ and~$p_0'$. If~$p_j=p_j'$ the zero or pole is double.

\emph{Exchange of rows and columns.}
Let~$x\ne y$ be points of~$\Om$ and let~$\sigma,\tau\in\mathbb C$. The differential
\begin{equation*}
 \mathsf F_p(z,x)\sigma\cdot\mathsf F_{p'}(z,y)\tau\cdot W(z)\,\dd z
\end{equation*}
is real along~$\partial\Om$. At the inner marks the zeros of~$W$ cancel the poles of the two columns, and at~$p_0$ and~$p_0'$ the zeros of the columns cancel the poles of~$W$. The integral over~$\partial\Om$ is thus real. By the residue theorem it is~$2\pi\ii$ times the sum of the residues at~$x$ and~$y$. The real part of this sum vanishes, that is
\begin{equation}\label{eq:shift-residues}
 \operatorname{Re}\big(\sigma\,W(x)\mathsf F_{p'}(x,y)\tau\big)
 +\operatorname{Re}\big(\tau\,W(y)\mathsf F_p(y,x)\sigma\big)=0\,.
\end{equation}
Let~$\mathsf c$ be complex conjugation, and let~$A^{\mathsf T}$ denote the transpose of a real-linear map~$A$ for the inner product~$\operatorname{Re}(\overline zw)$ on~$\mathbb C$. For~$z\in\mathbb C$ we have~$z^{\mathsf T}=\overline z=\mathsf cz\mathsf c$ as maps, so~$\mathsf cz$ is symmetric. Since~$\operatorname{Re}(\sigma z)$ is the inner product of~$\sigma$ and~$\mathsf cz$, \eqref{eq:shift-residues} is equivalent to
\begin{equation}\label{eq:shift-exchange}
 \mathsf F_{p'}(x,y)=-W(x)^{-1}\,\mathsf c\,\mathsf F_p(y,x)^{\mathsf T}\,\mathsf c\,W(y)\,.
\end{equation}

\emph{The cumulants.}
Insert~\eqref{eq:shift-exchange} in~\eqref{eq:shift-trace} for the marks~$p'$. The factors~$W$ cancel around each cycle, and~$\mathsf ca_j\mathsf c=a_j^{\mathsf T}$. The trace for the cyclic order~$(j_1,\ldots,j_k)$ becomes
\begin{equation*}
 (-1)^k\tr\big(a_{j_1}^{\mathsf T}\mathsf F_p(x_{j_2},x_{j_1})^{\mathsf T}\,a_{j_2}^{\mathsf T}\mathsf F_p(x_{j_3},x_{j_2})^{\mathsf T}
 \cdots a_{j_k}^{\mathsf T}\mathsf F_p(x_{j_1},x_{j_k})^{\mathsf T}\big)\,.
\end{equation*}
By transposition this is~$(-1)^k$ times the trace for the marks~$p$ and the reversed cyclic order. Summation gives~$\kappa_{p'}=(-1)^k\kappa_p$ for forms with disjoint supports. By~\eqref{eq:shift-cumulants} and~\eqref{eq:shift-hierarchy},
\begin{equation*}
 \Lambda_k(e(\Om,p'))=(-1)^k\Lambda_k(e(\Om,p))=\Lambda_k(-e(\Om,p))\qquad(k\ge2)\,.
\end{equation*}
These arrays determine the class, so~$e(\Om,p')=-e(\Om,p)$.
\end{proof}

\begin{proof}[Proof of Theorem~\ref{thm:shift}]
\emph{Conformal invariance.}
Let~$\psi:\Om\to\Om'$ be as in the last assertion of the theorem. By the covariance in Section~\ref{curr} the limiting cumulants of forms~$\alpha_1,\ldots,\alpha_k$ on~$\Om'$ with disjoint supports, for the marks~$\psi(p)$, are those of the forms~$\psi^*\alpha_1,\ldots,\psi^*\alpha_k$ on~$\Om$ for the marks~$p$. The matrix of Dirichlet energies and the Green function are conformally invariant, and~$T(\psi^*\alpha)=T(\alpha)$. Since the cumulants of order at least two determine the class,~$e(\Om,p)=e(\Om',\psi(p))$. By~\eqref{eq:shift-invariant} it now suffices to prove~$e(\Om,p)=\mathsf E(\Om,p)$ for circular domains whose outer boundary is the unit circle. Put
\begin{equation*}
 \mathsf d(\Om)=e(\Om,p)-\mathsf E(\Om,p)\in\RR^g/\ZZ^g\,,
\end{equation*}
which does not depend on~$p$ by Lemma~\ref{lem:shift-motion}.

\emph{The difference has order two.}
Fix~$p$ and let~$p'=(p_0,p_1',\ldots,p_g')$, where~$p_c'$ is at the clockwise angle~$2\pi y_c$ on~$B_c$ and~$y=(y_1,\ldots,y_g)\in\RR^g$. By~\eqref{eq:shift-move} and~\eqref{eq:shift-flux} a continuous determination of~$\mathsf E(\Om,p')$ increases by the~$c$th coordinate vector when~$y_c$ increases by one. It is a continuous map of~$\RR^g$ to itself at bounded distance from the identity, hence it is onto. We can therefore choose~$p'$ with~$\mathsf E(\Om,p')=-\mathsf E(\Om,p)$. Lemma~\ref{lem:shift-reversal} gives~$e(\Om,p')=-e(\Om,p)$. Subtracting, we obtain~$\mathsf d(\Om)=-\mathsf d(\Om)$.

\emph{The difference depends only on~$g$.}
Consider all circular domains with~$g$ labeled holes in the unit disk. They form a connected set, since one can first shrink the inner circles and then move their centers. We show that~$\mathsf d$ is continuous. For~$\mathsf E(\Om,p)$ continuity follows from~\eqref{eq:shift-b}. Let the circles and marks of~$(\Om_m,p_m)$ converge to those of~$(\Om,p)$. For fixed forms with disjoint compact supports in~$\Om$, all terms of~\eqref{eq:shift-cumulants} converge by Lemma~\ref{lem:shift-column} and the continuity of the Dirichlet problem. If~$e(\Om_m,p_m)$ tends to a class~$e_\infty$ along a subsequence, the arrays~$\Lambda_k(e_\infty)$ and~$\Lambda_k(e(\Om,p))$ for~$U_\Om$ therefore agree for~$k\ge2$, and~$e_\infty=e(\Om,p)$. Since~$\RR^g/\ZZ^g$ is compact, this proves continuity. The function~$\mathsf d$ takes values in the finite set of elements of order at most two, so it is constant.

\emph{The example.}
Let~$\Om$ be the polygonal domain of Proposition~\ref{prop:free-example} with the top deletion. Its marks lie at the highest points of the components on the vertical axis. The proof of that proposition shows that~$e(\Om,p)$ is the class of~$\frac12\mathbf 1$. Reflection~$z\mapsto\hat z$ in this axis preserves each component, each mark and each~$\omega_i$. It reverses the orientation of~$\partial\Om$, so~$t(\hat z)=\overline{t(z)}$. Consequently~$\vartheta_j(z)+\vartheta_j(\hat z)$ is an integer constant on~$B_j\setminus\{p_j\}$. We evaluate it at the lowest point of~$B_j$. For~$j=0$ the tangent has angles~$-\pi/3$ and~$\pi/3$ on the two sides meeting there. The constant is zero for a suitable choice of~$\vartheta_0$. For~$j\ge1$ the domain lies below the lowest side of the hole, so~$t$ points to the left. With~$\vartheta_j=\frac12$ on this side the constant is one. By symmetry of~$\partial_{\mathsf n}\omega_i\,\dd s$ and~\eqref{eq:shift-flux},
\begin{equation*}
 b_i(p)=\frac12\sum_{j=0}^g\int_{B_j}\big(\vartheta_j(z)+\vartheta_j(\hat z)\big)\partial_{\mathsf n}\omega_i\,\dd s
 =\frac12\sum_{j=1}^g(U_\Om)_{ij}\,.
\end{equation*}
Hence~$\mathsf E(\Om,p)$ is the class of~$-\frac12\mathbf 1$, which is also that of~$\frac12\mathbf 1$. By conformal invariance~$\mathsf d$ vanishes at the circular domains equivalent to~$\Om$. There is such an example for every~$g\ge1$, so~$\mathsf d=0$ in all cases.
\end{proof}

\clearpage
\appendix
\section{Enclosure by a uniformly chosen separating loop}\label{app:enclosure}

The harmonic part of the limiting field determines an average over the separating loops at each fixed count. We use the field only through smooth tests. The passage to individual points will use the geometry of the curves.

\begin{proposition}\label{thm:geometry}
Let~$A$ be a Jordan annulus and fix a relative height difference~$n\in\ZZ$. Use either annular model and any of the conditionings of Theorem~\ref{main}\clauseref{case:diff}--\clauseref{case:pair} with this difference. Fix~$k\ge1$ with~$k\ge |n|$ and~$k-n$ even. Condition further on exactly~$k$ essential loops and choose one of them uniformly. Its probability of enclosing~$b$ converges to the harmonic measure~$\omega(b)$ of the inner boundary, locally uniformly for~$b\in A$ off the discrete edges. The same conclusion holds starting from the free law and conditioning only on~$K_\delta=k$ for any fixed~$k\ge1$.
\end{proposition}

\begin{proof}
\emph{One law for each count.}
Work first in the free limit of the unmarked annulus given by Theorem~\ref{main}\clauseref{case:free}. Write~$\Gamma$ for the unoriented curves,~$\mathcal A$ for their separating subcollection,~$K=|\mathcal A|$ and~$p_k=\PP(K=k)$. Conditional on~$D=n$ use the signed realization of Section~\ref{sec:identify} with field~$H=\Psi_n/a$. This is the coupling used in Theorem~\ref{thm:chambers}\clauseref{ch:mix}.

For every~$k\ge1$ the event~$D=k$ has positive probability under~$\eta_{1/2}$, and~$K=k$ has positive probability given~$D=k$ by Corollary~\ref{cor:annulus}. Hence~$p_k>0$. By the same corollary, for every admissible~$n$ the law of~$\Gamma$ given~$D=n,K=k$ is the same. Indeed each such law is the limit of the free discrete law conditioned only on~$K_\delta=k$. Mixing over~$n$ identifies this common law with that of~$\Gamma$ given~$K=k$ in our free limit.

\emph{A generating function for enclosure.}
Fix a real~$f\in C_c^\infty(A)$. Write~$J(b)$ for the number of loops in~$\mathcal A$ whose bounded interiors contain~$b$. For~$\gamma\in\mathcal A$ write~$B_\gamma$ for the bounded component of the complement of its trace and put
\begin{equation*}
 u_\gamma=\int_{A\cap B_\gamma} f(b)\,\dd^2 b,\qquad
 w=\langle\omega,f\rangle\,.
\end{equation*}
Thus~$\sum_{\gamma\in\mathcal A}u_\gamma=\langle J,f\rangle$. Given~$\Gamma$, the signs on~$\mathcal A$ are independent and fair and their sum is~$D$ by Theorem~\ref{thm:chambers}\clauseref{ch:mix}. In particular
\begin{equation*}
 \E[D^2\mid\Gamma]=K,\qquad \E K=\E D^2<\infty\,,
\end{equation*}
since~$D$ is a difference of two lattice Gaussians.

By~\eqref{eq:shifted-field}, given~$D$ the variable~$\langle H,f\rangle$ has mean~$Dw$ and a finite variance independent of~$D$. It is integrable, as is the separating contribution, bounded in absolute value by~$K\|f\|_1$. In the signed series of Section~\ref{sec:identify}, conditional on~$\Gamma,D$ and the separating signs, the contractible signs are independent and fair. The coefficients of their contributions to this test are square summable by the squared-area bound there. Thus the contractible sum has conditional mean zero by conditional~$L^2$ convergence.

For real~$t$, conditioning first on~$D$ gives
\begin{equation*}
 \E\big[e^{\ii tD}(\langle H,f\rangle-Dw)\big]=0\,.
\end{equation*}
Compute the same expectation by conditioning on~$\Gamma$. Each separating loop contributes~$\sigma_\gamma(u_\gamma-w)$ before multiplication by~$e^{\ii tD}$. Its sign contributes the factor~$\E[\sigma_\gamma e^{\ii t\sigma_\gamma}\mid\Gamma]=\ii\sin t$, and each of the other separating signs contributes~$\cos t$. The empty collection contributes zero. Thus
\begin{equation*}
 0=\ii\sin t\sum_{k\ge1}p_k(\cos t)^{k-1}
      \E\big[\langle J-k\omega,f\rangle\mid K=k\big]\,.
\end{equation*}
The coefficient of~$(\cos t)^{k-1}$ in the sum has absolute value at most~$p_k k\|f\|_1$, since~$0\le J\le k$ on this event and~$0\le\omega\le1$. The bounds sum to~$\|f\|_1\E K<\infty$. For~$0<t<\pi$ we can divide by~$\ii\sin t$. The resulting power series vanishes throughout~$(-1,1)$, so every coefficient vanishes. By positivity of~$p_k$ and Fubini's theorem,
\begin{equation*}
 \int_A f(b)\left(\E[J(b)/k\mid K=k]-\omega(b)\right)\dd^2 b=0
 \qquad(k\ge1)\,.
\end{equation*}

\emph{From tests to points.}
In the unmarked free model, Lemma~\ref{lem:patch} gives \textup{(P)} and \textup{(D)} and Proposition~\ref{prop:ann-boundary} gives confinement. Proposition~\ref{prop:regular} therefore excludes a hit of any fixed~$b\in A$ by a limiting trace. This remains true given~$K=k$, an event of positive probability. Almost surely under this conditioning the finitely many separating traces all have positive distance from~$b$. Hence~$J$ is constant near~$b$ for that realization. Bounded convergence makes~$b\mapsto\E[J(b)/k\mid K=k]$ continuous. The test identity and continuity of~$\omega$ give equality everywhere in~$A$.

Finally take any conditioning in the proposition and any deterministic sequence~$b_\delta\to b\in A$ off the discrete edges. Corollary~\ref{cor:annulus} gives convergence to the common law at count~$k$. Couple along any sequence of meshes so that the matching distance tends to zero almost surely. The fixed disk in the hole ensures that the~$k$ essential curves are paired with their limiting partners for all sufficiently fine meshes, as in the proof of that corollary. Translate the paired curves by~$-b_\delta$ and~$-b$, respectively. Their uniform distances up to reparametrization and reversal still tend to zero, and the limiting traces miss the origin. Straight-line homotopy now preserves absolute winding about the origin for every pair. Thus the fraction of the~$k$ discrete loops enclosing~$b_\delta$ tends almost surely to~$J(b)/k$. Its expectation is the desired uniform-choice probability and tends to~$\omega(b)$ by bounded convergence. Failure of uniformity on a compact subset would give a sequence of offending points with a convergent subsequence, contradicting this conclusion and continuity of~$\omega$.
\end{proof}

\paragraph{Acknowledgements.}
This work was supported by the U.S. National \mbox{Science} Foundation under award No.~\mbox{DMS-2512154} and by the Simons Foundation under grant No.~\mbox{SFI-MPS-TSM-00025603}.

\paragraph{AI use.}
The author initiated and directed this research. The proofs were developed through extensive, iterative discussions with ChatGPT. Codex and Claude Code helped refine the exposition and generated Lean~4 formalizations of parts of the proofs. The author takes full responsibility.

\clearpage
\phantomsection

\end{document}